\documentclass[10pt, letterpaper,reqno]{amsart}
\usepackage[left=1in,right=1in,bottom=0.7in,top=0.7in]{geometry}
\usepackage{amsfonts}
\usepackage{amsmath, amssymb}
\usepackage{graphicx}
\usepackage[font=small,labelfont=bf]{caption}
\usepackage{epstopdf}
\usepackage{xcolor}
\usepackage{amsthm}
\usepackage{float}
\usepackage{enumitem}
\usepackage{pgfplots}
\usepackage{listings}
\usepackage{longtable}
\usepackage{mathrsfs}
\usepackage{dsfont}
\usepackage{mathtools}
\usepackage{dsfont}
\usepackage{stmaryrd}
\usepackage[pdfpagelabels,hyperindex]{hyperref}
\hypersetup{linkbordercolor=green}

\newcommand*{\rom}[1]{\expandafter\@slowromancap\romannumeral #1@}
 \colorlet{lgray}{white!80!black}
\colorlet{lred}{white!85!red}
\colorlet{lgreen}{white!60!green}
\colorlet{dgreen}{black!30!green}
\colorlet{lpurple}{white!60!purple}
\colorlet{lblue}{white!60!blue}
\definecolor{green}{rgb}{0.1,0.8,0.1}
\definecolor{yellow}{rgb}{1.0,0.85,0.25}
\definecolor{purple}{rgb}{1.0, 0, 1.0}
\definecolor{blue}{rgb}{0, 0, 1.0}
\tikzstyle{unfused}=[lgray, line width=1.5pt, ->]
\tikzstyle{fused}=[lgray, line width=4pt, ->]
\tikzstyle{dual}=[black, line width=1pt, dashed]
\tikzstyle{lightdual}=[black, line width=0.5pt, dashed]
\tikzstyle{cut}=[black, line width=1.0pt]

\theoremstyle{plain}
\newtheorem{theorem}{Theorem}[section]
\newtheorem{lemma}[theorem]{Lemma}
\newtheorem{proposition}[theorem]{Proposition}
\newtheorem{corollary}[theorem]{Corollary}

\theoremstyle{remark}
\newtheorem{definition}[theorem]{Definition}
\newtheorem{remark}[theorem]{Remark}

\colorlet{shadecolor}{gray!20}
\pgfplotsset{compat=1.9}
\usetikzlibrary{shapes.multipart}
\usetikzlibrary{patterns}
\usetikzlibrary{shapes.multipart}
\usetikzlibrary{arrows}
\usetikzlibrary{decorations.markings}
\usepgflibrary{decorations.shapes}
\usetikzlibrary{decorations.shapes}
\usepgflibrary{shapes.symbols}
\usetikzlibrary{shapes.symbols}
\usetikzlibrary{decorations.pathreplacing}
\tikzstyle{fleche}=[>=stealth', postaction={decorate}, thick]
\tikzstyle{axis}=[->, >=stealth', thick, gray]
\tikzstyle{paths}=[>->, >=stealth', thick]
\tikzstyle{path}=[->, >=stealth', thick]
\tikzstyle{grille}=[dotted, gray]
\DeclareFontFamily{U}{mathx}{}
\DeclareFontShape{U}{mathx}{m}{n}{<-> mathx10}{}
\DeclareSymbolFont{mathx}{U}{mathx}{m}{n}
\DeclareMathAccent{\widehat}{0}{mathx}{"70}
\DeclareMathAccent{\widecheck}{0}{mathx}{"71}

\usepackage{romannum}
\usepackage{upgreek}

\usepackage[scr=boondoxo]{mathalfa}

\usepgflibrary{fpu}
\makeatletter
\let\NAT@parse\undefined
\makeatother

\author{Yuchen Liao}
\address
{
Yuchen Liao,
University of Science and Technology of China
}
\email{ycliao@ustc.edu.cn}

\author{Zongrui Yang}
\address
{
Zongrui Yang, 
University of California, Berkeley
}
\email{zongrui@berkeley.edu}

\author{Xincheng Zhang}
\address
{
Xincheng Zhang,
California Institute of Technology
}
\email{xczhang@caltech.edu}

\newcommand{\R}{\mathbb{R}}
\newcommand{\Z}{\mathbb{Z}}
\providecommand{\C}{}
\renewcommand{\C}{\mathbb{C}}
\newcommand{\PP}{\mathbb{P}}
\newcommand{\EE}{\mathbb{E}}
\newcommand{\one}{\mathds{1}}
\newcommand{\dd}{\mathsf{d}}
\newcommand{\ii}{\mathrm{i}}
\newcommand{\tr}{\mathsf{T}}
\newcommand{\pt}{\partial}
\DeclareMathOperator{\Tr}{Tr}
\DeclareMathOperator{\Pf}{Pf}
\DeclareMathOperator{\Det}{Det}
\DeclareMathOperator{\sgn}{sgn}
\DeclareMathOperator{\diag}{diag}
\DeclareMathOperator{\adj}{adj}
\DeclareMathOperator{\spn}{span}
\renewcommand{\Re}{\operatorname{Re}}
\renewcommand{\Im}{\operatorname{Im}}
\newcommand{\HN}{\mathcal{H}_N}
\newcommand{\HNz}{\mathcal{H}_N^0}
\newcommand{\peaks}{\mathcal{P}}
\newcommand{\emp}{\varnothing}
\newcommand{\full}{\mathrm{full}}
\newcommand{\Lc}{\mathscr{L}}
\newcommand{\Mch}{\mathcal{M}}
\newcommand{\Uc}{\mathcal{U}}
\newcommand{\cau}{\mathsf{c}}
\newcommand{\vv}{\mathsf{v}}
\newcommand{\Kpr}{\mathsf{K}}
\newcommand{\Upr}{\mathsf{U}}
\newcommand{\Apr}{\mathsf{A}}
\newcommand{\Cpr}{\mathsf{C}}
\newcommand{\KK}{\mathbb{K}}
\newcommand{\JJ}{\mathbb{J}}

\newcommand{\Fr}{\mathsf{F}}
\newcommand{\Dp}{\Delta_{+}}
\newcommand{\qst}{q_{\mathrm{st}}}
\newcommand{\ext}{\mathfrak{a}}
\newcommand{\exb}{\mathfrak{b}}
\newcommand{\Pro}{\mathsf{P}}
\newcommand{\Hop}{\mathsf{H}}
\newcommand{\Dop}{\mathsf{D}}
\newcommand{\Gop}{\mathsf{G}}
\newcommand{\Rop}{\mathsf{R}}
\newcommand{\Wop}{\mathsf{W}}
\newcommand{\Kop}{\mathcal{K}}
\newcommand{\Dst}{\mathscr{D}}
\newcommand{\Acal}{\mathcal{A}}
\newcommand{\Bcal}{\mathcal{B}}
\newcommand{\Rcal}{\mathcal{R}}
\newcommand{\Qcal}{\mathcal{Q}}
\newcommand{\Curve}{\mathcal{C}}
\newcommand{\UC}{\mathrm{UC}_L}
\newcommand{\ff}{\mathfrak{f}}
\newcommand{\fg}{\mathfrak{g}}
\newcommand{\fh}{\mathfrak{h}}
\newcommand{\nw}{\mathfrak{d}_0}
\newcommand{\Qs}{\mathscr{Q}}
\newcommand{\Rs}{\mathscr{R}}
\newcommand{\Ns}{\mathcal{N}}
\newcommand{\bW}{\mathbf{W}}
\newcommand{\bD}{\mathbf{D}}
\newcommand{\bR}{\mathbf{R}}
\newcommand{\bX}{\mathbf{X}}
\newcommand{\be}{\mathbf{e}}
\newcommand{\Eop}{\mathsf{E}}
\newcommand{\eps}{\varepsilon}
\newcommand{\Fc}{\mathscr{F}}
\newcommand{\Pc}{\mathbf{P}}
\newcommand{\BM}{\mathsf{B}}
\newcommand{\free}{\mathrm{free}}
\newcommand{\Hits}{\mathsf{X}}
\newcommand{\Srv}{\mathsf{Q}} 
\allowdisplaybreaks

\title[The open KPZ fixed point]{The open KPZ fixed point}  
\begin{document}
\pagenumbering{arabic}

\begin{abstract}
We construct the open KPZ fixed point, a Markov process of random height profiles on a finite interval with two boundary parameters, as the $1:2:3$ scaling limit of the totally asymmetric simple exclusion process (TASEP) with open boundaries, and we compute its transition probabilities for general initial and terminal conditions. The starting point is an exact solution of the open TASEP with $N$ sites. We show that its generator, deformed by a fugacity $\chi$ for the particles that enter the system, has a complete set of explicit eigenvectors for sufficiently large $|\chi|$. These eigenvectors are given by Pfaffians indexed by the factorizations of one polynomial of degree $2N+4$. The sum over the spectrum can then be performed, and the transition probabilities of the open TASEP are written as a single contour integral of a Pfaffian over the roots of this polynomial. In the scaling limit we obtain a contour integral of a Fredholm Pfaffian over the roots of an explicit transcendental equation, in which the initial and the terminal condition enter symmetrically through the transition kernels of Brownian motions that are killed when they hit the corresponding profiles.
\end{abstract}
\maketitle

\section{Introduction and main results}\label{sec:introduction}

\subsection{Preface}\label{subsec:preface}

The Kardar--Parisi--Zhang (KPZ) universality class, which goes back to \cite{KPZ86}, consists of one-dimensional random growth models, interacting particle systems and directed polymers whose height functions have fluctuations of order $t^{1/3}$ and spatial correlations of order $t^{2/3}$ at a large time $t$; see \cite{Cor12,QS15} for surveys. It is expected that under the corresponding $1:2:3$ scaling all these models converge to one universal Markov process on the space of height profiles, which depends only on the geometry of the underlying space and, in the presence of boundaries, on one parameter for each of them. On the full line this process is the KPZ fixed point. It was constructed by Matetski, Quastel and Remenik \cite{MQR21} as the scaling limit of the totally asymmetric simple exclusion process (TASEP). Their construction is based on an explicit formula for the transition probabilities of the TASEP with general initial condition, and it leads to explicit transition probabilities for the limit.

The same program can be formulated for growth in other one-dimensional geometries: on a half-line with a boundary, on a ring, and on an interval with two boundaries. In half-space, formulas for the TASEP with general initial condition and their scaling limits were found in \cite{Zha24}, and in the periodic case in \cite{BL21,BLL26}. In this paper we treat the case of an interval. The relevant microscopic model is the TASEP with open boundaries, in which particles jump to the right on a finite lattice, and in which they are created at the left end and removed at the right end at certain rates.

The open TASEP and its partially asymmetric version are basic models of non-equilibrium statistical mechanics \cite{MGP68,Spitzer70,Liggett75}. Their stationary measures and their phase diagram have been known since \cite{DEHP93,SD93}, and they are by now understood in great detail. Much less is known about the evolution in time. At the scale $t\sim N^{3/2}$, on which a system with $N$ sites relaxes to equilibrium in the maximal current phase, the process still remembers the initial condition, and it feels both boundaries. This is the scale on which one expects the \emph{open KPZ fixed point} to appear as a limit. To the best of our knowledge, this process has not been constructed so far; see also the discussion in \cite{BLD25}. Moreover, no explicit formulas for the transition probabilities of the open TASEP with general initial condition have been available which are suitable for asymptotic analysis.

The purpose of this paper is to fill these gaps. Our first result, Theorem \ref{thm:open TASEP}, is a complete diagonalization of a deformed generator of the open TASEP for arbitrary boundary rates. It gives the transition probabilities as a contour integral of a sum over $2^N$ eigenvalues. In Theorem \ref{thm:open TASEP Pfaffian} we carry out this sum and obtain a contour integral of one Pfaffian. Our main result is Theorem \ref{thm:open KPZ FP}. In the $1:2:3$ scaling limit near the triple point of the phase diagram, the open TASEP with general initial condition converges to a Markov process, and the transition probabilities of the limit are given by a contour integral of a Fredholm Pfaffian. This provides the counterpart, in the setting of two open boundaries, of the results of \cite{MQR21} in full space, of \cite{Zha24} in half-space, and of \cite{BLL26} in the periodic setting.

\subsection{The open TASEP}\label{subsec:open TASEP}

We fix an integer $N\geq2$ and boundary rates $\alpha,\beta>0$.

\begin{definition}\label{def:open TASEP}
The \emph{open TASEP} on the lattice $\{0,1,\dots,N-1\}$ is the continuous-time Markov chain on the set $\{0,1\}^N$ of particle configurations $\eta=(\eta(0),\dots,\eta(N-1))$, where $\eta(x)=1$ if the site $x$ is occupied by a particle and $\eta(x)=0$ if it is empty, with the following transitions. A particle at a site $x\le N-2$ jumps to the site $x+1$ at rate $1$, provided that the site $x+1$ is empty. A particle is created at the site $0$ at rate $\alpha$, provided that this site is empty. A particle at the site $N-1$ is removed at rate $\beta$. We denote the configuration at time $t\ge0$ by $\eta_t$, and the number of particles created during the time interval $[0,t]$ by $J_t$.
\end{definition}

\begin{figure}[t]
\centering
\begin{tikzpicture}[scale=0.62,>=stealth]
\foreach \x in {0,...,8} \draw[thick] (\x+0.12,0)--(\x+0.88,0);
\foreach \x in {0,...,8} \node[below] at (\x+0.5,-0.05) {\footnotesize $\x$};
\foreach \x in {1,2,5,6,8} \fill (\x+0.5,0.33) circle (0.24);
\foreach \x in {0,3,4,7} \draw[gray] (\x+0.5,0.33) circle (0.24);
\draw[->,thick] (-0.75,0.62) to[bend left=50] node[above] {\footnotesize $\alpha$} (0.45,0.72);
\draw[->,thick] (2.5,0.72) to[bend left=50] node[above] {\footnotesize $1$} (3.5,0.72);
\draw[->,thick] (6.5,0.72) to[bend left=50] node[above] {\footnotesize $1$} (7.5,0.72);
\draw[->,thick] (8.55,0.72) to[bend left=50] node[above] {\footnotesize $\beta$} (9.75,0.62);
\begin{scope}[shift={(0,3.4)}]
\draw[gray,very thin] (0,-1.15)--(0,1.8);
\draw[gray,very thin] (9,-1.15)--(9,1.8);
\draw[very thick] (0,0)--(1,-0.6)--(2,0)--(3,0.6)--(4,0)--(5,-0.6)--(6,0)--(7,0.6)--(8,0)--(9,0.6);
\draw[dashed,thick] (0,0)--(0,-1.2)--(1,-0.6);
\draw[dashed,thick] (2,0)--(3,-0.6)--(4,0);
\draw[dashed,thick] (6,0)--(7,-0.6)--(8,0);
\draw[dashed,thick] (8,0)--(9,-0.6);
\foreach \x/\y in {0/0,3/0.6,7/0.6,9/0.6} \fill (\x,\y) circle (0.1);
\draw[->] (0.22,-0.15)--(0.22,-0.75);
\draw[->] (3,0.4)--(3,-0.35);
\draw[->] (7,0.4)--(7,-0.35);
\draw[->] (8.78,0.3)--(8.78,-0.3);
\node[left] at (0,0) {\footnotesize $h_t(0)$};
\node[right] at (9,0.6) {\footnotesize $h_t(N)$};
\end{scope}
\end{tikzpicture}
\caption{A configuration of the open TASEP with $N=9$ sites, its possible transitions, and its height function. The four peaks of the height function are marked by dots. Each of the transitions lowers one of the peaks by two.}
\label{fig:open TASEP}
\end{figure}
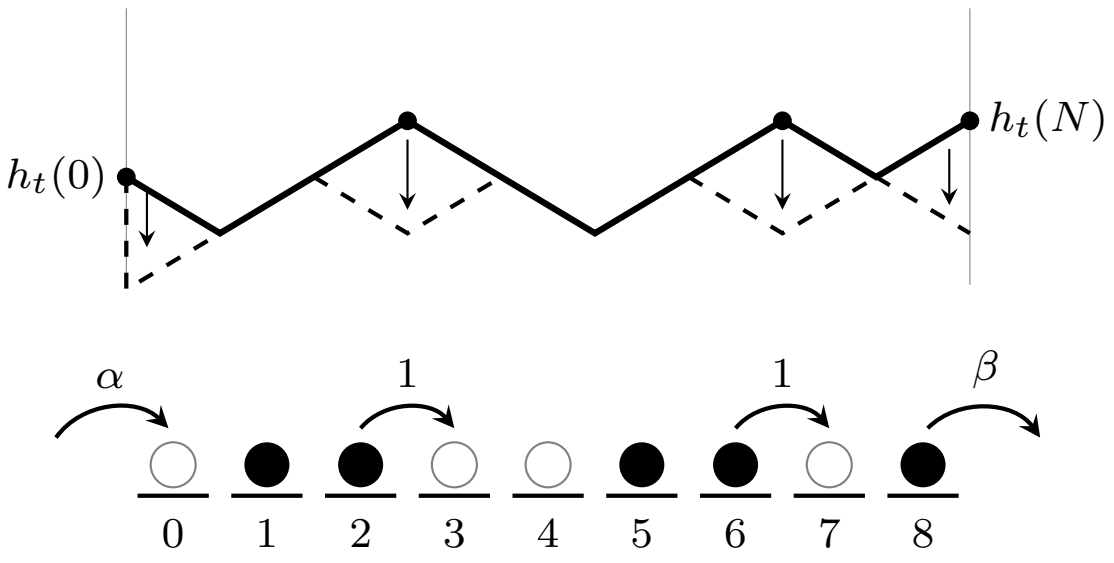

\begin{definition}\label{def:height}
The \emph{height function} of the open TASEP is
\[
h_t(x):=h_0(0)-2J_t+\sum_{y=0}^{x-1}\left(2\eta_t(y)-1\right),\qquad 0\le x\leq N,
\]
where $h_0(0)\in2\Z$ is given. It takes values in the space
\[
\HN:=\left\{h:\{0,\dots,N\}\to\Z\;:\;h(0)\in2\Z,\ |h(x)-h(x-1)|=1\text{ for }1\le x\leq N\right\}.
\]
The elements of $\HNz:=\{f\in\HN:f(0)=0\}$ are called \emph{profiles}. The \emph{particles} of a profile $f$ are the numbers $x_1<\dots<x_m$ in $\{0,\dots,N-1\}$ with $f(x_i+1)=f(x_i)+1$. We denote by $\emp(x):=-x$ the \emph{empty profile} and by $\full(x):=x$ the \emph{full profile}. A site $x\in\{0,\dots,N\}$ is called a \emph{peak} of $h\in\HN$ if $h(y)<h(x)$ for all $y\in\{0,\dots,N\}$ with $|y-x|=1$. The set of peaks of $h$ is denoted by $\peaks(h)$. We also put $c_0:=\alpha$, $c_N:=\beta$ and $c_x:=1$ for $0<x<N$.
\end{definition}

In terms of the height function, the dynamics is as follows (see Figure \ref{fig:open TASEP}): each peak $x$ of the height function is lowered by two at rate $c_x$. In particular, the height function is a Markov chain on $\HN$, and its dynamics commutes with vertical shifts by even integers.

Every element of $\HN$ can be written in a unique way as $2k+f$, and also as $2\ell-g$, with $k,\ell\in\Z$ and $f,g\in\HNz$. The transition probabilities of the height function are therefore described by the following function.

\begin{definition}\label{def:transition}
For $f,g\in\HNz$, $t\ge0$ and $d\in\Z$ let
\[
\Fr_t(d;f,g):=\PP\left(h_t\le2d-g\,\big|\,h_0=f\right),
\]
where the inequality holds pointwise on $\{0,\dots,N\}$. We also set $M(f,g):=\frac12\max_{0\le x\le N}\left(f(x)+g(x)\right)$.
\end{definition}

By the invariance under vertical shifts,
\begin{equation}\label{eq:transition shift}
\PP\left(h_t\leq2\ell-g\,\big|\,h_0=2k+f\right)=\Fr_t(\ell-k;f,g),\qquad k,\ell\in\Z,\ f,g\in\HNz .
\end{equation}
These numbers determine all transition probabilities. Indeed, $\PP(h_t=h')=\sum_{S\subset\peaks(h')}(-1)^{|S|}\,\PP(h_t\le h'-2\cdot\one_S)$ for $h'\in\HN$ by inclusion--exclusion, where $\one_S$ is the indicator function of $S$.

Our formulas for $\Fr_t$ are based on the spectral theory of the following matrix.

\begin{definition}\label{def:deformed generator}
For a profile $f\in\HNz$ and a peak $x\in\peaks(f)$ let $f^{(x)}\in\HNz$ be the profile that is obtained from $f$ by lowering its value at $x$ by two and, if $x=0$, by subsequently adding $2$ to all values. For $\chi\in\C\setminus\{0\}$ we define two matrices, indexed by $\HNz$, by
\[
(\Lc_\chi\varphi)(f):=\sum_{x\in\peaks(f)}c_x\left(\chi^{\one_{x=0}}\varphi(f^{(x)})-\varphi(f)\right),\qquad \Mch_\chi(f,g):=\chi^{-M(f,g)} .
\]
\end{definition}

For $\chi=1$ the matrix $\Lc_\chi$ is the generator of the Markov chain of profiles $h_t-h_t(0)$. For general $\chi$ it carries a fugacity $\chi$ for each particle that enters the system. We shall see that the spectrum of $\Lc_\chi$ is described by the factorizations of one explicit polynomial.

\begin{definition}[Bethe factors]\label{def:Bethe factors}
Let $n:=N+2$, $A:=2\alpha-1$ and $B:=2\beta-1$, and for $z\in\C$ define the polynomial
\begin{equation}\label{eq:Pz}
P_z(\xi):=(A^2-\xi^2)(B^2-\xi^2)(1-\xi^2)^N+\frac z4\,\xi^2 .
\end{equation}
A \emph{Bethe factor} over $z$ is a monic polynomial $q$ of degree $n$ such that
\begin{equation}\label{eq:Bethe factor}
q(\xi)\,q(-\xi)=P_z(\xi)\qquad\text{and}\qquad q(0)=AB .
\end{equation}
We write $q(\xi)=\prod_{i=1}^n(\xi+r_i)$ and call the numbers $r_1,\dots,r_n$ (rather than their negatives) the \emph{roots} of $q$. The \emph{fugacity} and the \emph{energy} of $q$ are
\begin{equation}\label{eq:fugacity energy}
\chi(q):=\frac{q(1)}{2^{n}\alpha\beta},\qquad E(q):=\frac14\left(\sum_{i=1}^nr_i-A-B-N\right).
\end{equation}
We call $z\ne0$ \emph{regular} if the squares $r_1^2,\dots,r_n^2$ of the roots, which are the zeros of the polynomial $y\mapsto P_z(\sqrt y)$, are pairwise distinct.
\end{definition}

The roots of a Bethe factor satisfy the polynomial equations $P_z(r_i)=0$, which play the role of the Bethe equations: a Bethe factor over $z$ is a choice of one root from each of the $n$ pairs $\pm r_i$ of zeros of the even polynomial $P_z$, subject to $\prod_ir_i=AB$. The simplest example is the \emph{stationary factor}
\begin{equation}\label{eq:qst}
\qst(\xi):=(\xi+A)(\xi+B)(\xi+1)^N,
\end{equation}
which is a Bethe factor over $z=0$ with $\chi(\qst)=1$ and $E(\qst)=0$. The eigenvectors of $\Lc_\chi$ are given by Pfaffians.

\begin{definition}\label{def:amplitude}
Let $q$ be a Bethe factor over $z\neq0$. We put
\[
\cau(\xi,\eta):=\frac{\eta-\xi}{\eta+\xi},\qquad \vv(\xi):=1+\frac A\xi,\qquad \psi_q(\xi):=\frac{(\xi+B)(\xi+1)^N}{q(\xi)},\qquad u_q(\xi):=(\xi-A)\,\psi_q(\xi),
\]
and define the kernels
\begin{equation}\label{eq:finite kernels}
\begin{aligned}
\Kpr^{11}(\xi,\eta)&:=\vv(\xi)\vv(\eta)\left[u_q(\eta)-u_q(\xi)-\cau(\xi,\eta)\left(1-u_q(\xi)u_q(\eta)\right)\right],\\
\Kpr^{12}(\xi,\eta)&:=\vv(\xi)\psi_q(\eta)\left[1+\cau(\xi,\eta)u_q(\xi)\right],\\
\Kpr^{22}(\xi,\eta)&:=\cau(\xi,\eta)\psi_q(\xi)\psi_q(\eta).
\end{aligned}
\end{equation}
Let $f$ be a profile with the particles $x_1<\dots<x_m$. For $1\le i\le m$ and a function $\phi$ of one variable which is meromorphic near $\infty$ and near $1$, respectively, we set
\begin{equation}\label{eq:functionals}
\ext_i[\phi]:=[\xi^{-1}]_{\xi\to\infty}\,(1+\xi)^{i-1}(1-\xi)^{x_i+1-i}\phi(\xi),\qquad \exb_i[\phi]:=[w^{i-1}]_{w\to0}\,\phi(1+w),
\end{equation}
where $[\xi^{-1}]_{\xi\to\infty}$ denotes the coefficient of $\xi^{-1}$ in the Laurent expansion at $\xi=\infty$ and $[w^{i-1}]_{w\to0}$ the coefficient of $w^{i-1}$ in the Taylor expansion at $w=0$. To a function $K(\xi,\eta)$ of two variables we apply two of these functionals one after the other, the first one in the variable $\xi$ and the second one in the variable $\eta$: for $\mathfrak c,\mathfrak c'\in\{\ext_1,\dots,\ext_m,\exb_1,\dots,\exb_m\}$ we write
\[
\mathfrak c\,\mathfrak c'\,K:=\mathfrak c'\bigl[\,\eta\mapsto\mathfrak c\,[\,\xi\mapsto K(\xi,\eta)\,]\,\bigr].
\]
Thus the left functional always acts on the first variable, for a fixed value of the second one, and the right functional acts on the resulting function of the second variable; for example,
\[
\ext_i\,\exb_j\,K=[w^{j-1}]_{w\to0}\,[\xi^{-1}]_{\xi\to\infty}\,(1+\xi)^{i-1}(1-\xi)^{x_i+1-i}\,K(\xi,1+w).
\]
For the kernels \eqref{eq:finite kernels}, which are rational functions of $(\xi,\eta)$, the inner coefficient is a rational function of $\eta$, so that the right functional can be applied to it. Let $\Kpr_f(q)$ be the $2m\times2m$ matrix which consists of the four $m\times m$ blocks
\begin{equation}\label{eq:Kf}
\Kpr_f(q):=\begin{bmatrix}\bigl[\,\ext_i\,\ext_j\,\Kpr^{11}\,\bigr]_{i,j=1}^m&\bigl[\,\ext_i\,\exb_j\,\Kpr^{12}\,\bigr]_{i,j=1}^m\\[8pt]-\bigl[\,\ext_j\,\exb_i\,\Kpr^{12}\,\bigr]_{i,j=1}^m&\bigl[\,\exb_i\,\exb_j\,\Kpr^{22}\,\bigr]_{i,j=1}^m\end{bmatrix}.
\end{equation}
In each block $i$ is the row index and $j$ is the column index. Thus, for $1\le i,j\le m$, the entry of $\Kpr_f(q)$ in the row $i$ and the column $m+j$ is $\ext_i\exb_j\Kpr^{12}$, the entry in the row $m+i$ and the column $j$ is $-\ext_j\exb_i\Kpr^{12}$, and the lower left block is the negative transpose of the upper right block. The two diagonal blocks are skew-symmetric: for the last block this follows from $\Kpr^{22}(\eta,\xi)=-\Kpr^{22}(\xi,\eta)$, since $\Kpr^{22}$ is analytic near $\xi=\eta=1$, and for the first block it is part of Lemma \ref{lem:amplitudes}(i) below. Hence $\Kpr_f(q)$ is skew-symmetric, and the \emph{amplitude} of $f$ is defined by
\begin{equation}\label{eq:amplitude}
\Phi_f(q):=2^{-\kappa(f)}\Pf\Kpr_f(q),\qquad \kappa(f):=\sum_{i=1}^m(x_i-i+2),
\end{equation}
where $\Phi_\emp(q):=1$. We write $\Phi(q):=(\Phi_f(q))_{f\in\HNz}$. If the matrix $\Mch_\chi$ is invertible for $\chi=\chi(q)$, then we also define the \emph{normalization} $n_\chi(q):=\Phi(q)^{\tr}\Mch_\chi^{-1}\Phi(q)$.
\end{definition}

The functionals $\ext_i$ and $\exb_i$ extract finitely many Laurent and Taylor coefficients, so that the entries of $\Kpr_f(q)$ are rational functions of the coefficients of $q$. The order in which the two functionals are applied matters only in the first block of \eqref{eq:Kf}. There both coefficients are taken at infinity, first in $\xi$ and then in $\eta$, which means that $\Kpr^{11}$ is expanded into a Laurent series in the domain $|\xi|>|\eta|>R$ with $R$ large, where $\cau(\xi,\eta)=-1+2\eta/\xi-2\eta^2/\xi^2+\cdots$. The opposite order corresponds to the domain $|\eta|>|\xi|>R$. Since $\cau$ has a pole at $\eta=-\xi$, the two expansions are different, but by Lemma \ref{lem:amplitudes}(i) below they give the same entries $\ext_i\ext_j\Kpr^{11}$. In the other blocks the order is immaterial, because the kernels are analytic at the points where the coefficients are taken: $\Kpr^{12}$ at $(\xi,\eta)=(\infty,1)$ and $\Kpr^{22}$ at $(\xi,\eta)=(1,1)$. We are ready to state our first result.

\begin{theorem}[Spectral decomposition]\label{thm:open TASEP}
Let $N\ge2$ and $\alpha,\beta>0$. There is a constant $R_0=R_0(N,\alpha,\beta)>1$ such that the following holds for every $\chi\in\C$ with $|\chi|\ge R_0$. There are exactly $2^N$ Bethe factors $q$ with $\chi(q)=\chi$, and the corresponding $\Phi(q)$ form a basis of eigenvectors of $\Lc_\chi$ with pairwise distinct eigenvalues,
\[
\Lc_\chi\,\Phi(q)=E(q)\,\Phi(q).
\]
The matrix $\Mch_\chi$ is invertible, and $n_\chi(q)\ne0$. Moreover, for all $t\geq0$, $k,\ell\in\Z$, $f,g\in\HNz$ and $R\geq R_0$,
\begin{equation}\label{eq:TASEP formula}
\PP\left(h_t\le2\ell-g\,\big|\,h_0=2k+f\right)=\frac1{2\pi\ii}\oint_{|\chi|=R}\frac{\chi^{\ell-k}}{\chi-1}\sum_{q:\,\chi(q)=\chi}e^{tE(q)}\,\frac{\Phi_f(q)\,\Phi_g(q)}{n_\chi(q)}\,\dd\chi .
\end{equation}
\end{theorem}

Theorem \ref{thm:open TASEP} is proved in Section \ref{subsec:proof TASEP}.

In \eqref{eq:TASEP formula} the number of terms grows exponentially with $N$, and the normalization $n_\chi(q)$ is not explicit. This makes the formula unsuitable for asymptotics. Both problems disappear if we change the variable of integration from $\chi$ to $z$. For fixed $z$ the Bethe factors differ only by the signs of their roots, and the sum over all choices of signs can be written as one Pfaffian. This requires some more notation.

\begin{definition}\label{def:weights}
For a Bethe factor $q(\xi)=\prod_{i=1}^n(\xi+r_i)=\xi^n+\sum_{j=1}^{n-1}c_j\xi^{n-j}+AB$ over $z\neq0$ we define
\begin{equation}\label{eq:varpi}
\Dp(q):=\prod_{1\le i<j\le n}(r_i+r_j),\qquad \varpi(q):=\frac{q(-B)}B=A-c_{n-1}+\sum_{j=2}^{n}(-1)^jc_{n-j}B^{j-1},
\end{equation}
where $c_0:=1$, and where the last expression is used as the definition of $\varpi(q)$ if $B=0$. If $\Dp(q)\ne0$, we set
\begin{equation}\label{eq:Omega}
\Omega_N(q):=2^{N(N+1)/2-3}\,\frac{\alpha^N\,\chi(q)^N}{\varpi(q)\,\Dp(q)} .
\end{equation}
\end{definition}

\begin{definition}\label{def:root flips}
Let $q(\xi)=\prod_{i=1}^n(\xi+r_i)$ be a Bethe factor over a regular $z$, and let $t\geq0$ and $d\in\Z$. We define the weights
\begin{equation}\label{eq:omega nu}
\omega_i:=\left(\frac{1-r_i}{1+r_i}\right)^N\theta_i\,\prod_{j\ne i}\frac{r_i+r_j}{r_j-r_i},\qquad \nu_i:=\omega_i\,e^{-tr_i/2}\left(\frac{1-r_i}{1+r_i}\right)^d,\qquad 1\le i\le n,
\end{equation}
where $\theta_i:=\frac{r_i-B}{r_i+B}$, except if $B=0$ and $r_i=0$, in which case we put $\theta_i:=\frac{A-q'(0)}{A+q'(0)}$. We also define the functions $b_i(\xi):=\frac{\xi+r_i}{\xi-r_i}$, with $b_i:=1$ if $r_i=0$, and the skew-symmetric $n\times n$ matrix $\Cpr$ with the entries $\Cpr_{ij}:=\cau(r_i,r_j)$ for $i\neq j$. For a profile $f$ with $m$ particles let $\Upr_f(q)$ be the $2m\times n$ matrix with the entries
\begin{equation}\label{eq:Uf}
\Upr_f(q)_{k,i}:=\ext_k\left[\vv\,(1-u_qb_i)\right],\qquad \Upr_f(q)_{m+k,i}:=-\exb_k\left[\psi_qb_i\right],\qquad 1\leq k\le m,\ 1\le i\le n.
\end{equation}
If $\Phi_f(q)\neq0$, then $\Kpr_f(q)$ is invertible, and we define the skew-symmetric $n\times n$ matrix
\begin{equation}\label{eq:Af}
\Apr_f(q):=\Cpr+\Upr_f(q)^{\tr}\,\Kpr_f(q)^{-1}\,\Upr_f(q),
\end{equation}
which we call the \emph{profile matrix} of $f$. For the empty profile, $\Apr_\emp(q):=\Cpr$.
\end{definition}

\begin{definition}\label{def:Pfaffian kernel}
In the setting of Definition \ref{def:root flips}, let $f$ and $g$ be profiles with $\Phi_f(q)\Phi_g(q)\neq0$. We denote by $\KK_q$ and $\JJ$ the $n\times n$ matrices with the $2\times2$ blocks
\begin{equation}\label{eq:Kq}
\KK_q(i,j):=\sqrt{\nu_i}\sqrt{\nu_j}\begin{bmatrix}\Apr_f(q)_{ij}&0\\0&-\Apr_g(q)_{ij}\end{bmatrix},\qquad \JJ(i,j):=\one_{i=j}\begin{bmatrix}0&1\\-1&0\end{bmatrix}.
\end{equation}
\end{definition}

For every skew-symmetric matrix $\KK=[\KK(i,j)]_{i,j=1}^n$ with $2\times2$ blocks one has the expansion \cite{Rai00}
\begin{equation}\label{eq:minor summation}
\Pf(\JJ+\KK)=\sum_{I\subset\{1,\dots,n\}}\Pf\left(\KK(i,j)\right)_{i,j\in I},
\end{equation}
where the empty set contributes $1$. For the matrix $\KK_q$ this reads (see Proposition \ref{prop:fiber sum formula})
\begin{equation}\label{eq:Pfaffian expansion}
\Pf(\JJ+\KK_q)=\sum_{\substack{I\subset\{1,\dots,n\}\\|I|\text{ even}}}\Pf\left[\Apr_f(q)\right]_I\,\Pf\left[\Apr_g(q)\right]_I\,\prod_{i\in I}\nu_i ,
\end{equation}
where $[\,\cdot\,]_I$ denotes the principal submatrix with rows and columns in $I$. In particular, $\Pf(\JJ+\KK_q)$ does not depend on the choice of the square roots of the numbers $\nu_i$ in \eqref{eq:Kq}, and it is symmetric in $f$ and $g$.

\begin{definition}[Distinguished Bethe factor]\label{def:distinguished factor}
Let $\alpha,\beta>0$. For $w$ in a sufficiently small neighborhood of zero, let $q_w$ be the unique Bethe factor over $z=-4w^2$ whose coefficients are analytic in $w$ and which satisfies (see Lemma \ref{lem:distinguished factor})
\[
    q_0=\qst,\qquad
    \left.\frac{\dd}{\dd w}E(q_w)\right|_{w=0}\ge0.
\]
Thus
\[
    q_w(\xi)q_w(-\xi)
    =(A^2-\xi^2)(B^2-\xi^2)(1-\xi^2)^N
    -w^2\xi^2,
    \qquad q_w(0)=AB.
\]
\end{definition}

\begin{theorem}\label{thm:open TASEP Pfaffian}
Let $N\ge2$, $\alpha,\beta>0$, $t\ge0$, $k,\ell\in\Z$ and $f,g\in\HNz$, and put $d:=\ell-k$. There exists a constant $\rho_0=\rho_0(N,\alpha,\beta)>0$ such that the distinguished Bethe factor $q_w$ of Definition~\ref{def:distinguished factor} is analytic in $|w|<\rho_0$, the number $z=-4w^2$ is regular for $0<|w|<\rho_0$, and
\[
    \Phi_h(q_w)\ne0\qquad\text{for all } h\in\HNz\text{ and } 0<|w|<\rho_0.
\]
For every $0<\rho<\rho_0$ we have
\begin{equation}\label{eq:one branch}
\begin{aligned}
&\PP\bigl(h_t\le2\ell-g\,\big|\,h_0=2k+f\bigr)\\
&\quad=\frac1{2\pi\ii}
\oint_{|w|=\rho}
z\,\Omega_N(q_w)\,e^{tE(q_w)}
\,\chi(q_w)^d\,
\Phi_f(q_w)\,\Phi_g(q_w)\,
\Pf(\JJ+\KK_{q_w})\,
\frac{\dd w}{w},
\qquad z=-4w^2.
\end{aligned}
\end{equation}
\end{theorem}

Theorem \ref{thm:open TASEP Pfaffian} is proved in Section \ref{subsec:proof TASEP Pfaffian}. The integrand in \eqref{eq:one branch} depends on $w$ only through $z$. It is $z$ times a sum over all Bethe factors over $z$, which arises from \eqref{eq:TASEP formula} by the change of variables from $\chi$ to $z$ and which is written here as one Pfaffian; any Bethe factor over $z$ with nonvanishing amplitudes could be used in the place of $q_w$ (Propositions \ref{prop:fiber sum formula} and \ref{prop:contour change}). The distinguished factor is a convenient choice near $z=0$. If $\alpha+\beta\neq1$, it depends analytically on $z$, and if $\alpha,\beta>\frac12$, it is the principal Bethe factor $q_+(z)$ of Definition \ref{def:principal factor}, all of whose roots have positive real part. On the line $\alpha+\beta=1$ two of its roots have a square root singularity at $z=0$, which is resolved by the variable $w$.

By \eqref{eq:Pfaffian expansion}, the right side of \eqref{eq:one branch} is symmetric in $f$ and $g$. This reflects the skew-time reversal invariance $\Fr_t(d;f,g)=\Fr_t(d;g,f)$ of the open TASEP. Theorem \ref{thm:open TASEP Pfaffian} is the starting point for the asymptotic analysis, in which $\alpha$ and $\beta$ tend to $\frac12$ or stay above $\frac12$. For $\alpha,\beta>\frac12$ we use it in the form of Corollary \ref{cor:principal branch}.

\subsection{The open KPZ fixed point}\label{subsec:open KPZ FP}

We now describe the $1:2:3$ scaling limit of the open TASEP near the point $\alpha=\beta=\frac12$. The limiting process lives on an interval of length $L>0$ and depends on two boundary parameters $a,b\in(-\infty,\infty]$. In this subsection $L$, $a$ and $b$ are fixed, and we usually suppress them from the notation. We begin with the state space.

\begin{definition}\label{def:UC}
Let $\UC$ be the set of all upper semicontinuous functions $\ff:[0,L]\to[-\infty,\infty)$ which are not identically equal to $-\infty$. We equip $\UC$ with the topology of \emph{hypograph convergence}: $\ff_n\to\ff$ if for every $x\in[0,L]$
\begin{equation}\label{eq:hypograph convergence}
\limsup_{n\to\infty}\ff_n(x_n)\le\ff(x)\ \text{ for all sequences }x_n\to x,\qquad\text{and}\qquad \lim_{n\to\infty}\ff_n(y_n)=\ff(x)\ \text{ for some sequence }y_n\to x .
\end{equation}
For $\fh,\fg\in\UC$ and $s\in\R$ we write $\fh\le s-\fg$ if $\fh(x)+\fg(x)\leq s$ for all $x\in[0,L]$. The \emph{narrow wedge} is the function $\nw\in\UC$ with $\nw(0):=0$ and $\nw(x):=-\infty$ for $0<x\leq L$.
\end{definition}

The analogue of the polynomial $P_z$ is the following entire function. We first state the definitions for positive finite parameters $a,b\in(0,\infty)$, where the expressions take their simplest unweighted form, and then give the unified formula for all $a,b\in(-\infty,\infty]$ in Definition \ref{def:unified formula}.

\begin{definition}[Spectral function]\label{def:spectral function}
For $\lambda\in\C$ let
\begin{equation}\label{eq:spectral function}
\Qs_\lambda(p):=\left(1-\frac{p^2}{a^2}\right)\left(1-\frac{p^2}{b^2}\right)e^{-2Lp^2}+\frac{\lambda p^2}4,\qquad \Rs_\lambda:=\left\{\xi\in\C:\Re\xi>0,\ \Qs_\lambda(\xi)=0\right\}.
\end{equation}
We call $\rho\in\left(0,\frac{16}{ab}\right)$ an \emph{admissible radius} if for all $\lambda$ with $|\lambda|=\rho$ all zeros of $\Qs_\lambda$ in $\Rs_\lambda$ are simple.
\end{definition}

All but at most three numbers in $\left(0,\frac{16}{ab}\right)$ are admissible, see Lemma \ref{lem:spectral function}.

\begin{definition}\label{def:scalar functions}
For $|\lambda|<\frac{16}{ab}$ and $v\in\R$ let
\[
\ell_\lambda(v):=\log\frac{\Qs_\lambda(\ii v)}{\Qs_0(\ii v)}=\log\left(1-\frac{\lambda v^2e^{-2Lv^2}}{4(1+v^2/a^2)(1+v^2/b^2)}\right),\qquad \widehat\ell_\lambda(x):=\frac1{2\pi}\int_\R e^{\ii vx}\ell_\lambda(v)\,\dd v,
\]
where the logarithm vanishes at $\lambda=0$ and is analytic in $\lambda$. For $\Re p>0$, $T>0$ and $s\in\R$ we define
\begin{equation}\label{eq:scalar functions}
\begin{gathered}
V_\lambda(p):=\exp\left(-\frac1{2\pi}\int_\R\frac{\ell_\lambda(v)}{p-\ii v}\,\dd v\right),\qquad \Ns(\lambda):=V_\lambda(a)\exp\left(\frac12\int_0^\infty x\,\widehat\ell_\lambda(x)^2\,\dd x\right),\\
\Psi_{T,s}(\lambda):=\frac1{4\pi}\int_\R(Tv^2+s)\,\ell_\lambda(v)\,\dd v .
\end{gathered}
\end{equation}
For $\lambda\ne0$ and a simple zero $\xi\in\Rs_\lambda$ of $\Qs_\lambda$ we define the weights
\begin{equation}\label{eq:limit weights}
\omega_\lambda(\xi):=\frac{\lambda\,\xi\,(\xi+a)}{8\,(\xi-a)\,\Qs_\lambda'(\xi)\,V_\lambda(\xi)^2},\qquad \nu_{\lambda;T,s}(\xi):=\omega_\lambda(\xi)\,e^{T\xi^3/3-s\xi}.
\end{equation}
\end{definition}

Note that $a\notin\Rs_\lambda$ for $\lambda\neq0$, since $\Qs_\lambda(a)=\lambda a^2/4$. The initial and the terminal condition enter through the following operators.

\begin{definition}\label{def:survival operators}
Let $(\BM_x)_{0\le x\le L}$ be a Brownian motion with generator $\frac{\dd^2}{\dd u^2}$, and let $\PP_u$ be its law when it is started from $u\in\R$. For $\ff\in\UC$ let $\Wop_\ff$ be the integral operator on $L^2(\R)$ with the kernel
\begin{equation}\label{eq:survival kernel}
\Wop_\ff(u,v)\,\dd v:=\PP_u\left(\BM_x>\ff(x)\text{ for all }x\in[0,L],\ \BM_L\in\dd v\right),
\end{equation}
and put $\Wop_\free:=e^{L\pt^2}$, where $\pt:=\dd/\dd u$. For $c>0$ let $\Dop_c:=\frac12\,\pt\,(1-c^{-2}\pt^2)^{-1}$, which has the kernel $\Dop_c(u,v)=-\frac{c^2}4\sgn(u-v)e^{-c|u-v|}$, and set $\Kop_\ff:=\Dop_b\Wop_\ff^{\tr}\Dop_a\Wop_\ff$. The \emph{amplitude} of $\ff$ is
\begin{equation}\label{eq:Xi}
\Xi_\ff(\lambda):=\Det\left[\left(I+\lambda\Kop_\ff\right)\left(I+\lambda\Kop_{\nw}\right)^{-1}\right]^{1/2},\qquad |\lambda|<\frac{16}{ab},
\end{equation}
where the branch of the square root is analytic in $\lambda$ and equal to $1$ at $\lambda=0$.
\end{definition}

\begin{definition}\label{def:profile matrices}
Let $\ff\in\UC$ and $0<|\lambda|<\frac{16}{ab}$. On $L^2(\R)\oplus L^2(\R)$ we define the block operators
\begin{equation}\label{eq:block operators}
\bW_\ff:=\begin{bmatrix}0&\Wop_\ff\\-\Wop_\ff^{\tr}&0\end{bmatrix},\qquad \bW_\free:=\begin{bmatrix}0&\Wop_\free\\-\Wop_\free^{\tr}&0\end{bmatrix},\qquad \bD_\lambda:=\begin{bmatrix}\Dop_a&0\\0&\lambda\Dop_b\end{bmatrix},
\end{equation}
as well as $\bX_\ff:=\bW_\free-\bW_\ff$ and $\bR_{\ff,\lambda}:=(I+\bD_\lambda\bW_\ff)^{-1}\bD_\lambda$. For $\xi\in\Rs_\lambda$ we define the \emph{free mode}
\begin{equation}\label{eq:free mode}
\be_{\lambda,\xi}(u):=V_\lambda(\xi)\,e^{\xi u}\begin{bmatrix}\dfrac{\xi}{1+\xi/a}\\[8pt]-2\left(1-\dfrac\xi a\right)e^{-L\xi^2}\end{bmatrix},\qquad u\in\R,
\end{equation}
and the \emph{profile matrix} of $\ff$ is the skew-symmetric matrix
\begin{equation}\label{eq:profile matrix}
\Apr_{\ff,\lambda}(\xi,\eta):=\Bigl\langle\be_{\lambda,\xi}\,,\left(\bX_\ff+\bX_\ff\,\bR_{\ff,\lambda}\,\bX_\ff\right)\,\be_{\lambda,\eta}\Bigr\rangle,\qquad \xi,\eta\in\Rs_\lambda,
\end{equation}
where $\langle\varphi,\psi\rangle:=\int_\R\left(\varphi_1(u)\psi_1(u)+\varphi_2(u)\psi_2(u)\right)\dd u$.
\end{definition}

The kernel of $\Wop_\free-\Wop_\ff$ describes the Brownian paths which hit the hypograph of $\ff$, and it decays fast enough for \eqref{eq:profile matrix} to converge absolutely, see Lemma \ref{lem:well defined}. A direct computation shows that $\be_{\lambda,\xi}$ is a formal solution of the equation $(I+\bD_\lambda\bW_\free)\be=0$ precisely because $\Qs_\lambda(\xi)=0$. Thus $\Apr_{\ff,\lambda}$ describes the scattering of the free modes at the barrier $\ff$.

\begin{definition}[Transition function of the open KPZ fixed point]\label{def:limit transition function}
For $T>0$, $s\in\R$, $\ff,\fg\in\UC$ and an admissible radius $\rho$ let
\begin{equation}\label{eq:limit transition function}
\Fc_T(s;\ff,\fg):=\frac1{2\pi\ii}\oint_{|\lambda|=\rho}\Ns(\lambda)\,e^{\Psi_{T,s}(\lambda)}\,\Xi_\ff(\lambda)\,\Xi_\fg(\lambda)\,\Pf(\JJ+\KK_\lambda)_{\Rs_\lambda}\,\frac{\dd\lambda}\lambda,
\end{equation}
where $\Pf(\JJ+\KK_\lambda)_{\Rs_\lambda}$ is the Fredholm Pfaffian of the $2\times2$ matrix kernel
\[
\KK_\lambda(\xi,\eta):=\sqrt{\nu_{\lambda;T,s}(\xi)}\,\sqrt{\nu_{\lambda;T,s}(\eta)}\begin{bmatrix}\Apr_{\ff,\lambda}(\xi,\eta)&0\\0&-\Apr_{\fg,\lambda}(\xi,\eta)\end{bmatrix}
\]
on the discrete set $\Rs_\lambda$. By definition, this means that
\begin{equation}\label{eq:Fredholm Pfaffian}
\Pf(\JJ+\KK_\lambda)_{\Rs_\lambda}:=\sum_{\substack{I\subset\Rs_\lambda\\|I|<\infty}}\Pf\left(\KK_\lambda(\xi,\eta)\right)_{\xi,\eta\in I}=\sum_{\substack{I\subset\Rs_\lambda\\|I|<\infty\text{ even}}}\Pf\left(\Apr_{\ff,\lambda}(\xi,\eta)\right)_{\xi,\eta\in I}\,\Pf\left(\Apr_{\fg,\lambda}(\xi,\eta)\right)_{\xi,\eta\in I}\,\prod_{\xi\in I}\nu_{\lambda;T,s}(\xi).
\end{equation}
\end{definition}

The absolute convergence of this series, uniformly for $|\lambda|=\rho$, is part of Proposition \ref{prop:convergence}. To cover all boundary parameters $a,b\in(-\infty,\infty]$ in one formula, we use the convention $1/\infty:=0$, an indented contour $\Gamma$, and the resolvent centered at the narrow wedge.

\begin{definition}[{Unified transition function for $a,b\in(-\infty,\infty]$}]\label{def:unified formula}
Let $a\in\R\setminus\{0\}$ and $b\in(\R\setminus\{0\})\cup\{\infty\}$ with $a+b\neq0$, and let $T>0$, $s\in\R$ and $\ff,\fg\in\UC$. For $\mu\in\C$ define
\begin{equation}\label{eq:unified spectral}
P_0(p):=(a^2-p^2)(1-p^2/b^2)e^{-2Lp^2},\qquad P_\mu(p):=P_0(p)+\tfrac14\mu p^2.
\end{equation}
Let $\Gamma$ be a smooth simple upward contour from $-\ii\infty$ to $+\ii\infty$ which is symmetric under $p\mapsto-p$, coincides with $\ii\R$ outside a compact set, and keeps $\{a,b\}\cap\R$ strictly to its right (hence its negative strictly to its left). Let $\Gamma_+$ be a smooth simple upward curve lying strictly in the right side of $\Gamma$, coinciding with a vertical line $\eps_0+\ii\R$ ($\eps_0>0$ small) outside a compact set, and still keeping $\{a,b\}\cap\R$ strictly to its right. For $a,b>0$ one may take $\Gamma=\ii\R$ and $\Gamma_+=\eps_0+\ii\R$.

Fix $\gamma>\max(|a|,\sup_{p\in\Gamma_+}|\Re p|)$ and take $\rho>0$ sufficiently small. For $|\mu|\le\rho$ let $\Rs$ be the set of zeros of $P_\mu$ to the right of $\Gamma_+$.

For $|\mu|\le\rho$, $\ell(p):=\log(P_\mu(p)/P_0(p))$ (vanishing at $\mu=0$) is single-valued and analytic near $\Gamma$ with Gaussian decay along its tails. Define
\begin{equation}\label{eq:unified scalars}
\begin{gathered}
V(p):=\exp\left(-\int_\Gamma\frac{\ell(q)}{p-q}\,\frac{\dd q}{2\pi\ii}\right)\quad (p\text{ to the right of }\Gamma),\\
\Psi:=\frac1{4\pi\ii}\int_\Gamma(s-Tp^2)\,\ell(p)\,\dd p,\qquad \Ns:=V(a)\exp\left(-\frac1{4\pi\ii}\int_\Gamma\log V(p)\,\frac{V'(-p)}{V(-p)}\,\dd p\right),
\end{gathered}
\end{equation}
where $\log V$ is the exponent in the first line and the values on $\Gamma$ are taken from the right. For $0<|\mu|\le\rho$ and $\xi\in\Rs$ let
\begin{equation}\label{eq:unified weights}
\omega(\xi):=\frac{\mu\,\xi\,(\xi+a)}{8\,(\xi-a)\,P_\mu'(\xi)\,V(\xi)^2},\qquad \nu(\xi):=\omega(\xi)\,e^{T\xi^3/3-s\xi}.
\end{equation}

Define the transforms
\[
\mathcal L_u[F]:=\int_{\Gamma_+}e^{pu}\frac{V(p)}{p+a}F(p)\,\frac{\dd p}{2\pi\ii}\quad(u>0),\qquad
\mathcal M_u[F]:=\int_{\Gamma_+}e^{pu}\frac{\mu p\,e^{Lp^2}}{2(1-p^2/b^2)}\frac{V(p)}{p+a}F(p)\,\frac{\dd p}{2\pi\ii}\quad(u\in\R).
\]
On the vertical tails the single and double integrals are understood by Fourier inversion in $L^2$ after removing the real exponential factors. We use $\cau(p,q)=(q-p)/(q+p)$ with $\cau(0,0):=0$. Since $-\Gamma_+$ lies strictly to the left of $\Gamma$, $p+q$ stays bounded away from $0$ on $\Gamma_+\times\Gamma_+$. Let $\mathbf S$ be the skew-symmetric $2\times2$ kernel on $\R$ with $\mathbf S_{21}=-\mathbf S_{12}^\tr$ and
\begin{equation}\label{eq:unified S}
\begin{aligned}
\mathbf S_{11}(u,y)&:=\begin{cases}-\tfrac14\sgn(u-y)e^{-a|u-y|},&u,y<0,\\\tfrac14e^{au}\mathcal L_y[1],&u<0<y,\\-\tfrac14\mathcal L_u^p\mathcal L_y^q[\cau(p,q)],&u,y>0,\end{cases}\\
\mathbf S_{12}(u,y)&:=\begin{cases}\tfrac14e^{au}\mathcal M_y[1],&u<0,\\-\tfrac14\mathcal L_u^p\mathcal M_y^q[\cau(p,q)],&u>0,\end{cases}\qquad
\mathbf S_{22}(u,y):=-\tfrac14\mathcal M_u^p\mathcal M_y^q[\cau(p,q)].
\end{aligned}
\end{equation}
For $\xi\in\Rs$, define the two-component function $\mathbf p_\xi$ by
\begin{equation}\label{eq:unified p}
\begin{aligned}
\mathbf p_\xi^1(u)&:=\begin{cases}\tfrac12e^{au},&u<0,\\\tfrac12\mathcal L_u\bigl[\tfrac{p+\xi}{p-\xi}\bigr]+\dfrac{\xi V(\xi)}{\xi+a}e^{\xi u},&u>0,\end{cases}\\
\mathbf p_\xi^2(u)&:=\tfrac12\mathcal M_u\bigl[\tfrac{p+\xi}{p-\xi}\bigr]+\frac{\mu\xi^2e^{L\xi^2}V(\xi)}{2(1-\xi^2/b^2)(\xi+a)}e^{\xi u}.
\end{aligned}
\end{equation}
By $P_\mu(\xi)=0$, the coefficient of $e^{\xi u}$ in $\mathbf p_\xi^2$ equals $2(\xi-a)e^{-L\xi^2}V(\xi)$, which also defines it at $\mu=0$.

For complex-valued functions $f,g$ of locally bounded variation, set
\begin{equation}\label{eq:boundary form}
[f,g]_b:=\begin{cases}
\displaystyle\tfrac12\int_\R(\kappa_b*f)(x)\,\dd g(x),&b\in\R\setminus\{0\}\quad(\kappa_b(x):=\tfrac b2e^{-b|x|}),\\[8pt]
\displaystyle\tfrac14\int_\R\bigl(f(x-)+f(x+)\bigr)\,\dd g(x),&b=\infty,
\end{cases}
\end{equation}
where $\dd g$ is the distributional derivative. We use this form for functions $h=f,g$ satisfying $\int_\R e^{\theta|x|}(|h(x)|\,\dd x+|\dd h|(x))<\infty$ for some $\theta>\max(0,-b)$. Let $\Eop_\ff:=\Wop_{\nw}-\Wop_\ff$ and define
\[
\mathbf Z_\ff(u,y):=\begin{bmatrix}-\mu\,[\Eop_\ff(u,\cdot),\Eop_\ff(y,\cdot)]_b&\Eop_\ff(u,y)\\-\Eop_\ff(y,u)&0\end{bmatrix}.
\]
Let $\mathsf m_\gamma$ be multiplication by $e^{-\gamma|u|}$ on $L^2(\R)\oplus L^2(\R)$, and put $S_\gamma:=\mathsf m_\gamma\mathbf S\mathsf m_\gamma$ and $Z_\gamma:=\mathsf m_\gamma^{-1}\mathbf Z_\ff\mathsf m_\gamma^{-1}$. We set
\begin{equation}\label{eq:unified profile}
\begin{aligned}
\Xi_\ff&:=\Det(I-S_\gamma Z_\gamma)^{1/2},\\
\Apr_\ff(\xi,\eta)&:=\cau(\xi,\eta)+\langle\mathbf p_\xi,\mathbf Z_\ff\mathbf p_\eta\rangle-\bigl\langle\mathsf m_\gamma^{-1}\mathbf Z_\ff\mathbf p_\xi,\,(I-S_\gamma Z_\gamma)^{-1}S_\gamma\,\mathsf m_\gamma^{-1}\mathbf Z_\ff\mathbf p_\eta\bigr\rangle,
\end{aligned}
\end{equation}
with the square root analytic in $\mu$ and equal to $1$ at $\mu=0$, and define
\begin{equation}\label{eq:unified limit}
\Fc_T^{a,b}(s;\ff,\fg):=\frac1{2\pi\ii}\oint_{|\mu|=\rho}\Ns\,e^\Psi\,\Xi_\ff\,\Xi_\fg\sum_{\substack{I\subset\Rs,\ |I|<\infty\\|I|\text{ even}}}\Pf[\Apr_\ff]_I\,\Pf[\Apr_\fg]_I\prod_{\xi\in I}\nu(\xi)\;\frac{\dd\mu}\mu.
\end{equation}
For the remaining pairs $(a,b)\in(-\infty,\infty]^2$ we use the following conventions.
\begin{itemize}
\item $\Fc_T^{\infty,b}(s;\ff,\fg):=\Fc_T^{b,\infty}(s;\ff^\leftarrow,\fg^\leftarrow)$ for $b\in\R\setminus\{0\}$, where $\ff^\leftarrow(x):=\ff(L-x)$;
\item $\Fc_T^{\infty,\infty}(s;\ff,\fg):=\lim_{d\to\infty}\Fc_T^{d,d}(s;\ff,\fg)$ (given explicitly by \eqref{eq:two infinity} in Section \ref{subsec:infinite});
\item On $\{a=0\}\cup\{b=0\}\cup\{a+b=0\}$ we take the unique continuous extension in the parameters $\arctan a,\arctan b$, with $\arctan\infty:=\pi/2$.
\end{itemize}
\end{definition}

As shown in Section \ref{sec:extension}, the transition function in Definition \ref{def:unified formula} is well defined and independent of $\Gamma,\Gamma_+,\gamma,\rho$. For $a,b\in(0,\infty)$ it agrees with \eqref{eq:limit transition function} via $\mu=a^2\lambda$. It remains to specify the scaling of the open TASEP.

\begin{definition}\label{def:scaling}
Let $\delta:=\eps^{1/2}$ for $\eps>0$. For each $\eps$ consider the open TASEP with $N=N_\eps$ sites and rates $\alpha=\alpha_\eps,\beta=\beta_\eps\in(0,\infty)$, where we assume that, as $\eps\downarrow0$,
\begin{equation}\label{eq:scaling}
\eps N_\eps\to2L,\qquad \frac{2\alpha_\eps-1}{\delta}\to a,\qquad \frac{2\beta_\eps-1}\delta\to b ,
\end{equation}
with $a,b\in(-\infty,\infty]$ (where $a=\infty$ means $(2\alpha_\eps-1)/\delta\to+\infty$, and similarly for $b$).
The \emph{rescaled height function} $\fh^\eps(T,\cdot):[0,L]\to\R$ at time $T\ge0$ is defined by
\begin{equation}\label{eq:rescaled height}
\fh^\eps(T,x_j):=\delta\left(h_{2T\delta^{-3}}(j)+T\delta^{-3}\right),\qquad x_j:=\frac{jL}{N_\eps},\quad 0\leq j\leq N_\eps,
\end{equation}
and by linear interpolation between these points. The \emph{rescaled profile} of a function $g\in\mathcal H_{N_\eps}$ is the function on $[0,L]$ which is equal to $\delta g(j)$ at the points $x_j$, $0\le j\le N_\eps$, and which is linear between them.
\end{definition}

This is the same scaling as the one for the KPZ fixed point on the full line in \cite{MQR21}. Our main result reads as follows.

\begin{theorem}\label{thm:open KPZ FP}
Let $L\in(0,\infty)$ and $a,b\in(-\infty,\infty]$. Equip $(-\infty,\infty]$ with the topology induced by $a\mapsto\arctan a\in(-\pi/2,\pi/2]$ (with $\arctan\infty:=\pi/2$).
\begin{enumerate}[label=(\roman*)]
\item \emph{(Transition probabilities)} For every $T>0$ and $\ff\in\UC$ there is a unique probability measure $\Pc_T(\ff,\cdot)$ on $\UC$ such that
\begin{equation}\label{eq:transition kernels}
\Pc_T\left(\ff,\{\fh\in\UC:\fh\leq s-\fg\}\right)=\Fc_T^{a,b}(s;\ff,\fg)\qquad\text{for all }s\in\R\text{ and }\fg\in\UC .
\end{equation}
The right side does not depend on the auxiliary choices in Definition \ref{def:unified formula} (or on the admissible radius in \eqref{eq:limit transition function} when $a,b\in(0,\infty)$).
\item \emph{(The open KPZ fixed point)} Let $\Pc_0(\ff,\cdot)$ be the Dirac measure at $\ff$. Then $(\Pc_T)_{T\geq0}$ are probability kernels on $\UC$ which satisfy the Chapman--Kolmogorov equations
\begin{equation}\label{eq:Chapman Kolmogorov}
\Pc_{T_1+T_2}(\ff,\cdot)=\int_{\UC}\Pc_{T_1}(\ff,\dd\fh)\,\Pc_{T_2}(\fh,\cdot),\qquad T_1,T_2\ge0 .
\end{equation}
Consequently, for every $\ff\in\UC$ there is a Markov process $(\fh(T,\cdot))_{T\ge0}$ with values in $\UC$, with $\fh(0,\cdot)=\ff$ and with the transition kernels $(\Pc_T)_{T\geq0}$, whose law is unique. We call it the \emph{open KPZ fixed point} on $[0,L]$ with the boundary parameters $a$ and $b$ and the initial condition $\ff$. For $T>0$ the measure $\Pc_T(\ff,\cdot)$ depends continuously, with respect to weak convergence, on $(a,b,T,\ff)\in(-\infty,\infty]^2\times(0,\infty)\times\UC$.
\item Assume \eqref{eq:scaling}, and suppose that the deterministic initial conditions $\fh^\eps(0,\cdot)$ of the rescaled open TASEP converge in $\UC$ to $\ff$. Let $(\fh(T,\cdot))_{T\geq0}$ be the open KPZ fixed point with the initial condition $\ff$. Then, for all $m\ge1$ and $0<T_1<\dots<T_m$, as $\eps\downarrow0$,
\begin{equation}\label{eq:scaling limit}
\left(\fh^\eps(T_1,\cdot),\dots,\fh^\eps(T_m,\cdot)\right)\longrightarrow\left(\fh(T_1,\cdot),\dots,\fh(T_m,\cdot)\right)\qquad\text{in distribution on }\UC^m .
\end{equation}
Moreover, if $T>0$, $s\in\R$, and if $\fg_\eps$ are the rescaled profiles of functions in $\mathcal H_{N_\eps}$ such that $\fg_\eps\to\fg$ in $\UC$, then
\begin{equation}\label{eq:limit of distribution functions}
\PP\left(\fh^\eps(T,\cdot)\leq s-\fg_\eps\right)\longrightarrow\PP\left(\fh(T,\cdot)\leq s-\fg\right)=\Fc_T^{a,b}(s;\ff,\fg).
\end{equation}
\end{enumerate}
\end{theorem}

Theorem \ref{thm:open KPZ FP} will be proved in Section \ref{subsec:proof KPZ} for $a,b\in(0,\infty)$ and in Section \ref{sec:extension} for all $a,b\in(-\infty,\infty]$.

By part (ii), the transition kernels map bounded continuous functions on $\UC$ to bounded continuous functions, so the open KPZ fixed point is a Feller process in this sense. By Skorokhod's representation theorem, part (iii) extends to random initial conditions which are independent of the dynamics and converge in distribution.

\begin{remark}\label{rem:symmetry}
The definitions \eqref{eq:limit transition function} and \eqref{eq:unified limit} (as well as \eqref{eq:two infinity} below) are symmetric in $\ff$ and $\fg$. Hence the open KPZ fixed point has the skew-time reversal symmetry $\Pc_T(\ff,\{\fh\le s-\fg\})=\Pc_T(\fg,\{\fh\le s-\ff\})$. By part (iii) it also inherits the symmetries of the open TASEP: it is invariant under vertical shifts, and the reflection $x\mapsto L-x$ exchanges $a$ and $b$. If we replace $\delta$ by $c\delta$ in Definition \ref{def:scaling}, we see that for every $c>0$ the process $(T,x)\mapsto c\,\fh(c^{-3}T,c^{-2}x)$ is the open KPZ fixed point on $[0,c^2L]$ with the boundary parameters $a/c$ and $b/c$. The choice $\fg(x)=-\infty$ for $x\notin\{y_1,\dots,y_k\}$ and $\fg(y_i)=-s_i$ yields the joint distribution functions $\PP(\fh(T,y_1)\le s_1,\dots,\fh(T,y_k)\leq s_k)=\Fc_T^{a,b}(0;\ff,\fg)$. By \eqref{eq:limit of distribution functions}, they are the limits of the joint distribution functions of $\fh^\eps(T,\cdot)$.
\end{remark}

\begin{remark}[Narrow wedge]\label{rem:narrow wedge}
If $\ff=\fg=\nw$, then \eqref{eq:limit transition function} is the distribution function of $\fh(T,0)$ for the open KPZ fixed point started from the narrow wedge at the left end of the interval. In this case $\Xi_{\nw}=1$ and $\Apr_{\nw,\lambda}(\xi,\eta)=\frac{\eta-\xi}{\eta+\xi}$. The second identity follows from Lemma \ref{lem:matrix convergence}, because the rescaled empty profiles converge to $\nw$, and because $\Apr_\emp(q)=\Cpr$ in \eqref{eq:Af}. By \eqref{eq:Schur} and Cauchy's determinant, the square of the Pfaffian of this matrix on a set $I$ of even cardinality is the determinant of $\left[\frac{2\xi}{\xi+\eta}\right]_{\xi,\eta\in I}$. Hence the Fredholm Pfaffian reduces to Fredholm determinants on $\ell^2(\Rs_\lambda)$, and
\[
\PP\left(\fh(T,0)\le s\right)=\frac1{2\pi\ii}\oint_{|\lambda|=\rho}\Ns(\lambda)\,e^{\Psi_{T,s}(\lambda)}\;\frac{\det(I+\mathsf M_\lambda)+\det(I-\mathsf M_\lambda)}2\;\frac{\dd\lambda}\lambda,
\]
with the trace-class kernel $\mathsf M_\lambda(\xi,\eta):=\sqrt{\nu_{\lambda;T,s}(\xi)}\,\frac{2\xi}{\xi+\eta}\,\sqrt{\nu_{\lambda;T,s}(\eta)}$. The same reduction applies to \eqref{eq:unified limit} for finite $a$ and $b\in(-\infty,\infty]$, using the formulas of Section \ref{subsec:degenerate lines} on the degenerate lines. Here $\Xi_{\nw}=1$, $\Apr_{\nw}=\cau$ and $\mathsf M(\xi,\eta)=\sqrt{\nu(\xi)}\,D_*(\xi,\eta)\sqrt{\nu(\eta)}$, where $D_*(\xi,\eta)=2\xi/(\xi+\eta)$ for $\xi\ne\eta$ and $D_*(\xi,\xi)=1$, including at $\xi=0$. For $a=\infty$ we take the limit of these distribution functions as $a\to\infty$.
\end{remark}

\begin{remark}[Boundary parameters]\label{rem:boundary parameters}
The case $a,b\in(0,\infty)$ corresponds to boundary rates slightly above $\frac12$, that is, to the maximal current side of the triple point of the phase diagram, where Corollary \ref{cor:principal branch} applies uniformly. The stationary measures of the open TASEP are usually described in terms of the parameters $\frac{1-\alpha}\alpha$ and $\frac{1-\beta}\beta$. For finite $a,b$, under \eqref{eq:scaling} these are equal to $1-2a\delta+o(\delta)$ and $1-2b\delta+o(\delta)$. Theorem \ref{thm:open KPZ FP} also covers the critical lines $a=0$ or $b=0$, the low-density region $a<\min(b,0)$, the high-density region $b<\min(a,0)$, the coexistence line $a=b<0$, and the limits $a=\infty$ or $b=\infty$.

On the line $a+b=0$ we may take $\alpha_\eps=(1+a\delta)/2$ and $\beta_\eps=1-\alpha_\eps$. The Bernoulli product measure with density $\alpha_\eps$ is then stationary for the open TASEP. By the invariance principle and Theorem \ref{thm:open KPZ FP}(iii), $\BM(x)+2ax$, with $\BM$ of variance $2x$, is stationary modulo vertical shifts in the limit, see \cite{BWW23,BZ24,WY25}.
\end{remark}

\subsection{Related works}\label{subsec:related works}

 Exact formulas for the TASEP on $\Z$ go back to Sch\"utz \cite{Sch97} and Johansson \cite{Joh00}. Sasamoto \cite{Sas05} and Borodin, Ferrari, Pr\"ahofer and Sasamoto \cite{BFPS07} expressed the joint distributions of particle positions by Fredholm determinants whose kernels solve a biorthogonalization problem. This problem was solved for general initial conditions in \cite{MQR21}, which led to the KPZ fixed point; see also \cite{NQR20} for one-sided reflected Brownian motions. The transition probabilities of the partially asymmetric exclusion process are due to Tracy and Widom \cite{TW08}. Distributions at several times were studied in \cite{Joh19,JR21,Liu22,LL25}. The directed landscape \cite{DOV22} contains the KPZ fixed points for all initial conditions. The convergence of further models to these limits was proved in \cite{QS23,ACH24,DZ24}.

 Pfaffian structures for growth models in half-space were discovered by Baik and Rains \cite{BR01} and Sasamoto and Imamura \cite{SI04}, and were developed in particular in \cite{BBCS18,BBNV18,BBC20,BBCW18,IMS26,He24}. Bethe ansatz formulas were derived in \cite{TW13} for finitely many particles on a half-line and in \cite{BC24} for the current of the half-line open ASEP. The asymptotic results in these works concern special initial conditions. For general initial conditions, Fredholm Pfaffian formulas for the half-space TASEP and their scaling limits were obtained in \cite{Zha24}, and a transition probability of Pfaffian type and a correlation kernel in \cite{dGMRW25}. The half-space version of the directed landscape was constructed in \cite{DZ26}. Our solution of the backward equation in Section \ref{subsec:Kolmogorov} extends the construction of \cite{Zha24} by a second boundary.

 The spectrum of the TASEP on a ring was studied by Bethe ansatz since \cite{GS92,DL98}. The fluctuations on the relaxation scale were found by Prolhac \cite{Pro16} and Baik and Liu \cite{BL18}. The joint distributions at several times and positions were computed in \cite{BL19,Lia22}, and the case of general initial conditions was treated in \cite{BL21}. The periodic KPZ fixed point with general initial conditions was introduced in \cite{BLL26}. The periodic directed landscape was constructed in \cite{ACS26}, where it is also suggested that a similar approach could apply to an interval. As in the periodic case, our formulas are contour integrals of expressions indexed by the roots of a polynomial equation, and they become transcendental equations in the limit; see also \cite{Pro20} for the role of Riemann surfaces.

 The stationary measure of the open TASEP was found in \cite{DEHP93,SD93}; see \cite{BE07} for a review and \cite{DEL04} for the fluctuations of the stationary height function. The open ASEP converges in a weakly asymmetric scaling to the open KPZ equation \cite{CS18,Par19}, whose stationary measures were described in \cite{CK24,BKWW23,BLD22,BCY24,DGR25}; see \cite{Cor22} for a survey and \cite{SY26} for a short proof. The limits of the stationary measures of open exclusion processes under the $1:2:3$ scaling were identified in \cite{BWW23,BZ24,WY25}; see also \cite{WWY24} for the shock region. In these works the limits are interpreted as the stationary measures of the open KPZ fixed point, a process which had not been constructed. It is natural to expect that they are indeed stationary for the process of Theorem \ref{thm:open KPZ FP}. Mixing times of open exclusion processes were studied in \cite{GNS23,Sch23,ES24}, and we use a result from \cite{Sch23} in the proof of tightness.

 Apart from the results on mixing times, most of what is known about the open TASEP on the time scale $N^{3/2}$ concerns the spectral gap \cite{dGE05,dGE06} and the statistics of the current at late times \cite{LM11,GLMV12,Laz13}. The cumulants of the height at late times were computed for the open KPZ equation in \cite{BLD25}, where it is also discussed what this implies for the open KPZ fixed point. In \cite{GP20,Pro24}, higher spectral gaps and the approach to stationarity were related, partly on a conjectural level, to analytic continuations of stationary quantities; see \cite{Pro24b} for a review of KPZ fluctuations in finite volume. Combinatorial expressions for the transition probabilities of the open TASEP in terms of tableaux were given in \cite{DalZovo26}. For the two extremal initial conditions, in which the system is empty or full, an explicit formula for the one-point distribution at a boundary is given in the recent preprint \cite{Mat26}. The works that are based on the Bethe ansatz are discussed in Section \ref{subsec:ABA}.

\subsection{Idea of proofs}\label{subsec:ideas}

The state space $\HN$ is infinite, but the dynamics commutes with vertical shifts. If each particle that enters the system is weighted by a fugacity $\chi$, then a geometric series gives
\[
\sum_{d\in\Z}\chi^{-d-1}\,\Fr_t(d;f,g)=\frac{(e^{t\Lc_\chi}\Mch_\chi)(f,g)}{\chi-1},\qquad |\chi|>1 .
\]
Hence the problem is to diagonalize the matrix $\Lc_\chi$ of size $2^N$ for large $|\chi|$. The duality $\Lc_\chi\Mch_\chi=\Mch_\chi\Lc_\chi^{\tr}$ yields the left eigenvectors from the right ones.

 For $\alpha,\beta>\frac12$ we construct a solution $\Dst(z;t,h)$ of the Kolmogorov backward equation which depends on a parameter $z$. It is the square root of a Fredholm determinant. As in \cite{MQR21,Zha24}, the initial profile enters through a random walk that is killed when it falls below the profile. The two boundaries enter through two skew-symmetric operators. When a peak of the profile is lowered, or when the time variable of one cutoff is changed, then the operators change by the same perturbation of rank one, and the square root of the determinant is an affine function of this perturbation. This proves the backward equation peak by peak. The invariance of the operators under translations implies that $\Dst(z;t,2k+f)=e^{tE}\chi^{-k}\Phi_f$, and so $\Phi$ is an eigenvector of $\Lc_\chi$ with eigenvalue $E$. A Wiener--Hopf factorization of the symbol $P_z/P_0$ leads to the factorization $q(\xi)q(-\xi)=P_z(\xi)$, and identifies $E$, $\chi$ and $\Phi$ with the quantities in Definitions \ref{def:Bethe factors} and \ref{def:amplitude} for the Bethe factor $q=q_+(z)$ all of whose roots have positive real part.

 The eigenvalue equation is an algebraic identity in the coefficients of $q$. It can therefore be continued analytically to all Bethe factors that can be reached from $q_+(z)$ by moving $z$ in the complex plane. For a suitable open set of rates we show that all Bethe factors can be reached, by a computation of the monodromy group. The same connectedness implies that the $2^N$ eigenvalues for given large $\chi$ are distinct on this open set. To compute the normalization $n_\chi(q)$ we evaluate a sum over all $q$ with $\chi(q)=\chi$ by deforming a contour on the curve of all Bethe factors. The resulting completeness relation is analytic in the rates, and hence it holds for all $\alpha,\beta>0$. It remains to show that the $2^N$ eigenvalues are distinct for all rates. For odd $N$ the curve of all Bethe factors is always connected, and the argument for the open set applies. For even $N$ a symmetry of the roots near $z=\infty$ reduces an identity between two eigenvalues for the same $\chi$ to a linear relation between roots over the same $z$, which we rule out by continuing the roots around the branch values of $z$.

 Written in terms of $z$, the spectral sum runs over all Bethe factors over the same $z$, which differ by an even number of sign changes of the roots. A change of signs modifies the matrices $\Kpr_f(q)$ by a finite rank perturbation which involves the Cauchy matrix $\Cpr$, and the ratio of the amplitudes is a quotient of two Pfaffians. The common denominator cancels against the ratio of the weights $\Omega_N$. What remains is the expansion of one Pfaffian in principal minors.

 For the scaling limit we use Theorem \ref{thm:open TASEP Pfaffian} for the Bethe factor $q_+(z)$, in the form of Corollary \ref{cor:principal branch}. The scalar factors can be treated by means of integral representations, and the amplitudes $\Phi_f(q)$ by the convergence of random walks to Brownian motion. The main difficulty lies in the matrices $\Apr_f(q)$ in the Pfaffian, which are defined in terms of matrices whose size grows with $N$. We find a representation of their entries as pairings of exponential functions with operators on $L^2(\R)\oplus L^2(\R)$, which converge in the limit. We compute these pairings for the empty profile and use the same finite-rank perturbation as in the proof of the Pfaffian formula for $\Phi_f(q)$. The large roots are controlled by the cubic decay of the weights $\nu_i$ and by an a priori bound for the matrix entries.

 We prove the convergence of the transition probabilities for all sequences of initial and terminal profiles, boundary parameters and times. Together with a tightness argument, which uses the convergence itself for the upper tail and an estimate for the current from \cite{Sch23} for the lower tail, this gives the weak convergence of the height function at a fixed time. The Markov property of the limit follows from the one of the open TASEP, since the convergence at one time is uniform enough to be iterated.

\subsection{Relation to the algebraic Bethe ansatz}\label{subsec:ABA}

Formulas for the transition probabilities of exclusion processes are traditionally derived by means of the Bethe ansatz. On $\Z$ and on a ring the number of particles is conserved, and the eigenfunctions are obtained from the coordinate Bethe ansatz \cite{GS92,Sch97,TW08}. With open boundaries this is no longer possible in the same way. By a similarity transformation, the generator of the open ASEP is equivalent to the Hamiltonian of an open XXZ spin chain with non-diagonal boundary terms \cite{ADHR94,San94,ER96}. This model is integrable in the sense of Sklyanin \cite{Skl88}, but because of the non-diagonal boundary terms it has no obvious reference state. Bethe equations were found by Nepomechie \cite{Nep04} under a constraint on the parameters, and de Gier and Essler \cite{dGE05,dGE06} observed that this constraint is satisfied for the open ASEP. They computed the spectral gap, and later the slowest relaxation modes \cite{dGE08} and the large deviations of the current \cite{dGE11}; in the latter problem the generator is deformed by a fugacity, as in Definition \ref{def:deformed generator}.

The eigenvectors were first studied with coordinate Bethe ansatz techniques, for special values of the parameters by Simon \cite{Sim09} and Cramp\'e, Ragoucy and Simon \cite{CRS10}, and by a matrix version of the ansatz in \cite{CRS11}. For the largest eigenvalue of the deformed generator, exact formulas were obtained from the matrix product ansatz by Lazarescu and Mallick \cite{LM11}, see also \cite{GLMV12,Laz13}, and from a $Q$-operator by Lazarescu and Pasquier \cite{LP14}. We refer to \cite{CRV14} for a review. For the open TASEP with a fugacity, Cramp\'e \cite{Cra15} constructed eigenvectors by a modified algebraic Bethe ansatz, which had been developed for the XXX chain in \cite{BC13}. The corresponding eigenvalues satisfy an inhomogeneous $T$--$Q$ relation. A second $T$--$Q$ relation was proposed by Cramp\'e and Nepomechie \cite{CN18}, who supported the equivalence of the two by numerical evidence. The completeness of the Bethe vectors was not proved in these works.

Theorem \ref{thm:open TASEP} can also be derived in this framework. We sketch the argument, which is different from the one in Section \ref{sec:TASEP}. Let $\mathsf a:=\alpha^{-1}-1$ and $\mathsf b:=\beta^{-1}-1$. The matrices
\[
R(x)=\begin{bmatrix}1&0&0&0\\0&0&x&0\\0&1&1-x&0\\0&0&0&1\end{bmatrix},\qquad K(x)=\begin{bmatrix}\frac{x(\mathsf a+x)}{1+\mathsf ax}&0\\[3pt]\frac{\chi(1-x^2)}{1+\mathsf ax}&1\end{bmatrix},\qquad \widetilde K(x)=\frac1{1+\mathsf bx}\begin{bmatrix}1&1\\0&\mathsf bx\end{bmatrix}
\]
satisfy the Yang--Baxter equation and the reflection equations \cite{Cra15}. Hence the double-row transfer matrices
\[
t(x):=\operatorname{tr}_0\left(\widetilde K_0(x)\,R_{0N}(x)\cdots R_{01}(x)\,K_0(x)\,R_{10}(x)\cdots R_{N0}(x)\right)
\]
commute for different $x$. Moreover $t(1)=I$, and $-\frac12t'(1)$ is the transpose of $\Lc_\chi$. An interpolation argument for the model with inhomogeneities gives a functional relation between $t(x)$ and $t(x^{-1})$. For an eigenvalue $\Lambda(x)$ of $t(x)$ it is equivalent to the statement that
\begin{equation}\label{eq:q from Lambda}
q(\xi):=\alpha\beta\,(1+\xi)^{N+2}\,(1+\mathsf ax)(1+\mathsf bx)\,\Lambda(x)\Big|_{x=\frac{\xi-1}{\xi+1}}
\end{equation}
is a Bethe factor in the sense of Definition \ref{def:Bethe factors}, with $\chi(q)=\chi$ and $E(q)=-\frac12\Lambda'(1)$. The equation $q(\xi)q(-\xi)=P_z(\xi)$ thus corresponds to the second $T$--$Q$ relation in \cite{CN18}.

For a given fugacity, \eqref{eq:Bethe factor} is a system of $N$ quadratic equations for the $N$ unknown coefficients of $q$. It has no solutions at infinity, and therefore $2^N$ solutions, counted with multiplicity. For generic inhomogeneities the joint spectrum of the transfer matrices is simple. A comparison of characteristic polynomials then shows that every Bethe factor of the given fugacity comes from an eigenvector, and if $\alpha,\beta\neq\frac12$, one obtains a basis of eigenvectors for all but finitely many $\chi$. Finally, exchanging neighboring inhomogeneities, and reflecting the last one at the boundary, leads to recursion relations for the components of an eigenvector, which can be solved by contour integrals. In the homogeneous limit this gives
\begin{equation}\label{eq:nested contours}
\Phi_f(q)=\oint_{\mathcal A_1}\frac{\dd\xi_1}{2\pi\ii}\cdots\oint_{\mathcal A_m}\frac{\dd\xi_m}{2\pi\ii}\ \prod_{1\leq i<j\leq m}\frac{\xi_j-\xi_i}{\xi_j+\xi_i}\ \prod_{i=1}^m\frac{q(\xi_i)\,(1+\xi_i)^{y_i+i-N}}{2^{y_i+2}\,\alpha\,\chi(q)\,\xi_i\,(\xi_i-1)^i\,(\xi_i+B)},
\end{equation}
where $y_1>\dots>y_m$ are the particles of $f$, and where $\mathcal A_1,\dots,\mathcal A_m$ are the positively oriented boundaries of nested annuli around $0$ that contain the points $\pm1$ and $-B$. As the eigenvector is unique up to a factor for generic parameters, \eqref{eq:nested contours} agrees with Definition \ref{def:amplitude}. For even $m$ the first product is a Pfaffian by \eqref{eq:Schur}, and for odd $m$ it is one after adding the variable $\xi_{m+1}=\infty$. This gives another explanation for the Pfaffian structure of the amplitudes. The normalization of the eigenvectors and the summation in Theorem \ref{thm:open TASEP Pfaffian} are not provided by the Bethe ansatz.

\subsection*{Organization of the rest of the paper}

Section \ref{sec:TASEP} contains the proofs of Theorems \ref{thm:open TASEP} and \ref{thm:open TASEP Pfaffian}. In Sections \ref{subsec:reduction}--\ref{subsec:principal Pfaffian} we construct one explicit eigenvector of the deformed generator. In Sections \ref{subsec:amplitudes}--\ref{subsec:completeness} we obtain all eigenvectors by analytic continuation and compute their normalization, in Section \ref{subsec:distinct} we show that the eigenvalues are distinct, and in Section \ref{subsec:fiber} we sum over the signs of the roots. The two theorems are proved in Sections \ref{subsec:proof TASEP} and \ref{subsec:proof TASEP Pfaffian}. Section \ref{sec:KPZ} is devoted to Theorem \ref{thm:open KPZ FP}. After some preparations in Sections \ref{subsec:well defined} and \ref{subsec:scaled formula}, we derive the operator form of the profile matrices in Section \ref{subsec:operator form}. The asymptotic analysis is carried out in Sections \ref{subsec:scalar asymptotics}--\ref{subsec:proof convergence}. In Section \ref{subsec:one time} we prove the convergence of the height function at a fixed time, and the proof of Theorem \ref{thm:open KPZ FP} for $a,b\in(0,\infty)$ is completed in Section \ref{subsec:proof KPZ}. Section \ref{sec:extension} extends Theorem \ref{thm:open KPZ FP} to all $a,b\in(-\infty,\infty]$.

\subsection*{Disclosure on the use of AI}
The authors used large language models (LLMs) extensively in the development of this work. The project began around August 2026, when the three authors independently used LLMs to derive transition probability formulas for the open TASEP and the open KPZ fixed point. Their differing perspectives led to distinct proof strategies and different representations of the same formulas. After becoming aware of one another's work, the authors began collaborating, compared the different approaches, and chose the approach developed in this paper, which can be viewed as the counterpart, in the open-boundary setting, of approaches previously taken in the half-space and periodic settings.  An alternative approach based on the algebraic Bethe ansatz is outlined in Section~\ref{subsec:ABA}. The authors read and verified the mathematical arguments in detail, revised and simplified the proofs, and take full responsibility for the contents of the paper. LLMs were also used for subsequent rewriting, proofreading, and figure preparation.
\subsection*{Acknowledgements} 
Z.Y. was partially supported by the Miller Institute for Basic Research in Science at the University of California, Berkeley.

\section{Transition probabilities of the open TASEP}\label{sec:TASEP}

In this section we prove Theorems \ref{thm:open TASEP} and \ref{thm:open TASEP Pfaffian}. Throughout the section $N\ge2$ is fixed, and we write $n=N+2$, $A=2\alpha-1$ and $B=2\beta-1$.

\subsection{Reduction to a finite spectral problem}\label{subsec:reduction}

We first use the invariance of the dynamics under vertical shifts to reduce the transition probabilities to the spectral theory of the finite matrix $\Lc_\chi$ from Definition \ref{def:deformed generator}. We also need the following symmetry.

\begin{definition}[Update maps]\label{def:update}
For $0\le x\le N$ let $\Uc_x:\HN\to\HN$ be the map that replaces the value $h(x)$ by $\max\{h(y)-1:\,0\le y\le N,\ |y-x|=1\}$ and leaves all other values unchanged. For $h,h'\in\HN$ put $M_*(h,h'):=\max_{0\le x\le N}\left(h(x)+h'(x)\right)$.
\end{definition}

If $x\in\peaks(h)$ then $\Uc_x$ lowers $h$ by two at $x$, and otherwise $\Uc_xh=h$. The height function of the open TASEP is therefore obtained by applying, for each site $x\in\{0,\dots,N\}$, the map $\Uc_x$ at the rings of a Poisson clock of rate $c_x$, where the clocks of different sites are independent.

\begin{lemma}\label{lem:update}
For all $h,h'\in\HN$ and $0\le x\le N$ we have $M_*(\Uc_xh,h')=M_*(h,\Uc_xh')$.
\end{lemma}

\begin{proof}
Let $y$ be a neighbor of $x$ at which the maximum defining $(\Uc_xh)(x)$ is attained. Since $h'(x)\le h'(y)+1$, we have $(\Uc_xh)(x)+h'(x)=h(y)-1+h'(x)\le h(y)+h'(y)$. Hence $M_*(\Uc_xh,h')=\max_{y\neq x}(h(y)+h'(y))$. The right side is symmetric in $h$ and $h'$.
\end{proof}

\begin{lemma}\label{lem:generating}
Let $f,g\in\HNz$ and $t\ge0$. For $|\chi|>1$ we have
\begin{equation}\label{eq:generating}
\sum_{d\in\Z}\chi^{-d-1}\,\Fr_t(d;f,g)=\frac{1}{\chi-1}\left(e^{t\Lc_\chi}\Mch_\chi\right)(f,g),
\end{equation}
and consequently, for all $R>1$ and $d\in\Z$,
\begin{equation}\label{eq:chi contour matrix}
\Fr_t(d;f,g)=\frac{1}{2\pi\ii}\oint_{|\chi|=R}\frac{\chi^{d}}{\chi-1}\left(e^{t\Lc_\chi}\Mch_\chi\right)(f,g)\,\dd\chi .
\end{equation}
Moreover, $\Lc_\chi\Mch_\chi=\Mch_\chi\Lc_\chi^{\tr}$ for every $\chi\neq0$, and $\Mch_\chi$ is invertible for $\chi\neq0,1$.
\end{lemma}

\begin{proof}
Start the height function from $h_0=f$ and write $h_t=f_t-2J_t$ with $f_t\in\HNz$. Then $h_t\le2d-g$ if and only if $d+J_t\ge M(f_t,g)$. Summing the geometric series over $d\ge M(f_t,g)-J_t$ gives
\[
\sum_{d\in\Z}\chi^{-d-1}\Fr_t(d;f,g)=\frac{1}{\chi-1}\,\EE_f\left[\chi^{J_t-M(f_t,g)}\right],
\]
where the interchange of sum and expectation is justified since $J_t$ is dominated by a Poisson variable of mean $\alpha t$. The pair $(f_t,J_t)$ is a Markov chain in which $J_t$ increases by one exactly when the profile is lowered at $x=0$. Hence $\EE_f[\chi^{J_t}\varphi(f_t)]=(e^{t\Lc_\chi}\varphi)(f)$ for every function $\varphi$ on $\HNz$, and \eqref{eq:generating} follows. Extracting the coefficient of $\chi^{-d-1}$ gives \eqref{eq:chi contour matrix}.

For the intertwining relation, note that $\Mch_\chi(f,g)=\chi^{-M_*(f,g)/2}$ and that $\Uc_0f=f^{(0)}-2$ if $0\in\peaks(f)$. Hence
\[
(\Lc_\chi\Mch_\chi)(f,g)=\sum_{x=0}^{N}c_x\left(\chi^{-M_*(\Uc_xf,g)/2}-\chi^{-M_*(f,g)/2}\right),
\]
which is symmetric in $f$ and $g$ by Lemma \ref{lem:update}. Since $\Mch_\chi$ is symmetric, this proves the intertwining relation.

For $h\in\HNz$ and $S\subset\peaks(h)$ put $\epsilon_S:=\one_{0\in S}$ and $h_S:=h-2\one_S+2\epsilon_S\in\HNz$. By inclusion--exclusion,
\[
\sum_{S\subset\peaks(h)}(-1)^{|S|}\one_{f\le h+2d-2\one_S}=\one_{f=h+2d}.
\]
Since $f(0)=h(0)=0$, the right side vanishes unless $d=0$. Multiplying by $\chi^{-d-1}$, summing over $d\in\Z$ for $|\chi|>1$ and using \eqref{eq:generating} at $t=0$ gives
\begin{equation}\label{eq:inverse coordinate}
\sum_{S\subset\peaks(h)}(-1)^{|S|}\chi^{-\epsilon_S}\Mch_\chi(f,-h_S)=(1-\chi^{-1})\,\one_{f=h}.
\end{equation}
This identity holds for all $\chi\ne0$ by polynomiality in $\chi^{-1}$ and gives the columns of $\Mch_\chi^{-1}$ for $\chi\ne0,1$.
\end{proof}

By \eqref{eq:chi contour matrix}, computing the transition probabilities amounts to diagonalizing $\Lc_\chi$ for large $|\chi|$.

\subsection{A determinantal solution of the Kolmogorov equation}\label{subsec:Kolmogorov}

We now construct, for $\alpha,\beta>1/2$, a one-parameter family of solutions of the backward Kolmogorov equation of the height function. The construction extends the one for TASEP in half-space in \cite{Zha24}: each peak of the profile carries a projection, and each boundary carries a skew-symmetric operator.

\begin{definition}[Conventions for operators]\label{def:conventions}
We use the bilinear pairing $\langle\varphi,\psi\rangle=\int_\R\varphi(u)\psi(u)\,\dd u$ on $L^2(\R)$, without complex conjugation, and write $\Kop^{\tr}$ for the transpose of an operator $\Kop$ with respect to it. We write $|\varphi\rangle\langle\psi|$ for the rank-one operator with kernel $\varphi(u)\psi(v)$. If $\Kop$ commutes with translations, its \emph{symbol} is the function $k(p)$, $p\in\ii\R$, for which $\Kop e^{pu}=k(p)e^{pu}$. Thus $\pt:=\dd/\dd u$ has symbol $p$, the transpose has symbol $k(-p)$, and $\|\Kop\|=\sup_{\ii\R}|k|$. We write $\Det$ for the Fredholm determinant of the identity plus a trace class operator, and refer to \cite{Sim05} for its properties.
\end{definition}

\begin{definition}[Convolution operators and cutoffs]\label{def:operators}
On $L^2(\R)$ we define the following operators.
\begin{itemize}
\item $\Rop_{+}:=(1+\pt)^{-1}$ and $\Rop_{-}:=(1-\pt)^{-1}$, with kernels $\Rop_+(u,v)=e^{-(u-v)}\one_{v<u}$ and $\Rop_-(u,v)=e^{-(v-u)}\one_{u<v}$.
\item $\Theta:=(1-\pt)(1+\pt)^{-1}$. For $j\in\Z$ the power $\Theta^{j/2}$ has symbol $\left(\tfrac{1-p}{1+p}\right)^{j/2}$, with the branch equal to $1$ at $p=0$.
\item $\Gop:=(1-\pt^2)^{-N/2}$, and $\Hop_c:=\tfrac12\,\pt\,(c^2-\pt^2)^{-1}$ for $c>0$. The kernel of the latter is $\Hop_c(u,v)=-\tfrac14\sgn(u-v)e^{-c|u-v|}$.
\item $\Pro_t$ is the multiplication by $\one_{(-t/2,\infty)}$ for $t\in\R$, and $\Pro:=\Pro_0$.
\end{itemize}
\end{definition}

We have $\Rop_+^{\tr}=\Rop_-$, $\Theta^{\tr}=\Theta^{-1}$, $\Gop^{\tr}=\Gop$ and $\Hop_c^{\tr}=-\Hop_c$. The operators $\Rop_\pm$ and $\Gop$ have norm one, $\Theta^{j/2}$ is unitary, and $\|\Hop_c\|=1/(4c)$. Since $\Rop_-(u,v)$ vanishes unless $u<v$ and $\Rop_+(u,v)$ vanishes unless $v<u$,
\begin{equation}\label{eq:cutoff absorption}
\Pro_t\Rop_-\Pro_t=\Pro_t\Rop_-,\qquad \Pro_t\Rop_+\Pro_t=\Rop_+\Pro_t .
\end{equation}

\begin{definition}[Profile operators]\label{def:profile operators}
Let $h\in\HN$ and $t\in\R$, and let $\sigma_x:=h(x)-h(x-1)\in\{-1,1\}$ for $1\le x\le N$. With the convention $\Rop_{\pm1}:=\Rop_\pm$, we define
\begin{equation}\label{eq:profile operator}
\Wop_h(t):=\Theta^{h(0)/2}\;\Pro_t\,\Rop_{\sigma_1}\Pro_t\,\Rop_{\sigma_2}\Pro_t\cdots\Rop_{\sigma_N}\Pro_t\;\Theta^{-h(N)/2}.
\end{equation}
The factor $\Pro_t$ that follows $\Rop_{\sigma_x}$, or the first one if $x=0$, is called the \emph{cutoff at site $x$}. If $\alpha,\beta>1/2$, we also define
\begin{equation}\label{eq:two wall operator}
\Kop_h(t):=\Hop_B\,\Wop_h(t)^{\tr}\,\Hop_A\,\Wop_h(t).
\end{equation}
\end{definition}

If $\mathcal{E}$ is an exponential random variable of mean one, then $(\Rop_{\sigma}\varphi)(u)=\EE[\varphi(u-\sigma\mathcal{E})]$. Hence, apart from the powers of $\Theta$, the operator $\Wop_h(t)$ is the transition operator of a random walk with exponential steps, which goes down when $h$ goes up and vice versa, and which is killed when it enters $(-\infty,-t/2]$.

\begin{lemma}\label{lem:profile operators}
Let $h\in\HN$ and $s,t\in\R$.
\begin{enumerate}[label=(\roman*)]
\item In \eqref{eq:profile operator}, the cutoffs at the sites $x\notin\peaks(h)$ can be omitted.
\item $\Wop_{\emp}(t)=\Pro_t\Gop$ and $\|\Wop_h(t)\|\le1$. In particular $\|\Kop_h(t)\|\le1/(16AB)$ if $\alpha,\beta>1/2$.
\item $\Wop_{h+2k}(t+s)=\mathsf{S}\,\Wop_h(t)\,\mathsf{S}^{-1}$ for $k\in\Z$, where $\mathsf{S}:=\Theta^ke^{(s/2)\pt}$.
\item For every $c>0$, the operators $\Hop_c\left(\Wop_h(t)-\Wop_{\emp}(0)\right)$ and $\Hop_c\left(\Wop_h(t)-\Wop_{\emp}(0)\right)^{\tr}$ are trace class.
\end{enumerate}
\end{lemma}

\begin{proof}
(i) If $x$ is not a peak, then $x$ has a neighbor at which $h$ is larger. Following $h$ upwards from $x$ in this direction we arrive at a peak $x'$. If $x'>x$, all steps between $x$ and $x'$ are up-steps, and by \eqref{eq:cutoff absorption} the cutoffs between $x$ and $x'$ are absorbed by the one at $x'$. If $x'<x$, all these steps are down-steps, and the cutoffs are again absorbed by the one at $x'$.

(ii) For $h=\emp$ the only peak is $x=0$, so $\Wop_\emp(t)=\Pro_t\Rop_-^N\Theta^{N/2}=\Pro_t\Gop$. The norm bound holds since every factor in \eqref{eq:profile operator} is a contraction.

(iii) The operators $\Theta$ and $e^{(s/2)\pt}$ commute with $\Rop_\pm$, and $e^{(s/2)\pt}\Pro_te^{-(s/2)\pt}=\Pro_{t+s}$ since $(e^{(s/2)\pt}\varphi)(u)=\varphi(u+s/2)$.

(iv) Put $\tau=-t/2$. The commutator $[\Pro_t,\Rop_+]$ has the kernel $\one_{v\le\tau<u}\,e^{-(u-\tau)}e^{-(\tau-v)}$ and is therefore of rank one, and the same holds for $[\Pro_t,\Rop_-]$. Since $\Theta=2\Rop_+-1$ and $\Theta^{-1}=2\Rop_--1$, the commutator of $\Pro_t$ with every integer power of $\Theta$ has finite rank. Recall that $h(0)$ is even. Moving all cutoffs in \eqref{eq:profile operator} to the left we obtain $\Wop_h(t)=\Pro_t\Theta^{h(0)/2}\Rop_{\sigma_1}\cdots\Rop_{\sigma_N}\Theta^{-h(N)/2}+\mathsf{F}=\Pro_t\Gop+\mathsf{F}$ with an operator $\mathsf{F}$ of finite rank. Here the last equality follows by comparing symbols, because $h$ has $(N+h(N)-h(0))/2$ up-steps. Hence $\Wop_h(t)-\Wop_\emp(0)=\mathsf{F}\pm\one_I\Gop$, where $I$ is the interval between $0$ and $-t/2$. Let $\mathsf m_{1/2}$ be the multiplication by $e^{-|u|/2}$. The kernel $G(u-v)$ of $\Gop$ is square integrable against $e^{|u-v|}\dd (u-v)$, since its symbol extends analytically to $|\Re p|<1$. Therefore $\Hop_c\one_I\Gop=(\Hop_c\mathsf m_{1/2})(\mathsf m_{1/2}^{-1}\one_I\Gop)$ and $\Hop_c\Gop\one_I=(\Hop_c\mathsf m_{1/2})(\mathsf m_{1/2}^{-1}\Gop\one_I)$ are products of two Hilbert--Schmidt operators.
\end{proof}

\begin{definition}[Relative determinant]\label{def:relative determinant}
Let $\alpha,\beta>1/2$, $h\in\HN$, $t\in\R$ and $|z|<16AB$. We define
\begin{equation}\label{eq:relative determinant}
\Dst(z;t,h):=\Det\left[\left(I+z\Kop_h(t)\right)\left(I+z\Kop_\emp(0)\right)^{-1}\right]^{1/2},
\end{equation}
where the branch of the square root is analytic in $z$ and equal to $1$ at $z=0$.
\end{definition}

This is meaningful. By Lemma \ref{lem:profile operators}(ii) both factors are invertible for $|z|<16AB$. The difference $\Kop_h(t)-\Kop_\emp(0)$ is trace class by Lemma \ref{lem:profile operators}(iv) and the decomposition
\[
\Kop_h(t)-\Kop_\emp(0)=\Hop_B\left(\Wop_h(t)-\Wop_\emp(0)\right)^{\tr}\Hop_A\Wop_h(t)+\Hop_B\Wop_\emp(0)^{\tr}\Hop_A\left(\Wop_h(t)-\Wop_\emp(0)\right).
\]
Hence the determinant is an analytic function without zeros on the disc $|z|<16AB$.

\begin{lemma}\label{lem:det identities}
The following identities hold for bounded operators on $L^2(\R)$.
\begin{enumerate}[label=(\roman*)]
\item Let $X_0,X_1,Y_0,Y_1$ be such that $X_1-X_0$ and $Y_1-Y_0$ are trace class and such that $I+X_0Y_0$ and $I+X_1Y_1$ are invertible. Then
\[
\Det\left[(I+X_1Y_1)(I+X_0Y_0)^{-1}\right]=\Det\left[(I+Y_1X_1)(I+Y_0X_0)^{-1}\right].
\]
\item Let $H$ and $S$ be skew-symmetric, and let $z\in\C$ be such that $I+zHS$ is invertible, let $g,y\in L^2(\R)$, and put $S_s:=S+s\left(|g\rangle\langle y|-|y\rangle\langle g|\right)$ for $s\in\C$. Then
\[
\Det\left[(I+zHS_s)(I+zHS)^{-1}\right]=(1+s\gamma)^2,\qquad \gamma:=z\,\bigl\langle y,(I+zHS)^{-1}Hg\bigr\rangle .
\]
\end{enumerate}
\end{lemma}

\begin{proof}
(i) For $i=0,1$ the block operator $M_i:=\left[\begin{smallmatrix}I&X_i\\-Y_i&I\end{smallmatrix}\right]$ has the two factorizations
\begin{equation}\label{eq:block factorization}
\begin{bmatrix}I&X_i\\0&I\end{bmatrix}\begin{bmatrix}I+X_iY_i&0\\0&I\end{bmatrix}\begin{bmatrix}I&0\\-Y_i&I\end{bmatrix}
=M_i=
\begin{bmatrix}I&0\\-Y_i&I\end{bmatrix}\begin{bmatrix}I&0\\0&I+Y_iX_i\end{bmatrix}\begin{bmatrix}I&X_i\\0&I\end{bmatrix}.
\end{equation}
The quotients of the triangular factors for $i=1$ and $i=0$ differ from the identity by strictly triangular trace class operators, so their determinants are one. Since the determinant is multiplicative and invariant under conjugation, the two factorizations show that $\Det(M_1M_0^{-1})$ is equal to both sides of the claim.

(ii) The operator $\Gamma:=(I+zHS)^{-1}H=H(I+zSH)^{-1}$ is skew-symmetric, so $\langle g,\Gamma g\rangle=\langle y,\Gamma y\rangle=0$ and $\langle g,\Gamma y\rangle=-\langle y,\Gamma g\rangle$. We have $I+zHS_s=(I+zHS)\left(I+sz|\Gamma g\rangle\langle y|-sz|\Gamma y\rangle\langle g|\right)$. The determinant of the last factor equals the $2\times2$ determinant
\[
\det\begin{bmatrix}1+sz\langle y,\Gamma g\rangle&-sz\langle y,\Gamma y\rangle\\ sz\langle g,\Gamma g\rangle&1-sz\langle g,\Gamma y\rangle\end{bmatrix}=(1+s\gamma)^2. \qedhere
\]
\end{proof}

Lemma \ref{lem:det identities}(i) with $X_i=\Hop_B\Wop^{\tr}$ and $Y_i=z\Hop_A\Wop$ shows that also
\begin{equation}\label{eq:relative determinant reflected}
\Dst(z;t,h)^2=\Det\left[\left(I+z\Hop_A\Wop_h(t)\Hop_B\Wop_h(t)^{\tr}\right)\left(I+z\Hop_A\Wop_\emp(0)\Hop_B\Wop_\emp(0)^{\tr}\right)^{-1}\right].
\end{equation}

\begin{proposition}[Kolmogorov equation]\label{prop:Kolmogorov}
Let $\alpha,\beta>1/2$ and $|z|<16AB$. For every $h\in\HN$ the function $t\mapsto\Dst(z;t,h)$ is continuously differentiable, and
\begin{equation}\label{eq:Kolmogorov}
\pt_t\Dst(z;t,h)=\sum_{x\in\peaks(h)}c_x\left(\Dst(z;t,\Uc_xh)-\Dst(z;t,h)\right).
\end{equation}
\end{proposition}

\begin{proof}
By Lemma \ref{lem:profile operators}(i) we may keep in $\Wop_h(t)$ only the cutoffs at the peaks of $h$. We let the cutoff at each peak $x$ depend on its own time variable $t_x$, so that $\pt_t=\sum_{x\in\peaks(h)}\pt_{t_x}$ on the diagonal, and we show that
\begin{equation}\label{eq:one peak}
\pt_{t_x}\Dst(z;t,h)=c_x\left(\Dst(z;t,\Uc_xh)-\Dst(z;t,h)\right),\qquad x\in\peaks(h).
\end{equation}
Write $\tau=-t/2$ and let $\delta_\tau$ be the Dirac mass at $\tau$. In the sense of distributions $\pt_t\Pro_t=\frac12|\delta_\tau\rangle\langle\delta_\tau|$, and
\begin{equation}\label{eq:resolvent of delta}
\Rop_+\delta_\tau(u)=e^{-(u-\tau)}\one_{u>\tau},\qquad \Rop_-\delta_\tau(u)=e^{-(\tau-u)}\one_{u<\tau}.
\end{equation}

 Let $0<x<N$. By Lemma \ref{lem:profile operators}(i) we may insert or omit cutoffs at all sites that are not peaks. Since $h$ and $\Uc_xh$ agree away from $x$, there are operators $\mathsf L$ and $\mathsf R$, products of the remaining factors, with
\[
\Wop_h(t)=\mathsf L\,\Pro_t\Rop_+\Pro_t\Rop_-\Pro_t\,\mathsf R,\qquad \Wop_{\Uc_xh}(t)=\mathsf L\,\Pro_t\Rop_-\Rop_+\Pro_t\,\mathsf R .
\]
For $u,v>\tau$ the kernel of $\Rop_-\Rop_+-\Rop_+\Pro_t\Rop_-=\Rop_+(I-\Pro_t)\Rop_-$ is $\int_{-\infty}^{\tau}e^{-(u-w)-(v-w)}\dd w=\frac12e^{-(u-\tau)}e^{-(v-\tau)}$. By \eqref{eq:resolvent of delta} this means that
\[
\Wop_{\Uc_xh}(t)-\Wop_h(t)=\tfrac12|\varphi\rangle\langle y|=\pt_{t_x}\Wop_h(t),\qquad \varphi:=\mathsf L\Rop_+\delta_\tau,\quad y:=\mathsf R^{\tr}\Rop_+\delta_\tau .
\]
Consider the segment $\Wop^{(s)}:=\Wop_h(t)+\frac s2|\varphi\rangle\langle y|$, $0\le s\le1$, between $\Wop_h(t)$ and $\Wop_{\Uc_xh}(t)$. Since $\Hop_A$ is skew-symmetric, $\langle\varphi,\Hop_A\varphi\rangle=0$, and with $S^{(s)}:=(\Wop^{(s)})^{\tr}\Hop_A\Wop^{(s)}$ and $g:=\Wop_h(t)^{\tr}\Hop_A\varphi$ we get
\[
S^{(s)}=S^{(0)}+\tfrac s2\left(|g\rangle\langle y|-|y\rangle\langle g|\right).
\]
By Lemma \ref{lem:det identities}(ii) the determinant \eqref{eq:relative determinant} for $\Wop^{(s)}$ is $\Dst(z;t,h)^2(1+s\gamma)^2$ with $\gamma=\gamma(z)$ analytic and $\gamma(0)=0$. As $\|\Wop^{(s)}\|\le1$, its normalized square root is $\Dst(z;t,h)(1+s\gamma)$ for all $|z|<16AB$. This is an affine function of $s$. Its derivative at $s=0$ is $\pt_{t_x}\Dst(z;t,h)$ and its increment from $s=0$ to $s=1$ is $\Dst(z;t,\Uc_xh)-\Dst(z;t,h)$. This proves \eqref{eq:one peak} with $c_x=1$.

 Let $x=0\in\peaks(h)$ and $k=h(0)/2$. Then
\[
\Wop_h(t)=\Theta^k\,\Pro_t\Rop_-\Pro_t\,\mathsf R,\qquad \Wop_{\Uc_0h}(t)=\Theta^{k-1}\,\Rop_+\Pro_t\,\mathsf R=\Theta^{k}\,\Rop_-\Pro_t\,\mathsf R,
\]
because $\Uc_0h$ has no peak at $0$ and $\Theta^{-1}\Rop_+=\Rop_-$. For $u<\tau<v$ we have $\Rop_-(u,v)=e^{-(\tau-u)}e^{-(v-\tau)}$. Hence $\Wop_{\Uc_0h}(t)-\Wop_h(t)=|\Theta^k\Rop_-\delta_\tau\rangle\langle y|$ with $y:=\mathsf R^{\tr}\Rop_+\delta_\tau$. Let $S_h:=\Wop_h(t)^{\tr}\Hop_A\Wop_h(t)$. Since $\Theta^k$ commutes with $\Hop_A$ and is orthogonal, it cancels in $S_h$, and we find
\[
S_{\Uc_0h}-S_h=|g\rangle\langle y|-|y\rangle\langle g|,\quad \pt_{t_0}S_h=\tfrac12\left(|g'\rangle\langle y|-|y\rangle\langle g'|\right),\quad
\begin{aligned}g&:=\mathsf R^{\tr}\Pro_t\Rop_+\Pro_t\Hop_A\Rop_-\delta_\tau,\\ g'&:=\mathsf R^{\tr}\Pro_t\Rop_+\Pro_t\Hop_A\delta_\tau.\end{aligned}
\]
To see that the derivative exists in trace norm, write $\Pro_{t+s}-\Pro_t$ as a signed projection onto an interval of length $|s|/2$. In the expansion of $S_h$ the two linear terms are integrals of rank-one operators whose factors depend continuously on the integration variable $v$ in $L^2$, since $\Hop_A\delta_v$ and $\Rop_+\delta_v$ are translates of $L^2$ functions. The quadratic term has trace norm $O(s^2)$ by $|\Hop_A(u,v)|\le1/4$.

Now $\frac12-\alpha\Rop_-=\frac12(1-\pt-2\alpha)\Rop_-=-\frac12(A+\pt)\Rop_-$, and $(A+\pt)\Hop_A=\frac12\pt(A-\pt)^{-1}$. Therefore
\[
\Pro_t\Hop_A\left(\tfrac12-\alpha\Rop_-\right)\delta_\tau=-\tfrac14\,\Pro_t\,\pt\,(A-\pt)^{-1}\Rop_-\delta_\tau=0,
\]
because $(A-\pt)^{-1}\Rop_-\delta_\tau$ is a Lipschitz function that vanishes on $[\tau,\infty)$. Thus $\frac12g'=\alpha g$, that is, $\pt_{t_0}S_h=\alpha(S_{\Uc_0h}-S_h)$. Along the segment $S^{(s)}=(1-s)S_h+sS_{\Uc_0h}$, $0\le s\le1$, we have $\|S^{(s)}\|\le\|\Hop_A\|$, and by Lemma \ref{lem:det identities}(ii) the square root of the determinant is affine in $s$, as before. This gives \eqref{eq:one peak} with $c_0=\alpha$.

 Let $x=N\in\peaks(h)$. By \eqref{eq:profile operator},
\[
\Wop_h(t)^{\tr}=\Theta^{h(N)/2}\,\Pro_t\,\Rop_{-\sigma_N}\Pro_t\cdots\Rop_{-\sigma_1}\Pro_t\,\Theta^{-h(0)/2}
\]
has the same structure as $\Wop_h(t)$, read from the right end of the lattice, with $h(N)$ in the place of $h(0)$. In the previous step the integrality of $h(0)/2$ was not used. The same computation, with $\Wop_h$, $\Hop_A$ and $\alpha$ replaced by $\Wop_h^{\tr}$, $\Hop_B$ and $\beta$, and with \eqref{eq:relative determinant reflected} in the place of \eqref{eq:relative determinant}, gives \eqref{eq:one peak} with $c_N=\beta$. Continuity of the derivatives in $t$ is clear from the formulas.
\end{proof}

\subsection{Separation of time and height}\label{subsec:separation}

We next show that the solution $\Dst(z;t,h)$ of the Kolmogorov equation factorizes, so that it produces an eigenvector of $\Lc_\chi$. We also identify the corresponding eigenvalue and fugacity.

\begin{lemma}\label{lem:multiplicative}
Let $\alpha,\beta>1/2$, $|z|<16AB$, $h\in\HN$, $j\in\Z$ and $s,t\in\R$. Then
\[
\Dst(z;t+s,h+2j)=\Dst(z;t,h)\,\Dst(z;s,\emp+2j).
\]
\end{lemma}

\begin{proof}
Let $\mathsf S:=\Theta^je^{(s/2)\pt}$. This operator commutes with $\Hop_A$ and $\Hop_B$, and $\mathsf S^{\tr}=\mathsf S^{-1}$. By Lemma \ref{lem:profile operators}(iii) we therefore have $\Kop_{h+2j}(t+s)=\mathsf S\Kop_h(t)\mathsf S^{-1}$ and $\Kop_{\emp+2j}(s)=\mathsf S\Kop_\emp(0)\mathsf S^{-1}$. Hence
\[
\left(I+z\Kop_{h+2j}(t+s)\right)\left(I+z\Kop_\emp(0)\right)^{-1}
=\mathsf S\left(I+z\Kop_h(t)\right)\left(I+z\Kop_\emp(0)\right)^{-1}\mathsf S^{-1}\cdot\left(I+z\Kop_{\emp+2j}(s)\right)\left(I+z\Kop_\emp(0)\right)^{-1}.
\]
Taking determinants gives the squares of both sides of the claim. The square roots agree at $z=0$, hence for all $|z|<16AB$.
\end{proof}

\begin{definition}[Principal Bethe factor]\label{def:principal factor}
Let $\alpha,\beta>1/2$ and $|z|<16AB$. The \emph{principal Bethe factor} $q_+(z)$ is the Bethe factor over $z$ all of whose roots have positive real part. We also write
\begin{equation}\label{eq:ell z}
\ell_z(v):=\log\frac{P_z(\ii v)}{P_0(\ii v)}=\log\left(1-\frac{zv^2}{4(A^2+v^2)(B^2+v^2)(1+v^2)^N}\right),\qquad v\in\R,
\end{equation}
where the logarithm vanishes at $z=0$ and is continued analytically in $z$.
\end{definition}

\begin{lemma}\label{lem:principal factor}
For $\alpha,\beta>1/2$ and $|z|<16AB$ the principal Bethe factor exists and is unique, its coefficients are analytic in $z$, and $q_+(0)$ is the stationary factor $\qst$ from \eqref{eq:qst}. Moreover, $\chi(q_+(0))=1$ and
\begin{equation}\label{eq:energy fugacity integrals}
E(q_+(z))=\frac1{8\pi}\int_\R\ell_z(v)\,\dd v,\qquad \log\chi(q_+(z))=\frac1{2\pi}\int_\R\frac{\ell_z(v)}{1+v^2}\,\dd v .
\end{equation}
\end{lemma}

\begin{proof}
By the inequality of arithmetic and geometric means, $(A^2+v^2)(B^2+v^2)\ge4ABv^2$. Thus the quotient in \eqref{eq:ell z} has modulus less than one, $P_z$ has no zeros on $\ii\R$, and $\ell_z$ is well defined. Since $P_z$ is even and has degree $2n$ for all $z$, the number of its zeros in the right half-plane is equal to $n$ for all $|z|<16AB$. Let $r_1,\dots,r_n$ be these zeros. Then $\prod_i(\xi+r_i)$ is the only monic polynomial with $q(\xi)q(-\xi)=P_z(\xi)$ whose roots have positive real part, and its coefficients are analytic in $z$. Its value at $\xi=0$ satisfies $q(0)^2=P_z(0)=A^2B^2$ and equals $AB$ at $z=0$, hence for all $z$.

For $\Re r,\Re u>0$ we have
\[
\int_\R\log\frac{r^2+v^2}{u^2+v^2}\,\dd v=2\pi(r-u),\qquad \frac1{2\pi}\int_\R\frac{\log(r^2+v^2)}{1+v^2}\,\dd v=\log(1+r),
\]
where the second identity is the Poisson formula for $\log(r+p)$ in the half-plane $\Re p>0$ at the point $p=1$. Applying them to the factors of $P_z(\ii v)=\prod_i(r_i^2+v^2)$ and $P_0(\ii v)$ and using the definition of $E(q)$ and $\chi(q)$, together with $\qst(1)=2^{n}\alpha\beta$, we obtain \eqref{eq:energy fugacity integrals}.
\end{proof}

\begin{proposition}\label{prop:principal eigenvector}
Let $\alpha,\beta>1/2$ and $|z|<16AB$, and put $\chi=\chi(q_+(z))$ and $E=E(q_+(z))$. Then
\begin{equation}\label{eq:separation}
\Dst(z;t,2k+f)=e^{tE}\chi^{-k}\,\Dst(z;0,f),\qquad f\in\HNz,\ k\in\Z,\ t\in\R .
\end{equation}
Consequently, the vector $\Phi^+(z):=(\Dst(z;0,f))_{f\in\HNz}$ satisfies $\Lc_\chi\Phi^+(z)=E\,\Phi^+(z)$ and $\Phi^+_\emp(z)=1$.
\end{proposition}

\begin{proof}
By Lemma \ref{lem:multiplicative}, $\Dst(z;t,2k+f)=\Dst(z;0,f)\Dst(z;t,\emp+2k)$, and $(t,k)\mapsto\Dst(z;t,\emp+2k)$ is a homomorphism from $\R\times\Z$ into $\C\setminus\{0\}$ which is continuous in $t$. Hence it suffices to prove that
\begin{equation}\label{eq:two scalars}
\log\Dst(z;t,\emp)=\frac{t}{8\pi}\int_\R\ell_z(v)\,\dd v,\qquad \log\Dst(z;0,\emp+2)=-\frac1{2\pi}\int_\R\frac{\ell_z(v)}{1+v^2}\,\dd v .
\end{equation}
Write $\Kop=\Kop_\emp(0)=\Hop_B\Gop\Pro\Hop_A\Pro\Gop$, let $\Kop'$ be $\Kop_\emp(t)$ or $\Kop_{\emp+2}(0)$, and recall that $\Kop$ and $\Kop'$ have norm at most $1/(16AB)$. Differentiating the logarithm of the determinant in $z$ and expanding the resolvents, we find
\begin{equation}\label{eq:log det series}
\log\Dst^2=\sum_{m\ge1}\frac{(-1)^{m-1}z^m}{m}\Tr\left((\Kop')^m-\Kop^m\right).
\end{equation}
Let $k(p):=\frac{p^2}{4(A^2-p^2)(B^2-p^2)(1-p^2)^N}$ be the symbol of $\Hop_B\Gop^2\Hop_A$, so that $\ell_z(v)=\log(1+zk(\ii v))$ and $|zk(\ii v)|<1$.

 The kernel $\Kop^{(m)}$ of $\Kop^m$ is continuous because $N\ge2$. The kernel of $\Kop_\emp(t)^m$ is $\Kop^{(m)}(u+\frac t2,v+\frac t2)$ by Lemma \ref{lem:profile operators}(iii). The trace of a trace class operator with a continuous kernel is the limit of the integrals of the kernel over the diagonal of $[-R,R]^2$. Therefore
\[
\Tr\left(\Kop_\emp(t)^m-\Kop^m\right)=\lim_{R\to\infty}\left(\int_R^{R+t/2}-\int_{-R}^{-R+t/2}\right)\Kop^{(m)}(u,u)\,\dd u=\frac t2\cdot\frac1{2\pi}\int_\R k(\ii v)^m\,\dd v,
\]
since by dominated convergence $\Kop^{(m)}(u,u)$ tends to $0$ as $u\to-\infty$, and to the value at $0$ of the convolution kernel of $(\Hop_B\Gop^2\Hop_A)^m$ as $u\to\infty$. Inserting this into \eqref{eq:log det series} gives the first identity in \eqref{eq:two scalars}.

 Let $\ell(u):=\sqrt2e^{-u}\one_{u>0}$. The Fourier transform of $\Theta^j\ell$ at $v$ is $\sqrt2(1-\ii v)^j(1+\ii v)^{-j-1}$. Hence $(\Theta^j\ell)_{j\in\Z}$ is an orthonormal basis of $L^2(\R)$, and those elements with $j\ge0$ span $L^2(0,\infty)$; these are the Laguerre functions. It follows that $\Theta^{-j}\Pro\Theta^j$ is the orthogonal projection onto the span of $\{\Theta^i\ell:i\ge-j\}$, which converges strongly to $I$ as $j\to\infty$ and to $0$ as $j\to-\infty$. Since $\Kop_{\emp+2}(0)=\Theta\Kop\Theta^{-1}$, computing the trace in this basis gives a telescoping sum,
\[
\Tr\left(\Theta\Kop^m\Theta^{-1}-\Kop^m\right)=\lim_{j\to\infty}\left(\langle\ell,\Theta^{j}\Kop^m\Theta^{-j}\ell\rangle-\langle\ell,\Theta^{-j}\Kop^m\Theta^{j}\ell\rangle\right)=-\bigl\langle\ell,(\Hop_B\Gop^2\Hop_A)^m\ell\bigr\rangle=-\frac1\pi\int_\R\frac{k(\ii v)^m}{1+v^2}\,\dd v .
\]
Inserting this into \eqref{eq:log det series} gives the second identity in \eqref{eq:two scalars}.

This proves \eqref{eq:separation}. If $f\in\HNz$ and $x\in\peaks(f)$, then $\Uc_xf=f^{(x)}$ for $x\ge1$ and $\Uc_0f=f^{(0)}-2$. Inserting \eqref{eq:separation} into the Kolmogorov equation \eqref{eq:Kolmogorov} at $h=f$ and dividing by $e^{tE}$ we obtain $E\,\Phi^+_f=\sum_{x\in\peaks(f)}c_x\left(\chi^{\one_{x=0}}\Phi^+_{f^{(x)}}-\Phi^+_f\right)=(\Lc_\chi\Phi^+)(f)$.
\end{proof}

\subsection{The Pfaffian formula on the principal branch}\label{subsec:principal Pfaffian}

In this subsection we show that $\Dst(z;0,f)$ is equal to the amplitude $\Phi_f(q_+(z))$ from Definition \ref{def:amplitude}. Throughout, $\alpha,\beta>1/2$ and $0<|z|<16AB$, and we abbreviate $q=q_+(z)$. We identify $L^2(0,\infty)$ with the range of $\Pro$.

\begin{definition}[Boundary functionals]\label{def:boundary functionals}
Let $f\in\HNz$ have the particles $x_1<\dots<x_m$. For $0\le j<m$ let $p_j(u):=e^{-u}(-u)^j/j!$ on $(0,\infty)$, and let $X:\C^m\to L^2(0,\infty)$ be the map $Xc:=\sum_{j=1}^mc_jp_{j-1}$. For $w$ in the Sobolev space $H^N(0,\infty)$ define $Zw\in\C^m$ by
\begin{equation}\label{eq:Z functional}
(Zw)_i:=\left[(1+\pt)^{i-1}(1-\pt)^{x_i+1-i}w\right](0+),\qquad 1\le i\le m .
\end{equation}
For an operator $\Kop$ on $L^2(0,\infty)$ we define its \emph{Laplace transform} $\widehat\Kop(\xi,\eta):=\langle e_\xi,\Kop e_\eta\rangle$ for $\Re\xi,\Re\eta>0$, where $e_\xi(u):=e^{-\xi u}\one_{u>0}$, and for $w\in L^2(0,\infty)$ we write $\widehat w(\xi):=\langle e_\xi,w\rangle$.
\end{definition}

If $\widehat w$ is a rational function, then comparing the expansions of both sides at $\xi=\infty$ and at $\xi=1$ we see that the functionals from Definition \ref{def:amplitude} satisfy
\begin{equation}\label{eq:functionals dictionary}
(Zw)_i=\ext_i[\widehat w],\qquad \langle p_{j-1},w\rangle=\exb_j[\widehat w].
\end{equation}

\begin{lemma}\label{lem:particle form}
The matrix $\Gamma:=ZX$ is upper triangular with $\Gamma_{ii}=(-1)^{i-1}2^{x_i+1-i}$, and
\[
\Wop_f(0)g=w-X\Gamma^{-1}Zw,\qquad w:=\Pro\Gop g,\qquad g\in L^2(\R).
\]
\end{lemma}

\begin{proof}
There are $m$ up-steps and $N-m$ down-steps, so that $f(N)=2m-N$. Since $\Theta^{N/2-m}=(1+\pt)^m(1-\pt)^{N-m}\Gop$, we have $\Wop_f(0)g=\mathsf Z_fw$ with
\[
\mathsf Z_fw:=\Pro\Rop_{\sigma_1}\Pro\Rop_{\sigma_2}\Pro\cdots\Rop_{\sigma_N}\Pro\,(1+\pt)^m(1-\pt)^{N-m}w .
\]
For $w\in H^1(0,\infty)$, integration by parts gives $\Pro\Rop_-\Pro(1-\pt)w=w$ and $\Pro\Rop_+\Pro(1+\pt)w=w-w(0)p_0$. We use this for the factors $x=N,N-1,\dots,1$ successively. The $i$-th particle corresponds to the up-step $x=x_i+1$, and is preceded by $i-1$ up-steps and $x_i+1-i$ down-steps. Therefore
\[
\mathsf Z_fw=w-\sum_{i=1}^m(Zw)_i\;\Pro\Rop_{\sigma_1}\Pro\cdots\Rop_{\sigma_{x_i}}\Pro\,p_0 .
\]
Since $\Pro\Rop_+\Pro p_j=-p_{j+1}$, and $\Pro\Rop_-\Pro$ maps $\spn(p_0,\dots,p_j)$ into itself, we get $\mathsf Z_fw=w-XYZw$ for some matrix $Y$. The relation $(1+\pt)p_j=-p_{j-1}$, with $p_{-1}:=0$, shows that $\Gamma$ is upper triangular with the stated diagonal. It also shows that $\mathsf Z_fp_j=0$ for $j<m$, hence $X=XY\Gamma$ and $Y=\Gamma^{-1}$.
\end{proof}

\begin{definition}[Half-line operators]\label{def:half-line operators}
On $L^2(0,\infty)$ we define $\Acal:=\Pro\Hop_A\Pro$ and $\Bcal:=\Pro\Hop_B\Gop^2\Pro$, as well as $\Rcal:=(I+z\Bcal\Acal)^{-1}$ and $\Qcal:=\Rcal\Bcal$. The inverse exists since $\|z\Bcal\Acal\|\le|z|/(16AB)<1$.
\end{definition}

\begin{lemma}\label{lem:Wiener Hopf}
With $\vv$, $\psi_q$, $u_q$ and $\cau$ as in Definition \ref{def:amplitude} we have, for $\Re\xi,\Re\eta>0$,
\begin{align}
\widehat{\Rcal}(\xi,\eta)&=\tfrac12\,\vv(\xi)\psi_q(\eta)\left(1+\cau(\xi,\eta)u_q(\xi)\right),\label{eq:R hat}\\
\widehat{\Acal\Rcal}(\xi,\eta)&=-\tfrac14\,\cau(\xi,\eta)\psi_q(\xi)\psi_q(\eta),\label{eq:AR hat}\\
z\,\widehat{\Qcal}(\xi,\eta)&=\vv(\xi)\vv(\eta)\left[u_q(\xi)-u_q(\eta)+\cau(\xi,\eta)\left(1-u_q(\xi)u_q(\eta)\right)\right].\label{eq:Q hat}
\end{align}
\end{lemma}

\begin{proof}
A direct integration with the kernel of $\Hop_A$ gives, for $g\in L^2(0,\infty)$,
\begin{equation}\label{eq:A action}
\widehat{\Acal g}(\xi)=\frac{2\xi\,\widehat g(\xi)-(\xi+A)\,\widehat g(A)}{4(A^2-\xi^2)}.
\end{equation}

 For $u<0$ we have $(\Hop_A\Pro g)(u)=\frac14e^{Au}\widehat g(A)$. Let $k$ be the symbol of $\Hop_B\Gop^2\Hop_A$, as in the proof of Proposition \ref{prop:principal eigenvector}, and let $\mathsf N$ be the convolution operator with symbol $1+zk$. Then
\[
I+z\Bcal\Acal=\Pro\mathsf N\Pro-\tfrac z4|\kappa_0\rangle\langle e_A|,\qquad \kappa_0:=\Pro\Hop_B\Gop^2\left(e^{Au}\one_{u<0}\right).
\]
Put $V_z(p):=\qst(p)/q(p)$. This function is analytic for $\Re p\ge0$ and tends to $1$ at infinity, $V_z(0)=1$ because $q(0)=\qst(0)=AB$, and
\begin{equation}\label{eq:WH factorization}
1+zk(p)=\frac{P_z(p)}{P_0(p)}=\frac1{V_z(p)V_z(-p)} .
\end{equation}
Let $\mathsf V$ be the convolution operator with symbol $V_z$. It maps $L^2(0,\infty)$ into itself, and therefore the inverse of the Wiener--Hopf operator $\Pro\mathsf N\Pro$ is $\mathsf S:=(\Pro\mathsf V\Pro)(\Pro\mathsf V^{\tr}\Pro)$. Since $\Pro\mathsf V^{\tr}e_\eta=V_z(\eta)e_\eta$, its Laplace transform is $\widehat{\mathsf S}(\xi,\eta)=V_z(\xi)V_z(\eta)/(\xi+\eta)$.

 The two-sided Laplace transform of $e^{Au}\one_{u<0}$ is $1/(A-p)$, and the symbol of $\Hop_B\Gop^2$ is $2k(p)(A^2-p^2)/p$. Hence the two-sided Laplace transform of $\mathsf V^{\tr}\Hop_B\Gop^2(e^{Au}\one_{u<0})$ is
\[
V_z(-p)\cdot\tfrac2z\left((1+zk(p))-1\right)\vv(p)=\tfrac2z\,\vv(p)\left(\frac1{V_z(p)}-1\right)+\tfrac2z\,\vv(p)\left(1-V_z(-p)\right),
\]
where $\vv(p)=(p+A)/p$. The singularities at $p=0$ are removable because $V_z(0)=1$. The first term is analytic in the right half-plane and the second one in the left half-plane. So the first term is the transform of the restriction to $(0,\infty)$. As $\Pro\mathsf V^{\tr}(I-\Pro)=0$, we obtain $\widehat{\mathsf S\kappa_0}(\xi)=\frac2z\vv(\xi)(1-V_z(\xi))$. In particular, $1-\frac z4\langle e_A,\mathsf S\kappa_0\rangle=V_z(A)$ since $\vv(A)=2$, and the Sherman--Morrison formula gives
\[
\widehat{\Rcal}(\xi,\eta)=\widehat{\mathsf S}(\xi,\eta)+\frac{z}{4V_z(A)}\,\widehat{\mathsf S\kappa_0}(\xi)\,\widehat{\mathsf S}(A,\eta)=\frac{V_z(\xi)V_z(\eta)}{\xi+\eta}+\frac{\vv(\xi)(1-V_z(\xi))V_z(\eta)}{2(A+\eta)} .
\]
Since $V_z(\xi)=(\xi+A)\psi_q(\xi)$ and $u_q(\xi)=(\xi-A)\psi_q(\xi)$, this is \eqref{eq:R hat}.

 Since $u_q(A)=0$, we have $\widehat\Rcal(A,\eta)=\psi_q(\eta)$, and \eqref{eq:AR hat} follows from \eqref{eq:A action} and \eqref{eq:R hat}. The operator $\Qcal$ is skew-symmetric and $z\Qcal\Acal=I-\Rcal$. Transposing this relation and using \eqref{eq:A action} we get
\begin{equation}\label{eq:Q relation}
z\left[2\eta\,\widehat\Qcal(\eta,\xi)-(\eta+A)\widehat\Qcal(A,\xi)\right]=4(A^2-\eta^2)\left[\frac1{\xi+\eta}-\widehat\Rcal(\xi,\eta)\right].
\end{equation}
For $\xi=A$ the second term on the left vanishes, and we find $z\widehat\Qcal(\eta,A)=2\vv(\eta)\left[u_q(\eta)-\frac{\eta-A}{\eta+A}\right]=-z\widehat\Qcal(A,\eta)$. Inserting this into \eqref{eq:Q relation} and simplifying we obtain \eqref{eq:Q hat}, with $\xi$ and $\eta$ interchanged.
\end{proof}

\begin{proposition}\label{prop:principal Pfaffian}
Let $\alpha,\beta>1/2$ and $0<|z|<16AB$. Then $\Dst(z;0,f)=\Phi_f(q_+(z))$ for all $f\in\HNz$.
\end{proposition}

\begin{proof}
The case $f=\emp$ is immediate. Suppose that $f$ has $m>0$ particles.
We use $X,Z,\Gamma=ZX$ from Lemma \ref{lem:particle form}. For $h=f,\emp$ set
\[
 \bW_h=\begin{bmatrix}0&\Wop_h(0)\\-\Wop_h(0)^\tr&0\end{bmatrix},
 \qquad \bD=\diag(\Hop_A,z\Hop_B),\qquad
 \bR_h=(I+\bD\bW_h)^{-1}\bD .
\]
The inverses exist by \eqref{eq:block factorization} and $|z|<16AB$.
With $X$ extended by zero to the negative half-line, set
\[
 F=\diag\bigl(X,(Z\Pro\Gop)^\tr\bigr),\qquad
 J_X=\begin{bmatrix}0&\Gamma^{-1}\\-\Gamma^{-\tr}&0\end{bmatrix},
 \qquad H_*=\begin{bmatrix}0&I\\ I/2&0\end{bmatrix}.
\]
Here $Z\Pro\Gop:L^2(\R)\to\C^m$ is bounded, because $\Gop$ maps $L^2(\R)$ into $H^N(\R)$.
Lemma \ref{lem:particle form} gives
$\Delta:=\bW_\emp-\bW_f=FJ_XF^\tr$.
Put $M_X=J_X^{-1}-F^\tr\bR_\emp F$.
Block elimination with $\Wop_\emp(0)=\Pro\Gop$ gives
\[
 \Pro(\bR_\emp)_{11}\Pro=\Acal\Rcal,\qquad
 \Pro(\bR_\emp)_{12}\Gop\Pro=\Rcal^\tr-I,\qquad
 \Pro\Gop(\bR_\emp)_{22}\Gop\Pro=z\Qcal .
\]
Thus by \eqref{eq:functionals dictionary} and Lemma \ref{lem:Wiener Hopf},
\begin{equation}\label{eq:compression}
 M_X=\begin{bmatrix}
 -X^\tr\Acal\Rcal X&-(Z\Rcal X)^\tr\\
 Z\Rcal X&-z Z\Qcal Z^\tr
 \end{bmatrix}=H_*^\tr\Kpr_f(q)H_* .
\end{equation}
Since $I+\bD\bW_f=(I+\bD\bW_\emp)(I-\bR_\emp\Delta)$,
\eqref{eq:block factorization} and Sylvester's determinant identity give
\[
 \Dst(z;0,f)^2
 =\Det(I-\bR_\emp\Delta)=\det(J_X)\det(M_X)
 =2^{-2\kappa(f)}\Pf(\Kpr_f(q))^2 .
\]
Indeed, $\det J_X=(\det\Gamma)^{-2}$,
$\det H_*=(-1)^m2^{-m}$, and
$\det\Gamma=(-1)^{m(m-1)/2}2^{\kappa(f)-m}$.
At $z=0$ the lower right block of $M_X$ vanishes and its upper right
block is $-\Gamma^\tr$. Hence
$\Pf M_X=(-1)^{m(m-1)/2+m}\det\Gamma$, so
$2^{-\kappa(f)}\Pf\Kpr_f(\qst)=1$. Analyticity fixes the sign throughout
the disc. For later use we record the identities
\begin{equation}\label{eq:finite Woodbury}
 M_X^{-1}=J_X+J_XF^\tr\bR_fFJ_X,\qquad
 \Delta+\Delta\bR_f\Delta=FM_X^{-1}F^\tr .
\end{equation}
They follow from $\bR_f=(I-\bR_\emp\Delta)^{-1}\bR_\emp$ and the
Woodbury identity.
\end{proof}

\subsection{Algebraic properties of the amplitudes}\label{subsec:amplitudes}

In the remaining subsections $\alpha,\beta>0$ are arbitrary unless stated otherwise, so that $A,B>-1$. We first collect the facts about the amplitudes $\Phi_f(q)$ of a general Bethe factor that we need below. Recall that $\chi(q)\ne0$ if $z\neq0$, since $q(1)q(-1)=P_z(1)=z/4$.

\begin{lemma}\label{lem:amplitudes}
Let $q(\xi)=\prod_{i=1}^n(\xi+r_i)$ be a Bethe factor over $z\neq0$, and let $f\in\HNz$ have the particles $x_1<\dots<x_m$.
\begin{enumerate}[label=(\roman*)]
\item The entries $\ext_i\ext_j\Kpr^{11}$ of $\Kpr_f(q)$ do not depend on the order in which the two functionals are applied. In particular, $\Kpr_f(q)$ is skew-symmetric.
\item We have $\chi(q)^m\,\Phi_f(q)=\mathscr P_f(r_1,\dots,r_n)$, where $\mathscr P_f$ is a symmetric polynomial of degree at most $\sigma(f):=\sum_{i=1}^m(x_i+1)$ whose coefficients are polynomials in $A$, $B$ and $(\alpha\beta)^{-1}$. The same formula defines $\Phi_f(\qst)$, and $\Phi_f(\qst)=1$ for all $\alpha,\beta>0$.
\item If $m=1$ and $x_1=x$, then
\begin{equation}\label{eq:one particle}
\Phi_f(q)=\frac{1}{2^{x+2}\alpha\,\chi(q)}\,[\xi^{-1}]_{\xi\to\infty}\,(1-\xi)^x\,\vv(\xi)\left(1-\frac{\xi-1}{\xi+1}\,u_q(\xi)\right).
\end{equation}
For $x=N-1$ this is equal to $1+\varpi(q)/q(1)$.
\item If $q'$ is a Bethe factor with $\chi(q')=\chi(q)$ and $\Phi_f(q')=\Phi_f(q)$ for all profiles $f$ with one particle, then $q'=q$.
\end{enumerate}
\end{lemma}

\begin{proof}
(i) Applying $\ext_i$ in the variable $\xi$ and $\ext_j$ in the variable $\eta$ amounts to integrating over large circles, where $|\xi|>|\eta|$ or $|\xi|<|\eta|$ depending on the order. Thus the two orders differ by the contribution of the pole of $\Kpr^{11}$ at $\xi=-\eta$. Its residue there is $-2\eta\,\vv(\eta)\vv(-\eta)\left(1-u_q(\eta)u_q(-\eta)\right)$, and by definition
\[
u_q(\eta)u_q(-\eta)=\frac{(A^2-\eta^2)(B^2-\eta^2)(1-\eta^2)^N}{q(\eta)q(-\eta)}=\frac{P_0(\eta)}{P_z(\eta)}=1+O(\eta^{-2N-2}),\qquad \eta\to\infty.
\]
The polynomials in the definition of $\ext_i$ and $\ext_j$ have degrees $x_i,x_j\le N-1$. So the difference is the integral over a large circle of a function of order $O(\eta^{-3})$, and it vanishes. The skew-symmetry follows since $\Kpr^{11}(\eta,\xi)=-\Kpr^{11}(\xi,\eta)$ and $\Kpr^{22}(\eta,\xi)=-\Kpr^{22}(\xi,\eta)$.

(ii) Let $\phi(\xi):=(\xi+B)(\xi+1)^N$, so that $\psi_q=\phi/q$. Multiplication of power series in $w$ by $q(1+w)$ acts on the coefficients of $1,w,\dots,w^{m-1}$ by a lower triangular $m\times m$ matrix $\mathsf L_q$ with diagonal entries $q(1)$. Hence
\[
q(1)^m\Pf\Kpr_f(q)=\Pf\left[\left[\begin{smallmatrix}I&0\\0&\mathsf L_q\end{smallmatrix}\right]\,\Kpr_f(q)\,\left[\begin{smallmatrix}I&0\\0&\mathsf L_q\end{smallmatrix}\right]^{\tr}\right],
\]
and the matrix on the right side is obtained from $\Kpr_f(q)$ if we replace $\psi_q$ by $\phi$ in $\Kpr^{12}$ and $\Kpr^{22}$. We compute its entries above the diagonal by extracting the coefficients in a fixed order. The coefficient of $\xi^{-c}$ in the expansion of $u_q(\xi)$ at infinity is a symmetric polynomial in $r_1,\dots,r_n$ of degree at most $c$. Counting powers we see that the entry with indices $i,j$ in the first block is a polynomial of degree at most $(x_i+1)+(x_j+1)$, that the entries in the $i$-th row of the upper right block have degree at most $x_i+1$, and that the entries of the last block are constant. Therefore $q(1)^m\Pf\Kpr_f(q)$ is a symmetric polynomial of degree at most $\sigma(f)$. Since $\chi(q)=q(1)/(2^{n}\alpha\beta)$, the first claim follows. The computation applies to every Bethe factor with $q(1)\neq0$, in particular to $\qst$, for which $\chi(\qst)=1$ and $\Phi_f(\qst)=\mathscr P_f(A,B,1,\dots,1)$. For $\alpha,\beta>1/2$ we have $q_+(z)\to\qst$ and $\Phi_f(q_+(z))=\Dst(z;0,f)\to1$ as $z\to0$, by Lemma \ref{lem:principal factor} and Proposition \ref{prop:principal Pfaffian}. Hence $\mathscr P_f(A,B,1,\dots,1)=1$ for $A,B>0$. Both sides are rational functions of $(A,B)$ without poles in $(-1,\infty)^2$, so that the identity holds for all $\alpha,\beta>0$.

(iii) For $m=1$ the Pfaffian is the entry $\ext_1\exb_1\Kpr^{12}$, and $\kappa(f)=x+1$. Since $\cau(\xi,1)=-\frac{\xi-1}{\xi+1}$ and $\psi_q(1)=2^{N+1}\beta/q(1)=1/(2\alpha\chi(q))$, this gives \eqref{eq:one particle}. Let $x=N-1$. Using $(1-\xi^2)^N(\xi^2-A^2)(B^2-\xi^2)=-P_z(\xi)+z\xi^2/4$ and $q(\xi)q(-\xi)=P_z(\xi)$ we find
\[
-(1-\xi)^{N-1}\vv(\xi)\frac{\xi-1}{\xi+1}u_q(\xi)=\frac{(1-\xi^2)^N(\xi^2-A^2)(\xi+B)}{\xi(\xi+1)q(\xi)}=\frac{q(-\xi)}{\xi(\xi+1)(\xi-B)}+O(\xi^{-n-1}),
\]
as $\xi\to\infty$. The coefficient of $\xi^{-1}$ of the rational function on the right is the sum of its residues, which is $-A+\frac{q(1)}{1+B}+\frac{q(-B)}{B(1+B)}$ if $B\ne0$. The coefficient of $\xi^{-1}$ of $(1-\xi)^{N-1}\vv(\xi)$ is $A$. Therefore the coefficient in \eqref{eq:one particle} is $(q(1)+\varpi(q))/(2\beta)$, and the claim follows from $q(1)=2^n\alpha\beta\,\chi(q)$. The case $B=0$ follows by continuity.

(iv) We have $g(\xi):=\vv(\xi)\left(1-\frac{\xi-1}{\xi+1}u_q(\xi)\right)=\sum_{k\ge1}g_k\xi^{-k}$ near infinity. By \eqref{eq:one particle}, the amplitudes of the profiles with one particle at $x=0,1,\dots,N-1$ and the value of $\chi(q)$ determine $g_1,\dots,g_N$ successively. They determine $u_q(\xi)$, and hence also $q(\xi)=(\xi-A)\phi(\xi)/u_q(\xi)$, up to a relative error $O(\xi^{-N-1})$. This gives the coefficients of $\xi^n,\dots,\xi^2$ in $q$. The remaining two coefficients are determined by $q(0)=AB$ and $q(1)=2^n\alpha\beta\,\chi(q)$.
\end{proof}

\subsection{The spectral curve}\label{subsec:curve}

The eigenvalue equation was derived in Section \ref{subsec:separation} for the principal Bethe factor and for $\alpha,\beta>1/2$ only. We extend it to all Bethe factors by analytic continuation in $z$. This requires that the Riemann surface of all Bethe factors be connected. It suffices to prove this for a convenient open set of rates, because we shall later continue all identities analytically in the rates.

\begin{definition}[Spectral curve]\label{def:spectral curve}
Recall from Definition \ref{def:Bethe factors} that a number $z\in\C\setminus\{0\}$ is regular if the zeros of the polynomial $y\mapsto P_z(\sqrt y)$, that is, the squares $r_1^2,\dots,r_n^2$ of the roots of the Bethe factors over $z$, are pairwise distinct. The \emph{spectral curve} $\Curve$ is the set of all Bethe factors over regular $z$. It is a finite covering of the set of regular $z$, and in this way a Riemann surface. The quantities $z$, $\chi(q)$, $E(q)$ and $\Phi_f(q)$ are analytic functions on $\Curve$.
\end{definition}

For all $A,B>-1$ there are exactly $2^{N+1}$ Bethe factors over a regular $z$. Indeed, one chooses one root from each of the $n=N+2$ pairs $\pm r_i$, subject to $\prod_ir_i=AB$. If $AB\neq0$ this leaves half of the $2^n$ choices, and if $AB=0$ then precisely one of the pairs consists of the double root zero. All but finitely many $z$ are regular.

\begin{proposition}\label{prop:connected}
The spectral curve $\Curve$ is connected for all $(A,B)\in\mathcal O:=\{(A,B):0<A<B<1\}$.
\end{proposition}

\begin{proof}
Let $0<A<B<1$. For $\xi\neq0$ we have $P_z(\xi)=0$ if and only if $z=G(\xi^2)$, where
\[
G(y):=-\frac{4(A^2-y)(B^2-y)(1-y)^N}{y}.
\]

 The critical points of $G$ different from $y=1$ are the zeros of a cubic polynomial, as one sees from the logarithmic derivative of $G$. The function $G$ is positive on $(-\infty,0)$ and tends to $+\infty$ at both ends of this interval. It is positive on $(A^2,B^2)$, negative on $(B^2,1)$, and vanishes at $A^2$, $B^2$ and $1$. Hence there are exactly three such critical points $c_1<0$, $c_2\in(A^2,B^2)$ and $c_3\in(B^2,1)$, and they are nondegenerate. For $A^2<y<B^2$ and $v>0$ we have
\[
G(y)=4(1-A^2/y)(B^2-y)(1-y)^N<4B^2<4(1+A^2/v)(B^2+v)(1+v)^N=G(-v).
\]
Thus $G(c_3)<0<G(c_2)<4B^2<G(c_1)$. The non-regular values of $z\ne0$ are these three critical values. When $z$ approaches one of them, exactly two of the squares $r_i^2$ collide, at a nonzero point.

 Fix a regular base point $z_0$ close to $0$, and call the $2n$ zeros of $P_{z_0}$ the signed roots. Continuation along loops based at $z_0$ in the set of regular $z$ gives a group $\mathcal G$ of permutations of the signed roots, which commute with the change of sign. It is generated by a loop $\gamma_0$ around $0$ and by loops $\gamma_1,\gamma_2,\gamma_3$ around the critical values. Each $\gamma_k$ with $k\ge1$ acts as a \emph{signed transposition}: for some signed roots $s$ and $s'\neq\pm s$ it exchanges $s$ with $s'$ and $-s$ with $-s'$, and fixes the other signed roots. We denote this permutation by $(s,s')=(-s,-s')$. The loop $\gamma_0$ fixes the signed root $s_A$ close to $A$, because $A$ is a simple zero of $P_0$.

The set $\{(z,\xi):P_z(\xi)=0,\ z\text{ regular}\}$ is parametrized by $\xi$ via $z=G(\xi^2)$, so it is connected. Hence $\mathcal G$ is transitive on the signed roots. Let $\mathcal G'$ be the subgroup generated by all signed transpositions in $\mathcal G$. It is normal, and $\mathcal G$ is generated by $\mathcal G'$ and $\gamma_0$. Since $\gamma_0$ fixes $s_A$, the $\mathcal G'$-orbit of $s_A$ is equal to its $\mathcal G$-orbit. Therefore $\mathcal G'$ is transitive on the signed roots as well.

 Consider the graph whose vertices are the signed roots, with an edge between $s$ and $s'$ if $(s,s')\in\mathcal G'$. By transitivity it is connected. If $(s,s')$ and $(s',s'')$ belong to $\mathcal G'$ and $s''\ne\pm s$, then so does $(s,s'')$, being a conjugate of $(s',s'')$ by $(s,s')$. We claim that $s$ and $s'$ are joined by an edge whenever $s'\neq\pm s$. Let $s=s_0,s_1,\dots,s_k=s'$ be a shortest path. If $k\geq2$, then $s_2=-s_0$ by the preceding remark, so that $k\geq3$, and $s_3=-s_1$ for the same reason. But then $(s_0,s_3)=(-s_0,-s_3)=(s_2,s_1)\in\mathcal G'$, and the path was not a shortest one. Hence $k=1$. In particular, $\mathcal G'$ contains both $(s,s')$ and $(s,-s')$ if $s'\ne\pm s$. Their product changes the signs of $s$ and $s'$ and fixes all signed roots other than $\pm s,\pm s'$. Any two Bethe factors over $z_0$ differ by an even number of changes of sign, since $\prod_ir_i=AB\ne0$. Hence $\mathcal G$ acts transitively on the Bethe factors over $z_0$, and $\Curve$ is connected.
\end{proof}

\begin{corollary}\label{cor:all eigenvectors}
Let $(A,B)\in\mathcal O$. Then $\Lc_{\chi(q)}\Phi(q)=E(q)\Phi(q)$ for every Bethe factor $q$ over every $z\neq0$.
\end{corollary}

\begin{proof}
On $\Curve$ both sides are analytic. By Propositions \ref{prop:principal eigenvector} and \ref{prop:principal Pfaffian} they agree on the open subset of the principal Bethe factors $q_+(z)$ with $z$ regular and $0<|z|<16AB$, hence everywhere. The remaining values of $z$ are covered by continuity.
\end{proof}

We now describe the curve near $z=\infty$, for arbitrary rates. There the roots of $P_z$ are close to multiples of roots of unity, except for two roots close to zero.

\begin{definition}[Selections]\label{def:selections}
Let $\zeta:=e^{\ii\pi/(N+1)}$ and $\mathbb I:=\Z/(2N+2)\Z$. A \emph{selection} is a set $\mathsf s\subset\mathbb I$ which contains exactly one element of each of the $N+1$ pairs $\{k,k+N+1\}$, $k\in\mathbb I$. There are $2^{N+1}$ selections.
\end{definition}

\begin{proposition}\label{prop:near infinity}
Let $\mathcal B$ be a compact subset of $(-1,\infty)^2$. There are $w_0>0$ and $R_0>1$ such that the following holds for all $(A,B)\in\mathcal B$.
\begin{enumerate}[label=(\roman*)]
\item There are functions $s_k(w)$, $k\in\mathbb I$, which are analytic in $(w,A,B)$ for $|w|<w_0$ and satisfy $s_k(0)=\zeta^k$ and $s_{k+N+1}=-s_k$, such that for $0<|w|<w_0$ and $z=4(-1)^{N+1}w^{-2(N+1)}$ the Bethe factors over $z$ are
\begin{equation}\label{eq:factors near infinity}
q_{w,\mathsf s}(\xi):=(\xi+r_*)\prod_{k\in\mathsf s}\left(\xi+\frac{s_k(w)}w\right),\qquad r_*:=AB\,w^{N+1}\prod_{k\in\mathsf s}s_k(w)^{-1},
\end{equation}
where $\mathsf s$ runs through the selections. All these $z$ are regular.
\item If $q$ is a Bethe factor with $|\chi(q)|\ge R_0$, then it is of the form $q_{w,\mathsf s}$ with $0<|w|<w_0$. For every $\chi$ with $|\chi|\geq R_0$ there are exactly $2^N$ Bethe factors $q$ with $\chi(q)=\chi$. They depend analytically on $\chi$, that is, $\dd\chi\neq0$ on this part of $\Curve$.
\item Let $\phi$ be analytic on $\{q\in\Curve:|\chi(q)|\ge R_0\}$, and denote by $\frac{\dd z}{\dd\chi}$ the derivative of $z$ along the local inverse of $\chi$ on $\Curve$. For $R\ge R_0$ and all sufficiently large $R'$,
\begin{equation}\label{eq:change of variables}
\oint_{|\chi|=R}\ \sum_{q:\,\chi(q)=\chi}\phi(q)\,\frac{\dd z}{\dd\chi}(q)\,\dd\chi=\oint_{|z|=R'}\ \sum_{q\text{ over }z}\phi(q)\,\dd z .
\end{equation}
\end{enumerate}
\end{proposition}

\begin{proof}
(i) Substituting $\xi=s/w$ and $z=4(-1)^{N+1}w^{-2(N+1)}$ in $P_z(\xi)=0$ and multiplying by $w^{2n}$ we obtain the equation
\[
(A^2w^2-s^2)(B^2w^2-s^2)(w^2-s^2)^N+(-1)^{N+1}s^2=0 .
\]
At $w=0$ it reduces to $s^2(s^{2N+2}-1)=0$. Its nonzero solutions $\zeta^k$ are simple, and the implicit function theorem gives the functions $s_k$. The symmetry $s\mapsto-s$ gives $s_{k+N+1}=-s_k$. The leading coefficient of $P_z(\sqrt y)$ as a polynomial in $y$ is $(-1)^n$ and its value at $y=0$ is $A^2B^2$. Hence the product of all squares of roots is $A^2B^2$, and the two remaining zeros of $P_z$ are $\pm r_*$. If $w_0$ is small, the squares are distinct, and \eqref{eq:factors near infinity} gives $2^{N+1}$ different Bethe factors.

(ii) By \eqref{eq:factors near infinity},
\begin{equation}\label{eq:chi near infinity}
\chi(q_{w,\mathsf s})=\frac{1+r_*}{2^n\alpha\beta}\prod_{k\in\mathsf s}\left(1+\frac{s_k(w)}w\right)=\frac{w^{-(N+1)}}{2^{n}\alpha\beta}\left(\prod_{k\in\mathsf s}\zeta^k+O(w)\right).
\end{equation}
Thus, for fixed $\mathsf s$, the function $w\mapsto\chi(q_{w,\mathsf s})$ has a pole of order $N+1$ at $w=0$. After decreasing $w_0$, it takes each value of large modulus exactly $N+1$ times, with nonzero derivative. If $|z|$ is bounded, then the roots, and hence $\chi$, are bounded. This shows that Bethe factors with large $|\chi(q)|$ have the form \eqref{eq:factors near infinity} with small $w$. Replacing $w$ by $\zeta w$ does not change $z$, and $s_k(\zeta w)=\zeta s_{k-1}(w)$ by uniqueness, so $q_{\zeta w,\mathsf s}=q_{w,\mathsf s-1}$. Therefore each Bethe factor corresponds to exactly $2N+2$ pairs $(w,\mathsf s)$. Hence the number of Bethe factors with a given fugacity of large modulus is $2^{N+1}(N+1)/(2N+2)=2^N$.

(iii) Expressing the Bethe factors through the pairs $(w,\mathsf s)$, both sides are equal to
\[
\frac1{2N+2}\sum_{\mathsf s}\oint\phi(q_{w,\mathsf s})\,\frac{\dd z}{\dd w}\,\dd w,
\]
where for each $\mathsf s$ the integral is over a simple closed curve around $w=0$, given by $|\chi(q_{w,\mathsf s})|=R$ and by $|z|=R'$ respectively, both with the same orientation. As the integrand is analytic in a punctured disc that contains both curves, the integrals agree.
\end{proof}

\subsection{Completeness and normalization of the eigenvectors}\label{subsec:completeness}

For $(A,B)\in\mathcal O$ we now show that the eigenvectors form a basis, and we compute their normalization. The proof of the following lemma is where the connectedness of the spectral curve is used for the second time. We state the lemma in a form that will be used again in Section \ref{subsec:distinct}.

\begin{lemma}\label{lem:basis}
Let $\alpha,\beta>0$ be such that the spectral curve $\Curve$ is connected and such that $\Lc_{\chi(q)}\Phi(q)=E(q)\Phi(q)$ for all Bethe factors $q$ with $|\chi(q)|$ sufficiently large. If $|\chi|$ is large enough, then the $2^N$ numbers $E(q)$ with $\chi(q)=\chi$ are pairwise distinct, and the corresponding vectors $\Phi(q)$ form a basis of $\C^{\HNz}$. In particular, this holds for $(A,B)\in\mathcal O$.
\end{lemma}

\begin{proof}
Consider the entry $a(q):=\left[\adj\left(E(q)I-\Lc_{\chi(q)}\right)\right]_{\emp,\emp}$ of the adjugate matrix, an analytic function on $\Curve$. As $z\to0$, the zeros of $P_z$ tend to those of $P_0$, and $q(0)^2=A^2B^2$ for every monic polynomial $q$ with $q(\xi)q(-\xi)=P_z(\xi)$. Hence there are Bethe factors $q$ over regular $z\to0$ whose roots tend to the roots $A,B,1,\dots,1$ of $\qst$, so that $\chi(q)\to1$ and $E(q)\to0$. The matrix $\Lc_1$ is the generator of the Markov chain $(f_t)$ from the proof of Lemma \ref{lem:generating}, which is irreducible. Therefore $\adj(-\Lc_1)$ is a nonzero multiple of the matrix all of whose rows are equal to the stationary distribution, and $a(q)$ has a nonzero limit. As $\Curve$ is connected, $a$ does not vanish identically on any open subset. By \eqref{eq:factors near infinity} the function $w\mapsto a(q_{w,\mathsf s})$ is meromorphic at $w=0$ for each $\mathsf s$, so it has no zeros in a punctured neighborhood of $w=0$. Consequently, if $|\chi|$ is large, then $a(q)\neq0$ for all $q$ with $\chi(q)=\chi$. This means that $E(q)I-\Lc_\chi$ has corank one, and that its kernel is spanned by $\Phi(q)$. If $E(q)=E(q')$ and $\chi(q)=\chi(q')=\chi$, then $\Phi(q)$ and $\Phi(q')$ are proportional. Since $\Phi_\emp(q)=\Phi_\emp(q')=1$ they are equal, and $q=q'$ by Lemma \ref{lem:amplitudes}(iv). The matrix $\Lc_\chi$ of size $2^N$ thus has $2^N$ distinct eigenvalues. For $(A,B)\in\mathcal O$ the two assumptions hold by Proposition \ref{prop:connected} and Corollary \ref{cor:all eigenvectors}.
\end{proof}

The next lemma will be used both for the normalization of the eigenvectors and for the final contour deformation.

\begin{lemma}[Fiber sums]\label{lem:fiber sums}
Let $z_0\in\C$, and let $\phi$ be a symmetric function of $(r_1,\dots,r_n)$ which is analytic in a neighborhood of all vectors $(r_1,\dots,r_n)$ that arise from factorizations $q(\xi)q(-\xi)=P_{z_0}(\xi)$ with $q(\xi)=\prod_i(\xi+r_i)$ and $q(0)=AB$. Then the function
\[
z\mapsto\sum_{q\text{ over }z}\frac{\phi(r_1,\dots,r_n)}{\Dp(q)},
\]
defined for regular $z$ close to $z_0$, has a removable singularity at $z_0$.
\end{lemma}

\begin{proof}
Assume first that $AB\ne0$. Let $r=(r_1,\dots,r_n)$ be the roots of one Bethe factor over $z$. The others are obtained by replacing $r$ by $\epsilon r=(\epsilon_1r_1,\dots,\epsilon_nr_n)$ with $\epsilon\in\{\pm1\}^n$ and $\prod_i\epsilon_i=1$. Since $(\epsilon_ir_i+\epsilon_jr_j)(\epsilon_ir_i-\epsilon_jr_j)=r_i^2-r_j^2$, the sum is equal to
\begin{equation}\label{eq:antisymmetrization}
\frac{\Delta_-(r)}{\prod_{i<j}(r_i^2-r_j^2)},\qquad \Delta_-(r):=\sum_{\epsilon:\,\prod\epsilon_i=1}\phi(\epsilon r)\prod_{i<j}(\epsilon_ir_i-\epsilon_jr_j).
\end{equation}
The function $\Delta_-$ is analytic near the vectors $r$ that arise from $z_0$. It changes its sign if $r_i$ and $r_j$ are exchanged, and it is invariant under changes of an even number of signs. Hence it also changes its sign if $r_i$ and $-r_j$ are exchanged. So $\Delta_-$ vanishes on the hyperplanes $r_i=\pm r_j$ and is divisible by $\prod_{i<j}(r_i^2-r_j^2)$ in the ring of analytic functions. The quotient \eqref{eq:antisymmetrization} is therefore bounded as $z\to z_0$. Since it is a single-valued analytic function of regular $z$, the singularity is removable.

If $AB=0$, then one of the roots vanishes. Summing over all $\epsilon$ with $\prod_i\epsilon_i=1$ we obtain each Bethe factor over a regular $z$ exactly once, and the same argument applies.
\end{proof}

\begin{proposition}\label{prop:normalization}
Let $(A,B)\in\mathcal O$ and let $|\chi|$ be large enough. Then for every Bethe factor $q$ with $\chi(q)=\chi$ we have $n_\chi(q)\neq0$ and
\begin{equation}\label{eq:normalization}
\frac{1}{(\chi-1)\,n_\chi(q)}=\Omega_N(q)\,\frac{\dd z}{\dd\chi}(q).
\end{equation}
\end{proposition}

\begin{proof}

\noindent\textbf{Step 1. } By Lemma \ref{lem:generating}, $\Mch_\chi^{-1}\Lc_\chi=\Lc_\chi^{\tr}\Mch_\chi^{-1}$, so $\Mch_\chi^{-1}\Phi(q)$ is an eigenvector of $\Lc_\chi^{\tr}$ with the eigenvalue $E(q)$. By Lemma \ref{lem:basis}, $\Phi(q')^{\tr}\Mch_\chi^{-1}\Phi(q)=0$ for $q\ne q'$, hence $n_\chi(q)\ne0$, and
\begin{equation}\label{eq:resolution of identity}
I=\sum_{q:\,\chi(q)=\chi}\frac{1}{n_\chi(q)}\,\Phi(q)\left(\Mch_\chi^{-1}\Phi(q)\right)^{\tr}.
\end{equation}

\noindent\textbf{Step 2. } Recall the full profile $\full(x)=x$, and let $f_*$ be the profile with exactly one particle, at $N-1$. Since $\peaks(\full)=\{N\}$, taking $h=\full$ in \eqref{eq:inverse coordinate} and using the symmetry of $\Mch_\chi$ and Lemma \ref{lem:amplitudes}(iii) gives
\begin{equation}\label{eq:dual coordinate}
\left(\Mch_\chi^{-1}\Phi(q)\right)_{\full}=\frac{\Phi_\emp(q)-\Phi_{f_*}(q)}{1-\chi^{-1}}=-\frac{\chi}{\chi-1}\cdot\frac{\varpi(q)}{q(1)}=-\frac{\varpi(q)}{2^n\alpha\beta\,(\chi-1)} .
\end{equation}

\noindent\textbf{Step 3. } For $f\in\HNz$ and $|\mu|\geq R_0$ let
\[
a_f(\mu):=\sum_{q:\,\chi(q)=\mu}\frac{\Phi_f(q)}{\Dp(q)}\,\frac{\dd z}{\dd\chi}(q)=\sum_{k\in\Z}a_{f,k}\mu^{-k}.
\]
We claim that there is a constant $a_*$ with
\begin{equation}\label{eq:expansion of full}
a_f(\mu)=a_*\,\mu^{-N}\,\one_{f=\full},\qquad f\in\HNz .
\end{equation}
Let $m$ be the number of particles of $f$. If $k\geq m+1$, then by \eqref{eq:change of variables} and Lemma \ref{lem:amplitudes}(ii)
\[
a_{f,k}=\frac1{2\pi\ii}\oint_{|\mu|=R}\mu^{k-1}a_f(\mu)\,\dd\mu=\frac1{2\pi\ii}\oint_{|z|=R'}\ \sum_{q\text{ over }z}\frac{\chi(q)^{k-1-m}\,\mathscr P_f(r_1,\dots,r_n)}{\Dp(q)}\,\dd z .
\]
The numerator is a polynomial in the roots. By Lemma \ref{lem:fiber sums} the sum extends to an entire function of $z$, and hence $a_{f,k}=0$. On the other hand, we can estimate $a_f(\mu)$ as $|\mu|\to\infty$ using \eqref{eq:factors near infinity}. If $q=q_{w,\mathsf s}$, then $\Dp(q)$ is a product of $N(N+1)/2$ sums of two large roots and of $N+1$ sums of a large root and $r_*$, all of which are of exact order $|w|^{-1}$, because $\zeta^k+\zeta^{l}\ne0$ for different $k,l\in\mathsf s$. Moreover, $\dd z/\dd\chi=O(|w|^{-N-1})$, and $\Phi_f(q)=\chi(q)^{-m}\mathscr P_f=O(|w|^{m(N+1)-\sigma(f)})$. As $|\chi(q)|$ is of exact order $|w|^{-N-1}$, this gives
\[
a_f(\mu)=O\left(|\mu|^{-m-(N(N+1)/2-\sigma(f))/(N+1)}\right).
\]
The numbers $x_i+1$ are distinct elements of $\{1,\dots,N\}$. Hence $\sigma(f)\leq N(N+1)/2$, with equality only for $f=\full$. If $f\ne\full$, we conclude that $a_{f,k}=0$ for $k\le m$, and so $a_f=0$. If $f=\full$, then $m=N$ and $a_{f,k}=0$ for $k<N$. This proves \eqref{eq:expansion of full}.

\noindent\textbf{Step 4. } Applying \eqref{eq:resolution of identity} to $e_{\full}$ and comparing the result with \eqref{eq:expansion of full}, we have two expansions of multiples of $e_{\full}$ in the basis $\{\Phi(q)\}$. Therefore
\[
\frac{1}{\Dp(q)}\frac{\dd z}{\dd\chi}(q)=a_*\chi^{-N}\,\frac{(\Mch_\chi^{-1}\Phi(q))_{\full}}{n_\chi(q)}.
\]
The left side is nonzero, so $a_*\neq0$. Inserting \eqref{eq:dual coordinate} and recalling the definition of $\Omega_N(q)$ we get
\begin{equation}\label{eq:up to constant}
\frac1{(\chi-1)n_\chi(q)}=C\,\Omega_N(q)\frac{\dd z}{\dd\chi}(q)
\end{equation}
with a constant $C$ that depends only on $N$, $\alpha$ and $\beta$.

\noindent\textbf{Step 5. } Both sides of \eqref{eq:up to constant} are meromorphic on the connected curve $\Curve$. So the equation holds for $q=q_+(z)$ with $|z|$ small, and we let $z\to0$. Since $\Phi_f(q_+(z))=\Dst(z;0,f)\to1$, the vector $m(z):=\Mch_\chi^{-1}\Phi(q_+(z))$, which satisfies $\Lc_\chi^{\tr}m(z)=E\,m(z)$ and $\sum_gm(z)_g=(\Mch_\chi m(z))_\emp=1$, converges to the stationary distribution of the Markov chain with generator $\Lc_1$. Thus $n_\chi(q_+(z))\to1$. By \eqref{eq:energy fugacity integrals}, $\chi(q_+(z))=1+c\,z+O(z^2)$ with some $c<0$. Hence \eqref{eq:up to constant} implies that $C\,z\,\Omega_N(q_+(z))\to1$. On the other hand, $q_+(z)\to\qst$, and $\varpi(q)\,q(B)/B=q(B)q(-B)/B^2=z/4$ for every Bethe factor over $z$. Therefore
\[
\lim_{z\to0}z\,\Omega_N(q_+(z))=\frac{2^{N(N+1)/2-1}\alpha^N\,\qst(B)}{B\,\Dp(\qst)}=\frac{2^{N(N+1)/2-1}\alpha^N\cdot2B(A+B)(1+B)^N}{B\,(A+B)(1+A)^N(1+B)^N2^{N(N-1)/2}}=1,
\]
because $1+A=2\alpha$ and $\frac{N(N+1)}2=N+\frac{N(N-1)}2$. We conclude that $C=1$.
\end{proof}

\begin{proposition}\label{prop:completeness all rates}
Let $\alpha,\beta>0$, and let $R_0$ be the constant from Proposition \ref{prop:near infinity} for $\mathcal B=\{(A,B)\}$. For $|\chi|\ge R_0$, every Bethe factor $q$ with $\chi(q)=\chi$ satisfies $\Lc_\chi\Phi(q)=E(q)\Phi(q)$, and
\begin{equation}\label{eq:completeness}
\sum_{q:\,\chi(q)=\chi}\Omega_N(q)\,\frac{\dd z}{\dd\chi}(q)\,\Phi_f(q)\Phi_g(q)=\frac{\chi^{-M(f,g)}}{\chi-1},\qquad f,g\in\HNz .
\end{equation}
\end{proposition}

\begin{proof}
By analytic continuation in $\chi$ along the Bethe factors from Proposition \ref{prop:near infinity}(ii), it suffices to prove both statements for large $|\chi|$. For $(A,B)\in\mathcal O$ the first one is Corollary \ref{cor:all eigenvectors}. Multiplying \eqref{eq:resolution of identity} by $\Mch_\chi$ from the right and using \eqref{eq:normalization} we obtain \eqref{eq:completeness}.

Now let $(A,B)$ vary in a compact subset $\mathcal B$ of $(-1,\infty)^2$. By Proposition \ref{prop:near infinity} and Lemma \ref{lem:amplitudes}(ii), in the parametrization \eqref{eq:factors near infinity} all quantities in both statements are analytic functions of $(w,A,B)$, or of $(\chi,A,B)$ after the summation over the Bethe factors. For the weight $\Omega_N$ we use that $\Dp(q)\neq0$ over regular $z$, and that $\varpi(q)\neq0$. The latter follows from $\varpi(q)\,q(B)/B=z/4$, where $q(B)/B$ stands for a polynomial in $B$ and the coefficients of $q$ defined as in \eqref{eq:varpi}. This relation persists for $B=0$. We choose for $\mathcal B$ a closed rectangle whose interior contains the given pair $(A,B)$ and meets $\mathcal O$. Since $\mathcal O$ is open, both statements extend to all pairs in $\mathcal B$ by the identity theorem.
\end{proof}

\subsection{Distinctness of the eigenvalues}\label{subsec:distinct}

It remains to show that the eigenvalues over a large fugacity are distinct for all rates. For odd $N$ we prove that the spectral curve is connected, so that Lemma \ref{lem:basis} applies. For even $N$ the curve need not be connected, and we use a different argument.

\begin{proposition}\label{prop:distinct}
Let $\alpha,\beta>0$. If $|\chi|$ is large enough, then the $2^N$ numbers $E(q)$ with $\chi(q)=\chi$ are pairwise distinct.
\end{proposition}

The proof is based on the monodromy of the roots. We use the notation of Proposition \ref{prop:near infinity} for $\mathcal B=\{(A,B)\}$, and for a selection $\mathsf s$ we put $\Pi(\mathsf s):=\prod_{k\in\mathsf s}\zeta^k$. Since $s_{k+N+1}=-s_k$, replacing $k$ by $k+N+1$ in one of the pairs changes the signs of $\Pi(\mathsf s)$ and of the root $r_*$ in \eqref{eq:factors near infinity}. Fix $w_1$ with $0<|w_1|<w_0$ and let $z_1:=4(-1)^{N+1}w_1^{-2(N+1)}$. As in the proof of Proposition \ref{prop:connected}, the nonzero zeros of $P_{z_1}$ are called the signed roots, and $\mathcal G$ is the group of permutations of the signed roots which is given by continuation along loops based at $z_1$ in the set of regular $z$. It commutes with the change of sign, and it acts on the Bethe factors over $z_1$. Let $\overline{\mathcal G}$ be the group of permutations of the \emph{pairs} $\{s,-s\}$ of signed roots which is induced by $\mathcal G$. These are the $N+1$ \emph{large pairs} $\pm s_k(w_1)/w_1$ and, if $AB\neq0$, the \emph{small pair} $\pm r_*$. A \emph{change of sign} in a pair is the permutation which exchanges its two elements and fixes the other signed roots. The squares of the signed roots are the solutions of $G(y)=z_1$, where $G$ is the rational function from the proof of Proposition \ref{prop:connected}. If $AB=0$, it is the polynomial $G(y)=4(c_*-y)(1-y)^N$ with $c_*:=A^2+B^2$. Apart from $y=1$, its only critical point is then $y_0:=(1+Nc_*)/(N+1)$, and
\begin{equation}\label{eq:critical value}
G(y_0)=-\frac{4N^N}{(N+1)^{N+1}}\,(1-c_*)^{N+1}.
\end{equation}
We shall use the following facts.
\begin{enumerate}[label=(\alph*)]
\item $\overline{\mathcal G}$ is the monodromy group of $G$. It is transitive, because the set of all $y$ such that $G(y)$ is a regular value of $z$ is a sphere with finitely many points removed. If $\overline{\mathcal G}$ contains an element which permutes all but one of the pairs cyclically, then it is doubly transitive.
\item Let $\gamma_\infty\in\mathcal G$ belong to the clockwise circle $|z|=|z_1|$, along which $w$ moves from $w_1$ to $\zeta w_1$. Since $s_k(\zeta w)=\zeta s_{k-1}(w)$ and $q_{\zeta w,\mathsf s}=q_{w,\mathsf s-1}$, it maps $s_k(w_1)/w_1$ to $s_{k-1}(w_1)/w_1$, and $r_*$ to $-r_*$ because $\Pi(\mathsf s-1)=-\Pi(\mathsf s)$. Thus $\gamma_\infty$ permutes the large pairs cyclically and fixes the small pair.
\item Let $g\in\mathcal G$ belong to a small loop around a number $z_*\neq0$, which is joined to $z_1$ by a path. Each nondegenerate critical point $y_*\neq0$ of $G$ with $G(y_*)=z_*$ contributes to $g$ a signed transposition as in the proof of Proposition \ref{prop:connected}, because the two solutions of $G(y)=z$ near $y_*$ are exchanged and $\sqrt y$ is analytic near $y_*$. If $AB=0$ and $G(0)=z_*$, then the solution near $y=0$, which is simple, contributes a change of sign in its pair. If $G$ has no further critical points with the critical value $z_*$, then $g$ fixes all other signed roots.
\end{enumerate}

\begin{proof}[Proof of Proposition \ref{prop:distinct}]
\noindent\textbf{The case of odd $N$. } We show that $\mathcal G$ acts transitively on the Bethe factors over $z_1$. Then $\Curve$ is connected, and the claim follows from Lemma \ref{lem:basis}, whose second assumption holds by Proposition \ref{prop:completeness all rates}.

Let $AB\neq0$. As $N+1$ is even, by (b) the element $\gamma_\infty^{N+1}$ changes the signs in all large pairs and fixes $r_*$. By (a), its conjugates change the signs in all pairs but an arbitrary one, and the product of two of them changes the signs in two arbitrary pairs and fixes the other signed roots. This implies transitivity, since any two Bethe factors over $z_1$ differ by an even number of changes of sign.

Let $AB=0$. Then the signs of the $N+1$ nonzero roots of a Bethe factor over $z_1$ are arbitrary, and by (a) it suffices to find a change of sign in one pair. Let $c_*>0$. Since $N+1$ is even, the critical values $0$ and $G(y_0)$ of $G$ are not positive by \eqref{eq:critical value}, so they are different from $G(0)=4c_*$. By (c), a loop around $4c_*$ gives a change of sign in one pair. Let $c_*=0$, so that $G(y)=-4y(1-y)^N$. A loop around $z=0$ changes the sign in the pair near $0$ and permutes the $N$ signed roots near $1$ cyclically. As $N$ is odd, its $N$-th power is a change of sign in one pair.

\smallskip
\noindent\textbf{The case of even $N$. Step 1. } Suppose that the claim fails. Then there are sequences of Bethe factors $q\neq q'$ with $E(q)=E(q')$ and $\chi(q)=\chi(q')\to\infty$. By Proposition \ref{prop:near infinity}(ii) we have $q=q_{w,\mathsf s}$ and $q'=q_{w',\mathsf s'}$ with $w,w'\to0$, and we may assume that the selections $\mathsf s$ and $\mathsf s'$ are the same for all terms of the sequences. Then $(w'/w)^{N+1}\to\Pi(\mathsf s')/\Pi(\mathsf s)=\pm1$ by \eqref{eq:chi near infinity}. Since $q_{\zeta w',\mathsf s'}=q_{w',\mathsf s'-1}$, we may also assume that $w'/w\to1$, and hence $\Pi(\mathsf s)=\Pi(\mathsf s')$. By \eqref{eq:chi near infinity} and the implicit function theorem, for small $w\neq0$ the equation $\chi(q_{w',\mathsf s'})=\chi(q_{w,\mathsf s})$ has exactly one solution $w'=\phi(w)$ with $w'/w$ close to one, and $\phi$ is analytic at $w=0$ with $\phi(w)=w+O(w^2)$. In particular $\mathsf s\neq\mathsf s'$, since otherwise $w'=w$ and $q'=q$. The function $E(q_{\phi(w),\mathsf s'})-E(q_{w,\mathsf s})$ is meromorphic at $w=0$ and vanishes along a sequence $w\to0$. Therefore
\begin{equation}\label{eq:equal energies}
\chi\bigl(q_{\phi(w),\mathsf s'}\bigr)=\chi\bigl(q_{w,\mathsf s}\bigr),\qquad E\bigl(q_{\phi(w),\mathsf s'}\bigr)=E\bigl(q_{w,\mathsf s}\bigr)\qquad\text{for all small }w\neq0 .
\end{equation}

\noindent\textbf{Step 2. } Let $T_{\mathsf s}(w):=4E(q_{w,\mathsf s})+A+B+N=r_*+\sum_{k\in\mathsf s}s_k(w)/w$. The equation for the functions $s_k$ in the proof of Proposition \ref{prop:near infinity}(i) contains only $w^2$, so that $s_k(-w)=s_k(w)$ by uniqueness. As $N+1$ is odd, $r_*$ and $T_{\mathsf s}$ are odd functions of $w$, and $q_{-w,\mathsf s}(\xi)=q_{w,\mathsf s}(-\xi)$ because $n$ is even. Together with $q(1)q(-1)=z/4$ this gives
\begin{equation}\label{eq:reflection near infinity}
\chi\bigl(q_{w,\mathsf s}\bigr)\,\chi\bigl(q_{-w,\mathsf s}\bigr)=\frac{z}{4\,(2^n\alpha\beta)^2},\qquad z=4(-1)^{N+1}w^{-2(N+1)} .
\end{equation}
We claim that $T_{\mathsf s}=T_{\mathsf s'}$. By \eqref{eq:equal energies} we have $T_{\mathsf s'}\circ\phi=T_{\mathsf s}$. If $T_{\mathsf s}$ is constant, then so is $T_{\mathsf s'}$, and both functions vanish because they are odd. Otherwise $T_{\mathsf s'}(w)=\tilde w^{\,j}$ with an integer $j\neq0$ and a local coordinate $\tilde w=\tilde w(w)$ at $w=0$. Since $T_{\mathsf s}$ and $T_{\mathsf s'}$ are odd,
\[
T_{\mathsf s'}(\phi(w))=T_{\mathsf s}(w)=-T_{\mathsf s}(-w)=T_{\mathsf s'}(-\phi(-w)).
\]
Hence $\tilde w(\phi(w))$ and $\tilde w(-\phi(-w))$ differ by a $|j|$-th root of unity. Their ratio tends to one as $w\to0$, so that $\phi$ is odd. Multiplying the first identity in \eqref{eq:equal energies} by the same identity at $-w$ and using \eqref{eq:reflection near infinity} we get $\phi(w)^{2N+2}=w^{2N+2}$, and therefore $\phi(w)=w$. This proves the claim. Since $\Pi(\mathsf s)=\Pi(\mathsf s')$, the selections $\mathsf s$ and $\mathsf s'$ differ in an even number of pairs, and they have the same $r_*$. As $s_{k+N+1}=-s_k$, the claim means that
\begin{equation}\label{eq:vanishing sum}
\sum_{k\in I}\frac{s_k(w)}{w}=0\qquad\text{for }0<|w|<w_0,\qquad I:=\mathsf s\setminus\mathsf s' .
\end{equation}
The set $I$ is nonempty, its cardinality is even, and $I\neq\mathsf s$ because $|\mathsf s|=N+1$ is odd. If $|I|=2$, the squares of two roots of $q_{w,\mathsf s}$ would coincide, which is impossible for regular $z$. Hence $|I|\geq4$ and $N\geq4$.

\noindent\textbf{Step 3. } We claim that either $\mathcal G$ contains a change of sign in every pair, or $\overline{\mathcal G}$ is doubly transitive and $\mathcal G$ contains an element $g$ which is a signed transposition, or a product of two disjoint signed transpositions, or a product of a signed transposition and a change of sign in a third pair.

Let $AB=0$. If $c_*=1$, then $G(y)=4(1-y)^{N+1}$, and by (c) a loop around $G(0)=4$ gives a change of sign in one pair. By (a), its conjugates give a change of sign in every pair. If $c_*\neq1$, then $G$ has a zero of order $N$ at $1$ and a simple zero at $c_*$. Thus a loop around $z=0$ permutes all but one of the pairs cyclically, and $\overline{\mathcal G}$ is doubly transitive by (a). The critical point $y_0$ is nondegenerate and different from zero, and $G(y_0)\neq0$ by \eqref{eq:critical value}. By (c), a loop around $G(y_0)$ gives a signed transposition, multiplied by a change of sign in a third pair if $G(y_0)=G(0)$.

Let $AB\neq0$. Then $\overline{\mathcal G}$ is doubly transitive by (a) and (b). The zeros of $G$ are the distinct elements $b_1<b_2<\dots$ of $\{A^2,B^2,1\}$. There are at most three of them, and their number is the degree of the numerator of the logarithmic derivative of $G$. Since $G$ is positive on $(-\infty,0)$ and tends to $+\infty$ at both ends of this interval, it has a critical point there, and it has one between any two consecutive zeros. Hence these critical points are nondegenerate, and $G$ has no other critical points with a nonzero critical value. If there are at most two of them, or if their critical values are not all equal, then by (c) a loop around one of these values gives a signed transposition or a product of two disjoint ones. Suppose that there are three. If $b_2\neq1$, then $b_2$ is a simple zero of $G$, so that $G$ has opposite signs on $(b_1,b_2)$ and on $(b_2,b_3)$. If $b_2=1$, say $A^2<1<B^2$, then $0<G(y)<4B^2<G(x)$ for $A^2<y<1$ and $x<0$, as in the proof of Proposition \ref{prop:connected}. In both cases the three critical values are not all equal.

\noindent\textbf{Step 4. } We read \eqref{eq:vanishing sum} as a relation $\sum_{i\in I}r_i=0$ between signed roots over $z$ near $z_1$, where $I$ is now a set of at least four large pairs, with one signed root $r_i$ chosen in each of them. It persists under continuation along the loops that define $\mathcal G$. If $\mathcal G$ contains a change of sign in every pair, we change the sign of one $r_i$ and subtract the two relations. This gives $2r_i=0$, which is absurd. Otherwise let $g$ be as in Step 3. By double transitivity we may conjugate $g$ so that its first signed transposition exchanges a pair in $I$ with a pair outside $I$, say $g(r_i)=\epsilon r_j$ with $\epsilon=\pm1$. We continue the relation along $g$ and subtract the result from the original relation. The difference contains the terms $r_i-\epsilon r_j$. A second signed transposition contributes two more terms with coefficients $\pm1$ if it exchanges a pair in $I$ with a pair outside $I$, and either no terms or two terms with coefficients $\pm2$ if it exchanges two pairs in $I$. A change of sign in a pair in $I$ contributes one term with a coefficient $\pm2$. Nothing else contributes. The new relation persists under continuation as well, which permutes the pairs. It is an identity between the functions $\pm s_k(w)/w$ and $\pm r_*$, which are analytic for $0<|w|<w_0$. We multiply it by $w$ and let $w\to0$. Then a root in a large pair tends to a unit vector $\pm\zeta^k$, where different large pairs give different lines through the origin, and a root in the small pair tends to zero. We distinguish three cases.

\emph{All coefficients are $\pm1$.} There are two or four terms. If $AB\neq0$, then at least one of the $N+2\geq6$ pairs does not occur in the relation, and by (a) we may move it to the small pair, so that all terms belong to large pairs. But neither two nor four unit vectors on different lines add up to zero. Indeed, two unit vectors with a given nonzero sum are determined up to their order, so that $u_1+u_2=-u_3-u_4$ implies $u_2=-u_1$ or $\{u_1,u_2\}=\{-u_3,-u_4\}$.

\emph{One coefficient is $\pm2$.} By (a) we may assume that this term belongs to a large pair. In the limit it has length two, and the other two terms have length at most one. They can cancel the first term only if they are equal unit vectors, which is impossible.

\emph{Two coefficients are $\pm2$.} By double transitivity we may assume that these two terms belong to the large pairs with $k=0$ and $k=N/2$. The lines of these pairs make the angle $\vartheta:=\frac{N\pi}{2(N+1)}$, and $\frac\pi3<\vartheta<\frac\pi2$ because $N\geq4$. Hence in the limit the sum of these two terms has length at least $4\sin(\vartheta/2)>2$, whereas the other two terms have total length at most two.

In all cases we have a contradiction, which proves the proposition for even $N$.
\end{proof}

\subsection{Summation over a fiber}\label{subsec:fiber}

For fixed $z$, the Bethe factors over $z$ differ only in the signs of their roots. We now sum over all of them.

\begin{definition}[Flipped Bethe factors]\label{def:flipped}
Let $q(\xi)=\prod_{i=1}^n(\xi+r_i)$ be a Bethe factor over a regular $z$, and let $I\subset\{1,\dots,n\}$ have even cardinality. We define $q^I(\xi):=q(\xi)\prod_{i\in I}\frac{\xi-r_i}{\xi+r_i}$. For an $n\times n$ matrix $M$ we denote by $M_I$ or $[M]_I$ the submatrix with rows and columns in $I$, and for a matrix $\Upr$ with $n$ columns we denote by $\Upr_I$ the submatrix consisting of the columns in $I$.
\end{definition}

The polynomials $q^I$ are precisely the Bethe factors over $z$, and each of them is obtained exactly once. If $AB\neq0$, this holds because $\prod_ir_i=AB$ is preserved. If $AB=0$, exactly one root $r_s$ vanishes, and $q^I$ depends only on $I\setminus\{s\}$, which is an arbitrary set of indices different from $s$. Recall Schur's identity \cite{Ste90}: for an even number of variables $s_i$ with $s_i+s_j\neq0$ for $i\neq j$,
\begin{equation}\label{eq:Schur}
\Pf\left[\frac{s_j-s_i}{s_j+s_i}\right]_{i,j}=\prod_{i<j}\frac{s_j-s_i}{s_j+s_i}.
\end{equation}
Recall also that, for skew-symmetric matrices $\mathsf A$ and $\mathsf D$ of even size such that $\mathsf A$ is invertible,
\begin{equation}\label{eq:Pfaffian Schur complement}
\Pf\begin{bmatrix}\mathsf A&\mathsf B\\-\mathsf B^{\tr}&\mathsf D\end{bmatrix}=\Pf(\mathsf A)\,\Pf\left(\mathsf D+\mathsf B^{\tr}\mathsf A^{-1}\mathsf B\right).
\end{equation}
In particular, $\Pf(\Cpr_I)\ne0$ for regular $z$, where $\Cpr$ is the matrix from Definition \ref{def:root flips}.

\begin{lemma}\label{lem:flips}
In the setting of Definition \ref{def:flipped}, let $f\in\HNz$, $t\ge0$ and $d\in\Z$. Then
\begin{align}
\Kpr_f(q^I)&=\Kpr_f(q)+\Upr_{f,I}\,\Cpr_I^{-1}\,\Upr_{f,I}^{\tr},\label{eq:flip of K}\\
\Omega_N(q^I)\,e^{tE(q^I)}\chi(q^I)^d&=\Omega_N(q)\,e^{tE(q)}\chi(q)^d\;\Pf(\Cpr_I)^2\prod_{i\in I}\nu_i .\label{eq:flip of Omega}
\end{align}
Here $\Upr_{f,I}$ consists of the columns of $\Upr_f(q)$ in $I$, and $\nu_i$ are the weights \eqref{eq:omega nu}.
\end{lemma}

\begin{proof}
Let $b_i(\xi)=\frac{\xi+r_i}{\xi-r_i}$, let $b(\xi)$ be the column vector $(b_i(\xi))_{i\in I}$, let $\mathbf 1$ be the vector with all entries equal to one, and put $b_I(\xi):=\prod_{i\in I}b_i(\xi)$. We first show that
\begin{equation}\label{eq:Cauchy Blaschke}
b(\xi)^{\tr}\Cpr_I^{-1}b(\eta)=-\cau(\xi,\eta)\left(1-b_I(\xi)b_I(\eta)\right),\qquad b(\xi)^{\tr}\Cpr_I^{-1}\mathbf 1=b_I(\xi)-1 .
\end{equation}
Apply \eqref{eq:Schur} to the variables $r_i$, $i\in I$, followed by $-\xi$ and $-\eta$. Since $\cau(r_i,-\xi)=b_i(\xi)$ and $\cau(-\xi,-\eta)=\cau(\xi,\eta)$, the resulting Pfaffian is $\Pf(\Cpr_I)\,b_I(\xi)b_I(\eta)\cau(\xi,\eta)$. By \eqref{eq:Pfaffian Schur complement} it is also equal to $\Pf(\Cpr_I)\left(\cau(\xi,\eta)+b(\xi)^{\tr}\Cpr_I^{-1}b(\eta)\right)$. This gives the first identity, and the second one follows by letting $\eta\to\infty$.

By definition, $u_{q^I}^{\vphantom I}=u_qb_I$ and $\psi_{q^I}^{\vphantom I}=\psi_qb_I$. The columns of $\Upr_f$ are obtained by applying the functionals $\ext_k$ to $\vv(1-u_qb_i)$ and $\exb_k$ to $-\psi_qb_i$. Using \eqref{eq:Cauchy Blaschke} and $\mathbf 1^{\tr}\Cpr_I^{-1}\mathbf 1=0$ we compute, with $\cau=\cau(\xi,\eta)$,
\begin{align*}
\vv(\xi)\vv(\eta)\,(\mathbf 1-u_qb)(\xi)^{\tr}\Cpr_I^{-1}(\mathbf 1-u_qb)(\eta)
&=\vv(\xi)\vv(\eta)\left[u_q(\eta)(b_I(\eta)-1)-u_q(\xi)(b_I(\xi)-1)\right.\\
&\left.\qquad-\cau\,u_q(\xi)u_q(\eta)(1-b_I(\xi)b_I(\eta))\right],\\
-\vv(\xi)\psi_q(\eta)\,(\mathbf 1-u_qb)(\xi)^{\tr}\Cpr_I^{-1}b(\eta)
&=\vv(\xi)\psi_q(\eta)\left[b_I(\eta)-1-\cau\,u_q(\xi)(1-b_I(\xi)b_I(\eta))\right],\\
\psi_q(\xi)\psi_q(\eta)\,b(\xi)^{\tr}\Cpr_I^{-1}b(\eta)&=-\cau\,\psi_q(\xi)\psi_q(\eta)(1-b_I(\xi)b_I(\eta)).
\end{align*}
These are the differences of the kernels $\Kpr^{11}$, $\Kpr^{12}$ and $\Kpr^{22}$ for $q^I$ and $q$. This proves \eqref{eq:flip of K}.

For \eqref{eq:flip of Omega} we note that
\[
E(q^I)=E(q)-\frac12\sum_{i\in I}r_i,\qquad \chi(q^I)=\chi(q)\prod_{i\in I}\frac{1-r_i}{1+r_i},\qquad \varpi(q^I)\prod_{i\in I}\theta_i=\varpi(q).
\]
If $B\neq0$, then $r_i\neq\pm B$ because $q(B)q(-B)=P_z(B)=zB^2/4\neq0$, and the last identity follows by evaluating $q^I$ at $-B$, since $|I|$ is even. If $B=0$, let $r_s=0$. Then $\theta_i=1$ for $i\neq s$, while $\varpi(q)=A-q'(0)$ and $(A-q'(0))(A+q'(0))=z/4\neq0$ by the coefficient of $\xi^2$ in \eqref{eq:Bethe factor}. Passing from $q$ to $q^I$ changes the sign of $q'(0)=\prod_{j\neq s}r_j$ precisely when $s\in I$, which gives the identity in this case. Moreover,
\[
\frac{\Dp(q)}{\Dp(q^I)}=(-1)^{|I|(|I|-1)/2}\prod_{i\in I,\,j\notin I}\frac{r_j+r_i}{r_j-r_i}
=\Pf(\Cpr_I)^2\prod_{i\in I}\prod_{j\ne i}\frac{r_i+r_j}{r_j-r_i},
\]
where the last equality uses \eqref{eq:Schur}. Since $|I|$ is even, \eqref{eq:flip of Omega} follows from the definitions of $\Omega_N$ and $\nu_i$.
\end{proof}

\begin{proposition}\label{prop:fiber sum formula}
Let $q$ be a Bethe factor over a regular $z$, let $f,g\in\HNz$, $t\ge0$ and $d\in\Z$, and suppose that $\Phi_f(q)\Phi_g(q)\neq0$. Then the expansion \eqref{eq:Pfaffian expansion} holds, and
\begin{equation}\label{eq:fiber sum}
\sum_{\tilde q\text{ over }z}\Omega_N(\tilde q)\,e^{tE(\tilde q)}\chi(\tilde q)^d\,\Phi_f(\tilde q)\Phi_g(\tilde q)=\Omega_N(q)\,e^{tE(q)}\chi(q)^d\,\Phi_f(q)\Phi_g(q)\,\Pf(\JJ+\KK_q).
\end{equation}
\end{proposition}

\begin{proof}
Let $I\subset\{1,\dots,n\}$ have even cardinality. The matrix $\Kpr_f(q)$ is invertible since $\Phi_f(q)\neq0$. By \eqref{eq:flip of K} and by \eqref{eq:Pfaffian Schur complement}, applied to the lower right block and to the upper left block,
\[
\Pf(\Cpr_I)\,\Pf\Kpr_f(q^I)=\Pf\begin{bmatrix}\Kpr_f(q)&\Upr_{f,I}\\-\Upr_{f,I}^{\tr}&\Cpr_I\end{bmatrix}=\Pf\Kpr_f(q)\,\Pf[\Apr_f(q)]_I,
\]
and similarly for $g$. Together with \eqref{eq:flip of Omega} this shows that the left side of \eqref{eq:fiber sum} is equal to
\[
\Omega_N(q)\,e^{tE(q)}\chi(q)^d\,\Phi_f(q)\Phi_g(q)\sum_{|I|\text{ even}}\Pf[\Apr_f(q)]_I\,\Pf[\Apr_g(q)]_I\prod_{i\in I}\nu_i ,
\]
because the factors $\Pf(\Cpr_I)$ cancel. It remains to prove \eqref{eq:Pfaffian expansion}. By \eqref{eq:minor summation}, $\Pf(\JJ+\KK_q)$ is the sum over all $I\subset\{1,\dots,n\}$ of the Pfaffians of the block matrices $(\KK_q(i,j))_{i,j\in I}$. Reordering the rows and columns of such a matrix, which is a permutation of sign $(-1)^{|I|(|I|-1)/2}$, gives the direct sum of the matrices $\sqrt{\nu_i}\sqrt{\nu_j}\Apr_f(q)_{ij}$ and $-\sqrt{\nu_i}\sqrt{\nu_j}\Apr_g(q)_{ij}$ with $i,j\in I$. If $|I|$ is odd, its Pfaffian vanishes, and if $|I|$ is even, the total sign is $(-1)^{|I|(|I|-1)/2+|I|/2}=1$.
\end{proof}

\subsection{Proof of Theorem \ref{thm:open TASEP}}\label{subsec:proof TASEP}

\begin{proof}[Proof of Theorem \ref{thm:open TASEP}]
Let $R_0$ be the constant from Proposition \ref{prop:near infinity} and let $|\chi|\geq R_0$. By Proposition \ref{prop:near infinity}(ii) there are exactly $2^N$ Bethe factors $q$ with $\chi(q)=\chi$. Let $\mathbf\Phi$ be the matrix of size $2^N$ with the columns $\Phi(q)$, and let $\mathbf D$ and $\mathbf E$ be the diagonal matrices with the entries $(\chi-1)\Omega_N(q)\frac{\dd z}{\dd\chi}(q)$ and $E(q)$. Proposition \ref{prop:completeness all rates} says that
\[
\Lc_\chi\mathbf\Phi=\mathbf\Phi\mathbf E,\qquad \mathbf\Phi\,\mathbf D\,\mathbf\Phi^{\tr}=\Mch_\chi .
\]
Since $\Mch_\chi$ is invertible by Lemma \ref{lem:generating}, so are $\mathbf\Phi$ and $\mathbf D$. Therefore the vectors $\Phi(q)$ form a basis of $\C^{\HNz}$ consisting of eigenvectors of $\Lc_\chi$ with the eigenvalues $E(q)$. Moreover $\mathbf\Phi^{\tr}\Mch_\chi^{-1}\mathbf\Phi=\mathbf D^{-1}$, which means that $\Phi(q)^{\tr}\Mch_\chi^{-1}\Phi(q')=0$ for $q\neq q'$ and
\begin{equation}\label{eq:normalization all rates}
\frac{1}{n_\chi(q)}=(\chi-1)\,\Omega_N(q)\,\frac{\dd z}{\dd\chi}(q)\neq0 .
\end{equation}
It follows that $e^{t\Lc_\chi}\Mch_\chi=\mathbf\Phi e^{t\mathbf E}\mathbf D\mathbf\Phi^{\tr}$, and inserting this into \eqref{eq:chi contour matrix} gives the formula \eqref{eq:TASEP formula}.

Finally, by Proposition \ref{prop:distinct} we may increase $R_0$ so that the eigenvalues $E(q)$ with $\chi(q)=\chi$ are pairwise distinct for $|\chi|\geq R_0$.
\end{proof}

\subsection{Proof of Theorem \ref{thm:open TASEP Pfaffian}}\label{subsec:proof TASEP Pfaffian}

We first change the variable of integration in \eqref{eq:TASEP formula} from $\chi$ to $z$.

\begin{proposition}\label{prop:contour change}
Let $\alpha,\beta>0$, $t\ge0$, $d\in\Z$ and $f,g\in\HNz$. The function
\[
\mathcal S(z):=\sum_{q\text{ over }z}\Omega_N(q)\,e^{tE(q)}\chi(q)^d\,\Phi_f(q)\Phi_g(q),
\]
which is defined for regular $z$, extends to an analytic function on $\C\setminus\{0\}$, and for every $\rho>0$
\begin{equation}\label{eq:large circle}
\Fr_t(d;f,g)=\frac1{2\pi\ii}\oint_{|z|=\rho}\mathcal S(z)\,\dd z .
\end{equation}
\end{proposition}

\begin{proof}
We insert \eqref{eq:normalization all rates} into \eqref{eq:TASEP formula} and apply \eqref{eq:change of variables}. This gives \eqref{eq:large circle} for all sufficiently large $\rho$. By Lemma \ref{lem:amplitudes}(ii), the summands of $\mathcal S(z)$ are of the form $\phi(r_1,\dots,r_n)/\Dp(q)$, where
\[
\phi(r_1,\dots,r_n)=2^{N(N+1)/2-3}\alpha^N\,\frac{\chi(q)^{N+d-m_f-m_g}}{\varpi(q)}\,e^{tE(q)}\,\mathscr P_f(r_1,\dots,r_n)\,\mathscr P_g(r_1,\dots,r_n)
\]
is a symmetric function of the roots, and $m_f,m_g$ are the numbers of particles of $f$ and $g$. For every Bethe factor over a number $z_0\neq0$ we have $\chi(q)\neq0$ and $\varpi(q)\ne0$, and so $\phi$ is analytic near its roots. By Lemma \ref{lem:fiber sums}, $\mathcal S$ extends to an analytic function on $\C\setminus\{0\}$. Thus \eqref{eq:large circle} holds for every $\rho>0$.
\end{proof}

By Propositions \ref{prop:fiber sum formula} and \ref{prop:contour change}, the transition probabilities are contour integrals of the right side of \eqref{eq:fiber sum}, for any choice of a Bethe factor over $z$ with nonvanishing amplitudes. It remains to construct the distinguished Bethe factor of Definition \ref{def:distinguished factor}.

\begin{lemma}\label{lem:distinguished factor}
Let $\alpha,\beta>0$. There is a constant $\rho_0>0$ with the following properties.
\begin{enumerate}[label=(\roman*)]
\item For $|w|<\rho_0$ there is a unique Bethe factor $q_w$ over $z=-4w^2$ whose coefficients are analytic in $w$, with $q_0=\qst$ and $\frac{\dd}{\dd w}E(q_w)\big|_{w=0}\ge0$. If $\alpha+\beta\neq1$, then $q_w$ depends analytically on $z$.
\item If $0<|w|<\rho_0$, then $z=-4w^2$ is regular, and $\Phi_h(q_w)\neq0$ for all $h\in\HNz$.
\item If $\alpha,\beta>1/2$, then $q_w=q_+(-4w^2)$.
\end{enumerate}
\end{lemma}

\begin{proof}
(i) Let $q_w$ be a Bethe factor over $z=-4w^2$ which depends continuously on $w$, with $q_0=\qst$. For small $w$ its roots are close to the roots $A,B,1,\dots,1$ of $\qst$, and their squares are zeros of the polynomial $y\mapsto P_z(\sqrt y)$ close to $A^2$, $B^2$ or $1$.

Suppose first that $A+B\neq0$. Since $A,B>-1$, no two nonzero numbers among $A,B,1$ are opposite. By continuity, for every $u\in\{A,B,1\}\setminus\{0\}$ the roots of $q_w$ close to $u$ are therefore the square roots close to $u$ of all zeros of $P_z(\sqrt y)$ close to $u^2$, and if $AB=0$, the remaining root is zero. This determines $q_w$. Conversely, the symmetric functions of the roots in each of these groups are analytic in $z$, since their power sums are contour integrals of $(\sqrt y)^j$ times the logarithmic derivative of $P_z(\sqrt y)$ around $u^2$. This gives a monic polynomial $q$ with $q(\xi)q(-\xi)=P_z(\xi)$ whose coefficients are analytic in $z$, and $q(0)=AB$ because $q(0)^2=A^2B^2$ and $q=\qst$ at $z=0$. The derivative of its energy with respect to $w$ vanishes at $w=0$.

Now let $A+B=0$. The roots close to $1$ are determined as before. If $A\neq0$, we put $y=A^2+wv$ in the equation $P_z(\sqrt y)=0$ with $z=-4w^2$ and divide by $w^2$. The resulting equation $v^2(1-A^2-wv)^N=A^2+wv$ has the two simple solutions $\pm A(1-A^2)^{-N/2}$ at $w=0$, which extend to analytic solutions $v_\pm(w)$. Let $y_\pm:=A^2+wv_\pm(w)$, and choose both square roots close to $A$. A Bethe factor with one root close to $A$ and one root close to $B=-A$ has either the roots $\sqrt{y_+},-\sqrt{y_-}$ or the roots $\sqrt{y_-},-\sqrt{y_+}$. Their sum is $\pm w(1-A^2)^{-N/2}+O(w^2)$, and the sum of the other roots is analytic in $z$. Hence the derivative of the energy at $w=0$ is $\pm\frac14(1-A^2)^{-N/2}$. The two choices are different for $w\neq0$, and the condition in (i) selects the first one. If $A=B=0$, then $P_z(\sqrt y)=y\left(y(1-y)^N-w^2\right)$, whose only nonzero zero close to $0$ is $y=w^2(1+O(w^2))$. Hence $q_w$ has the root $0$ and one of the roots $\pm w(1+O(w^2))$, and the condition in (i) selects the sign $+$. In both cases $q_w(0)=AB$ by continuity.

(ii) All but finitely many $z$ are regular. By Lemma \ref{lem:amplitudes}(ii), $\Phi_h(q_w)\to\Phi_h(\qst)=1$ as $w\to0$. As there are only $2^N$ profiles, (ii) holds after decreasing $\rho_0$.

(iii) For $\alpha,\beta>1/2$ the factor $q_+(-4w^2)$ has the properties in (i) by Lemma \ref{lem:principal factor}.
\end{proof}

\begin{proof}[Proof of Theorem \ref{thm:open TASEP Pfaffian}]
The first statement is Lemma \ref{lem:distinguished factor}. Let $0<\rho<\rho_0$. By Lemma \ref{lem:distinguished factor}(ii) and Proposition \ref{prop:fiber sum formula}, the integrand in \eqref{eq:one branch} is equal to $z\,\mathcal S(z)$ with $z=-4w^2$. When $w$ runs once through the circle $|w|=\rho$, then $z$ runs twice through the circle $|z|=4\rho^2$, and $\dd z/z=2\,\dd w/w$. Hence the right side of \eqref{eq:one branch} is equal to $\frac1{2\pi\ii}\oint_{|z|=4\rho^2}\mathcal S(z)\,\dd z$, and the claim follows from Proposition \ref{prop:contour change} and \eqref{eq:transition shift}.
\end{proof}

For $\alpha,\beta>1/2$ the same argument applies to the principal Bethe factor on the whole disc $|z|<16AB$. This is the form of Theorem \ref{thm:open TASEP Pfaffian} that will be used in Section \ref{sec:KPZ}.

\begin{corollary}\label{cor:principal branch}
Let $\alpha,\beta>1/2$, $t\ge0$, $k,\ell\in\Z$ and $f,g\in\HNz$, and put $d:=\ell-k$. Then $\Phi_f(q_+(z))\neq0$ for $0<|z|<16AB$, and for every $\rho\in(0,16AB)$ we have, with $q=q_+(z)$,
\begin{equation}\label{eq:principal branch}
\PP\left(h_t\le2\ell-g\,\big|\,h_0=2k+f\right)=\frac1{2\pi\ii}\oint_{|z|=\rho}\Omega_N(q)\,e^{tE(q)}\,\chi(q)^{d}\,\Phi_f(q)\,\Phi_g(q)\,\Pf(\JJ+\KK_q)\,\dd z .
\end{equation}
In $0<|z|<16AB$ the integrand is defined except at finitely many points, where its singularities are removable.
\end{corollary}

\begin{proof}
By Proposition \ref{prop:principal Pfaffian} we have $\Phi_f(q_+(z))=\Dst(z;0,f)\neq0$ and $\Phi_g(q_+(z))\neq0$ for $0<|z|<16AB$. Hence, by Proposition \ref{prop:fiber sum formula}, the integrand in \eqref{eq:principal branch} is equal to $\mathcal S(z)$ for regular $z$. In particular its singularities at the finitely many non-regular points in $0<|z|<16AB$ are removable, and \eqref{eq:principal branch} follows from Proposition \ref{prop:contour change} and \eqref{eq:transition shift}.
\end{proof}

\section{The open KPZ fixed point: definition and transition probabilities}\label{sec:KPZ}

In this section we prove Theorem \ref{thm:open KPZ FP} for $a,b\in(0,\infty)$, using the unweighted formulas \eqref{eq:spectral function}--\eqref{eq:limit transition function}. We use the conventions for operators from Definition \ref{def:conventions}, and the operators from Definitions \ref{def:operators} and \ref{def:profile operators}. As before, $\Pro$ is the multiplication by $\one_{(0,\infty)}$. The letters $C,c>0$ denote constants which may change from line to line. They may depend on the parameters that are considered as fixed, but never on $\eps$.

\subsection{The limiting objects are well defined}\label{subsec:well defined}

We first check that the quantities which appear in Theorem \ref{thm:open KPZ FP} make sense.

\begin{lemma}\label{lem:spectral function}
The function $\Qs_\lambda$ has the following properties.
\begin{enumerate}[label=(\roman*)]
\item If $0<|\lambda|<\frac{16}{ab}$, then $\Qs_\lambda$ has no zeros on $\ii\R$. All but at most three numbers $\rho\in\left(0,\frac{16}{ab}\right)$ are admissible radii.
\item There are $\rho_0\in(0,\frac{16}{ab})$ and $\sigma_0>0$ such that $\Re\xi\ge\sigma_0$ for all $\xi\in\Rs_\lambda$ and all $\lambda$ with $0<|\lambda|\le\rho_0$.
\end{enumerate}
\end{lemma}

\begin{proof}
(i) For $v\neq0$ we have $(1+v^2/a^2)(1+v^2/b^2)e^{2Lv^2}\ge4v^2/(ab)>|\lambda|v^2/4$, hence $\Qs_\lambda(\ii v)\ne0$. Also $\Qs_\lambda(0)=1$. For $\xi\ne0$ we have $\Qs_\lambda(\xi)=0$ if and only if $\lambda=G(\xi^2)$, where $G(w):=-4(1-w/a^2)(1-w/b^2)e^{-2Lw}/w$. If $\lambda\ne0$, then such a zero is not simple if and only if $G'(\xi^2)=0$. The logarithmic derivative $\frac1{w-a^2}+\frac1{w-b^2}-\frac1w-2L$ of $G$ has at most three zeros. Hence $\Qs_\lambda$ can have multiple zeros only for at most three values of $\lambda\ne0$.

(ii) Let $\sigma_0:=\frac12\min(a,b)$ and $|\Re p|\le\sigma_0$. For $c\in\{a,b\}$ we have $|1\pm p/c|\geq\max\left(\frac12,|\Im p|/c\right)$, and $|e^{-2Lp^2}|\geq e^{-2L\sigma_0^2}$. Therefore $|(1-p^2/a^2)(1-p^2/b^2)e^{-2Lp^2}|\ge c_1(1+|p|^2)$ in this strip for some $c_1>0$, and $\Qs_\lambda$ has no zeros there if $|\lambda|\leq4c_1$.
\end{proof}

\begin{definition}[Hitting operators]\label{def:hitting operators}
For $\ff\in\UC$ let $\Hits_\ff:=\Wop_\free-\Wop_\ff$ and $\Eop_\ff:=\Wop_{\nw}-\Wop_\ff$.
\end{definition}

Since $\Wop_{\nw}=\Pro\Wop_\free$, we have $\Hits_\ff=(I-\Pro)\Wop_\free+\Eop_\ff$. The kernel $\Hits_\ff(u,v)$ is the density of $\BM_L$ at $v$ on the event that the Brownian motion started from $u$ meets the hypograph of $\ff$.

\begin{lemma}\label{lem:Gaussian bound}
For every $M>0$ there are $C,c>0$ such that $|\Eop_\ff(u,v)|\leq Ce^{-c(u^2+v^2)}$ for all $u,v\in\R$ and all $\ff\in\UC$ with $|\max\ff|\leq M$.
\end{lemma}

\begin{proof}
Let $Z:=\max_{x}|\BM_x-\BM_0|$. If $u>0$, then $\Eop_\ff(u,v)=\Hits_\ff(u,v)$ is the density of $\BM_L$ on the event that the path meets the hypograph of $\ff$, and there $Z\geq u-M$. If $u\leq0$, then $-\Eop_\ff(u,v)=\Wop_\ff(u,v)$ is the density of $\BM_L$ on the event that the path stays above $\ff$. In particular the path exceeds $-M$ at a point where $\ff$ attains its maximum, and $Z\geq|u|-M$. In both cases we have $|u|\leq M+Z$ and $|v|\leq M+2Z$. By the reflection principle, the density of $\BM_L-\BM_0$ on the event $\{Z\ge r\}$ is at most $2(4\pi L)^{-1/2}e^{-r^2/(4L)}$ for $r\geq0$. Taking $r=\max\left(|u|-M,\frac12(|v|-M),0\right)$ we obtain the claim.
\end{proof}

\begin{lemma}\label{lem:well defined}
Let $\ff\in\UC$ and $|\lambda|<\frac{16}{ab}$.
\begin{enumerate}[label=(\roman*)]
\item We have $\|\Wop_\ff\|\le1$ and $\|\Kop_\ff\|\leq\frac{ab}{16}$, and $\Kop_\ff-\Kop_{\nw}$ is trace class. Hence $\Xi_\ff$ is well defined, analytic and without zeros for $|\lambda|<\frac{16}{ab}$.
\item The operator $I+\bD_\lambda\bW_\ff$ is invertible, and the norm of its inverse is bounded by a constant that depends only on upper bounds for $a$, $b$, $|\lambda|$ and $(1-|\lambda|ab/16)^{-1}$.
\item Let $\lambda\neq0$. The integrals in \eqref{eq:profile matrix} converge absolutely, and $\Apr_{\ff,\lambda}$ is skew-symmetric.
\end{enumerate}
\end{lemma}

\begin{proof}
(i) The kernel of $\Wop_\ff$ is nonnegative and bounded by the one of $\Wop_\free$, so $\|\Wop_\ff\|\leq1$. The symbol of $\Dop_c$ shows that $\|\Dop_c\|=c/4$. Let $\mathsf m$ denote the multiplication by $e^{-|u|}$. The operators $\Dop_a\Eop_\ff=(\Dop_a\mathsf m)(\mathsf m^{-1}\Eop_\ff)$ and $\Dop_b\Eop_\ff^{\tr}=(\Dop_b\mathsf m)(\mathsf m^{-1}\Eop_\ff^{\tr})$ are products of two Hilbert--Schmidt operators by Lemma \ref{lem:Gaussian bound}. Therefore
\begin{equation}\label{eq:trace class difference}
\Kop_\ff-\Kop_{\nw}=-(\Dop_b\Eop_\ff^{\tr})\,\Dop_a\Wop_\ff-\Dop_b\Wop_{\nw}^{\tr}\,(\Dop_a\Eop_\ff)
\end{equation}
is trace class. The remaining claims are clear.

(ii) This follows from \eqref{eq:block factorization} with $X=\Dop_a\Wop_\ff$ and $Y=\lambda\Dop_b\Wop_\ff^{\tr}$, since $\|XY\|\le|\lambda|ab/16<1$.

(iii) For $\Re\xi,\Re\eta>0$ we have $\Wop_\free e^{\eta\,\cdot}=e^{L\eta^2}e^{\eta\,\cdot}$, and by Lemma \ref{lem:Gaussian bound} the functions
\begin{equation}\label{eq:hitting exponentials}
\Hits_\ff e^{\eta\,\cdot}=e^{L\eta^2}(I-\Pro)e^{\eta\,\cdot}+\Eop_\ff e^{\eta\,\cdot},\qquad \Hits_\ff^{\tr}e^{\xi\,\cdot}=\Wop_\free(I-\Pro)e^{\xi\,\cdot}+\Eop_\ff^{\tr}e^{\xi\,\cdot}
\end{equation}
belong to $L^2(\R)$. The same lemma shows that
\begin{equation}\label{eq:hitting pairing}
\langle e^{\xi\,\cdot},\Hits_\ff e^{\eta\,\cdot}\rangle=\frac{e^{L\eta^2}}{\xi+\eta}+\langle e^{\xi\,\cdot},\Eop_\ff e^{\eta\,\cdot}\rangle
\end{equation}
converges absolutely. Hence $\bX_\ff\be_{\lambda,\eta}\in L^2(\R)\oplus L^2(\R)$, and the pairing in \eqref{eq:profile matrix} is well defined. As $\bX_\ff^{\tr}=-\bX_\ff$, $\bD_\lambda^{\tr}=-\bD_\lambda$ and $\bW_\ff^{\tr}=-\bW_\ff$, we also have $\bR_{\ff,\lambda}^{\tr}=-\bR_{\ff,\lambda}$. This gives the skew-symmetry.
\end{proof}

\subsection{The scaled one-branch formula}\label{subsec:scaled formula}

We now put the formula of Corollary \ref{cor:principal branch} into the scaling of Definition \ref{def:scaling}. We allow all parameters to depend on $\eps$, because then the continuity statements in Theorem \ref{thm:open KPZ FP} are consequences of the convergence.

\begin{definition}[Convergent data]\label{def:convergent data}
Let $\eps$ run through a sequence that tends to zero, and let $\delta=\eps^{1/2}$. We say that numbers $N_\eps\ge2$, $\alpha_\eps,\beta_\eps>0$, $t_\eps\geq0$, $d_\eps\in\Z$ and functions $f_\eps,g_\eps\in\mathcal H_{N_\eps}$ are \emph{convergent data} with the limit $(a,b,T,s,\ff,\fg)\in(-\infty,\infty]^2\times(0,\infty)\times\R\times\UC\times\UC$ if
\begin{equation}\label{eq:convergent data}
a_\eps:=\frac{2\alpha_\eps-1}\delta\to a,\quad b_\eps:=\frac{2\beta_\eps-1}\delta\to b,\quad \frac{\delta^2N_\eps}{2}\to L,\quad T_\eps:=\frac{\delta^3t_\eps}2\to T,\quad s_\eps:=2\delta\left(d_\eps+\frac{t_\eps}4\right)\to s,
\end{equation}
and if $\ff_\eps\to\ff$ and $\fg_\eps\to\fg$ in $\UC$, where $\ff_\eps$ and $\fg_\eps$ are the rescaled profiles of $f_\eps$ and $g_\eps$ from Definition \ref{def:scaling}.
\end{definition}

In this section $a,b\in(0,\infty)$, so that $\alpha_\eps,\beta_\eps>\frac12$ for all sufficiently small $\eps$. We omit the index $\eps$ of $N$, $\alpha$, $\beta$, $t$ and $d$. Note that $h_t\le2d-g_\eps$ holds if and only if $\delta(h_t(j)+\frac t2)\leq s_\eps-\fg_\eps(jL/N)$ for all $j$. The main step in the proof of Theorem \ref{thm:open KPZ FP} is the following result.

\begin{proposition}\label{prop:convergence}
Let $\rho\in\left(0,\frac{16}{ab}\right)$ be an admissible radius. The series in \eqref{eq:Fredholm Pfaffian} converges absolutely, uniformly for $|\lambda|=\rho$. For all convergent data with the limit $(a,b,T,s,\ff,\fg)$ we have
\[
\lim_{\eps\to0}\PP\left(h_t\le2d-g_\eps\,\big|\,h_0=f_\eps\right)=\Fc_T(s;\ff,\fg).
\]
\end{proposition}

The proof occupies the next subsections and is completed in Section \ref{subsec:proof convergence}. We first extend the notation of Section \ref{subsec:open TASEP} from profiles to general height functions.

\begin{definition}[Amplitudes and matrices of height functions]\label{def:shifted amplitudes}
Let $h=2k+f$ with $k\in\Z$ and $f\in\HNz$, and let $q$ be a Bethe factor over $z\ne0$. We put $\Phi_h(q):=\chi(q)^{-k}\Phi_f(q)$. In the setting of Definition \ref{def:root flips} we put
\[
\Apr_h(q)_{ij}:=\left(\frac{1+r_i}{1-r_i}\right)^k\left(\frac{1+r_j}{1-r_j}\right)^k\Apr_f(q)_{ij}.
\]
\end{definition}

By \eqref{eq:separation} and Proposition \ref{prop:principal Pfaffian} we have $\Phi_h(q_+(z))=\Dst(z;0,h)$ for $0<|z|<16AB$. If $h=2k+f$ and $g=2k'+f'$ with $f,f'\in\HNz$, then $\PP(h_t\le2d-g\,|\,h_0=h)=\Fr_t(d-k-k';f,f')$ by \eqref{eq:transition shift}. The factors $\chi(q)^{-k-k'}$ and $\left(\frac{1-r_i}{1+r_i}\right)^{-k-k'}$, by which the integrand of \eqref{eq:principal branch} for this value of $d$ differs from the one for $d$, are absorbed by the new definitions. So \eqref{eq:principal branch} and \eqref{eq:Pfaffian expansion} give, for $\alpha,\beta>\frac12$ and $h,g\in\HN$,
\begin{equation}\label{eq:one branch general}
\PP(h_t\leq2d-g\,|\,h_0=h)=\frac1{2\pi\ii}\oint_{|z|=\rho'}\Omega_N(q)\,e^{tE(q)}\chi(q)^d\,\Phi_h(q)\Phi_g(q)\sum_{|I|\text{ even}}\Pf[\Apr_h(q)]_I\,\Pf[\Apr_g(q)]_I\prod_{i\in I}\nu_i\;\dd z,
\end{equation}
where $q=q_+(z)$, $0<\rho'<16AB$, and $I$ runs through the subsets of $\{1,\dots,n\}$ of even cardinality.

\begin{definition}[Scaled quantities]\label{def:scaled quantities}
For convergent data and $\lambda\in\C$ with $0<|\lambda|<\frac{16}{a_\eps b_\eps}$ let
\[
z:=\delta^2a_\eps^2b_\eps^2\lambda,\qquad q_\eps:=q_+(z),\qquad \Rs_{\eps,\lambda}:=\{\xi:\delta\xi\text{ is a root of }q_\eps\}.
\]
If the squares of the roots $r_i$ of $q_\eps$ are distinct, we write, for $\xi=r_i/\delta$ and $\eta=r_j/\delta$ in $\Rs_{\eps,\lambda}$ and $h\in\HN$,
\[
\omega_{\eps,\lambda}(\xi):=\omega_i,\qquad \nu_{\eps,\lambda}(\xi):=\nu_i,\qquad \Apr^\eps_{h,\lambda}(\xi,\eta):=\Apr_h(q_\eps)_{ij},
\]
where $\omega_i$ and $\nu_i$ are the weights from Definition \ref{def:root flips} for $t=t_\eps$ and $d=d_\eps$. We also put
\begin{equation}\label{eq:scaled spectral function}
\Qs_{\eps,\lambda}(p):=\frac{P_z(\delta p)}{\delta^4a_\eps^2b_\eps^2}=\left(1-\frac{p^2}{a_\eps^2}\right)\left(1-\frac{p^2}{b_\eps^2}\right)(1-\delta^2p^2)^N+\frac{\lambda p^2}4,\qquad V_{\eps,\lambda}(p):=\frac{\qst(\delta p)}{q_\eps(\delta p)}.
\end{equation}
\end{definition}

By definition, $\Rs_{\eps,\lambda}$ is the set of zeros of $\Qs_{\eps,\lambda}$ in the right half-plane. The condition $|\lambda|<\frac{16}{a_\eps b_\eps}$ means that $|z|<16AB$. As $\dd z/z=\dd\lambda/\lambda$, formula \eqref{eq:one branch general} takes the form
\begin{equation}\label{eq:scaled formula}
\begin{split}
\PP\left(h_t\le2d-g_\eps\,\big|\,h_0=f_\eps\right)=\frac1{2\pi\ii}\oint_{|\lambda|=\rho}&z\,\Omega_N(q_\eps)\cdot e^{tE(q_\eps)}\chi(q_\eps)^d\cdot\Phi_{f_\eps}(q_\eps)\,\Phi_{g_\eps}(q_\eps)\\
&\times\sum_{\substack{I\subset\Rs_{\eps,\lambda}\\|I|\text{ even}}}\Pf\left[\Apr^\eps_{f_\eps,\lambda}\right]_I\,\Pf\left[\Apr^\eps_{g_\eps,\lambda}\right]_I\,\prod_{\xi\in I}\nu_{\eps,\lambda}(\xi)\;\frac{\dd\lambda}\lambda .
\end{split}
\end{equation}
We shall show that every factor converges to the corresponding factor in \eqref{eq:limit transition function}. The convergence of the entries of the matrices $\Apr^\eps_{h,\lambda}$ is not visible from their definition \eqref{eq:Af}, in which the sizes of the matrices $\Kpr_f(q)$ and $\Upr_f(q)$ grow with $N$. Therefore our first task is to find a representation by operators on a fixed space.

\subsection{Operator form of the finite profile matrices}\label{subsec:operator form}

In this subsection $N\ge2$, $\alpha,\beta>\frac12$ and $z$ with $0<|z|<16AB$ are fixed, $z$ is regular in the sense of Definition \ref{def:Bethe factors}, and $q=q_+(z)$ has the roots $r_1,\dots,r_n$. We derive the lattice analogue of \eqref{eq:profile matrix}.

\begin{definition}[Block operators and free modes on the lattice]\label{def:lattice blocks}
For $h\in\HN$ and $t\in\R$ we define the following operators on $L^2(\R)\oplus L^2(\R)$,
\[
\bW_h(t):=\begin{bmatrix}0&\Wop_h(t)\\-\Wop_h(t)^{\tr}&0\end{bmatrix},\qquad \bW_\free:=\begin{bmatrix}0&\Gop\\-\Gop&0\end{bmatrix},\qquad \bD:=\begin{bmatrix}\Hop_A&0\\0&z\Hop_B\end{bmatrix},
\]
as well as $\bX_h(t):=\bW_\free-\bW_h(t)$ and $\bR_h(t):=(I+\bD\bW_h(t))^{-1}\bD$. For a root $r$ of $q$ with $\Re r<1$ we define
\begin{equation}\label{eq:lattice mode}
\be_r(u):=\psi_q(r)\,e^{ru}\begin{bmatrix}r\\-2(A^2-r^2)(1-r^2)^{N/2}\end{bmatrix},\qquad u\in\R,
\end{equation}
where the power is equal to one at $r=0$ and continued analytically to $|\Re r|<1$. For $i\neq j$ with $\Re r_i,\Re r_j<1$ let
\begin{equation}\label{eq:A of t}
\mathfrak A_{ij}(t,h):=\Bigl\langle\be_{r_i},\left(\bX_h(t)+\bX_h(t)\,\bR_h(t)\,\bX_h(t)\right)\be_{r_j}\Bigr\rangle .
\end{equation}
\end{definition}

The inverse exists since $\|z\Hop_B\Wop_h(t)^{\tr}\Hop_A\Wop_h(t)\|\leq|z|/(16AB)<1$, see the proof of Lemma \ref{lem:well defined}(ii). Since $\Gop e^{r\,\cdot}=(1-r^2)^{-N/2}e^{r\,\cdot}$, the two components of $\be_r$ satisfy
\begin{equation}\label{eq:mode equations}
\be_r^1=-\frac{r}{2(A^2-r^2)}\,\Gop\be_r^2,\qquad \be_r^2=\frac{z\,r}{2(B^2-r^2)}\,\Gop\be_r^1,
\end{equation}
where the second equation is equivalent to $P_z(r)=0$. This means that $\be_r$ is a formal solution of $(I+\bD\bW_\free)\be=0$. By the proof of Lemma \ref{lem:profile operators}(iv), $\Wop_h(t)-\Pro_t\Gop$ is a finite sum of operators $|\varphi\rangle\langle\varphi'|$, where $\varphi$ and $\varphi'$ are $O(e^{-\theta|u|})$ for every $\theta<1$. So $\bX_h(t)\be_r$ belongs to $L^2(\R)\oplus L^2(\R)$ if $0<\Re r<1$, and the pairing in \eqref{eq:A of t} converges absolutely.

\begin{proposition}\label{prop:operator form}
Let $i\neq j$ be such that $\Re r_i,\Re r_j<1$. For every $h\in\HN$,
\begin{equation}\label{eq:operator form}
\Apr_h(q)_{ij}=\mathfrak A_{ij}(0,h)=\Bigl\langle\be_{r_i},\left(\bX_h(0)+\bX_h(0)\,\bR_h(0)\,\bX_h(0)\right)\be_{r_j}\Bigr\rangle .
\end{equation}
\end{proposition}

We first compute the pairing for the empty profile.

\begin{lemma}\label{lem:empty mode}
Let $i\ne j$ be such that $\Re r_i,\Re r_j<1$. Then $\mathfrak A_{ij}(0,\emp)=\cau(r_i,r_j)$.
\end{lemma}

\begin{proof}
Recall that $\Wop_\emp(0)=\Pro\Gop$. We determine $\mathbf p:=\be_{r_j}+\bR_\emp(0)\bX_\emp(0)\be_{r_j}$ explicitly. This is the unique function with $\mathbf p-\be_{r_j}\in L^2(\R)\oplus L^2(\R)$ and $(I+\bD\bW_\emp(0))(\mathbf p-\be_{r_j})=\bD\bX_\emp(0)\be_{r_j}$. By \eqref{eq:mode equations} and the definition of $\Hop_A$ and $\Hop_B$, the two components of this equation say that
\begin{equation}\label{eq:empty equations}
\mathbf p^1-\be^1_{r_j}=\Hop_A\left[\Gop\be_{r_j}^2-\Pro\Gop\mathbf p^2\right],\qquad \mathbf p^2-\be^2_{r_j}=z\Hop_B\Gop\left[\Pro\mathbf p^1-\be^1_{r_j}\right],
\end{equation}
where the expressions in brackets belong to $L^2(\R)$. Let $b_j(\xi)=\frac{\xi+r_j}{\xi-r_j}$ as in Definition \ref{def:root flips}. The rational functions
\[
\widehat Y(\xi):=\vv(\xi)\left(1-u_q(\xi)b_j(\xi)\right),\qquad \tfrac12\psi_q(\xi)b_j(\xi),\qquad \widehat n(\xi):=\vv(\xi)+\frac{b_j(\xi)\,q(-\xi)}{\xi(B-\xi)(1-\xi)^N}
\]
are $O(1/\xi)$ at infinity. The first two have no poles in $\Re\xi\ge0$ except for a simple pole at $r_j$; note that $\widehat Y$ is regular at $0$ because $u_q(0)=b_j(0)=-1$. The third one is analytic for $\Re\xi\le0$, since $A+b_j(0)q(0)/B=0$. Hence there are functions $Y$ and $Y'$ on $(0,\infty)$, of the form $ce^{r_ju}$ plus an exponentially decreasing function, whose Laplace transforms are the first two functions, and there is $n\in L^2(-\infty,0)$ whose two-sided Laplace transform is $\widehat n$. We claim that
\begin{equation}\label{eq:empty solution}
\mathbf p^1=Y'\ \text{ on }(0,\infty),\qquad \mathbf p^1(u)=\tfrac12e^{Au}\ \text{ for }u<0,\qquad \Gop\mathbf p^2=-Y\ \text{ on }(0,\infty),\qquad \Gop\mathbf p^2=n\ \text{ on }(-\infty,0).
\end{equation}

To prove this, let $\mathbf p^1$ be defined by the first two equations in \eqref{eq:empty solution}, and let $\mathbf p^2$ be defined by the second equation in \eqref{eq:empty equations}. The residues of $\widehat Y$ and $\frac12\psi_qb_j$ at $r_j$ are $-2(r_j+A)u_q(r_j)$ and $r_j\psi_q(r_j)$. Up to the sign of the first one, these are the coefficients of $e^{r_ju}$ in $\Gop\be_{r_j}^2$ and $\be_{r_j}^1$. Therefore the two-sided Laplace transforms on $\ii\R$ of the $L^2$ functions $\Gop\be^2_{r_j}+\one_{(0,\infty)}Y$ and $\Pro\mathbf p^1-\be_{r_j}^1$ are $\widehat Y$ and $\frac12\psi_qb_j$, respectively. The transform of $\Gop(\mathbf p^2-\be^2_{r_j})$ is, by \eqref{eq:empty equations} and since $\frac z4p^2=q(p)q(-p)-P_0(p)$,
\[
\frac{z\,p}{2(B^2-p^2)(1-p^2)^N}\cdot\frac{\psi_q(p)b_j(p)}{2}=\widehat n(p)-\widehat Y(p).
\]
Adding $\Gop\be_{r_j}^2$ we obtain the last two equations in \eqref{eq:empty solution}. In particular, the bracket in the first equation of \eqref{eq:empty equations} is $\Gop\be^2_{r_j}+\one_{(0,\infty)}Y$, and it remains to note that
\[
\frac{p}{2(A^2-p^2)}\,\widehat Y(p)=\frac12\psi_q(p)b_j(p)+\frac1{2(A-p)}
\]
is the transform of $\mathbf p^1-\be^1_{r_j}$. This proves \eqref{eq:empty solution}.

Since $\mathfrak A_{ij}(0,\emp)=\langle\be_{r_i},\bX_\emp(0)\mathbf p\rangle$ and $\Gop\one_{(-\infty,0)}$ and $\one_{(-\infty,0)}\Gop$ are the off-diagonal entries of $\bX_\emp(0)$ up to sign,
\[
\mathfrak A_{ij}(0,\emp)=\int_{-\infty}^0\be^1_{r_i}(u)\,n(u)\,\dd u-\int_{-\infty}^0(\Gop\be_{r_i}^2)(u)\,\tfrac12e^{Au}\,\dd u=\psi_q(r_i)\left[r_i\,\widehat n(-r_i)+A-r_i\right].
\]
By the definition of $\widehat n$ and $\psi_q$, the bracket is equal to $-b_j(-r_i)/\psi_q(r_i)$, and $-b_j(-r_i)=\cau(r_i,r_j)$.
\end{proof}

\begin{proof}[Proof of Proposition \ref{prop:operator form}]
Let $k\in\Z$, $s\in\R$ and $\mathsf S:=\Theta^ke^{(s/2)\pt}$. By Lemma \ref{lem:profile operators}(iii) we have $\Wop_{h+2k}(t+s)=\mathsf S\Wop_h(t)\mathsf S^{-1}$. Since $\mathsf S^{\tr}=\mathsf S^{-1}$ commutes with $\Gop$, $\Hop_A$ and $\Hop_B$, and since $\mathsf S^{-1}e^{r\,\cdot}=\left(\frac{1+r}{1-r}\right)^ke^{-rs/2}e^{r\,\cdot}$, it follows that
\begin{equation}\label{eq:shift of A}
\mathfrak A_{ij}(t+s,h+2k)=\left(\frac{1+r_i}{1-r_i}\right)^k\left(\frac{1+r_j}{1-r_j}\right)^ke^{-s(r_i+r_j)/2}\,\mathfrak A_{ij}(t,h).
\end{equation}
By Definition \ref{def:shifted amplitudes} it therefore suffices to prove \eqref{eq:operator form} for $h=f\in\HNz$.

For $f\ne\emp$ take
$F,J_X,H_*,\Delta,M_X$ from the proof of Proposition
\ref{prop:principal Pfaffian} and suppress the time argument $0$. Set
$\mathbf p_i=(I+\bR_\emp\bX_\emp)\be_{r_i}$ and write $U_i$ for
column $i$ of $\Upr_f(q)$. By \eqref{eq:empty solution} and \eqref{eq:functionals dictionary},
\begin{equation}\label{eq:mode columns}
 F^\tr\mathbf p_i
 =\begin{bmatrix}X^\tr\mathbf p_i^1\\ Z\Pro\Gop\mathbf p_i^2\end{bmatrix}
 =\begin{bmatrix}
 (\tfrac12\exb_k[\psi_q b_i])_{k=1}^m\\
 (-\ext_k[\vv(1-u_q b_i)])_{k=1}^m
 \end{bmatrix}
 =-H_*^\tr U_i .
\end{equation}
The evaluations at $1$ converge since $\Re r_i<1$, and the expansion
at infinity gives the right derivatives at zero. The columns of $X$ decay as polynomials times
$e^{-u}$ on the positive half-line, and those of $(Z\Pro\Gop)^\tr$
have transforms equal to polynomials of degree at most $N-1$ times
$(1-p^2)^{-N/2}$. By Plancherel on shifted vertical lines these columns
belong to $L^2(e^{2\theta|u|}\dd u)$ for every $0<\theta<1$.

Since $\bX_f=\bX_\emp+\Delta$ and
$\bR_f-\bR_\emp=\bR_\emp\Delta\bR_f=\bR_f\Delta\bR_\emp$,
expansion gives, with $D_h:=\bX_h+\bX_h\bR_h\bX_h$,
\[
 D_f-D_\emp=(I+\bX_\emp\bR_\emp)
       (\Delta+\Delta\bR_f\Delta)(I+\bR_\emp\bX_\emp).
\]
Both $\bR_\emp$ and $\bX_\emp$ are skew-symmetric. Pairing with the two
modes, using \eqref{eq:finite Woodbury}, \eqref{eq:mode columns} and
\eqref{eq:compression}, yields
\[
 \mathfrak A_{ij}(0,f)-\mathfrak A_{ij}(0,\emp)
 =(F^\tr\mathbf p_i)^\tr M_X^{-1}(F^\tr\mathbf p_j)
 =U_i^\tr\Kpr_f(q)^{-1}U_j .
\]
Here one may first truncate the modes to $[-R,R]$ and let $R\to\infty$.
The pairings with $F$ converge by the preceding bounds, and the images
under $\bX_\emp$ converge in $L^2$ by dominated convergence, since the
off-diagonal blocks are $(I-\Pro)\Gop$ and $-\Gop(I-\Pro)$.
Lemma \ref{lem:empty mode} and \eqref{eq:Af} finish the proof.
\end{proof}

\subsection{Asymptotics of the roots and of the scalar factors}\label{subsec:scalar asymptotics}

In the rest of Section \ref{sec:KPZ}, up to the end of Section \ref{subsec:proof convergence}, we fix convergent data as in Definition \ref{def:convergent data} and an admissible radius $\rho\in(0,\frac{16}{ab})$. We use the notation from Definition \ref{def:scaled quantities}, and all statements are for sufficiently small $\eps$. In particular, $\rho a_\eps b_\eps/16$ is bounded away from $1$.

We first treat the scalar factors in \eqref{eq:scaled formula}. They can be expressed through the following analogue of the function $\ell_\lambda$ from Definition \ref{def:scalar functions}.

\begin{definition}[Scaled logarithm]\label{def:scaled logarithm}
For $v,x\in\R$ and $|\lambda|\leq\rho$ let
\begin{equation}\label{eq:ell eps}
\ell_{\eps,\lambda}(v):=\log\frac{\Qs_{\eps,\lambda}(\ii v)}{\Qs_{\eps,0}(\ii v)}=\log\left(1-\frac{\lambda v^2(1+\delta^2v^2)^{-N}}{4(1+v^2/a_\eps^2)(1+v^2/b_\eps^2)}\right),\qquad \widehat\ell_{\eps,\lambda}(x):=\frac1{2\pi}\int_\R e^{\ii vx}\ell_{\eps,\lambda}(v)\,\dd v .
\end{equation}
\end{definition}

\begin{lemma}\label{lem:scalar asymptotics}
Uniformly for $|\lambda|\le\rho$ we have, as $\eps\to0$,
\begin{equation}\label{eq:scalar limits}
z\,\Omega_N(q_\eps)\to\Ns(\lambda),\qquad e^{tE(q_\eps)}\chi(q_\eps)^d\to e^{\Psi_{T,s}(\lambda)},\qquad \sup_{\Re p\ge0}|V_{\eps,\lambda}(p)-V_\lambda(p)|\to0,
\end{equation}
and $V_{\eps,\lambda}$ and $1/V_{\eps,\lambda}$ are bounded on $\{\Re p\geq0\}$, uniformly in $\eps$ and $\lambda$. Here $V_\lambda$ is extended continuously to $\Re p\ge0$. The functions $\Ns$, $\Psi_{T,s}$ and, for $\Re p>0$, $V_\lambda(p)$ are analytic in $\lambda$ for $|\lambda|<\frac{16}{ab}$, and $\Ns(0)=V_0(p)=1$, $\Psi_{T,s}(0)=0$.
\end{lemma}

\begin{proof}
Since $\delta^2N\to2L$, the binomial expansion shows that $(1+\delta^2v^2)^N\ge c_m(1+v^2)^m$ for every $m$, and the derivative of $\log(1+\delta^2v^2)^N$ is bounded by $C|v|$. The fraction in \eqref{eq:ell eps} has modulus at most $\rho a_\eps b_\eps/16$. By dominated convergence, $\ell_{\eps,\lambda}\to\ell_\lambda$ in $H^1(\R)$ and in $L^1(\R,(1+v^2)\dd v)$, uniformly for $|\lambda|\leq\rho$. Hence $\widehat\ell_{\eps,\lambda}\to\widehat\ell_\lambda$ in $L^2(\R,(1+x^2)\dd x)$, and therefore also in $L^1(\R)$.

The function $\ell_z$ from Definition \ref{def:principal factor} satisfies $\ell_z(\delta v)=\ell_{\eps,\lambda}(v)$. Therefore Lemma \ref{lem:principal factor} gives
\[
E(q_\eps)=\frac{\delta}{8\pi}\int_\R\ell_{\eps,\lambda}(v)\,\dd v,\qquad \log\chi(q_\eps)=\frac\delta{2\pi}\int_\R\frac{\ell_{\eps,\lambda}(v)}{1+\delta^2v^2}\,\dd v .
\]
Inserting $t=2T_\eps\delta^{-3}$ and $d=\frac{s_\eps}{2\delta}-\frac t4$ we see that the terms of order $\delta^{-2}$ cancel, and
\[
tE(q_\eps)+d\log\chi(q_\eps)=\frac1{4\pi}\int_\R\frac{T_\eps v^2+s_\eps}{1+\delta^2v^2}\,\ell_{\eps,\lambda}(v)\,\dd v\longrightarrow\Psi_{T,s}(\lambda).
\]

Next, $\log(1/V_{\eps,\lambda})$ is analytic in the right half-plane and $O(1/p)$ at infinity, and $V_{\eps,\lambda}(\ii v)V_{\eps,\lambda}(-\ii v)=e^{-\ell_{\eps,\lambda}(v)}$ by \eqref{eq:WH factorization}. Cauchy's formula for the half-plane and the identity $\frac1{p-\ii v}=\int_0^\infty e^{-(p-\ii v)x}\dd x$ yield
\begin{equation}\label{eq:V representation}
\log V_{\eps,\lambda}(p)=-\frac1{2\pi}\int_\R\frac{\ell_{\eps,\lambda}(v)}{p-\ii v}\,\dd v=-\int_0^\infty e^{-px}\,\widehat\ell_{\eps,\lambda}(x)\,\dd x,\qquad \Re p>0,
\end{equation}
and the same representation holds for $V_\lambda$. The convergence in $L^1(\R)$ implies the statements about $V_{\eps,\lambda}$.

It remains to consider $z\Omega_N(q_\eps)$. Let $u_1,\dots,u_n$ be the numbers $A,B,1,\dots,1$, that is, the roots of $\qst$, and let $r_1,\dots,r_n$ be the roots of $q_\eps$. From $\varpi(q)q(B)/B=z/4$ and the evaluation of $z\Omega_N$ at $z=0$ in the proof of Proposition \ref{prop:normalization} we get
\begin{equation}\label{eq:normalization factor one}
z\,\Omega_N(q_\eps)=\chi(q_\eps)^N\,\frac{q_\eps(B)}{\qst(B)}\cdot\frac{\Dp(\qst)}{\Dp(q_\eps)} .
\end{equation}
For $x>0$ we have $\frac1{2\pi}\int_\R e^{\ii vx}\ell_z(v)\dd v=\frac1x\sum_j(e^{-u_jx}-e^{-r_jx})$, because $\frac1{2\pi}\int_\R e^{\ii vx}\frac{2y}{y^2+v^2}\dd v=e^{-yx}$ for $\Re y>0$. We square this identity, multiply it by $x$ and integrate. By Frullani's formula and a change of variables,
\[
\exp\left(\int_0^\infty x\,\widehat\ell_{\eps,\lambda}(x)^2\,\dd x\right)=\prod_{i,j=1}^n\frac{(u_i+r_j)^2}{(u_i+u_j)(r_i+r_j)}=\left(\frac{\Dp(\qst)}{\Dp(q_\eps)}\prod_{i=1}^n\frac{q_\eps(u_i)}{\qst(u_i)}\right)^2,
\]
where we used $\prod_ir_i=\prod_iu_i$ in the last step. Since $\qst(1)=2^n\alpha\beta$, the product over $i$ on the right side is equal to $\chi(q_\eps)^N/\left(V_{\eps,\lambda}(a_\eps)V_{\eps,\lambda}(b_\eps)\right)$. Taking the square root that is equal to one at $\lambda=0$ and inserting the result into \eqref{eq:normalization factor one} we find
\[
z\,\Omega_N(q_\eps)=V_{\eps,\lambda}(a_\eps)\,\exp\left(\frac12\int_0^\infty x\,\widehat\ell_{\eps,\lambda}(x)^2\,\dd x\right)\longrightarrow\Ns(\lambda).
\]
The analyticity in $\lambda$ and the values at $\lambda=0$ are clear from the definitions.
\end{proof}

\begin{lemma}\label{lem:roots}
There are $C,c>0$ such that the following holds for all $\lambda$ with $|\lambda|=\rho$ and all sufficiently small $\eps$.
\begin{enumerate}[label=(\roman*)]
\item The $n$ elements of $\Rs_{\eps,\lambda}$ are simple zeros of $\Qs_{\eps,\lambda}$, that is, $z=\delta^2a_\eps^2b_\eps^2\lambda$ is regular. For all $\xi\in\Rs_{\eps,\lambda}$ and $M\geq1$,
\begin{equation}\label{eq:root bounds}
\Re\xi\geq c(1+|\xi|),\qquad |1-\delta^2\xi^2|\ge\tfrac12,\qquad \delta|\xi|\leq\sqrt2,\qquad \#\{\xi\in\Rs_{\eps,\lambda}:|\xi|\le M\}\le CM^2 .
\end{equation}
\item For all $\xi\in\Rs_{\eps,\lambda}$,
\begin{equation}\label{eq:weight bounds}
|\omega_{\eps,\lambda}(\xi)|\leq\frac C{1+|\xi|^2},\qquad |\nu_{\eps,\lambda}(\xi)|\leq Ce^{-c|\xi|^3}.
\end{equation}
\item Let $\lambda_\eps\to\lambda$ with $|\lambda_\eps|=\rho$, and let $M>0$ be such that no zero of $\Qs_\lambda$ lies on the circle $|p|=M$. For small $\eps$ there is a bijection between the finite sets $\Rs_{\eps,\lambda_\eps}\cap\{|p|<M\}$ and $\Rs_\lambda\cap\{|p|<M\}$ such that corresponding elements $\xi_\eps$ and $\xi$ satisfy $\xi_\eps\to\xi$, $\omega_{\eps,\lambda_\eps}(\xi_\eps)\to\omega_\lambda(\xi)$ and $\nu_{\eps,\lambda_\eps}(\xi_\eps)\to\nu_{\lambda;T,s}(\xi)$.
\end{enumerate}
The bounds $\Re\xi\ge c(1+|\xi|)$, $\#\{\xi\in\Rs_\lambda:|\xi|\le M\}\leq CM^2$ and \eqref{eq:weight bounds} hold for $\Rs_\lambda$, $\omega_\lambda$ and $\nu_{\lambda;T,s}$ as well.
\end{lemma}

\begin{proof}
 Let $r=r_i$ be a simple root of $q_\eps$ and $\xi=r/\delta$. Since $P_z(\xi)=q_\eps(\xi)q_\eps(-\xi)$, we have $P_z'(r)=-q_\eps(r)\prod_{j\neq i}(r_j-r)$ and $q_\eps(r)=2r\prod_{j\ne i}(r_j+r)$. Hence the product in \eqref{eq:omega nu} is equal to $-q_\eps(r)^2/(2rP_z'(r))$. We insert $q_\eps(r)=\qst(r)/V_{\eps,\lambda}(\xi)$ and simplify by means of $P_z(r)=0$. The result is
\begin{equation}\label{eq:omega exact}
\omega_{\eps,\lambda}(\xi)=\frac{\lambda\,\xi\,(\xi+a_\eps)}{8\,(\xi-a_\eps)\,\Qs_{\eps,\lambda}'(\xi)\,V_{\eps,\lambda}(\xi)^2}.
\end{equation}
Differentiating $\Qs_{\eps,\lambda}$ and using $\Qs_{\eps,\lambda}(\xi)=0$ again we get
\begin{equation}\label{eq:derivative at root}
\frac{2\,\Qs_{\eps,\lambda}'(\xi)}{\lambda\xi}=1+\frac{\xi^2}{a_\eps^2-\xi^2}+\frac{\xi^2}{b_\eps^2-\xi^2}+\frac{N\delta^2\xi^2}{1-\delta^2\xi^2}.
\end{equation}

 Let $\xi\in\Rs_{\eps,\lambda}$, $r=\delta\xi$ and $\eta:=|1-r^2|$. We consider $|\xi|\geq K$, where $K$ is a large constant that will be chosen independently of $\eps$ and $\lambda$. The equation $\Qs_{\eps,\lambda}(\xi)=0$ gives
\begin{equation}\label{eq:modulus equation}
\eta^N=\frac{\rho|\xi|^2}{4|1-\xi^2/a_\eps^2|\,|1-\xi^2/b_\eps^2|}\in\left[c|\xi|^{-2},C|\xi|^{-2}\right].
\end{equation}
For large $K$ this implies $\eta<1$, so $r^2$ lies in the disc of radius one around $1$. Hence $\Re r>|r|/\sqrt2$ and $|r|<\sqrt2$. Taking logarithms in \eqref{eq:modulus equation} we find
\begin{equation}\label{eq:log eta}
0<\log\frac1\eta\leq C\delta^2\log(2+|\xi|).
\end{equation}
As $|\xi|\leq\sqrt2/\delta$, the right side is small, and $\eta\geq\frac12$. The last term in \eqref{eq:derivative at root} has modulus at least $N\delta^2|\xi|^2\ge L|\xi|^2$, while the other terms are bounded for $|\xi|\geq K$. For large $K$ we conclude that $|\Qs_{\eps,\lambda}'(\xi)|\geq c|\xi|^3$. So the root is simple, and \eqref{eq:omega exact} and Lemma \ref{lem:scalar asymptotics} give the bound for $\omega_{\eps,\lambda}(\xi)$.

 The functions $\Qs_{\eps,\lambda}$ converge to $\Qs_\lambda$ locally uniformly on $\C$, uniformly for $|\lambda|=\rho$. By Lemma \ref{lem:spectral function}(i) and the choice of $\rho$, $\Qs_\lambda$ has no zeros on the imaginary axis and only simple zeros in the right half-plane. By compactness in $\lambda$ and Hurwitz' theorem, the zeros $\xi\in\Rs_{\eps,\lambda}$ with $|\xi|\le K$ satisfy $\Re\xi\geq c$ and $|\Qs'_{\eps,\lambda}(\xi)|\geq c$. They stay away from $a_\eps$, because $\Qs_\lambda(a)=\lambda a^2/4\ne0$. This proves the remaining statements in \eqref{eq:root bounds}, except for the last one, and the bound for $\omega_{\eps,\lambda}$. It also proves (iii), where the convergence of $\nu_{\eps,\lambda_\eps}$ follows from
\begin{equation}\label{eq:exponent expansion}
-\frac{tr}2+d\log\frac{1-r}{1+r}=-\frac{T_\eps}{2\delta^3}\,\mathfrak l(r)+\frac{s_\eps}{2\delta}\log\frac{1-r}{1+r},\qquad \mathfrak l(r):=2r+\log\frac{1-r}{1+r}=-\frac23r^3+O(r^5).
\end{equation}
Finally, $\Qs_{\eps,\lambda}(0)=1$ and $|\Qs_{\eps,\lambda}(p)|\leq C(1+|p|)^4e^{C|p|^2}$, so the last bound in \eqref{eq:root bounds} follows from Jensen's formula.

  We show that for large $K$ and $|\xi|\ge K$
\begin{equation}\label{eq:cubic lower bound}
\Re\mathfrak l(r)\geq\tfrac14|r|^3 .
\end{equation}
Since $|\log|\frac{1-r}{1+r}||\leq C|r|$ by the first part of the proof, \eqref{eq:exponent expansion} then gives $|\nu_{\eps,\lambda}(\xi)|\leq C\exp(-\frac T{16}|\xi|^3+C|\xi|)$, and the bounded roots are covered by (iii) and compactness.

Write $r^2=1+\eta e^{4\ii\varphi}$ with $|\varphi|\leq\frac\pi4$, and for $u\in[\eta,1]$ let $r(u)$ be the root of $1+ue^{4\ii\varphi}$ with nonnegative real part. By \eqref{eq:log eta},
\[
|r(u)^2-r^2|\leq1-\eta\leq\log\tfrac1\eta\leq C|r|^2\,\frac{\log(2+|\xi|)}{|\xi|^2}.
\]
If $K$ is large, this is much smaller than $|r|^2$. Since $\mathfrak l'(r)=-2r^2/(1-r^2)$, we have $\frac{\dd}{\dd u}\mathfrak l(r(u))=r(u)/u$, and hence
\[
|\mathfrak l(r(1))-\mathfrak l(r)|\leq2|r|\log\tfrac1\eta\leq C|r|^3\,\frac{\log(2+|\xi|)}{|\xi|^2}.
\]
Therefore it suffices to show that $\Re\mathfrak l(r_0)\geq\frac13|r_0|^3$ for $r_0=r(1)$, that is, on the curve $r_0(\varphi)=(1+e^{4\ii\varphi})^{1/2}=\sqrt{2\cos2\varphi}\;e^{\ii\varphi}$. On this curve $\frac{\dd}{\dd\varphi}\mathfrak l(r_0(\varphi))=4\ii\,r_0(\varphi)$. We integrate from the endpoint $|\varphi|=\frac\pi4$, where $r_0=0$, and substitute $v=\cos2\theta$ to obtain
\[
\Re\mathfrak l(r_0(\varphi))=\int_{|\varphi|}^{\pi/4}4\sqrt{2\cos2\theta}\,\sin\theta\,\dd\theta\geq\int_0^{\cos2\varphi}\sqrt{2v}\,\dd v=\tfrac13|r_0(\varphi)|^3 .
\]

 By (iii), every element of $\Rs_\lambda$ is a limit of elements of $\Rs_{\eps,\lambda}$, and the weights converge. So the bounds for the limiting quantities follow from \eqref{eq:root bounds} and \eqref{eq:weight bounds}.
\end{proof}

\subsection{Convergence of the survival operators}\label{subsec:survival convergence}

In this subsection and the next one we formulate all results for the profiles $f_\eps$ with $\ff_\eps\to\ff$. They hold for $g_\eps$ in the same way. We write $f=f_\eps$ and fix $M>0$ such that $|\max\ff_\eps|\leq M$ for all $\eps$; this is possible since $\max\ff_\eps\to\max\ff$. As $|f(j)-f(j')|\le N$, we have $|f(0)|,|f(N)|\leq C\delta^{-2}$.

\begin{definition}[Dilated operators and random walks]\label{def:walks}
Let $(\mathsf S_\delta\varphi)(u):=\delta^{-1/2}\varphi(u/\delta)$, a unitary operator on $L^2(\R)$ with $\mathsf S_\delta^{\tr}=\mathsf S_\delta^{-1}$, and let
\[
\Wop_\eps:=\mathsf S_\delta\Wop_{f}(0)\mathsf S_\delta^{-1},\qquad \Gop_\eps:=\mathsf S_\delta\Gop\mathsf S_\delta^{-1}=(1-\delta^2\pt^2)^{-N/2}.
\]
For $j\in\Z$ let $\Lambda_j$ be the convolution operator with the symbol $\Lambda_j(p):=e^{-\delta jp}\left(\frac{1+\delta p}{1-\delta p}\right)^{j/2}$, where $\Lambda_j(0)=1$. Let $\mathcal E_1,\mathcal E_2,\dots$ be independent exponential random variables with mean one, put $\sigma_j:=f(j)-f(j-1)$, and consider the random walk $S_k:=-\delta\sum_{j=1}^k\sigma_j(\mathcal E_j-1)$, $0\leq k\leq N$. We define operators on $L^2(\R)$ by the kernels
\begin{equation}\label{eq:walk kernels}
\begin{split}
\Srv_\eps(u,v)\,\dd v&:=\PP\left(u+S_k>\delta f(k)\text{ for }0\leq k\leq N,\ u+S_N\in\dd v\right),\\
\Srv_{\eps,\free}(u,v)\,\dd v&:=\PP(u+S_N\in\dd v),
\end{split}
\end{equation}
and set $\Eop_\eps:=\Pro\Srv_{\eps,\free}-\Srv_\eps$.
\end{definition}

\begin{lemma}\label{lem:walk representation}
We have
\begin{equation}\label{eq:walk representation}
\Wop_\eps=\Lambda_{f(0)}^{-1}\,\Srv_\eps\,\Lambda_{f(N)},\qquad \Gop_\eps=\Lambda_{f(0)}^{-1}\,\Srv_{\eps,\free}\,\Lambda_{f(N)} .
\end{equation}
The operators $\Lambda_j$ are unitary with $\Lambda_j^{\tr}=\Lambda_j^{-1}$. If $|j|\leq C\delta^{-2}$, then $|\log\Lambda_j(p)|\le C'\delta|p|^3$ for $|p|\leq\frac1{2\delta}$, and $\Lambda_j\to I$ strongly as $\eps\to0$, uniformly in these $j$.
\end{lemma}

\begin{proof}
Conjugation by $\mathsf S_\delta$ replaces $\pt$ by $\delta\pt$ and commutes with $\Pro$. Let $\Theta_\delta:=(1-\delta\pt)(1+\delta\pt)^{-1}$, so that $\Lambda_j=e^{-\delta j\pt}\Theta_\delta^{-j/2}$. Since $((1+\sigma\delta\pt)^{-1}\varphi)(u)=\EE[\varphi(u-\sigma\delta\mathcal E_1)]$ for $\sigma=\pm1$, we have $\Wop_\eps\varphi=\Theta_\delta^{f(0)/2}\tilde\varphi$ with
\[
\tilde\varphi(u):=\EE\left[(\Theta_\delta^{-f(N)/2}\varphi)(u-\mathcal S_N)\,;\ u-\mathcal S_k>0\text{ for }0\leq k\leq N\right],\qquad \mathcal S_k:=\delta\sum_{j\leq k}\sigma_j\mathcal E_j .
\]
As $\mathcal S_k=\delta f(k)-\delta f(0)-S_k$, the constraint is $u+\delta f(0)+S_k>\delta f(k)$. Therefore
\[
\tilde\varphi=e^{\delta f(0)\pt}\,\Srv_\eps\,e^{-\delta f(N)\pt}\,\Theta_\delta^{-f(N)/2}\varphi .
\]
This gives the first formula, and the second one is obtained by omitting the constraints. The symbol of $\Lambda_j$ can be written as $\Lambda_j(p)=\exp\left(j(\operatorname{artanh}(\delta p)-\delta p)\right)$, and it has modulus one on $\ii\R$. Since $|\operatorname{artanh}(x)-x|\le|x|^3$ for $|x|\leq\frac12$, the remaining statements follow.
\end{proof}

\begin{lemma}\label{lem:survival convergence}
The operators from Definition \ref{def:walks} have the following properties.
\begin{enumerate}[label=(\roman*)]
\item There is a constant $C$ depending on $M$ such that for $0\leq\gamma\leq\frac1{20\delta}$ and all sufficiently small $\eps$
\begin{equation}\label{eq:weighted bound}
\iint_{\R^2}e^{2\gamma(|u|+|v|)}\,|\Eop_\eps(u,v)|^2\,\dd u\,\dd v\leq Ce^{C\gamma^2}.
\end{equation}
\item For every fixed $\gamma\geq0$ we have $\iint_{\R^2}e^{2\gamma(|u|+|v|)}\,|\Eop_\eps(u,v)-\Eop_\ff(u,v)|^2\,\dd u\,\dd v\to0$ as $\eps\to0$.
\item As $\eps\to0$, $\Gop_\eps\to\Wop_\free$, $\Wop_\eps\to\Wop_\ff$ and $\Wop_\eps^{\tr}\to\Wop_\ff^{\tr}$ strongly.
\item Put $j_0=f_\eps(0)$ and
$\Wop_\eps^\circ=\Lambda_{j_0}^{-1}\Pro\Lambda_{j_0}\Gop_\eps$.
For $\Kop_\eps=\Dop_{b_\eps}\Wop_\eps^\tr\Dop_{a_\eps}\Wop_\eps$,
let $\Kop_\eps^\circ$ be the same expression with $\Wop_\eps^\circ$
in place of $\Wop_\eps$. Then
$\Kop_\eps-\Kop_\eps^\circ\to\Kop_\ff-\Kop_{\nw}$ in trace norm.
\end{enumerate}
\end{lemma}

\begin{proof}
(i) Let $Z:=\max_{k\leq N}|S_k|$. As in the proof of Lemma \ref{lem:Gaussian bound}, $|\Eop_\eps(u,v)|\,\dd v\le\PP(Z\geq|u|-M,\ u+S_N\in\dd v)$. Indeed, for $u>0$ the walk $u+S_k$ has to reach $(-\infty,M]$, and for $u\leq0$ it has to exceed $-M$ at a maximizer of $f$. On this event $|u|\leq M+Z$ and $|v|\leq M+2Z$. The characteristic function of $S_N$ has modulus $(1+\delta^2v^2)^{-N/2}$, so the density of $S_N$ is uniformly bounded. Therefore the left side of \eqref{eq:weighted bound} is at most
\[
C\iint e^{2\gamma(|u|+|v|)}|\Eop_\eps(u,v)|\,\dd u\,\dd v\leq C\,\EE\left[2(M+Z)\,e^{2\gamma(2M+3Z)}\right]\leq C'e^{4\gamma M}\,\EE\left[e^{(6\gamma+1)Z}\right].
\]
Since $\EE e^{\kappa(\mathcal E_1-1)}=e^{-\kappa}/(1-\kappa)\leq e^{C\kappa^2}$ for $|\kappa|\leq\frac34$, and since $N\delta^2$ is bounded, $\EE e^{\pm\theta S_N}\leq e^{C\theta^2}$ for $0\leq\theta\delta\leq\frac34$. Doob's $L^2$ inequality for the submartingales $e^{\pm\theta S_k}$ gives $\EE e^{\theta Z}\leq4e^{C\theta^2}$ for $0\le\theta\delta\le\frac38$. This applies to $\theta=6\gamma+1$ if $\eps$ is small.

(ii) By (i) with $\gamma+1$ instead of $\gamma$, and since the kernels are uniformly bounded, it suffices to show that $\Eop_\eps(u,u+y)\to\Eop_\ff(u,u+y)$ for every $y\in\R$ and almost every $u\in\R$. Let $g_\eps$ be the density of $S_N$, and $g$ the density of $\BM_L-\BM_0$. Then
\begin{equation}\label{eq:conditioned kernel}
\Eop_\eps(u,u+y)=g_\eps(y)\left(\one_{u>0}-\PP\left(\max_{0\leq k\leq N}\left(\delta f(k)-S_k\right)<u\,\Big|\,S_N=y\right)\right).
\end{equation}
We claim that, conditionally on $S_N=y$, the linear interpolation of $x_k\mapsto S_k$, where $x_k=kL/N$, converges in law in $C([0,L])$ to the Brownian bridge $(\BM_x-\BM_0)_{x\le L}$ from $0$ to $y$. For a block of $m$ consecutive increments of the walk with $\frac12m\delta^2\to l>0$, the characteristic function converges to $e^{-lv^2}$ and is bounded by $(1+\delta^2v^2)^{-m/2}\le C/(1+v^2)$. By Fourier inversion, the density of the block increment converges uniformly to the heat kernel at time $l$. In particular $g_\eps(y)\to g(y)>0$, and the conditional finite-dimensional distributions, whose densities are quotients of products of such densities, converge to those of the bridge. The unconditioned walk is tight in $C([0,L])$, since its increments are independent and centered with $\EE|S_k-S_{k'}|^4\leq C(\delta^2|k-k'|)^2$. On the first half of the interval, the density of the conditional law with respect to the unconditioned one is a quotient of the density of the second block and $g_\eps(y)$, and is therefore bounded. This gives tightness of the conditional laws on the first half, and the second half is treated by reversing the order of the increments.

If $\ff_\eps\to\ff$ in $\UC$ and if $\mathfrak b_\eps\to\mathfrak b$ uniformly for continuous functions on $[0,L]$, then $\max(\ff_\eps-\mathfrak b_\eps)\to\max(\ff-\mathfrak b)$. This follows from \eqref{eq:hypograph convergence}, by considering limit points of maximizers for the upper bound and a maximizer of $\ff-\mathfrak b$ for the lower bound. The maximum in \eqref{eq:conditioned kernel} is the maximum over $[0,L]$ of the difference of the interpolated functions. By the continuous mapping theorem, its conditional law converges to the law of $\max_x(\ff(x)-\BM_x+\BM_0)$ under the bridge measure. This law has at most countably many atoms. Hence, for almost every $u$, the right side of \eqref{eq:conditioned kernel} converges to the corresponding expression for the Brownian motion, which is $\Eop_\ff(u,u+y)$.

(iii) The symbols $(1+\delta^2v^2)^{-N/2}$ of $\Gop_\eps$ on $\ii\R$ are bounded by one and converge to $e^{-Lv^2}$. This proves the first statement. By \eqref{eq:walk representation} we have $\Pro\Srv_{\eps,\free}\Lambda_{f(N)}=\Pro\Lambda_{f(0)}\Gop_\eps$, and therefore
\begin{equation}\label{eq:W eps decomposition}
\Wop_\eps=\Lambda_{f(0)}^{-1}\Pro\Lambda_{f(0)}\Gop_\eps-\Lambda_{f(0)}^{-1}\Eop_\eps\Lambda_{f(N)} .
\end{equation}
By (ii), $\Eop_\eps\to\Eop_\ff$ in Hilbert--Schmidt norm. Together with Lemma \ref{lem:walk representation} it follows that $\Wop_\eps\to\Pro\Wop_\free-\Eop_\ff=\Wop_\ff$ strongly, and the same argument applies to the transposes.

(iv) By \eqref{eq:W eps decomposition},
$\Wop_\eps-\Wop_\eps^\circ=-\Lambda_{j_0}^{-1}\Eop_\eps\Lambda_{f(N)}$.
The reference operator and its transpose converge strongly to
$\Wop_{\nw}$ and $\Wop_{\nw}^\tr$, respectively. Let $\mathsf m$ be
multiplication by $e^{-|u|}$. The factorization
\[
 \Dop_{a_\eps}(\Wop_\eps-\Wop_\eps^\circ)
 =-(\Dop_{a_\eps}\Lambda_{j_0}^{-1}\mathsf m)
   (\mathsf m^{-1}\Eop_\eps)\Lambda_{f(N)}
\]
gives trace-norm convergence to $-\Dop_a\Eop_\ff$. Indeed, the first
factor in parentheses converges in Hilbert--Schmidt norm by Plancherel
and dominated convergence for its convolution symbol, and the second
by (ii). The unitary $\Lambda_{f(N)}$ and its transpose converge strongly to $I$.
The same argument gives trace-norm convergence of
$\Dop_{b_\eps}(\Wop_\eps-\Wop_\eps^\circ)^\tr$ to
$-\Dop_b\Eop_\ff^\tr$. Expand the difference of the two products as in
\eqref{eq:trace class difference} and use (iii).
\end{proof}

\subsection{Convergence of the amplitudes and of the profile matrices}\label{subsec:matrix convergence}

\begin{lemma}\label{lem:amplitude convergence}
We have $\Phi_{f_\eps}(q_\eps)\to\Xi_\ff(\lambda)$ as $\eps\to0$, uniformly for $|\lambda|\leq\rho$.
\end{lemma}

\begin{proof}
The reference operator $\Wop_\eps^\circ$ is the dilation of
$\Wop_{\emp+j_0}(2j_0)$ by Lemma \ref{lem:profile operators}(iii)
and the formula for $\Lambda_{j_0}$. Here $j_0=f_\eps(0)$ is even.
Conjugating by $\mathsf S_\delta$ and factoring the relative
determinant through this reference gives
\[
 \Phi_{f_\eps}(q_\eps)^2=M_{j_0}^2
 \Det\!\left[I+\lambda(\Kop_\eps-\Kop_\eps^\circ)
             (I+\lambda\Kop_\eps^\circ)^{-1}\right],
 \qquad M_{j_0}:=e^{2j_0 E(q_\eps)}\chi(q_\eps)^{-j_0/2}.
\]
Indeed, $M_{j_0}=\Dst(z;2j_0,\emp+j_0)$ by \eqref{eq:separation}.
By the proof of Lemma \ref{lem:scalar asymptotics},
\begin{equation}\label{eq:reference amplitude}
 \log M_{j_0}=\frac{j_0\delta^3}{4\pi}
   \int_\R\frac{v^2\ell_{\eps,\lambda}(v)}{1+\delta^2v^2}\,\dd v
 =O(\delta)
\end{equation}
uniformly on $|\lambda|\le\rho$, since $j_0=O(\delta^{-2})$.
Since $\rho a_\eps b_\eps/16$ is bounded away from $1$, the Neumann
series gives strong convergence of the reference resolvents and their
transposes whenever $\lambda_\eps\to\lambda$ in this disc.
Lemma \ref{lem:survival convergence}(iv) now gives convergence in
trace norm of the perturbations of $I$, hence uniform convergence of
the determinants to $\Xi_\ff(\lambda)^2$. The normalized analytic
square roots converge as well because the limit is nonvanishing.
\end{proof}

\begin{definition}[Scaled block operators and free modes]\label{def:scaled blocks}
Let $\bW_\eps$, $\bX_\eps$ and $\bD_{\eps,\lambda}$ be defined as in \eqref{eq:block operators}, with $\Wop_\ff$, $\Wop_\free$, $a$ and $b$ replaced by $\Wop_\eps$, $\Gop_\eps$, $a_\eps$ and $b_\eps$, and let $\bR_{\eps,\lambda}:=(I+\bD_{\eps,\lambda}\bW_\eps)^{-1}\bD_{\eps,\lambda}$. For $\xi\in\Rs_{\eps,\lambda}$ with $\delta|\xi|<1$ let
\[
\be_{\eps,\lambda,\xi}(u):=V_{\eps,\lambda}(\xi)\,e^{\xi u}\begin{bmatrix}\dfrac{\xi}{1+\xi/a_\eps}\\[8pt]-2\left(1-\dfrac\xi{a_\eps}\right)(1-\delta^2\xi^2)^{N/2}\end{bmatrix}.
\]
\end{definition}

\begin{lemma}\label{lem:scaled operator form}
Let $|\lambda|=\rho$, and let $\xi\neq\eta$ be elements of $\Rs_{\eps,\lambda}$ with $\delta|\xi|,\delta|\eta|<1$. Then
\begin{equation}\label{eq:scaled operator form}
\Apr^\eps_{f_\eps,\lambda}(\xi,\eta)=\bigl\langle\be_{\eps,\lambda,\xi},(\bX_\eps+\bX_\eps\,\bR_{\eps,\lambda}\,\bX_\eps)\,\be_{\eps,\lambda,\eta}\bigr\rangle .
\end{equation}
\end{lemma}

\begin{proof}
Let $r=\delta\xi$ and $r'=\delta\eta$. We apply $\mathsf S_\delta$ to both components in \eqref{eq:operator form}. This replaces $\bW_{f_\eps}(0)$ and $\bX_{f_\eps}(0)$ by $\bW_\eps$ and $\bX_\eps$, and $\bD$ by $\diag(\delta^{-1}a_\eps^{-2}\Dop_{a_\eps},\delta a_\eps^2\lambda\Dop_{b_\eps})=\mathsf c\,\bD_{\eps,\lambda}\,\mathsf c$, where $\mathsf c:=\diag(\delta^{-1/2}a_\eps^{-1},\delta^{1/2}a_\eps)$. Since $\mathsf c\bW_\eps\mathsf c=\bW_\eps$ and $\mathsf c\bX_\eps\mathsf c=\bX_\eps$, the operator $\bR_{f_\eps}(0)$ is replaced by $\mathsf c\,\bR_{\eps,\lambda}\,\mathsf c$, and the pairing is equal to the right side of \eqref{eq:scaled operator form} with $\be_{\eps,\lambda,\xi}$ replaced by $\mathsf c^{-1}\mathsf S_\delta\be_r$, and similarly for $\eta$. From $\psi_{q_\eps}(r)=\qst(r)/((r+A)q_\eps(r))=V_{\eps,\lambda}(\xi)/(\delta(\xi+a_\eps))$ and \eqref{eq:lattice mode} we see that $\mathsf c^{-1}\mathsf S_\delta\be_r=\be_{\eps,\lambda,\xi}$.
\end{proof}

For roots of order $\delta^{-1}$ we need an a priori bound, which may be crude because of the fast decay of the weights in \eqref{eq:weight bounds}.

\begin{lemma}\label{lem:crude bound}
There is a constant $C$ such that $|\Apr_{f_\eps}(q_\eps)_{ij}|\leq e^{CN}$ for all $i\neq j$, all $\lambda$ with $|\lambda|=\rho$ and all sufficiently small $\eps$.
\end{lemma}

\begin{proof}
Write $f_\eps=2k+f$ with $f\in\HNz$. Then $|k|=O(N)$, since
$|\max f_\eps|=O(\delta^{-1})$ and the oscillation is at most $N$.
By Lemma \ref{lem:roots}, $|r_i|\le\sqrt2$, $\Re r_i\ge c\delta$
and $|1\pm r_i|\ge c$. Hence the shift factors in Definition
\ref{def:shifted amplitudes} are bounded by $e^{CN}$ and
$|\cau(r_i,r_j)|\le C/\delta$. We may take $f$ to have $m>0$ particles.

We use the notation of the proof of Proposition \ref{prop:principal Pfaffian}, with $q=q_\eps$.
Block elimination and $|z|/(16AB)\le1-c$ give
$\|\bR_f\|\le C/\delta$, since $\|\Hop_A\|=O(\delta^{-1})$,
$\|z\Hop_B\|=O(\delta)$ and $\|\Wop_f(0)\|\le1$.
Also $\|F\|\le C\sqrt m$. Indeed, each column of $X$ has norm at
most one and the squared modulus of the Fourier transform of column
$i$ of $(Z\Pro\Gop)^\tr$ is $(1+v^2)^{x_i-N}\le(1+v^2)^{-1}$.

To bound $J_X$, recall from Lemma \ref{lem:particle form} that
each column of $X\Gamma^{-1}$ is a product of contractions applied
to $p_0$. For $d\in\C^m$ write
\[
 \widehat{Xd}(p)=\sum_{i=1}^m(-1)^{i-1}d_i y^i,\qquad y=(1+p)^{-1}.
\]
On $|y-\frac12|=\frac14$ we have $\Re p\ge\frac13$, so this polynomial
is bounded there by $C\|Xd\|_2$. Cauchy's estimate about $1/2$ followed
by the binomial expansion gives $\|d\|\le C^m\|Xd\|_2$. Applying this
to the columns of $\Gamma^{-1}$ gives $\|J_X\|\le e^{CN}$.
By \eqref{eq:compression} and \eqref{eq:finite Woodbury} we obtain $\|\Kpr_f(q)^{-1}\|\le e^{CN}$.

Finally the factors in \eqref{eq:Uf} have modulus at most $e^{CN}$
on $|p|=4$ for the coefficient at infinity and on a sufficiently small
fixed circle about $1$ for the Taylor coefficients. This follows from
$q(p)=\prod_i(p+r_i)$ and the preceding root bounds. Cauchy's
estimates give $\|\Upr_f(q)\|\le e^{CN}$, and \eqref{eq:Af} proves
the claim.
\end{proof}

\begin{lemma}\label{lem:matrix convergence}
There is a constant $C$ such that for all sufficiently small $\eps$, all $\lambda$ with $|\lambda|=\rho$ and all $\xi\ne\eta$ in $\Rs_{\eps,\lambda}$,
\begin{equation}\label{eq:matrix bound}
\left|\Apr^\eps_{f_\eps,\lambda}(\xi,\eta)\right|\leq C\,e^{C(|\xi|^2+|\eta|^2)} .
\end{equation}
If $\lambda_\eps\to\lambda$ with $|\lambda_\eps|=\rho$, and if $\xi_\eps\neq\eta_\eps$ in $\Rs_{\eps,\lambda_\eps}$ converge to $\xi\ne\eta$ in $\Rs_\lambda$, then $\Apr^\eps_{f_\eps,\lambda_\eps}(\xi_\eps,\eta_\eps)\to\Apr_{\ff,\lambda}(\xi,\eta)$. The bound \eqref{eq:matrix bound} holds for $\Apr_{\ff,\lambda}$ as well.
\end{lemma}

\begin{proof}
If $\delta|\xi|>\frac1{100}$ or $\delta|\eta|>\frac1{100}$, then $N\leq C(|\xi|^2+|\eta|^2)$ and \eqref{eq:matrix bound} follows from Lemma \ref{lem:crude bound}. Let $\delta|\xi|,\delta|\eta|\leq\frac1{100}$. We use \eqref{eq:scaled operator form}. The off-diagonal entries of $\bX_\eps$ are $\Hits_\eps:=\Gop_\eps-\Wop_\eps$ and $-\Hits_\eps^{\tr}$, and \eqref{eq:walk representation} gives
\[
\Hits_\eps=\Lambda_{f(0)}^{-1}\left((I-\Pro)\Srv_{\eps,\free}+\Eop_\eps\right)\Lambda_{f(N)} .
\]
Applying the convolution operators to exponential functions, and since $\Lambda_j^{\tr}=\Lambda_j^{-1}$, we obtain the analogues of \eqref{eq:hitting exponentials} and \eqref{eq:hitting pairing},
\begin{align*}
\Hits_\eps e^{\eta\,\cdot}&=\Lambda_{f(N)}(\eta)\,\Lambda_{f(0)}^{-1}\left(\EE[e^{\eta S_N}]\,(I-\Pro)e^{\eta\,\cdot}+\Eop_\eps e^{\eta\,\cdot}\right),\\
\Hits_\eps^{\tr}e^{\xi\,\cdot}&=\Lambda_{f(0)}(\xi)\,\Lambda_{f(N)}^{-1}\left(\Srv_{\eps,\free}^{\tr}(I-\Pro)e^{\xi\,\cdot}+\Eop_\eps^{\tr}e^{\xi\,\cdot}\right),\\
\langle e^{\xi\,\cdot},\Hits_\eps e^{\eta\,\cdot}\rangle&=\Lambda_{f(0)}(\xi)\,\Lambda_{f(N)}(\eta)\left(\frac{\EE[e^{\eta S_N}]}{\xi+\eta}+\langle e^{\xi\,\cdot},\Eop_\eps e^{\eta\,\cdot}\rangle\right).
\end{align*}
By Lemma \ref{lem:walk representation} and the estimates in the proof of Lemma \ref{lem:survival convergence}(i),
\[
|\Lambda_{f(N)}(\eta)|\leq e^{C\delta|\eta|^3}\leq e^{C|\eta|^2},\qquad |\EE[e^{\eta S_N}]|\leq e^{C|\eta|^2},\qquad |(1-\delta^2\xi^2)^{\pm N/2}|\leq e^{C|\xi|^2},
\]
and similarly for $\Lambda_{f(0)}(\xi)$. Using the Cauchy--Schwarz inequality and \eqref{eq:weighted bound} with $\gamma=1+\max(|\xi|,|\eta|)\leq\frac1{20\delta}$ we get $\|\Eop_\eps e^{\eta\,\cdot}\|+\|\Eop_\eps^{\tr}e^{\xi\,\cdot}\|+|\langle e^{\xi\,\cdot},\Eop_\eps e^{\eta\,\cdot}\rangle|\leq Ce^{C(|\xi|^2+|\eta|^2)}$. Moreover, $\Re\xi,\Re\eta\geq c$, $V_{\eps,\lambda}$ is bounded, and the norm of $\bR_{\eps,\lambda}$ is bounded as in Lemma \ref{lem:well defined}(ii). Inserting these estimates into \eqref{eq:scaled operator form} we obtain \eqref{eq:matrix bound}.

For the convergence we note that by Lemma \ref{lem:survival convergence}(ii), $\Eop_\eps e^{\eta_\eps\cdot}\to\Eop_\ff e^{\eta\,\cdot}$ and $\Eop_\eps^{\tr}e^{\xi_\eps\cdot}\to\Eop_\ff^{\tr}e^{\xi\,\cdot}$ in $L^2(\R)$, and $\langle e^{\xi_\eps\cdot},\Eop_\eps e^{\eta_\eps\cdot}\rangle\to\langle e^{\xi\,\cdot},\Eop_\ff e^{\eta\,\cdot}\rangle$. Furthermore, $\Lambda_{f(0)}(\xi_\eps)$ and $\Lambda_{f(N)}(\eta_\eps)$ tend to $1$, and hence $\EE[e^{\eta_\eps S_N}]=\Lambda_{f(0)}(\eta_\eps)(1-\delta^2\eta_\eps^2)^{-N/2}/\Lambda_{f(N)}(\eta_\eps)\to e^{L\eta^2}$. By Lemma \ref{lem:survival convergence}(iii), $\bW_\eps\to\bW_\ff$ strongly. Since the inverses are uniformly bounded, $\bR_{\eps,\lambda_\eps}\to\bR_{\ff,\lambda}$ strongly. Thus all ingredients of \eqref{eq:scaled operator form} converge to the corresponding ones of \eqref{eq:profile matrix}. The last statement follows by taking limits, since every element of $\Rs_\lambda$ is the limit of elements of $\Rs_{\eps,\lambda}$ by Lemma \ref{lem:roots}(iii).
\end{proof}

\subsection{Convergence of the transition functions}\label{subsec:proof convergence}

\begin{proof}[Proof of Proposition \ref{prop:convergence}]
Let $|\lambda|=\rho$. We first estimate the terms of the series in \eqref{eq:scaled formula} and \eqref{eq:Fredholm Pfaffian} simultaneously. Let $\Rs$ stand for $\Rs_{\eps,\lambda}$ or $\Rs_\lambda$, and let $\Apr_1$, $\Apr_2$ and $\nu$ be the corresponding matrices and weights. Let $I\subset\Rs$ have $k$ elements, where $k$ is even. By Lemma \ref{lem:matrix convergence} we can write $\Apr_1(\xi,\eta)=e^{C|\xi|^2}\,\Apr_1'(\xi,\eta)\,e^{C|\eta|^2}$ with $|\Apr_1'(\xi,\eta)|\leq C$. Hadamard's inequality gives $|\Pf[\Apr_1']_I|^2=|\det[\Apr'_1]_I|\leq(C\sqrt k)^k$. Together with \eqref{eq:weight bounds} we get
\begin{equation}\label{eq:Hadamard bound}
\left|\Pf[\Apr_1]_I\,\Pf[\Apr_2]_I\prod_{\xi\in I}\nu(\xi)\right|\leq(C\sqrt k)^k\prod_{\xi\in I}\bar\nu(\xi),\qquad \bar\nu(\xi):=Ce^{2C|\xi|^2-c|\xi|^3}.
\end{equation}
By the bound on the number of roots in Lemma \ref{lem:roots}, the sum $\sum_{\xi\in\Rs}\bar\nu(\xi)$ is bounded, and $\sum_{\xi\in\Rs,\,|\xi|\geq K}\bar\nu(\xi)\to0$ as $K\to\infty$, both uniformly in $\lambda$ and $\eps$. The sum of \eqref{eq:Hadamard bound} over all sets $I$ with $k$ elements is at most $\frac{(C\sqrt k)^k}{k!}\left(\sum_\xi\bar\nu(\xi)\right)^k$, which is summable in $k$. This proves the statement about the convergence of \eqref{eq:Fredholm Pfaffian}. If the sum is restricted to sets $I$ which contain an element with $|\xi|\geq K$, then one of the factors $\sum_\xi\bar\nu(\xi)$ can be replaced by $k\sum_{|\xi|\geq K}\bar\nu(\xi)$. So the contribution of these sets tends to zero as $K\to\infty$, uniformly in $\lambda$ and $\eps$.

Now let $\lambda_\eps\to\lambda$ with $|\lambda_\eps|=\rho$, and let $K$ be such that $\Qs_\lambda$ has no zeros on the circle $|p|=K$. There are only finitely many subsets of $\Rs_\lambda\cap\{|p|<K\}$. By Lemma \ref{lem:roots}(iii) and Lemma \ref{lem:matrix convergence}, applied to $f_\eps$ and to $g_\eps$, the corresponding terms in \eqref{eq:scaled formula} converge to those in \eqref{eq:Fredholm Pfaffian}. Letting $K\to\infty$ we see that the sum over $I$ in \eqref{eq:scaled formula} for $\lambda_\eps$ converges to $\Pf(\JJ+\KK_\lambda)_{\Rs_\lambda}$. By Lemmas \ref{lem:scalar asymptotics} and \ref{lem:amplitude convergence} the other factors converge, too. Since the sequence $\lambda_\eps$ was arbitrary, the integrand in \eqref{eq:scaled formula} converges uniformly on the circle $|\lambda|=\rho$ to the one in \eqref{eq:limit transition function}. The claim follows.
\end{proof}

We next draw some conclusions about the function $\Fc_T(s;\ff,\fg)$, which are obtained by varying the convergent data. For this we need to know that all elements of $\UC$ can be approximated.

\begin{lemma}\label{lem:approximation}
Let $N_\eps$ satisfy $\delta^2N_\eps\to2L$. For every $\ff\in\UC$ there are $f_\eps\in\mathcal H_{N_\eps}$ whose rescaled profiles converge to $\ff$ in $\UC$. If $\ff$ is continuous, then they can be chosen such that the convergence is uniform on $[0,L]$.
\end{lemma}

\begin{proof}
Let $x_j=jL/N$ and $\ff^*(j):=\max\{\ff(x):|x-x_j|\leq L/N\}$, and define
\[
f_\eps(j):=\max_{0\leq i\leq N}\left(2\Bigl\lfloor\frac{\ff^*(i)}{2\delta}\Bigr\rfloor+(i\bmod2)-|i-j|\right),\qquad 0\leq j\leq N.
\]
All finite numbers in this maximum have the same parity as $j$, and each of them changes by $\pm1$ if $j$ is replaced by $j+1$. Hence $f_\eps\in\HN$. By definition, $\delta f_\eps(j)\geq\ff^*(j)-2\delta$. This gives the second condition in \eqref{eq:hypograph convergence} for the rescaled profiles, if we choose mesh points $y_\eps$ with $|y_\eps-x|\leq L/N$. On the other hand, $\delta f_\eps(j)\leq\delta+\max_i\left(\ff^*(i)-\frac{\delta N}{L}|x_i-x_j|\right)$. Since $\delta N\to\infty$ and $\ff$ is upper semicontinuous and bounded from above, this gives the first condition in \eqref{eq:hypograph convergence}. If $\ff$ is continuous, then both bounds are uniform.
\end{proof}

\begin{corollary}\label{cor:properties}
The function $\Fc_T(s;\ff,\fg)$ has the following properties.
\begin{enumerate}[label=(\roman*)]
\item It does not depend on the choice of the admissible radius, and it is continuous as a function of $(a,b,T,s,\ff,\fg)\in(0,\infty)^3\times\R\times\UC\times\UC$.
\item For fixed $a,b,T,\ff,\fg$ we have $\Fc_T(s;\ff,\fg)\to1$ as $s\to\infty$.
\end{enumerate}
\end{corollary}

\begin{proof}
(i) By Lemma \ref{lem:approximation}, every element of $(0,\infty)^3\times\R\times\UC\times\UC$ is the limit of convergent data. The first statement follows from Proposition \ref{prop:convergence}, since the left side there does not depend on $\rho$. Now suppose that $\theta_n\to\theta$ in $(0,\infty)^3\times\R\times\UC\times\UC$, which is a metrizable space by Lemma \ref{lem:topology} below, and denote by $\Fc(\theta)$ the value of the function at $\theta$. By Proposition \ref{prop:convergence} we can choose $\eps_n\leq\frac1n$ and an element of a sequence of convergent data with the limit $\theta_n$, such that the corresponding tuple $(a_{\eps_n},b_{\eps_n},T_{\eps_n},s_{\eps_n},\ff_{\eps_n},\fg_{\eps_n})$ has distance at most $\frac1n$ from $\theta_n$, such that $|\frac12\eps_nN_{\eps_n}-L|\leq\frac1n$, and such that the corresponding transition probability differs from $\Fc(\theta_n)$ by at most $\frac1n$. These elements form convergent data with the limit $\theta$. Hence the transition probabilities converge to $\Fc(\theta)$, and so does $\Fc(\theta_n)$.

(ii) Let $\rho_0$ and $\sigma_0$ be as in Lemma \ref{lem:spectral function}(ii), and let $C_0$ be such that $\frac1{4\pi}\left|\int_\R\ell_\lambda(v)\dd v\right|\leq C_0|\lambda|$ for $|\lambda|\leq\rho_0$. By (i) we may choose the admissible radius such that $\rho\leq\rho_0$ and $C_0\rho\leq\sigma_0$. The function $\Ns(\lambda)e^{\Psi_{T,s}(\lambda)}\Xi_\ff(\lambda)\Xi_\fg(\lambda)$ is analytic in the disc $|\lambda|<\frac{16}{ab}$ and equal to one at $\lambda=0$. So the contribution of $I=\emptyset$ to \eqref{eq:limit transition function} is equal to one. For $s\geq0$ and $|I|\geq2$,
\[
\left|e^{\Psi_{T,s}(\lambda)-\Psi_{T,0}(\lambda)}\right|\,\prod_{\xi\in I}|e^{-s\xi}|\leq e^{C_0\rho s-2\sigma_0s}\leq e^{-\sigma_0s}.
\]
Therefore $|\Fc_T(s;\ff,\fg)-1|\leq Ce^{-\sigma_0s}$, where $C$ is a bound for the sum of the absolute values of all terms at $s=0$.
\end{proof}

\subsection{Convergence at a fixed time}\label{subsec:one time}

We now pass from the convergence of the transition probabilities to the weak convergence of the rescaled height functions. We first collect some properties of the state space.

\begin{definition}[Functionals on the state space]\label{def:functionals}
For $\fg\in\UC$ let $X_\fg:\UC\to[-\infty,\infty)$, $X_\fg(\fh):=\max_{x\in[0,L]}\left(\fh(x)+\fg(x)\right)$. For $M>0$ let $\mathcal X_M:=\{\fh\in\UC:-M\leq\max\fh\leq M\}$.
\end{definition}

With this notation, $\{\fh\leq s-\fg\}=\{X_\fg\leq s\}$.

\begin{lemma}\label{lem:topology}
The state space has the following properties.
\begin{enumerate}[label=(\roman*)]
\item The space $\UC$ is Polish, and the sets $\mathcal X_M$ are compact.
\item If $\varphi\in C([0,L])$, then $X_\varphi$ is real-valued and continuous. If $\fg\in\UC$, then there are Lipschitz continuous functions $\fg_1\geq\fg_2\geq\cdots$ which converge to $\fg$ in $\UC$, and $X_{\fg_m}(\fh)\downarrow X_\fg(\fh)$ for all $\fh\in\UC$.
\item A probability measure $\mu$ on $\UC$ is determined by the values $\mu(X_\varphi\leq s)$ for $\varphi\in C([0,L])$ and $s\in\R$.
\end{enumerate}
\end{lemma}

\begin{proof}
(i) We identify $\fh$ with the set $\{(x,y):0\leq x\leq L,\ 0\leq y\leq e^{\fh(x)}\}$, where $e^{-\infty}=0$. Hypograph convergence implies the convergence of the maxima. Therefore it is equivalent to the convergence of these sets in the Hausdorff metric. The space of all nonempty compact subsets of $[0,L]\times[0,\infty)$ with this metric is Polish. Together with the segment $[0,L]\times\{0\}$, the sets that arise from $\UC$ form a closed subset, because the property that all sections $\{y:(x,y)\in\mathsf D\}$ are intervals which contain $0$ is preserved under limits. Hence $\UC$ is homeomorphic to an open subset of a Polish space, and it is Polish itself. The set $\mathcal X_M$ corresponds to a closed set of compact subsets of $[0,L]\times[0,e^M]$; the lower bound on the maximum excludes the segment. So $\mathcal X_M$ is compact.

(ii) If $\fh_n\to\fh$ in $\UC$, then $\fh_n+\varphi\to\fh+\varphi$ and the maxima converge. For the second statement let $\fg_m(x):=\max_y(\fg(y)-m|x-y|)$. Since $\fg$ is upper semicontinuous and bounded from above, $\fg_m\downarrow\fg$ pointwise and in $\UC$. For every $t<\lim_mX_{\fg_m}(\fh)$ the nonempty compact sets $\{x:\fh(x)+\fg_m(x)\ge t\}$ are nested. A point in their intersection gives $X_\fg(\fh)\ge t$, and the opposite inequality $X_\fg(\fh)\le\lim_mX_{\fg_m}(\fh)$ is clear.

(iii) The sets $\{X_\varphi\leq s\}$ form a system which is closed under finite intersections, since $\{X_\varphi\leq s\}\cap\{X_{\varphi'}\leq s'\}=\{X_{\max(\varphi-s,\varphi'-s')}\leq0\}$. It remains to show that it generates the Borel $\sigma$-algebra. We have $|X_\varphi-X_{\varphi'}|\leq\|\varphi-\varphi'\|_\infty$, and $\fh(x)=\lim_{m\to\infty}X_{-m|\cdot-x|}(\fh)$. Hence the countable family $(X_\varphi)$, where $\varphi$ runs through a dense subset of $C([0,L])$, separates the points of $\UC$. By the Lusin--Souslin theorem \cite[Theorem 15.1]{Kec95}, a countable family of real-valued continuous functions which separates the points of a Polish space generates its Borel $\sigma$-algebra.
\end{proof}

\begin{definition}[Data converging at a fixed time]\label{def:one time data}
Let $\eps\to0$ along a sequence, and let $N_\eps,\alpha_\eps,\beta_\eps,t_\eps$ and $f_\eps\in\mathcal H_{N_\eps}$ satisfy the conditions of Definition \ref{def:convergent data} which concern these quantities, with the limits $a,b\in(-\infty,\infty]$, $T>0$ and $\ff\in\UC$. We denote by $\fh_\eps^*$ the continuous function on $[0,L]$ with $\fh^*_\eps(jL/N)=\delta\left(h_{t_\eps}(j)+\frac{t_\eps}2\right)$ for $0\leq j\leq N$ and with linear interpolation in between, where $h$ is the height function of the open TASEP with $h_0=f_\eps$.
\end{definition}

\begin{lemma}\label{lem:tightness}
In the situation of Definition \ref{def:one time data} with $a,b\in(0,\infty)$, the laws of the random functions $\fh^*_\eps$ are tight on $\UC$.
\end{lemma}

\begin{proof}
By Lemma \ref{lem:topology}(i) it suffices to show that the laws of $\max\fh_\eps^*$ are tight on $\R$.

 Let $g_\eps(j):=j\bmod2$, whose rescaled profile converges uniformly to $0$. For $s\in\R$ choose $d_\eps\in\Z$ with $s_\eps=2\delta(d_\eps+\frac{t_\eps}4)\to s$. If $h_{t_\eps}\leq2d_\eps-g_\eps$, then $\max\fh^*_\eps\leq s_\eps$. By Proposition \ref{prop:convergence},
\[
\limsup_{\eps\to0}\PP\left(\max\fh_\eps^*>s+1\right)\leq1-\lim_{\eps\to0}\PP\left(h_{t_\eps}\leq2d_\eps-g_\eps\,\big|\,h_0=f_\eps\right)=1-\Fc_T(s;\ff,0),
\]
and the right side tends to zero as $s\to\infty$ by Corollary \ref{cor:properties}(ii).

 Let $j_*$ be a point where $f_\eps$ attains its maximum. Since the open TASEP is symmetric under the reflection $j\mapsto N-j$ of the height function, which exchanges $\alpha$ and $\beta$, we may assume that $N-j_*\geq N/2$. Let $\theta:=2T(2/L)^{3/2}$ and $K:=\lceil(t_\eps/\theta)^{2/3}\rceil$. Then $\delta^2K\to\frac L2$, so $K\leq N/2$ for small $\eps$, and $0\leq\theta K^{3/2}-t_\eps\leq C\sqrt K$. Let $\tilde h$ be the height function of the open TASEP on $K$ sites with both boundary rates equal to $1$ and with $\tilde h_0(i)=-i$, and let $\tilde J_t$ be the number of particles that enter this system up to time $t$. We claim that there is a coupling with
\begin{equation}\label{eq:sub-interval}
h_t(j_*+i)\geq f_\eps(j_*)+\tilde h_t(i),\qquad 0\leq i\leq K,\ t\geq0 .
\end{equation}
For $t=0$ this holds since $|f_\eps(j)-f_\eps(j')|\leq|j-j'|$. We use the same Poisson clocks for both processes at $j_*+i$ and $i$. Since $\alpha_\eps,\beta_\eps\leq1$ for small $\eps$, the process $\tilde h$ may need additional independent clocks at its end points, and these can only lower $\tilde h$. When a common clock rings, the maps from Definition \ref{def:update} replace the value of the height function by the maximum of the neighboring values minus one. As every neighbor of $i$ in $\{0,\dots,K\}$ corresponds to a neighbor of $j_*+i$ in $\{0,\dots,N\}$, the inequality \eqref{eq:sub-interval} is preserved.

For $i=0$ we have $\tilde h_t(0)=-2\tilde J_t$. Since $\tilde J_t$ is nondecreasing in $t$, \eqref{eq:sub-interval} implies
\[
\max\fh^*_\eps\geq\delta f_\eps(j_*)-2\delta\left(\tilde J_{t_\eps}-\frac{t_\eps}4\right)\geq\max\ff_\eps-2\delta\left(\tilde J_{\theta K^{3/2}}-\frac{\theta K^{3/2}}4\right)-\frac\delta2\left(\theta K^{3/2}-t_\eps\right).
\]
The first term converges to $\max\ff$, and the last one is bounded because $\delta\sqrt K$ is bounded. By \cite[Proposition 2.5]{Sch23}, the laws of $K^{-1/2}(\tilde J_{\theta K^{3/2}}-\frac14\theta K^{3/2})$ are tight. This gives the lower tail.
\end{proof}

\begin{proposition}\label{prop:one time}
Let $a,b,T\in(0,\infty)$ and $\ff\in\UC$. There is a unique probability measure $\Pc_T(\ff,\cdot)$ on $\UC$ which satisfies \eqref{eq:transition kernels}. In the situation of Definition \ref{def:one time data} the laws of $\fh^*_\eps$ converge weakly to $\Pc_T(\ff,\cdot)$.
\end{proposition}

\begin{proof}
By Lemma \ref{lem:tightness} and Prokhorov's theorem, every subsequence of the laws of $\fh^*_\eps$ has a weakly convergent subsequence. Let $\mu$ be such a limit. Let $\varphi\in C([0,L])$ and $s\in\R$, and use Lemma \ref{lem:approximation} to choose $g_\eps\in\HN$ whose rescaled profiles $\fg_\eps$ converge uniformly to $\varphi$. If $s_\eps=2\delta(d_\eps+\frac{t_\eps}4)$, then $h_{t_\eps}\leq2d_\eps-g_\eps$ is equivalent to $X_{\fg_\eps}(\fh^*_\eps)\leq s_\eps$, because the maximum of a piecewise linear function is attained at a mesh point. Since $|X_{\fg_\eps}-X_\varphi|\leq\|\fg_\eps-\varphi\|_\infty\to0$, Proposition \ref{prop:convergence} and the continuity of $\Fc_T$ in $s$ show that $\PP(X_\varphi(\fh^*_\eps)\leq s)\to\Fc_T(s;\ff,\varphi)$ for all $s\in\R$. As $X_\varphi$ is continuous on $\UC$, we conclude that
\begin{equation}\label{eq:identification}
\mu(X_\varphi\leq s)=\Fc_T(s;\ff,\varphi),\qquad \varphi\in C([0,L]),\ s\in\R .
\end{equation}
By Lemma \ref{lem:topology}(iii) this determines $\mu$. Therefore the laws of $\fh^*_\eps$ converge weakly. The limit does not depend on the data, since any two sequences of data with the same limits can be interlaced. We denote it by $\Pc_T(\ff,\cdot)$. It is defined for all $\ff\in\UC$ by Lemma \ref{lem:approximation}.

Now let $\fg\in\UC$, and let $\fg_m\downarrow\fg$ be as in Lemma \ref{lem:topology}(ii). For $s\in\R$ and $\theta>0$ we have
\[
\Pc_T(\ff,\{X_{\fg_m}\leq s\})\leq\Pc_T(\ff,\{X_\fg\leq s\})\leq\lim_{m\to\infty}\Pc_T(\ff,\{X_{\fg_m}\leq s+\theta\}).
\]
By \eqref{eq:identification} and Corollary \ref{cor:properties}(i), the first expression converges to $\Fc_T(s;\ff,\fg)$ as $m\to\infty$, and the last one is equal to $\Fc_T(s+\theta;\ff,\fg)$. Letting $\theta\downarrow0$ we obtain \eqref{eq:transition kernels}. The uniqueness is clear from Lemma \ref{lem:topology}(iii).
\end{proof}

\subsection{Proof of Theorem \ref{thm:open KPZ FP} for positive parameters}\label{subsec:proof KPZ}

\begin{proof}[Proof of Theorem \ref{thm:open KPZ FP} for $a,b\in(0,\infty)$]
Part (i) is Proposition \ref{prop:one time}, together with Corollary \ref{cor:properties}(i).

 Let $(a_n,b_n,T_n,\ff_n)\to(a,b,T,\ff)$ in $(0,\infty)^3\times\UC$, and let $\mu_n$ denote the corresponding measures. The weak convergence of probability measures on the Polish space $\UC$ is metrizable. By Proposition \ref{prop:one time}, we can choose for each $n$ some $\eps_n\leq\frac1n$ and data for $\eps_n$ as in Definition \ref{def:one time data} such that their distance from the limits $(a_n,b_n,T_n,\ff_n)$ is at most $\frac1n$, such that $|\frac12\eps_nN_{\eps_n}-L|\leq\frac1n$, and such that the law of $\fh^*_{\eps_n}$ has distance at most $\frac1n$ from $\mu_n$. These data converge to $(a,b,T,\ff)$. Hence the laws of $\fh^*_{\eps_n}$ converge weakly to $\Pc_T(\ff,\cdot)$, and so do the measures $\mu_n$. In particular, $\ff\mapsto\Pc_T(\ff,\mathsf A)$ is Borel measurable for every Borel set $\mathsf A$, so that $\Pc_T$ is a probability kernel.

 Assume \eqref{eq:scaling}, let $0=T_0<T_1<\dots<T_m$, and suppose that $\fh^\eps(0,\cdot)\to\ff$ in $\UC$. We show by induction on $m$ that
\begin{equation}\label{eq:several times}
\left(\fh^\eps(T_1,\cdot),\dots,\fh^\eps(T_m,\cdot)\right)\longrightarrow\Pc_{T_1}(\ff,\dd\fh_1)\,\Pc_{T_2-T_1}(\fh_1,\dd\fh_2)\cdots\Pc_{T_m-T_{m-1}}(\fh_{m-1},\dd\fh_m)
\end{equation}
weakly on $\UC^m$. For $m=1$ this is Proposition \ref{prop:one time}, since $\fh^\eps(T_1,\cdot)=\fh^*_\eps$ for $t_\eps=2T_1\delta^{-3}$.

Let $t_i:=2T_i\delta^{-3}$, and let $m_i$ be an even integer with $|m_i+\frac{t_i}2|\leq1$. Then $h_{t_i}-m_i\in\HN$, and its rescaled profile $\fh_i^\eps$ satisfies $\|\fh_i^\eps-\fh^\eps(T_i,\cdot)\|_\infty\leq\delta$. By the Markov property, and since the dynamics commutes with vertical shifts by even integers, the conditional law of $\fh_{i+1}^\eps$ given $h_{t_1},\dots,h_{t_i}$ is $\Pc_i^\eps(\fh_i^\eps,\cdot)$. Here $\Pc_i^\eps(\fh',\cdot)$, for the rescaled profile $\fh'$ of $h'\in\HN$, is the law of the rescaled profile of $h_{t_{i+1}-t_i}+m_i-m_{i+1}$ for the open TASEP with $h_0=h'$. As $|m_i-m_{i+1}-\frac{t_{i+1}-t_i}2|\leq2$, Proposition \ref{prop:one time} shows that
\begin{equation}\label{eq:kernel convergence}
\Pc^\eps_i(\fh'_\eps,\cdot)\longrightarrow\Pc_{T_{i+1}-T_i}(\fh',\cdot)\quad\text{weakly, whenever }\fh'_\eps\to\fh'\text{ in }\UC .
\end{equation}
Suppose that \eqref{eq:several times} holds with $m-1$ in the place of $m$, and let $(\fh_1,\dots,\fh_{m-1})$ have the limiting law. By Skorokhod's representation theorem we may assume that $(\fh_1^\eps,\dots,\fh_{m-1}^\eps)\to(\fh_1,\dots,\fh_{m-1})$ almost surely. For every bounded continuous function $\varphi$ on $\UC^m$ we get from \eqref{eq:kernel convergence} and dominated convergence
\[
\begin{split}
\EE\,\varphi(\fh_1^\eps,\dots,\fh_m^\eps)&=\EE\int\varphi(\fh_1^\eps,\dots,\fh_{m-1}^\eps,\fh')\,\Pc_{m-1}^\eps(\fh_{m-1}^\eps,\dd\fh')\\
&\longrightarrow\EE\int\varphi(\fh_1,\dots,\fh_{m-1},\fh')\,\Pc_{T_m-T_{m-1}}(\fh_{m-1},\dd\fh').
\end{split}
\]
This proves \eqref{eq:several times}.

 Let $T_1,T_2>0$ and $\ff\in\UC$. By Lemma \ref{lem:approximation} there are initial conditions with $\fh^\eps(0,\cdot)\to\ff$. The second marginal of the limit in \eqref{eq:several times} for the times $T_1$ and $T_1+T_2$ is the right side of \eqref{eq:Chapman Kolmogorov}. On the other hand, by \eqref{eq:several times} for the single time $T_1+T_2$, it is equal to $\Pc_{T_1+T_2}(\ff,\cdot)$. This proves \eqref{eq:Chapman Kolmogorov} for positive times, and the cases $T_1=0$ and $T_2=0$ are trivial. Since $\UC$ is Polish, Kolmogorov's extension theorem yields the existence and the uniqueness in law of the Markov process in part (ii). Its finite-dimensional distributions are given by the right side of \eqref{eq:several times}, and so \eqref{eq:scaling limit} follows from \eqref{eq:several times}.

It remains to prove \eqref{eq:limit of distribution functions}. Let $\fg_\eps$ be the rescaled profile of $g_\eps\in\HN$, and let $t=2T\delta^{-3}$. Since $\max_j(h_t(j)+g_\eps(j))$ is an even integer, the event $\{\fh^\eps(T,\cdot)\leq s-\fg_\eps\}$ is equal to $\{h_t\leq2d_\eps-g_\eps\}$, where $d_\eps$ is the largest integer such that $s_\eps:=2\delta(d_\eps+\frac t4)\leq s$. As $0\leq s-s_\eps<2\delta$, the claim follows from Proposition \ref{prop:convergence} and part (i).
\end{proof}

\section{Extension to \texorpdfstring{$a,b\in(-\infty,\infty]$}{a,b in (-infinity,infinity]}}\label{sec:extension}

In this section we show that the transition function of Definition \ref{def:unified formula} is well defined, verify that it agrees with \eqref{eq:limit transition function} for $a,b\in(0,\infty)$, and prove Theorem \ref{thm:open KPZ FP} for all $a,b\in(-\infty,\infty]$. We keep the notation of Sections \ref{sec:TASEP} and \ref{sec:KPZ}, and call $(a,b)\in\R^2$ \emph{nondegenerate} if $a\ne0$, $b\ne0$ and $a+b\ne0$. The following table lists the four regimes of $(a,b)$, the new difficulty in each of them, and the place where it is resolved.

\smallskip
\begin{center}
\small
\renewcommand{\arraystretch}{1.25}
\begin{tabular}{@{}p{0.27\textwidth}p{0.44\textwidth}p{0.23\textwidth}@{}}
\hline
\textbf{Regime of $(a,b)$} & \textbf{Obstacle beyond Section \ref{sec:KPZ}} & \textbf{Where handled} \\
\hline
$a,b\in\R\setminus\{0\},\ a+b\neq0$ & Boundary roots may cross $\ii\R$ and the boundary kernels may grow exponentially & Sections \ref{subsec:unified well defined}--\ref{subsec:signed nondegenerate} \\
$a,b\in\R$, $ab(a+b)=0$ & No separating contour $\Gamma$ & Section \ref{subsec:degenerate lines} \\
$a\in\R$, $b=\infty$ or the reflected case & One boundary operator tends to $\frac12\pt$ & Sections \ref{subsec:unified well defined}, \ref{subsec:degenerate lines}--\ref{subsec:infinite} \\
$a=b=\infty$ & Both boundary operators tend to $\frac12\pt$ & Section \ref{subsec:infinite} \\
\hline
\end{tabular}
\end{center}
\smallskip

Throughout this section, $C,C',c,c_1,c_2,\dots$ denote positive constants whose values may change from line to line and which depend only on the quantities fixed in the statement at hand; in Sections \ref{subsec:degenerate lines} and \ref{subsec:infinite} the letter $c$ without index is reserved for the abscissa of a vertical line $c+\ii\R$. As in Definition \ref{def:unified formula}, in the limiting formulas the letter $d$ stands for a large value of a boundary parameter, with $d=\infty$ allowed where indicated, whereas in statements about the open TASEP it denotes the integer level of Definition \ref{def:convergent data}. The two uses never occur in the same argument.

\subsection{Well-definedness and equivalence for positive parameters}\label{subsec:unified well defined}

We begin with three preliminaries. The first is a bound for the boundary form \eqref{eq:boundary form} which is uniform in large values $d$ of its parameter, including $d=\infty$. For a function $f:\R\to\C$ of locally bounded variation and $j\in\Z$, let $\|f\|_j$ denote the sum of $\sup_{x\in[j,j+1]}\max(|f(x-)|,|f(x+)|)$ and the total variation of $f$ on $[j,j+1]$. For $\Re d>0$ recall that $\kappa_d(x)=\frac d2e^{-d|x|}$ and that $\Dop_d=\frac12\pt(\kappa_d*\,\cdot\,)=d^2\Hop_d$ has the symbol $\frac p{2(1-p^2/d^2)}$. Since $\kappa_d$ is even, Fubini's theorem gives $[f,g]_d=\langle f,\Dop_dg\rangle$. For $d\in[2,\infty)$, and locally uniformly for complex $d$ in a small sector about $[2,\infty)$, we have $|\kappa_d(x)|\le C(\Re d)e^{-(\Re d)|x|}$. Integrating $\kappa_d$ over unit intervals, and using its full mass for neighboring intervals, we obtain
\begin{equation}\label{eq:cell bound}
|[f,g]_d|\le C\sum_{j,k\in\Z}e^{-|j-k|/2}\,\|f\|_j\,\|g\|_k\qquad (2\le d\le\infty).
\end{equation}
Because $\kappa_d$ is an even approximate identity, dominated convergence gives $[f,g]_d\to[f,g]_\infty$ as $d\to\infty$ whenever the right side of \eqref{eq:cell bound} is finite. Since each $\Dop_d$ is skew-symmetric, it follows that $[\cdot,\cdot]_\infty$ is skew-symmetric as well, even when $f$ and $g$ jump at the same point.

The second preliminary concerns the Brownian kernels. Fix $M>0$ and let $\ff\in\UC$ with $|\max\ff|\le M$. Let $w_x$ be a row or a column of a Brownian survival kernel over time $L/2$ or $L$ with the other endpoint fixed at $x$ (the kernels over time $L/2$ are introduced in Section \ref{subsec:infinite}), and recall that $\Eop_\ff=\Wop_{\nw}-\Wop_\ff$ with $\Wop_{\nw}=\Pro\Wop_\free$. Then
\begin{equation}\label{eq:cell variation}
\|w_x\|_j\le Ce^{-c_1(j-x)^2},\qquad \|\Eop_\ff(x,\cdot)\|_j+\|\Eop_\ff(\cdot,x)\|_j\le Ce^{-c_1(j^2+x^2)},
\end{equation}
with $C,c_1>0$ depending only on $M$ and $L$. Indeed, $w_x$ is the product of a Gaussian density and a Brownian bridge survival probability, and the latter is nondecreasing in the varying endpoint by the linear coupling of bridges. Bounding the total variation of a product by the supremum of each factor times the variation of the other gives the first bound in \eqref{eq:cell variation}. For $\Eop_\ff$, the bridge factor has constant sign and is monotone on each side of $0$, and on a unit interval the ratio of the largest to the smallest value of the Gaussian density is at most $Ce^{C|j-x|}$. Hence the same product bound and Lemma \ref{lem:Gaussian bound} yield the second estimate, including the possible jump at $0$, after decreasing $c_1$.

The third preliminary is a canonical square root of a Fredholm determinant. Let $R,Y$ be skew-symmetric Hilbert--Schmidt operators on $L^2(\R)\oplus L^2(\R)$. Choose real orthogonal projections $P_k$ of finite rank increasing strongly to the identity, put $R_k:=P_kRP_k$ and $Y_k:=P_kYP_k$, and let $m_k:=\operatorname{rank}P_k$. By the Schur complement formula, the polynomial
\[
f_k(t):=(-1)^{m_k(m_k-1)/2}\,\Pf\begin{bmatrix}tR_k&I\\-I&-Y_k\end{bmatrix}
\]
satisfies $f_k(0)=1$ and $f_k(t)^2=\det(I-tR_kY_k)$. Moreover, $\|tR_kY_k\|_1\le|t|\,\|R\|_2\|Y\|_2$, where $\|\cdot\|_1$ and $\|\cdot\|_2$ denote the trace and Hilbert--Schmidt norms, so the inequality $|\det(I+A)|\le e^{\|A\|_1}$ gives $|f_k(t)|\le\exp(\frac12|t|\,\|R\|_2\|Y\|_2)$ for all $t\in\C$. Since $R_kY_k\to RY$ in trace norm, $f_k(t)^2\to\Det(I-tRY)$ locally uniformly in $t$. By Montel's theorem, every subsequential limit $f$ of $(f_k)$ is an entire function with $f(0)=1$ and $f(t)^2=\Det(I-tRY)$. Such a function is unique: if $g$ is another one, then $(f-g)(f+g)\equiv0$, so $f\equiv\pm g$, and $f(0)=g(0)=1$ forces $f=g$. Hence the whole sequence converges. We call $f(1)$ the \emph{normalized square root} of $\Det(I-RY)$. By the same argument, it depends holomorphically on analytic parameters and continuously on $(R,Y)$ in Hilbert--Schmidt norm.

\begin{lemma}\label{lem:unified well defined}
Fix $M>0$. Let $a\in\R\setminus\{0\}$ and $b\in(\R\setminus\{0\})\cup\{\infty\}$ with $a+b\neq0$, and let $\Gamma$, $\Gamma_+$ and $\gamma>\max(|a|,\sup_{p\in\Gamma_+}|\Re p|)$ be as in Definition \ref{def:unified formula}. Then there exist $\rho_*>0$ and $C>0$ such that the following hold for all $|\mu|\le\rho_*$ and all $\ff,\fg\in\UC$ with $|\max\ff|,|\max\fg|\le M$.
\begin{enumerate}[label=(\roman*)]
\item The operator $Z_\gamma=\mathsf m_\gamma^{-1}\mathbf Z_\ff\mathsf m_\gamma^{-1}$ is Hilbert--Schmidt on $L^2(\R)\oplus L^2(\R)$. More precisely, $\|e^{\theta|\cdot|}\mathbf Z_\ff e^{\theta|\cdot|}\|_2\le Ce^{C\theta^2}$ for every $\theta\ge0$.
\item The operator $S_\gamma=\mathsf m_\gamma\mathbf S\mathsf m_\gamma$ is Hilbert--Schmidt on $L^2(\R)\oplus L^2(\R)$, depends analytically on $\mu$, and satisfies $\|S_\gamma-S_\gamma|_{\mu=0}\|_2\le C|\mu|$.
\item The operator $I-S_\gamma Z_\gamma$ is invertible with $\|(I-S_\gamma Z_\gamma)^{-1}\|\le C$. The amplitude $\Xi_\ff$ in \eqref{eq:unified profile} is well defined, analytic and nonvanishing in $\mu$, and it is the normalized square root of $\Det(I-S_\gamma Z_\gamma)$.
\item For $\xi\in\Rs$ and $\theta_\xi:=\gamma+1+|\xi|$ we have $\|e^{-\theta_\xi|\cdot|}\mathbf p_\xi\|_{L^2}\le C(1+|\xi|)$. The pairings in \eqref{eq:unified profile} converge absolutely, $|\Apr_\ff(\xi,\eta)-\cau(\xi,\eta)|\le Ce^{C(|\xi|^2+|\eta|^2)}$ for $\xi,\eta\in\Rs$, and $\Apr_\ff$ is skew-symmetric. Moreover, $\Xi_\ff$ and $\Apr_\ff$ do not depend on the choice of $\gamma$.
\item If $a,b\in(0,\infty)$, $\Gamma=\ii\R$ and $\Gamma_+=\eps_0+\ii\R$ with $\eps_0>0$ sufficiently small, then $\Fc_T^{a,b}(s;\ff,\fg)=\Fc_T(s;\ff,\fg)$, where the right side is given by \eqref{eq:limit transition function}.
\end{enumerate}
The bounds in (i)--(iii) hold uniformly when $(a,b)$ varies in a compact subset of $\{(a,b)\in\R\times(\R\cup\{\infty\}):a,b,a+b\neq0\}$ with a fixed choice of $\Gamma$, $\Gamma_+$ and $\gamma$. They extend to small complex neighborhoods of finite parameters and, for large $|b|$, to a sector $|\arg b|<\theta_0$ with $\theta_0>0$ small.
\end{lemma}

\begin{proof}
(i) For $b\in\C\setminus\{0\}$, the upper-left entry of $\mathbf Z_\ff$ equals
\[
-\mu\,[\Eop_\ff(u,\cdot),\Eop_\ff(y,\cdot)]_b=\frac{\mu b^2}4\iint_{\R^2}\Eop_\ff(u,x)\sgn(x-z)e^{-b|x-z|}\Eop_\ff(y,z)\,\dd x\,\dd z.
\]
By Lemma \ref{lem:Gaussian bound}, $|\Eop_\ff(u,x)|\le Ce^{-c(u^2+x^2)}$. Completing the square in $x$ and $z$ against $e^{|b|(|x|+|z|)}$ gives $|[\Eop_\ff(u,\cdot),\Eop_\ff(y,\cdot)]_b|\le C'e^{-c(u^2+y^2)}$ locally uniformly in $b\in\C$. For $b=\infty$, \eqref{eq:cell bound} and \eqref{eq:cell variation} yield
\[
|[\Eop_\ff(u,\cdot),\Eop_\ff(y,\cdot)]_\infty|\le C\sum_{j,k\in\Z}e^{-|j-k|/2}\,e^{-c_1(j^2+u^2+k^2+y^2)}\le C'e^{-c_1(u^2+y^2)}.
\]
Combining this with Lemma \ref{lem:Gaussian bound} for $\Eop_\ff$ and integrating against $e^{2\theta(|u|+|y|)}$ gives
\[
\|e^{\theta|\cdot|}\mathbf Z_\ff e^{\theta|\cdot|}\|_2\le Ce^{C\theta^2}\qquad(\theta\ge0),
\]
uniformly for $|\mu|\le\rho_*$.

(ii) Since $\Gamma$ is a smooth simple upward curve symmetric under $p\mapsto-p$ and equal to $\ii\R$ outside a compact set, the map $p\mapsto-p$ reverses its orientation and therefore swaps its left and right open sides. Because $\Gamma_+$ lies strictly in the right side of $\Gamma$ and coincides with a vertical line $\eps_0+\ii\R$ ($\eps_0>0$) outside a compact set, $-\Gamma_+$ lies strictly in the left side of $\Gamma$. In particular, $\eta_0:=\inf_{p,q\in\Gamma_+}|p+q|>0$, and $\Gamma_+$ stays at positive distance from $\Gamma$ and from $\{a,b\}\cap\R$.

Along the vertical tails of $\Gamma$, $|P_0(p)|\ge c(1+|p|)^2e^{2L(\Im p)^2}$, while on the compact part of $\Gamma$, $P_0$ is bounded away from $0$. Thus for $|\mu|\le\rho_*$ small we have $\sup_{p\in\Gamma}|\mu p^2/(4P_0(p))|<\frac12$, so $\ell(p)$ is analytic near $\Gamma$ with $|\ell(p)|\le C|\mu|e^{-c(\Im p)^2}$. Consequently $V(p)$ and $1/V(p)$ are uniformly bounded on $\Gamma_+$ and equal $1+O(|\mu|)$ uniformly there (with derivative $O(|\mu|)$). It follows that on $\Gamma_+$,
\[
\left|\frac{V(p)}{p+a}\right|\le\frac C{1+|p|},\qquad
\left|\frac{\mu p\,e^{Lp^2}}{2(1-p^2/b^2)}\right|\le C|\mu|(1+|p|)e^{-L(\Im p)^2}.
\]

We check each block of $S_\gamma=\mathsf m_\gamma\mathbf S\mathsf m_\gamma$. On $(-\infty,0)^2$, since $\gamma>|a|$, we have $|u-y|\le|u|+|y|$ and thus
\[
\bigl|\mathsf m_\gamma(u)\mathbf S_{11}(u,y)\mathsf m_\gamma(y)\bigr|=\tfrac14e^{-\gamma(|u|+|y|)-a|u-y|}\le\tfrac14e^{-(\gamma-|a|)(|u|+|y|)}\in L^2((-\infty,0)^2).
\]
For the $u<0<y$ block of $\mathbf S_{11}$ and the $u<0$ block of $\mathbf S_{12}$ (and their negative transposes), the kernels are rank-one products of $\frac14e^{(\gamma+a)u}\in L^2(-\infty,0)$ with $e^{-\gamma y}\mathcal L_y[1]\in L^2(0,\infty)$ or $e^{-\gamma|y|}\mathcal M_y[1]\in L^2(\R)$; these lie in $L^2$ because $\gamma>\max(|a|,c_+)$, where $c_+:=\sup_{p\in\Gamma_+}|\Re p|$. For the double integrals, $|p+q|\ge\eta_0>0$ implies $|\cau(p,q)|\le C(|p|+|q|)/(1+|p+q|)$, and hence
\[
\left|\frac{V(p)}{p+a}\,\frac{V(q)}{q+a}\,\cau(p,q)\right|\le\frac C{1+|p+q|}\left(\frac1{1+|p|}+\frac1{1+|q|}\right)\qquad(p,q\in\Gamma_+).
\]
The right side lies in $L^2(\Gamma_+\times\Gamma_+)$, because integrating the square of the first term in $q$ yields
\[
\frac{C}{(1+|p|)^2}\int_{\Gamma_+}\frac{|\dd q|}{(1+|p+q|)^2}\le\frac C{(1+|p|)^2}
\]
uniformly in $p$ (as $\Gamma_+$ is vertical outside a compact set), which is integrable in $p$. Decompose $\Gamma_+=\Gamma_{\mathrm c}\cup\Gamma_{\mathrm v}$, where $\Gamma_{\mathrm c}$ is compact and $\Gamma_{\mathrm v}$ consists of the two vertical rays $\eps_0\pm\ii[R,\infty)$. For any $K\in L^2(\Gamma_+\times\Gamma_+)$, the contribution of $\Gamma_{\mathrm c}\times\Gamma_{\mathrm c}$ to the weighted space $L^2((0,\infty)^2,e^{-2\gamma(u+y)}\dd u\,\dd y)$ is bounded by Cauchy--Schwarz (since $e^{-(\gamma-c_+)u}\in L^2(0,\infty)$), the contribution of $\Gamma_{\mathrm v}\times\Gamma_{\mathrm v}$ is bounded by two-variable Plancherel (as $e^{-\gamma u}e^{\eps_0 u}\le1$ on $u>0$), and the mixed terms combine Cauchy--Schwarz in one variable with Plancherel in the other. The same argument applies to $\mathbf S_{12}$ on $(0,\infty)\times\R$ and $\mathbf S_{22}$ on $\R^2$, since $e^{-\gamma|u|+(\Re p)u}\le e^{-(\gamma-c_+)|u|}$ on $\R$ and the factor $e^{Lp^2}$ provides Gaussian decay on $\Gamma_{\mathrm v}$. Thus $S_\gamma$ is Hilbert--Schmidt and analytic in $\mu$. At $\mu=0$, we have $V\equiv1$ and $\mathcal M_u\equiv0$, and the same estimates, applied to $V-1$ and to the kernels containing $\mathcal M_u$, produce a factor $O(|\mu|)$. This gives $\|S_\gamma-S_\gamma|_{\mu=0}\|_2\le C|\mu|$.

(iii) At $\mu=0$ we have $\mathcal M_u=0$, hence $\mathbf S_{12}=\mathbf S_{22}=0$, and the upper-left entry of $\mathbf Z_\ff$ vanishes. Thus $S_\gamma Z_\gamma$ is strictly upper block triangular, so that $(S_\gamma Z_\gamma)^2=0$, the operator $I-S_\gamma Z_\gamma$ has the inverse $I+S_\gamma Z_\gamma$, and $\Det(I-tS_\gamma Z_\gamma)=1$ for all $t\in\C$. By (i) and (ii), the product $S_\gamma Z_\gamma$ differs from its value at $\mu=0$ by $O(|\mu|)$ in trace norm. Hence, after decreasing $\rho_*$, the Neumann series gives a uniformly bounded inverse, and the determinant stays close to $1$. In particular, the branch of the square root in \eqref{eq:unified profile} is well defined, analytic and nonvanishing. It coincides with the normalized square root, since both are analytic in $\mu$, have the same square, and are equal to $1$ at $\mu=0$.

(iv) After decreasing $\rho_*$, the bounded roots in $\Rs$ stay at a positive distance from $\Gamma_+$ and from $-a$. For large $\xi\in\Rs$, the equation $P_\mu(\xi)=0$ gives
\[
 |e^{-L\xi^2}|=\frac{|\mu|^{1/2}|\xi|}{2|a^2-\xi^2|^{1/2}|1-\xi^2/b^2|^{1/2}}\le C|\mu|^{1/2}<1,
\]
so that $\Re(\xi^2)>0$ and hence $\Re\xi\ge|\xi|/\sqrt2$. Thus $(p+\xi)/(p-\xi)$ is bounded on $\Gamma_+$ uniformly in $\xi\in\Rs$, and $V$ and $1/V$ are uniformly bounded on $\Rs$. The coefficients of $e^{\xi u}$ in \eqref{eq:unified p} satisfy
\[
 \left|\frac{\xi V(\xi)}{\xi+a}\right|\le C,\qquad
 \bigl|2(\xi-a)e^{-L\xi^2}V(\xi)\bigr|\le C(1+|\xi|).
\]
Since $\theta_\xi=\gamma+1+|\xi|$, we obtain $\|e^{-\theta_\xi|\cdot|}\mathbf p_\xi\|_{L^2}\le C(1+|\xi|)$ from the Cauchy--Schwarz inequality on $\Gamma_{\mathrm c}$ and Plancherel's theorem on $\Gamma_{\mathrm v}$. Together with (i) for $\theta=\max(\theta_\xi,\theta_\eta)$ and with (iii), the Cauchy--Schwarz inequality shows that the pairings in \eqref{eq:unified profile} converge absolutely and are bounded by $C(1+|\xi|)(1+|\eta|)e^{C\theta^2}\le C'e^{C'(|\xi|^2+|\eta|^2)}$. Skew-symmetry follows from $\mathbf S^\tr=-\mathbf S$ and $\mathbf Z_\ff^\tr=-\mathbf Z_\ff$.

Finally, let $\gamma_1<\gamma_2$ be two admissible values of $\gamma$, and write $\mathsf m':=\mathsf m_{\gamma_2-\gamma_1}$, $S_i:=S_{\gamma_i}$ and $Z_i:=Z_{\gamma_i}$. Then $S_2=\mathsf m'S_1\mathsf m'$ and $Z_1=\mathsf m'Z_2\mathsf m'$. The identities $\Det(I-AB)=\Det(I-BA)$ and $(I-AB)^{-1}A=A(I-BA)^{-1}$, applied with the bounded operator $A=\mathsf m'$ and the trace class operators $B=tS_1\mathsf m'Z_2$, give
\[
 \Det(I-tS_2Z_2)=\Det(I-tS_1Z_1)\quad(t\in\C),\qquad
 (I-S_2Z_2)^{-1}S_2=\mathsf m'(I-S_1Z_1)^{-1}S_1\mathsf m' .
\]
Since $\mathsf m'\mathsf m_{\gamma_2}^{-1}=\mathsf m_{\gamma_1}^{-1}$, both lines of \eqref{eq:unified profile} are independent of $\gamma$.

(v) Let $a,b\in(0,\infty)$, $\Gamma=\ii\R$ and $\Gamma_+=\eps_0+\ii\R$ with $0<\eps_0<\min(a,b,\sigma_0)$, where $\rho_0$ and $\sigma_0$ are as in Lemma \ref{lem:spectral function}(ii), and put $\mu=a^2\lambda$ with $|\lambda|\le\rho_0$. Then $P_\mu=a^2\Qs_\lambda$, so that $\Rs=\Rs_\lambda$, $V=V_\lambda$ and $\Psi=\Psi_{T,s}(\lambda)$. By \eqref{eq:V representation}, $\log V(\ii v)=-\int_0^\infty e^{-\ii vx}\widehat\ell_\lambda(x)\,\dd x$ and $V'(-\ii v)/V(-\ii v)=\int_0^\infty xe^{\ii vx}\widehat\ell_\lambda(x)\,\dd x$, so Plancherel's theorem on $\ii\R$ gives
\[
-\frac1{4\pi\ii}\int_{\ii\R}\log V(p)\,\frac{V'(-p)}{V(-p)}\,\dd p=\frac12\int_0^\infty x\,\widehat\ell_\lambda(x)^2\,\dd x,
\]
which identifies $\Ns$ in \eqref{eq:unified scalars} with $\Ns(\lambda)$ in \eqref{eq:scalar functions}. Since $P_\mu'=a^2\Qs_\lambda'$, the weights \eqref{eq:unified weights} coincide with \eqref{eq:limit weights}.

On $L^2(\R)\oplus L^2(\R)$, put $\Sigma:=\diag(a^{-1},a)$. Then $\Sigma\bD_\lambda\Sigma=\widetilde\bD_\mu:=\diag(\Hop_a,\mu\Dop_b)$, $\Sigma\bW_\ff\Sigma=\bW_\ff$, and by \eqref{eq:mode equations} (using $P_\mu(\xi)=0$) the rescaled free mode $\Sigma\be_{\lambda,\xi}$ equals
\[
e_\xi(u):=\frac{\xi V(\xi)}{\xi+a}e^{\xi u}\begin{bmatrix}1\\[3pt]\dfrac{\mu\xi e^{L\xi^2}}{2(1-\xi^2/b^2)}\end{bmatrix}.
\]
Let $\bR_0:=(I+\widetilde\bD_\mu\bW_{\nw})^{-1}\widetilde\bD_\mu$, $\mathbf B:=\diag(0,\mu\Dop_b)$, $\bX_0:=\bW_\free-\bW_{\nw}$, and $\mathbf E_\ff:=\bigl[\begin{smallmatrix}0&\Eop_\ff\\-\Eop_\ff^\tr&0\end{smallmatrix}\bigr]=\bW_{\nw}-\bW_\ff$. Write $\mathcal T:=\mu\Dop_b\Wop_\free^\tr\Pro$ (from $L^2(0,\infty)$ to $L^2(\R)$), $\Acal_a:=\Pro\Hop_a\Pro$, $\mathcal B_0:=\Pro\Wop_\free\mu\Dop_b\Wop_\free^\tr\Pro$, and $\Rcal_0:=(I+\mathcal B_0\Acal_a)^{-1}$. Block elimination on $(I+\widetilde\bD_\mu\bW_{\nw})\bR_0=\widetilde\bD_\mu$ gives
\[
(\bR_0)_{21}=\mathcal T\Pro(\bR_0)_{11},\qquad (\bR_0)_{12}=(\bR_0)_{11}\Pro\mathcal T^\tr,\qquad (\bR_0)_{22}=\mu\Dop_b+\mathcal T\bigl(\Pro(\bR_0)_{11}\Pro\bigr)\mathcal T^\tr,
\]
with $\Pro(\bR_0)_{11}\Pro=\Acal_a\Rcal_0$. Taking the limit in Lemma \ref{lem:Wiener Hopf} (as in the proof of Lemma \ref{lem:matrix convergence} for the empty profile) yields the Laplace transforms $\widehat{\Acal_a\Rcal_0}(p,q)=-\frac14\cau(p,q)\frac{V(p)}{p+a}\frac{V(q)}{q+a}$ and $\widehat{\Rcal_0}(a,q)=\frac{V(q)}{q+a}$ for $\Re p,\Re q>0$. Thus $(\bR_0)_{11}(u,y)=\frac14e^{au}\mathcal L_y[1]$ for $u<0<y$ (using $(\bR_0)_{11}\Pro=\Hop_a\Pro\Rcal_0$ and $\Hop_a(u,y)=\frac14e^{au-ay}$), while for $u,y<0$ the correction to $\Hop_a$ is proportional to $e^{a(u+y)}$ and skew-symmetric, hence zero. For $u,y>0$, inverting $\widehat{\Acal_a\Rcal_0}$ on $\eps_0+\ii\R$ (where $\Re(p+q)=2\eps_0>0$ keeps the pole $p=-q$ strictly to the left) gives $(\bR_0)_{11}=\mathbf S_{11}$. Applying $\mathcal T$ multiplies the Laplace transform by $\frac{\mu p\,e^{Lp^2}}{2(1-p^2/b^2)}$ on $\ii\R$, and shifting to $\eps_0+\ii\R$ crosses no poles because $\eps_0<\min(a,b)$; thus $\bR_0=\mathbf S+\mathbf B$.

Similarly, the limiting form of \eqref{eq:empty solution} identifies $\mathbf p_\xi=e_\xi+\bR_0\bX_0e_\xi$: its first component equals $\frac12e^{au}$ for $u<0$, and on $(0,\infty)$ has Laplace transform $\frac12\frac{V(p)}{p+a}\frac{p+\xi}{p-\xi}$ for $\Re p>\Re\xi$. Inverting on $\eps_0+\ii\R$ crosses the simple pole at $p=\xi$ with residue $\frac{\xi V(\xi)}{\xi+a}e^{\xi u}=e_\xi^1(u)$, giving the first line of \eqref{eq:unified p}. Its second component satisfies $\mathbf p_\xi^2=e_\xi^2+\mu\Dop_b\Wop_\free^\tr(\Pro\mathbf p_\xi^1-e_\xi^1)$; the transform of $\Pro\mathbf p_\xi^1-e_\xi^1$ on $\ii\R$ is again $\frac12\frac{V(p)}{p+a}\frac{p+\xi}{p-\xi}$ (after subtracting the exponential pole at $\xi$), and shifting to $\eps_0+\ii\R$ crosses no poles, yielding the second line of \eqref{eq:unified p}. (The pairings with the exponentially growing free modes $e_\xi$ are justified by working in the dual pair $L^2(e^{\mp2\theta u_+}\dd u)$ with $u_+:=\max(u,0)$ and $\Re\xi<\theta$, since $\bX_0e_\xi,\mathbf E_\ff e_\xi\in L^2(e^{2\theta u_+}\dd u)$ by Lemma \ref{lem:Gaussian bound}.)

Now $\mathbf Z_\ff=\mathbf E_\ff+\mathbf E_\ff\mathbf B\mathbf E_\ff$ and $(\mathbf B\mathbf E_\ff)^2=0$, from which we verify directly that
\[
I-(\mathbf S+\mathbf B)\mathbf E_\ff=(I-\mathbf S\mathbf Z_\ff)(I-\mathbf B\mathbf E_\ff),\qquad
\mathbf E_\ff\bigl(I-(\mathbf S+\mathbf B)\mathbf E_\ff\bigr)^{-1}=\mathbf Z_\ff(I-\mathbf S\mathbf Z_\ff)^{-1}.
\]
Because $a,b>0$ and $|\mu|<16a/b$, both $\bR_0\mathsf m_\gamma=(I+\widetilde\bD_\mu\bW_{\nw})^{-1}(\widetilde\bD_\mu\mathsf m_\gamma)$ and $\mathbf B\mathsf m_\gamma$ are Hilbert--Schmidt, so $\mathbf S\mathsf m_\gamma=(\bR_0-\mathbf B)\mathsf m_\gamma$ is Hilbert--Schmidt as well. Thus $(\mathbf B\mathsf m_\gamma)(\mathsf m_\gamma^{-1}\mathbf E_\ff)$ is trace class and strictly lower block triangular, so that $\Det(I-\mathbf B\mathbf E_\ff)=1$, and cycling the bounded factor $\mathsf m_\gamma$ yields
\[
\Det(I-\bR_0\mathbf E_\ff)=\Det(I-\mathbf S\mathbf Z_\ff)=\Det(I-S_\gamma Z_\gamma).
\]
Since $I+\widetilde\bD_\mu\bW_\ff=(I+\widetilde\bD_\mu\bW_{\nw})(I-\bR_0\mathbf E_\ff)$, this shows that $\Xi_\ff$ in \eqref{eq:unified profile} equals \eqref{eq:Xi} for $|\mu|\le\rho_*$ (the normalized square roots agree at $\mu=0$). For the profile matrix, set $\bR_\ff:=(I+\widetilde\bD_\mu\bW_\ff)^{-1}\widetilde\bD_\mu=(I-\bR_0\mathbf E_\ff)^{-1}\bR_0$ and $\bX_\ff=\bX_0+\mathbf E_\ff$. A short expansion gives the Woodbury identity
\[
\bX_\ff+\bX_\ff\bR_\ff\bX_\ff=\bX_0+\bX_0\bR_0\bX_0+(I+\bX_0\bR_0)\bigl(\mathbf E_\ff+\mathbf E_\ff(I-\bR_0\mathbf E_\ff)^{-1}\bR_0\mathbf E_\ff\bigr)(I+\bR_0\bX_0).
\]
Here $\mathbf E_\ff+\mathbf E_\ff(I-\bR_0\mathbf E_\ff)^{-1}\bR_0\mathbf E_\ff=\mathbf E_\ff(I-\bR_0\mathbf E_\ff)^{-1}=\mathbf Z_\ff(I-\mathbf S\mathbf Z_\ff)^{-1}=\mathbf Z_\ff+\mathbf Z_\ff(I-\mathbf S\mathbf Z_\ff)^{-1}\mathbf S\mathbf Z_\ff$. Pairing with $e_\xi,e_\eta$, using $\langle e_\xi,(\bX_0+\bX_0\bR_0\bX_0)e_\eta\rangle=\cau(\xi,\eta)$ (from Remark \ref{rem:narrow wedge}), $(I+\bX_0\bR_0)^\tr=I+\bR_0\bX_0$, $\mathbf p_\xi=(I+\bR_0\bX_0)e_\xi$, and $\mathbf Z_\ff^\tr=-\mathbf Z_\ff$, we obtain equality of \eqref{eq:unified profile} and \eqref{eq:profile matrix}. Finally, $\dd\mu/\mu=\dd\lambda/\lambda$, so for a sufficiently small admissible radius the contour integrals \eqref{eq:unified limit} and \eqref{eq:limit transition function} coincide term by term, and Corollary \ref{cor:properties}(i) completes the proof of (v).

It remains to discuss uniformity. All constants in the proofs of (i)--(iii) depend continuously on the finite parameters, so the estimates are uniform on the indicated compact sets and persist under small complex perturbations. For large $|b|$ in the sector, we use \eqref{eq:cell bound} in (i) and the lower bound $|1-p^2/b^2|\ge c(1+|p|^2/|b|^2)$ on $\Gamma$ and $\Gamma_+$ in (ii).
\end{proof}

\subsection{Convergence for finite nondegenerate parameters}\label{subsec:signed nondegenerate}

We now prove \eqref{eq:limit of distribution functions} for finite nondegenerate boundary parameters. Along the way we complete the proof that \eqref{eq:unified limit} is well defined for such parameters: for small $\rho$ the zeros in $\Rs$ are simple on $|\mu|=\rho$, and the series converges absolutely. We index the convergent data of Definition \ref{def:convergent data} by $\delta=\eps^{1/2}$ instead of $\eps$, writing $a_\delta,b_\delta,T_\delta,s_\delta,f_\delta,g_\delta$, and we omit the index of $N$, $\alpha$, $\beta$, $t$ and $d$ as in Section \ref{sec:KPZ}. The operators of Section \ref{sec:KPZ}, such as $\Srv_\eps$ and $\Eop_\eps$, keep their index $\eps$.

\begin{proposition}\label{prop:finite signed convergence}
Let $a_0,b_0\in\R\setminus\{0\}$ with $a_0+b_0\neq0$, and let $T>0$, $s\in\R$ and $\ff,\fg\in\UC$. Let $\Gamma,\Gamma_+,\gamma$ be as in Definition \ref{def:unified formula} for $(a,b)=(a_0,b_0)$. Then for all sufficiently small $\rho>0$ the zeros in $\Rs$ are simple for $|\mu|=\rho$, the series in \eqref{eq:unified limit} converges absolutely and uniformly on $|\mu|=\rho$, and for every sequence of convergent data with limit $(a_0,b_0,T,s,\ff,\fg)$ we have
\begin{equation}\label{eq:signed limit}
\lim_{\delta\downarrow0}\PP(h_t\le2d-g_\delta\mid h_0=f_\delta)=\Fc_T^{a_0,b_0}(s;\ff,\fg).
\end{equation}
In particular, $\Fc_T^{a_0,b_0}(s;\ff,\fg)$ is independent of $\Gamma,\Gamma_+,\gamma,\rho$ and continuous in $(a_0,b_0,T,s,\ff,\fg)$.
\end{proposition}

\begin{proof}
Fix $M>0$ such that $|\max\ff_\delta|,|\max\fg_\delta|\le M$. Write $a=a_\delta$, $b=b_\delta$, $A=\delta a$, $B=\delta b$, $z=\delta^2b^2\mu$, and
\[
P_{\delta,\mu}(p):=(\delta^4b^2)^{-1}P_z(\delta p)=(a^2-p^2)(1-p^2/b^2)(1-\delta^2p^2)^N+\tfrac14\mu p^2.
\]
Choose $0<r_0<\frac14\min(|a_0|,|b_0|,|a_0+b_0|)$, taking $4r_0<\bigl||a_0|-|b_0|\bigr|$ as well if $a_0\ne b_0$. Let $\varphi$ be a smooth function on $[0,\infty)$ with compact support in $(0,\infty)$ which, for $x=a_0,b_0$, equals $\one_{x<0}$ on $[|x|-r_0,|x|+r_0]$. The odd diffeomorphisms
\[
 \Upsilon_\vartheta(p):=e^{\ii\pi\vartheta\varphi(|p|)}p,\qquad 0\le\vartheta\le1,
\]
carry $(|a_0|,|b_0|)$ to $(a(\vartheta),b(\vartheta)):=(\Upsilon_\vartheta(|a_0|),\Upsilon_\vartheta(|b_0|))$ and rotate the corresponding closed discs of radius $r_0$ rigidly. Thus $(a(1),b(1))=(a_0,b_0)$ and $|a(\vartheta)+b(\vartheta)|\ge|a_0+b_0|>4r_0$.

For $0<\eps_0<r_0$ let $\Gamma(\vartheta)=\Upsilon_\vartheta(\ii\R)$ and $\Gamma_+(\vartheta)=\Upsilon_\vartheta(\eps_0+\ii\R)$. The discs about $a(\vartheta),b(\vartheta)$ lie strictly to the right of both contours and their negatives strictly to the left. We first use $\Gamma=\Gamma(1)$ and $\Gamma_+=\Gamma_+(1)$. By Lemma \ref{lem:unified well defined}(iv) we may enlarge $\gamma$ so that $\gamma>\max(|a_0|,|b_0|,\sup_{\vartheta,\,p\in\Gamma_+(\vartheta)}|\Re p|)$. We allow $(a,b)$ to vary in a neighborhood of the path, keeping the contours fixed locally.

\smallskip
\noindent\textbf{Step 1: Separation of roots, scalar identities, and bulk bounds.}
For $p=x+\ii y$ with $\delta|x|\le\frac12$, we have $|1-\delta^2p^2|\ge1-\delta^2x^2+\delta^2y^2$. Since $\delta^2N\to2L$ and $|x|$ is uniformly bounded on both contours, the binomial theorem gives $|(1-\delta^2p^2)^{-N}|\le C_k(1+y^2)^{-k}$ for every fixed $k$ and all small $\delta$. On these contours and the boundaries of the discs, $|(a^2-p^2)(1-p^2/b^2)|$ is uniformly bounded away from $0$, so there exists $\rho>0$ such that
\[
\sup_p\left|\frac{\mu p^2}{4P_{\delta,0}(p)}\right|<\tfrac12
\]
uniformly on these sets for $\vartheta\in[0,1]$, $|\mu|\le\rho$ and small $\delta$. By Rouch\'e's theorem, $P_{\delta,\mu}$ has exactly $n=N+2$ zeros, counted with multiplicity, to the right of $\Gamma_+(\vartheta)$, two in the union of the discs about $a(\vartheta),b(\vartheta)$ and $N$ outside. Here we truncate the domain by a large right semicircle on which $P_{\delta,0}$ dominates $\frac14\mu p^2$. Since $-\Gamma_+(\vartheta)$ lies to the left of $\Gamma(\vartheta)$, no two selected zeros are opposite. Writing $r_1,\dots,r_n$ for $\delta$ times these zeros, we obtain a Bethe factor $q_\star(\xi):=\prod_{i=1}^n(\xi+r_i)$ over $z$, analytic along the path, with $q_\star=q_+(z)$ at $\vartheta=0$. Indeed, $q_\star(0)^2=P_z(0)=A^2B^2$ and $q_\star(0)=AB$ at $\mu=0$.

Set $\ell_\delta(p):=\log(P_{\delta,\mu}(p)/P_{\delta,0}(p))$ on $\Gamma(\vartheta)$ (vanishing at $\mu=0$) and $V_\delta(p):=\exp(-\int_{\Gamma(\vartheta)}\frac{\ell_\delta(q)}{p-q}\frac{\dd q}{2\pi\ii})$ to the right of $\Gamma(\vartheta)$. At $\vartheta=0$ (where $a,b>0$ and $\Gamma(0)=\ii\R$), Lemma \ref{lem:principal factor}, \eqref{eq:V representation}, and the Plancherel calculation in Lemma \ref{lem:unified well defined}(v) (together with the identity for $z\Omega_N(q_+)$ in the proof of Lemma \ref{lem:scalar asymptotics}) yield
\begin{gather*}
V_\delta(p)=\frac{\qst(\delta p)}{q_\star(\delta p)},\qquad
E(q_\star)=\frac\delta{8\pi\ii}\int_{\Gamma(\vartheta)}\ell_\delta(p)\,\dd p,\qquad
\log\chi(q_\star)=\frac\delta{2\pi\ii}\int_{\Gamma(\vartheta)}\frac{\ell_\delta(p)}{1-\delta^2p^2}\,\dd p,\\
z\Omega_N(q_\star)=V_\delta(a)\exp\left(-\frac1{4\pi\ii}\int_{\Gamma(\vartheta)}\log V_\delta(p)\,\frac{V_\delta'(-p)}{V_\delta(-p)}\,\dd p\right).
\end{gather*}
Since $a(\vartheta)$ stays strictly to the right of $\Gamma(\vartheta)$ and $\log V_\delta(p)=O(|p|^{-1})$ along $\Gamma(\vartheta)$ (so the last integrand is $O(|p|^{-3})$), all four identities continue analytically along $\vartheta\in[0,1]$ (locally holding $\Gamma(\vartheta)$ fixed, and using $q_\star(\delta p)\neq0$ on $\Gamma(\vartheta)$). With $t=2T_\delta\delta^{-3}$ and $d=\frac{s_\delta}{2\delta}-\frac t4$, the order-$\delta^{-2}$ terms cancel:
\[
tE(q_\star)+d\log\chi(q_\star)=\frac1{4\pi\ii}\int_{\Gamma(\vartheta)}\frac{s_\delta-T_\delta p^2}{1-\delta^2p^2}\,\ell_\delta(p)\,\dd p.
\]
Along the target sequence $(a_\delta,b_\delta)\to(a_0,b_0)$ at $\vartheta=1$, dominated convergence on $\Gamma=\Gamma(1)$ (as in Lemma \ref{lem:scalar asymptotics}, noting that $\ell_\delta\to\ell$ in $L^1(\Gamma,(1+|p|^2)|\dd p|)$ and $H^1(\Gamma)$) gives, uniformly for $|\mu|\le\rho$,
\[
z\Omega_N(q_\star)\to\Ns,\qquad e^{tE(q_\star)}\chi(q_\star)^d\to e^\Psi,\qquad V_\delta(p)\to V(p)
\]
(the last uniformly on the right side of $\Gamma_+$, with $V_\delta$ and $1/V_\delta$ uniformly bounded there). Moreover, differentiating $P_z(r)=q_\star(r)q_\star(-r)$ at a simple root $r=\delta\xi$ as in \eqref{eq:omega exact} gives
\begin{equation}\label{eq:signed omega exact}
\omega_\delta(\xi)=\frac{\mu\,\xi\,(\xi+a)}{8\,(\xi-a)\,P_{\delta,\mu}'(\xi)\,V_\delta(\xi)^2},\qquad \xi\in\Rs_\delta:=\{\xi:\delta\xi\text{ is a root of }q_\star\}.
\end{equation}

On $|\mu|=\rho$ we write $\nu_\delta(\xi)$ for the weight in \eqref{eq:omega nu} at $r=\delta\xi$. For $|\xi|\ge K$, where $K$ is large independently of $0<\rho\le1$, the proof of Lemma \ref{lem:roots} applies uniformly along the path. Indeed, with $\eta=|1-r^2|$ we have $\eta^N\asymp\rho|\xi|^{-2}$, so $\eta<1$, $\Re r>|r|/\sqrt2$, $|r|<\sqrt2$ and $0<\log\eta^{-1}\le C_\rho\delta^2\log(2+|\xi|)$. Thus $\eta\ge\frac12$ for small $\delta$ and \eqref{eq:derivative at root} gives $|P_{\delta,\mu}'(\xi)|\ge c\rho|\xi|^3$. In particular the large roots are simple. For each fixed $\rho$, \eqref{eq:signed omega exact} and the proof of \eqref{eq:cubic lower bound} give, with constants depending on $\rho$,
\[
 |\omega_\delta(\xi)|\le C/(1+|\xi|^2),\qquad
 |\nu_\delta(\xi)|\le Ce^{-c|\xi|^3}.
\]

For $|\xi|\le K$, the local uniform convergence $P_{\delta,\mu}\to P_\mu$ and compactness of the path confine the selected zeros to the two discs for small $\rho$ and $\delta$. If $a_0\ne b_0$, each disc contains one simple zero. If $a_0=b_0$, the double zero of $P_0$ at $a(\vartheta)=b(\vartheta)$ splits into
\[
 a(\vartheta)\pm\tfrac\ii4 a(\vartheta)e^{La(\vartheta)^2}\sqrt\mu+O(\mu)
\]
uniformly in $\vartheta$. The coefficient of $\sqrt\mu$ is bounded away from zero. Hence, for each sufficiently small fixed $\rho>0$, Hurwitz's theorem and compactness give simplicity on $|\mu|=\rho$ for small $\delta$ and all $(a,b)$ in a neighborhood of the path. The bounded roots stay away from $\Gamma_+(\vartheta)$ and from $a,b$ since $P_\mu(p)=\mu p^2/4$ at $p=a,b$. This gives the same weight bounds and the root and weight convergence of Lemma \ref{lem:roots}(iii). Since $P_{\delta,\mu}(0)=a^2$ and $|P_{\delta,\mu}(p)|\le C(1+|p|)^4e^{C|p|^2}$, Jensen's formula gives $\#\{\xi\in\Rs_\delta:|\xi|\le R\}\le CR^2$ for $R\ge1$. The bounds pass to $\Rs$, $\omega$ and $\nu$.

\smallskip
\noindent\textbf{Step 2: Continuation of the lattice operator identities.}
Let $h\in\HN$ be $f_\delta$ or $g_\delta$, put $j_0:=h(0)$, $j_N:=h(N)$, $\sigma_i:=h(i)-h(i-1)$, and let $\Srv_\eps,\Srv_{\eps,\free},\Eop_\eps=\Pro\Srv_{\eps,\free}-\Srv_\eps$ be as in Definition \ref{def:walks}. We have $|j_0|,|j_N|\le N+M/\delta=O(N)$. The free walk $\Srv_{\eps,\free}$ has the symbol
\[
\mathsf g_\delta(p):=\prod_{i=1}^N\frac{e^{\delta\sigma_ip}}{1+\delta\sigma_ip},\qquad \mathsf g_\delta(p)\mathsf g_\delta(-p)=(1-\delta^2p^2)^{-N}.
\]
Expanding $\delta\sigma_ip-\log(1+\delta\sigma_ip)=\frac12\delta^2p^2+O(\delta^3|p|^3)$ shows that $\mathsf g_\delta(p)\to e^{Lp^2}$ locally uniformly in every vertical strip. Moreover, for $p=x+\ii y$ with $\delta|x|\le\frac12$, writing $|1+\delta\sigma_ip|^2=(1+\delta\sigma_ix)^2(1+\delta^2y^2/(1+\delta\sigma_ix)^2)$ gives
\begin{equation}\label{eq:g delta bound}
|\mathsf g_\delta(x+\ii y)|\le e^{Cx^2}\left(1+\frac{\delta^2y^2}{(1+\delta|x|)^2}\right)^{-N/2}\qquad(\delta|x|\le\tfrac12),
\end{equation}
so $\mathsf g_\delta(p)\to e^{Lp^2}$ in $L^1$ and $L^2$ on $\Gamma_+$ with any fixed polynomial weight. The same expansion yields $|\mathsf g_\delta(-\xi)|\le e^{C|\xi|^2}$ whenever $\delta|\xi|\le\frac12$.

Define $\mathbf S_\delta$, $\mathbf p_{\delta,\xi}$, and $\mathbf Z_{\delta,h}$ by the formulas in Definition \ref{def:unified formula}, using $\Gamma_+(\vartheta)$, $V_\delta$, $a,b$ and $\Eop_\eps$, and replacing $e^{Lp^2}$ by $\mathsf g_\delta(-p)$ both in $\mathcal M$ and in the quotient in \eqref{eq:unified p} at $p=\xi$. Put $S_{\delta,\gamma}:=\mathsf m_\gamma\mathbf S_\delta\mathsf m_\gamma$, $Z_{\delta,\gamma}:=\mathsf m_\gamma^{-1}\mathbf Z_{\delta,h}\mathsf m_\gamma^{-1}$, and
\[
\begin{aligned}
\Xi_{\delta,h}&:=\Det(I-S_{\delta,\gamma}Z_{\delta,\gamma})^{1/2},\\
\Apr_{\delta,h}^{\mathrm{loc}}(\xi,\eta)&:=\cau(\xi,\eta)+\langle\mathbf p_{\delta,\xi},\mathbf Z_{\delta,h}\mathbf p_{\delta,\eta}\rangle-\bigl\langle\mathsf m_\gamma^{-1}\mathbf Z_{\delta,h}\mathbf p_{\delta,\xi},\,(I-S_{\delta,\gamma}Z_{\delta,\gamma})^{-1}S_{\delta,\gamma}\,\mathsf m_\gamma^{-1}\mathbf Z_{\delta,h}\mathbf p_{\delta,\eta}\bigr\rangle.
\end{aligned}
\]
By Lemma \ref{lem:survival convergence}(i), using the weight $\max(\theta,|b|+1)$ for the two factors of $\Eop_\eps$ in the upper-left entry of $\mathbf Z_{\delta,h}$, we have $\|e^{\theta|\cdot|}\mathbf Z_{\delta,h}e^{\theta|\cdot|}\|_2\le Ce^{C\theta^2}$ for $0\le\theta\le1/(20\delta)$. Together with \eqref{eq:g delta bound} and the estimates of Lemma \ref{lem:unified well defined}(ii)--(iii), after decreasing $\rho>0$ if necessary, $I-S_{\delta,\gamma}Z_{\delta,\gamma}$ has a uniformly bounded inverse along the entire path $\vartheta\in[0,1]$, for $|\mu|\le\rho$, and for all small $\delta$.

At $\vartheta=0$ (where $a,b>0$), put $\boldsymbol\Lambda:=\diag(\Lambda_{j_0},\Lambda_{j_N})$ and $\Sigma_\delta:=\diag(\delta^{1/2},\delta^{-1/2})$, with $\Lambda_j$ from Lemma \ref{lem:walk representation}, and recall $\mathsf S_\delta$ from Definition \ref{def:walks}. Since $\mathsf S_\delta\Hop_A\mathsf S_\delta^{-1}=\delta^{-1}\Hop_a$ and $\mathsf S_\delta z\Hop_B\mathsf S_\delta^{-1}=\delta\mu\Dop_b$ (as $z=\delta^2b^2\mu$), we have $\Sigma_\delta\mathsf S_\delta\bD\mathsf S_\delta^{-1}\Sigma_\delta=\diag(\Hop_a,\mu\Dop_b)$, while $\boldsymbol\Lambda$ commutes with $\diag(\Hop_a,\mu\Dop_b)$ and $\Sigma_\delta^{-1}\bW \Sigma_\delta^{-1}=\bW$ for any block off-diagonal operator $\bW$. By \eqref{eq:walk representation}, $\boldsymbol\Lambda\Sigma_\delta^{-1}\mathsf S_\delta\bW_h(0)\mathsf S_\delta^{-1}\Sigma_\delta^{-1}\boldsymbol\Lambda^{-1}=\bigl[\begin{smallmatrix}0&\Srv_\eps\\-\Srv_\eps^\tr&0\end{smallmatrix}\bigr]$ and similarly for $\bW_\free$ and $\Srv_{\eps,\free}$. Moreover, writing $\mathsf g_\delta(-p)=\Lambda_{j_N}(p)(1-\delta^2p^2)^{-N/2}/\Lambda_{j_0}(p)$ and using $P_{\delta,\mu}(\xi)=0$, we find $\boldsymbol\Lambda\Sigma_\delta\mathsf S_\delta\be_{\delta\xi}=\Lambda_{j_0}(\xi)e_{\delta,\xi}$, where
\[
e_{\delta,\xi}(u):=\frac{\xi V_\delta(\xi)}{\xi+a}e^{\xi u}\begin{bmatrix}1\\[3pt]\dfrac{\mu\xi\,\mathsf g_\delta(-\xi)}{2(1-\xi^2/b^2)}\end{bmatrix}.
\]
Under $\boldsymbol\Lambda^{-1}$ the upper right block $\Pro\Srv_{\eps,\free}$ of the reference operator becomes $\Wop_\eps^\circ=\Lambda_{j_0}^{-1}\Pro\Lambda_{j_0}\Gop_\eps$. By \eqref{eq:reference amplitude} and Step 1 its amplitude is
\begin{equation}\label{eq:M j0}
M_{j_0}:=\exp\bigl(2j_0E(q_\star)\bigr)\,\chi(q_\star)^{-j_0/2}=\exp\left(-\frac{j_0\delta^3}{4\pi\ii}\int_{\Gamma(\vartheta)}\frac{p^2\ell_\delta(p)}{1-\delta^2p^2}\,\dd p\right)=1+O(\delta).
\end{equation}
At $\vartheta=0$ we repeat the calculation of Lemma \ref{lem:unified well defined}(v) with $\Srv_{\eps,\free}$ and $\mathsf g_\delta(-p)$. The half-line transforms and the reference modes are given by Lemmas \ref{lem:Wiener Hopf} and \ref{lem:empty mode}, with the shift in \eqref{eq:shift of A}. The bound \eqref{eq:g delta bound} justifies shifting $\ii\R$ to $\Gamma_+(0)$. Thus Propositions \ref{prop:principal Pfaffian} and \ref{prop:operator form} give, for $\delta|\xi|,\delta|\eta|<1/40$,
\begin{equation}\label{eq:signed finite id}
\Phi_h(q_\star)=M_{j_0}\,\Xi_{\delta,h},\qquad
\Apr_h(q_\star)_{\delta\xi,\delta\eta}=\Lambda_{j_0}(\xi)\Lambda_{j_0}(\eta)\,\Apr_{\delta,h}^{\mathrm{loc}}(\xi,\eta).
\end{equation}
The subscripts on the left refer to unscaled roots. Write $\bX_0$ and $\mathbf E_\eps$ for the skew-symmetric block operators with zero diagonal and upper right blocks $(I-\Pro)\Srv_{\eps,\free}$ and $\Eop_\eps$, respectively. For $\max(\Re\xi,\Re\eta)<\theta<1/(20\delta)$ and $u_+=\max(u,0)$ the modes lie in $L^2(e^{-2\theta u_+}\dd u)$ and their images under $\bX_0$ and $\mathbf E_\eps$ lie in the dual space $L^2(e^{2\theta u_+}\dd u)$ by Lemma \ref{lem:survival convergence}(i) and the exponential moments of $\Srv_{\eps,\free}$. The latter space is $L^2(\R)\cap L^2(e^{2\theta u}\dd u)$. For fixed $\delta,i$, the symbols of $\Lambda_i^{\pm1}$ are bounded on $|\Re p|\le\theta$, so these operators preserve both spaces by Plancherel and duality. This justifies the pairings by density.

We now continue \eqref{eq:signed finite id} along $\vartheta\in[0,1]$. Differentiating $P_{\delta,\mu}(\xi)=0$ with respect to $a$ and $b$ gives
\[
\partial_aP_{\delta,\mu}(\xi)=-\frac{\mu a\xi^2}{2(a^2-\xi^2)},\qquad
\partial_bP_{\delta,\mu}(\xi)=-\frac{\mu\xi^4}{2b(b^2-\xi^2)}.
\]
Together with $|P_{\delta,\mu}'(\xi)|\ge c\rho|\xi|^3$ this gives $|\partial_a\xi|\le C|\xi|^{-3}$ and $|\partial_b\xi|\le C|\xi|^{-1}$ for large roots. Since the path has bounded length, every root with $\delta|\xi|\le1/100$ at $\vartheta=1$ stays in $\delta|\xi|<1/40$ along the path for small $\delta$. The first identity in \eqref{eq:signed finite id} extends by analyticity in $(a,b)$, with the square root normalized at $\mu=0$. Thus $\Phi_h(q_\star)\ne0$ along the path, and the second identity extends in the same way. The squared roots are pairwise distinct on $|\mu|=\rho$, so \eqref{eq:large circle}, Proposition \ref{prop:fiber sum formula}, and Definition \ref{def:shifted amplitudes} yield
\begin{equation}\label{eq:signed scaled formula}
\begin{split}
\PP(h_t\le2d-g_\delta\mid h_0=f_\delta)=\frac1{2\pi\ii}\oint_{|\mu|=\rho}&z\Omega_N(q_\star)\,e^{tE(q_\star)}\chi(q_\star)^d\,\Phi_{f_\delta}(q_\star)\Phi_{g_\delta}(q_\star)\\
&\times\sum_{\substack{I\subset\Rs_\delta\\|I|\text{ even}}}\Pf[\Apr_{f_\delta}(q_\star)]_I\,\Pf[\Apr_{g_\delta}(q_\star)]_I\prod_{\xi\in I}\nu_\delta(\xi)\,\frac{\dd\mu}\mu.
\end{split}
\end{equation}

\smallskip
\noindent\textbf{Step 3: Matrix bounds and passage to the limit.}
For $\delta|\xi|,\delta|\eta|\le1/100$, the ratio $(p+\xi)/(p-\xi)$ is uniformly bounded on $\Gamma_+$ (for boundary roots, $|\xi-p|$ is bounded below by the separation from $\Gamma_+$; for bulk roots, $\Re\xi>|\xi|/\sqrt2$ and $\Re p$ is bounded), while $|\mathsf g_\delta(-\xi)|\le e^{C|\xi|^2}$ and $|\frac{\xi V_\delta(\xi)}{\xi+a}|\le C$. Hence Plancherel on the rays of $\Gamma_+$ and Cauchy--Schwarz on its compact part give
\[
\|e^{-\theta_\xi|\cdot|}\mathbf p_{\delta,\xi}\|_{L^2}\le Ce^{C|\xi|^2},\qquad \theta_\xi:=\gamma+1+|\xi|.
\]
Applying $\|e^{\theta|\cdot|}\mathbf Z_{\delta,h}e^{\theta|\cdot|}\|_2\le Ce^{C\theta^2}$ with $\theta=\max(\theta_\xi,\theta_\eta)\le1/(20\delta)$, the uniform bound on $(I-S_{\delta,\gamma}Z_{\delta,\gamma})^{-1}$, and $|\log\Lambda_{j_0}(\xi)|\le C\delta|\xi|^3\le C|\xi|^2$ (Lemma \ref{lem:walk representation}), we obtain $|\Apr_h(q_\star)_{\delta\xi,\delta\eta}|\le Ce^{C(|\xi|^2+|\eta|^2)}$ for $\delta|\xi|,\delta|\eta|\le1/100$. Moreover, for $h=f_\delta$, if $\mu_\delta\to\mu$ on $|\mu|=\rho$ and $\xi_\delta\to\xi,\eta_\delta\to\eta$ in $\Rs$, then Lemma \ref{lem:survival convergence}(ii) and \eqref{eq:g delta bound} imply $S_{\delta,\gamma}\to S_\gamma$ and $Z_{\delta,\gamma}\to Z_\gamma$ in Hilbert--Schmidt norm, $e^{-\theta|\cdot|}\mathbf p_{\delta,\xi_\delta}\to e^{-\theta|\cdot|}\mathbf p_\xi$ in $L^2$ for fixed large $\theta$, and $\Lambda_{j_0}(\xi_\delta)\to1$. Consequently $\Xi_{\delta,h}\to\Xi_\ff$ (hence $\Phi_h(q_\star)\to\Xi_\ff$ by \eqref{eq:M j0}) and $\Apr_h(q_\star)_{\delta\xi_\delta,\delta\eta_\delta}\to\Apr_\ff(\xi,\eta)$. The same holds for $g_\delta$ and $\fg$.

If $\delta|\xi|>1/100$ or $\delta|\eta|>1/100$, then $N\le C(|\xi|^2+|\eta|^2)$. As in Lemma \ref{lem:crude bound}, it suffices to show $\|\Kpr_f(q_\star)^{-1}\|\le e^{CN}$ for $f=h-j_0\in\HNz$ with $m\ge1$ particles at $x_1<\cdots<x_m$. Indeed, $|r_i|\le\sqrt2$, $|1\pm r_i|\ge c$ and $|\cau(r_i,r_j)|\le C/\delta$ by the separation of the selected roots from their negatives and the sector bound for the large roots. Thus the same estimates for the shift factors and $\Upr_f(q_\star)$ apply.

Use $F,J_X,H_*,M_X$ from the proof of Proposition \ref{prop:principal Pfaffian}. At $\vartheta=0$, \eqref{eq:compression} and \eqref{eq:finite Woodbury} give
\[
 (H_*^\tr\Kpr_f(q_\star)H_*)^{-1}=M_X^{-1}=J_X+J_XF^\tr\bR_f(0)FJ_X .
\]
Put $\widetilde F:=\Theta_\delta^{j_0/2}\boldsymbol\Lambda\Sigma_\delta^{-1}\mathsf S_\delta F$, where $\Theta_\delta=(1-\delta\pt)(1+\delta\pt)^{-1}$ acts on both components (see the proof of Lemma \ref{lem:walk representation}). Using $\Wop_h(0)=\Theta^{j_0/2}\Wop_f(0)\Theta^{-j_0/2}$ and the resolvent transformation from Step 2, we obtain
\[
F^\tr \bR_f(0)F=(\mathsf m_\gamma^{-1}\widetilde F)^\tr\,\bigl(I-(S_{\delta,\gamma}+B_{\delta,\gamma})E_{\delta,\gamma}\bigr)^{-1}(S_{\delta,\gamma}+B_{\delta,\gamma})\,(\mathsf m_\gamma^{-1}\widetilde F),
\]
where $B_{\delta,\gamma}:=\diag(0,\mu\,\mathsf m_\gamma\Dop_b\mathsf m_\gamma)$ and $E_{\delta,\gamma}:=\mathsf m_\gamma^{-1}\mathbf E_\eps\mathsf m_\gamma^{-1}$. Since $\gamma>|b_0|$, the Hilbert--Schmidt norm of $B_{\delta,\gamma}$ is $O(|\mu|)$ uniformly along the path. As in Lemma \ref{lem:unified well defined}(iii), the inverse stays uniformly bounded for $|\mu|\le\rho$ after decreasing $\rho$ if needed. Substituting this expression for $F^\tr\bR_f(0)F$ continues the formula for $M_X^{-1}$ analytically to $\vartheta=1$.

The proof of Lemma \ref{lem:crude bound} gives $\|J_X\|\le e^{CN}$. To bound $\mathsf m_\gamma^{-1}\widetilde F$, put $\tilde p:=\delta p$. Using $\Lambda_{j_0}\Theta_\delta^{j_0/2}=e^{-\delta j_0\pt}$ and $\Lambda_{j_N}\Theta_\delta^{j_0/2}=e^{-\delta j_N\pt}\Theta_\delta^{(j_0-j_N)/2}$, we find that the bilateral Laplace transforms of the two types of columns of $\widetilde F$ are
\[
e^{-j_0\tilde p}(-1)^{i-1}(1+\tilde p)^{-i},\qquad \delta e^{-j_N\tilde p}\left(\frac{1+\tilde p}{1-\tilde p}\right)^{(j_N-j_0)/2}(1-\tilde p)^{i-1}(1+\tilde p)^{x_i+1-i}(1-\tilde p^2)^{-N/2}.
\]
Since $j_N-j_0=2m-N$ and $x_i\le N-1-(m-i)$, the exponents of $1+\tilde p$ and $1-\tilde p$ in the second expression are $m-N+x_i+1-i\le0$ and $i-1-m\le-1$. As $|j_0|+|j_N|=O(N)$, both expressions are bounded by $e^{CN}/(1+|\Im\tilde p|)$ on $\Re p=\pm\gamma$ for small $\delta$. Plancherel on these lines gives $\|\mathsf m_\gamma^{-1}\widetilde F\|\le e^{CN}$, hence $\|\Kpr_f(q_\star)^{-1}\|\le e^{CN}$.

Putting both regions together gives $|\Apr_h(q_\star)_{\delta\xi,\delta\eta}|\le Ce^{C(|\xi|^2+|\eta|^2)}$ for all distinct $\xi,\eta\in\Rs_\delta$. Combined with the root and weight bounds of Step 1, Hadamard's inequality yields the uniform tail bound \eqref{eq:Hadamard bound} in \eqref{eq:signed scaled formula} and \eqref{eq:unified limit}. Exactly as in the proof of Proposition \ref{prop:convergence}, the integrand of \eqref{eq:signed scaled formula} converges uniformly on $|\mu|=\rho$ to that of \eqref{eq:unified limit}, proving \eqref{eq:signed limit} and the absolute, uniform convergence of \eqref{eq:unified limit}.

For any other pair of contours in Definition \ref{def:unified formula}, choose $c$ larger than $|\Re p|$ on all four contours and $2\max(|a_0|,|b_0|)$ and then take $\rho$ sufficiently small. The contour shifts to $c+\ii\R$ in the proof of Lemma \ref{lem:analytic finite}(i) give the same expressions for both pairs. Indeed, the same two selected zeros near $a_0,b_0$ lie between the contours and the line, and all other selected zeros are to its right. In the double transforms shift one variable at a time, so that the pole $p=-q$ is never crossed. Approximating $\ff,\fg$ by Lemma \ref{lem:approximation}, we obtain independence of all auxiliary choices from \eqref{eq:signed limit}. Joint continuity follows by the diagonal argument of Corollary \ref{cor:properties}(i).
\end{proof}

\subsection{The degenerate finite lines and the upper tail}\label{subsec:degenerate lines}

To continue $\Fc_T^{a,b}$ analytically across $\{a=0\}\cup\{b=0\}\cup\{a+b=0\}$, and across $a=0$ when $b=\infty$, we shift $\Gamma$ and $\Gamma_+$ to the right, to a fixed vertical line $c+\ii\R$, where $c>0$ is large compared with $1+|a|+|b|+L^{-1/2}$. The selected zeros then split into \emph{boundary roots} in $|p|<c/2$ (two for finite $b$ and one for $b=\infty$) and \emph{bulk roots} $\mathscr B:=\{\xi\in\Rs:\Re\xi>c\}$. For finite $b$ we rescale the spectral variable to $\zeta:=b^2\mu$, so that
\[
\widetilde P_\zeta(p):=b^2P_\mu(p)=(a^2-p^2)(b^2-p^2)e^{-2Lp^2}+\tfrac14\zeta p^2
\]
remains regular at $b=0$.

\begin{lemma}\label{lem:analytic finite}
Fix $T>0$ and $\ff,\fg\in\UC$.
\begin{enumerate}[label=(\roman*)]
\item The function $(a,b,s)\mapsto\Fc_T^{a,b}(s;\ff,\fg)$, defined by \eqref{eq:unified limit} for nondegenerate $(a,b)\in\R^2$ and $s\in\R$, extends to an entire function on $\C^3$. In particular, $\Fc_T^{a,b}(s;\ff,\fg)$ extends uniquely to a continuous function on $\R^2\times(0,\infty)\times\R\times\UC\times\UC$, and \eqref{eq:signed limit} holds for every limit $(a_0,b_0)\in\R^2$.
\item The function $(a,s)\mapsto\Fc_T^{a,\infty}(s;\ff,\fg)$, defined by \eqref{eq:unified limit} for $a\in\R\setminus\{0\}$ and $s\in\R$, extends to an entire function on $\C^2$. Its value at $a=0$ is the continuous extension to $(a,b)=(0,\infty)$.
\item For all $a\in\R$ and $b\in(-\infty,\infty]$ we have $\Fc_T^{a,b}(s;\ff,\fg)\to1$ as $s\to+\infty$.
\end{enumerate}
\end{lemma}

\begin{proof}
(i) Fix $M>3$ and let $(a,b)$ range over the polydisc $\{|a|,|b|<M\}\subset\C^2$. Choose $c$ large depending on $M$ and $L$, and then $\rho_0>0$ small. Write $\varsigma_\delta(p):=(1-\delta^2p^2)^N$ for $\delta>0$, $\varsigma_0(p):=e^{-2Lp^2}$, and $\widetilde P_{\delta,\zeta}(p):=(a^2-p^2)(b^2-p^2)\varsigma_\delta(p)+\frac14\zeta p^2$ for $\delta\ge0$, so that $\widetilde P_{0,\zeta}=\widetilde P_\zeta$. By the binomial lower bound on $\varsigma_\delta$ in $|\Re p|\le2c$, for $|p|\ge c/2$ in that strip and $|\zeta|\le\rho_0$ we have $|\zeta p^2/(4\widetilde P_{\delta,0}(p))|<\frac12$. By Rouch\'e's theorem, $\widetilde P_{\delta,\zeta}$ has exactly four zeros, counted with multiplicity, in $|\Re p|\le2c$, and all four lie in $|p|<c/2$ (for both $\delta=0$ and small $\delta>0$). On $c+\ii\R$ define
\[
\begin{gathered}
H_\delta(x):=\int_{c+\ii\R}e^{-px}\log\frac{\widetilde P_{\delta,\zeta}(p)}{\widetilde P_{\delta,0}(p)}\,\frac{\dd p}{2\pi\ii}\quad(x\ge0),\\
U_\delta(p):=\exp\left(-\int_0^\infty e^{-px}H_\delta(x)\,\dd x\right)\quad(\Re p>-c),\qquad v_\delta:=U_\delta(0),
\end{gathered}
\]
and write $H,U,v$ when $\delta=0$. Moving the line to $3c/2+\ii\R$ and using dominated convergence, for $0\le j\le4$ we have $|H_\delta^{(j)}(x)|\le C|\zeta|e^{-3cx/2}$ and $\sup_{x\ge0}e^{3cx/2}|H_\delta^{(j)}(x)-H^{(j)}(x)|\to0$ locally uniformly in $(a,b,\zeta)$. In particular, $U_\delta$ extends to $\Re p>-3c/2$ and $U_\delta,1/U_\delta=1+O(|\zeta|)$ uniformly on $\Re p\ge-c$.

For $\delta>0$, integrating by parts in $H_\delta$ and closing to the right gives $H_\delta(x)=\frac1x\sum_{\xi\in\mathscr B_\delta}(e^{-x/\delta}-e^{-\xi x})$ ($x>0$) and $U_\delta(p)=\prod_{\xi\in\mathscr B_\delta}\frac{p+\delta^{-1}}{p+\xi}$ (by Frullani's formula), where $\mathscr B_\delta$ is the multiset of $N$ bulk zeros of $\widetilde P_{\delta,\zeta}$ in $\Re p>c$. Hence $\widetilde P_{\delta,\zeta}(p)\,U_\delta(p)U_\delta(-p)/\varsigma_\delta(p)$ is an even monic quartic with constant term $\varkappa^2$, where $\varkappa:=abv_\delta$. Factoring it as $D(p)D(-p)=(p^2+\varkappa)^2-\tau^2p^2$ with $D(p):=p^2+\tau p+\varkappa=(p+\xi_1)(p+\xi_2)$ and evaluating at $p=b$ (and by continuity at $b=0$) yields
\begin{equation}\label{eq:tau sq}
\tau^2=(b+av_\delta)^2-\frac{\zeta\,U_\delta(b)U_\delta(-b)}{4\varsigma_\delta(b)},\qquad
\tau^2-4\varkappa=(b-av_\delta)^2-\frac{\zeta\,U_\delta(b)U_\delta(-b)}{4\varsigma_\delta(b)},
\end{equation}
and the same identities hold at $\delta=0$ by passage to the limit in $|\Re p|<c$. At $\zeta=0$ the left sides are $(a+b)^2$ and $(a-b)^2$. Whenever either vanishes, the corresponding right side is $-\zeta/(4\varsigma_\delta(b))+O(\zeta^2)$. Fix a target $(a_0,b_0)$ in the polydisc. Choose $0<\rho<\rho_0$ sufficiently small and then a neighborhood of the target so that $\tau^2$ and $\tau^2-4\varkappa$ are bounded away from zero on $|\zeta|=\rho$, uniformly for small $\delta\ge0$. If $a_0+b_0\ne0$, take the branch with $\tau=a+b$ at $\zeta=0$. If $a_0+b_0=0$, use either local branch on arcs of the circle. In both cases $|\tau-a-b|$ can be made arbitrarily small, and $b+av_\delta+\tau$ is bounded away from zero on the circle by \eqref{eq:tau sq}. In the lattice variables, $z=\delta^2\zeta$ and
\[
 q(\delta p)=\delta^{N+2}D(p)\prod_{\xi\in\mathscr B_\delta}(p+\xi),\qquad
 q(0)=AB,\qquad V_\delta(p)=\frac{\qst(\delta p)}{q(\delta p)}
 =\frac{(p+a)(p+b)}{D(p)}U_\delta(p).
\]

Now let $(a,b)\in\R^2$ be nondegenerate and $\delta=0$. Take $c$ larger than $|\Re p|$ on both contours in Definition \ref{def:unified formula}, and $\rho$ sufficiently small for those contours. The only zeros of $\widetilde P_\zeta$ between either contour and $c+\ii\R$ are $\xi_1,\xi_2$, counted with multiplicity. We move the contours to this line by residues.
\begin{itemize}
\item By symmetry, $\log V(p)=-\int_\Gamma\ell(q)(p+q)^{-1}\dd q/(2\pi\ii)$ for $p$ to the right of $\Gamma$. Integrating by parts with $\log(p+q)$ and moving the contour across the poles of $\ell'$ at $\xi_1,\xi_2,a,b$ gives
\[
 V(p)=\Pi(p)U(p),\qquad \Pi(p):=\frac{(p+a)(p+b)}{D(p)},\qquad
 \frac{V(p)}{p+a}=\frac{(p+b)U(p)}{D(p)}.
\]
\item The same calculation with the primitive $sp-Tp^3/3$ gives
\[
\Psi=\tfrac s2\bigl(H(0)+\tau-a-b\bigr)-\tfrac T2\bigl(H''(0)+\tfrac13(\tau^3-3\varkappa\tau-a^3-b^3)\bigr),
\]
since $\xi_1+\xi_2=\tau$ and $\xi_1^3+\xi_2^3=\tau^3-3\varkappa\tau$.
\item For $\Ns$, shifting $\Gamma$ right across the zeros $a,b$ and poles $\xi_1,\xi_2$ of $V(-p)$ in $-\frac1{4\pi\ii}\int_\Gamma\log V(p)\frac{V'(-p)}{V(-p)}\,\dd p=\frac1{4\pi\ii}\int_\Gamma\log V(p)\,\dd\log V(-p)$ contributes $\bigl(\frac{V(\xi_1)V(\xi_2)}{V(a)V(b)}\bigr)^{1/2}$. Expand $\log V=\log \Pi+\log U$ on $c+\ii\R$. The $U$--$U$ term equals $\frac12\int_0^\infty xH(x)^2\,\dd x$ by Plancherel. The $U$--$\Pi$ and $\Pi$--$\Pi$ terms vanish upon closing to $\Re p>c$. Integrating the $\Pi$--$U$ term by parts and closing to $\Re p<c$ (crossing the zeros $-a,-b$ and poles $-\xi_1,-\xi_2$ of $\Pi$) contributes $\bigl(\frac{U(\xi_1)U(\xi_2)}{U(a)U(b)}\bigr)^{1/2}$. Multiplying by $V(a)=\Pi(a)U(a)$ gives $\bigl(\frac{\Pi(a)\Pi(\xi_1)\Pi(\xi_2)}{\Pi(b)}\bigr)^{1/2}\frac{U(\xi_1)U(\xi_2)}{U(b)}\exp(\frac12\int_0^\infty xH(x)^2\,\dd x)$. Since $D(b)=b(b+av+\tau)$ and $\Pi(\xi_1)\Pi(\xi_2)=D(a)D(b)/(4abv\tau^2)$, we have $\Pi(a)\Pi(\xi_1)\Pi(\xi_2)/\Pi(b)=(b+av+\tau)^2/(4\tau^2v)$, yielding
\begin{equation}\label{eq:c line N}
\Ns=\frac{\tau+b+av}{2\tau\sqrt v}\,\frac{U(\xi_1)U(\xi_2)}{U(b)}\,\exp\left(\tfrac12\int_0^\infty xH(x)^2\,\dd x\right),
\end{equation}
with $\sqrt v=1$ at $\zeta=0$. For $\delta>0$ the same calculation gives $z\Omega_N(q)$ with $U_\delta,H_\delta,v_\delta$ in place of $U,H,v$.
\item For $\omega(\xi)$ at $\xi\in\{\xi_1,\xi_2\}$ (writing $\eta:=\tau-\xi$), differentiating $\widetilde P_\zeta(p)U(p)U(-p)e^{2Lp^2}=D(p)D(-p)$ gives $\widetilde P_\zeta'(\xi)=2\xi\tau(2\xi-\tau)e^{-2L\xi^2}/(U(\xi)U(-\xi))$. Using $\widetilde P_\zeta(\xi)=0$, $V(\xi)=(\xi+a)(\xi+b)U(\xi)/(2\xi\tau)$, and $(\xi-b)(\eta+b)=b(av-b+2\xi-\tau)$ (together with $(\xi+b)(\eta+b)=D(b)=b(b+av+\tau)$), formula \eqref{eq:unified weights} (with $\zeta=b^2\mu$) simplifies to
\begin{equation}\label{eq:c line omega}
\omega(\xi)=\frac\tau{\tau-2\xi}\,\frac{\xi-b}{\xi+b}\,\frac{U(-\xi)}{U(\xi)}=\frac\tau{\tau-2\xi}\,\frac{av-b+2\xi-\tau}{b+av+\tau}\,\frac{U(-\xi)}{U(\xi)},\qquad \xi\in\{\xi_1,\xi_2\},
\end{equation}
where the second expression is regular at $ab=0$. In particular, $\omega(0)=-1$ if $a=0$, and $\omega(0)=(av-\tau)/(av+\tau)$ if $b=0$. On $\mathscr B$ use \eqref{eq:unified weights} with $\zeta,\widetilde P_\zeta$ in place of $\mu,P_\mu$.
\item In \eqref{eq:unified S}--\eqref{eq:unified p} move one variable at a time, so that the pole $p=-q$ stays to the left. The factor $(p+b)U(p)/D(p)$ has no pole between $\Gamma_+$ and $c+\ii\R$. The pole $p=b$ of $\zeta pe^{Lp^2}/(2(b^2-p^2))$ adds $e^{bu}m[F]$ to the new line integral for $\mathcal M_u[F]$, where
\[
m[F]:=m_*(b+av-\tau)F(b),\qquad m_*:=\frac{2e^{-Lb^2}}{U(-b)},
\]
using \eqref{eq:tau sq} and $\frac{V(b)}{b+a}=\frac{2U(b)}{b+av+\tau}$. In $\mathcal M_u^p\mathcal M_y^q[\cau(p,q)]$ the double residue vanishes since $\cau(b,b)=0$. Moving $\Gamma_+$ right across $p=\xi$ cancels the explicit exponential terms in \eqref{eq:unified p} precisely when $\xi\in\{\xi_1,\xi_2\}$. For these roots the identity $(b+av-\tau)\frac{b+\xi}{b-\xi}=\frac{(b-\xi)(b-\eta)}b\frac{b+\xi}{b-\xi}=b-av+2\xi-\tau$ replaces $m\bigl[\frac{p+\xi}{p-\xi}\bigr]$ by $m_*(b-av+2\xi-\tau)$. In the lattice formulas $e^{Lp^2}$ is replaced by $\mathsf g_\delta(-p)$ and $m_*$ by $2\varsigma_\delta(b)\mathsf g_\delta(-b)/U_\delta(-b)$.
\end{itemize}
We give the estimates for complex $a,b$ in the neighborhood chosen above. Use the factorization in Lemma \ref{lem:unified well defined}(v) to write \eqref{eq:unified profile} with
\[
 R_\gamma=\mathsf m_\gamma\bigl(\mathbf S+\diag(0,\zeta\Hop_b)\bigr)\mathsf m_\gamma,\qquad
 E_\gamma=\mathsf m_\gamma^{-1}\begin{bmatrix}0&\Eop_\ff\\-\Eop_\ff^\tr&0\end{bmatrix}\mathsf m_\gamma^{-1}
\]
in place of $S_\gamma,Z_\gamma$ and $\mathbf E_\ff:=\mathsf m_\gamma E_\gamma\mathsf m_\gamma$ in place of $\mathbf Z_\ff$. Here $\gamma>c$ and $\Hop_b$ is given by its kernel. Write $R_{\delta,\gamma},E_{\delta,\gamma}$ for their lattice counterparts. On $c+\ii\R$,
\[
 \left|\frac{(p+b)U_\delta(p)}{D(p)}\right|\le\frac C{1+|p|},\qquad
 |\cau(p,b)|\le C,\qquad |m[1]|\le C(|\zeta|+|\tau-a-b|).
\]
Thus \eqref{eq:g delta bound} and the proof of Lemma \ref{lem:unified well defined}(ii) show that $R_{\delta,\gamma}$ differs in Hilbert--Schmidt norm by $O(|\zeta|+|\tau-a-b|)$ from its value at $\zeta=0,\tau=a+b$, uniformly for small $\delta\ge0$. At that point $(R_{\delta,\gamma}E_{\delta,\gamma})^2=0$. By Lemma \ref{lem:survival convergence} the $E_{\delta,\gamma}$ are uniformly Hilbert--Schmidt, so the inverses are uniformly bounded on the chosen arcs for small $\rho$. The operators converge in Hilbert--Schmidt norm as $\delta\downarrow0$.

Choose lattice data approximating $T,s,\ff,\fg$ for real $s$, keeping the rates as variables. For $\xi\in\mathscr B_\delta$ we have $\Re\xi>2c$ and $|\varsigma_\delta(\xi)|\asymp\rho|\xi|^{-2}$. Thus the modulus and derivative estimates of Step 1 of Proposition \ref{prop:finite signed convergence} give
\[
 |\widetilde P_{\delta,\zeta}'(\xi)|\ge c_1\rho|\xi|^3,\quad
 |\nu_\delta(\xi)|\le Ce^{-c_1|\xi|^3},\quad
 \#\{\xi\in\mathscr B_\delta:|\xi|\le K\}\le C(1+K^2)
\]
on the whole polydisc, with $c$ large and $\rho_0$ small. Indeed, the factors $|a^2-\xi^2|,|b^2-\xi^2|$ are comparable to $|\xi|^2$, and $V_\delta(\xi)$ and its reciprocal are bounded. At fixed $\zeta$ both parameter derivatives of $\widetilde P_{\delta,\zeta}$ at $\xi$ are $O(\rho)$, so $|\partial_a\xi|+|\partial_b\xi|\le C|\xi|^{-3}$. The bulk roots are therefore simple and can be followed throughout the polydisc, with $\delta|\xi|<1/40$ for any root starting at $\delta|\xi|\le1/100$, by comparison along straight segments.

For fixed $|\zeta|=\rho$ and small $\delta>0$, the two-sheeted surface for $\tau$ over the complement of $\{ab\,\tau^2(\tau^2-4\varkappa)=0\}$ in the polydisc is connected. Indeed, the base is connected, and setting $b=1$, $a=-1+\sqrt\zeta\,x$ in \eqref{eq:tau sq} gives $\tau^2/\zeta=x^2-1/(4\varsigma_\delta(1))+O(\sqrt{|\zeta|})$ for bounded $x$. A loop around either simple zero exchanges the sheets. Thus the lattice identities \eqref{eq:c line N}, \eqref{eq:c line omega}, \eqref{eq:signed finite id} and the finite-rank resolvent formula of Step 3 of Proposition \ref{prop:finite signed convergence} continue from positive $a,b$ to both sheets. The inverses continue meromorphically, and we use the normalized square root of Section \ref{subsec:unified well defined}. The local bounds and the residue formulas extend the identities across $ab=0$ on the chosen arcs.

To see the convergence of the scalar exponent, put $\psi_{1,\delta}=H_\delta(0)+\tau-a-b$ and $\psi_{3,\delta}=H_\delta''(0)+(\tau^3-3\varkappa\tau-a^3-b^3)/3$. From the products for $q,U_\delta$,
\[
\begin{aligned}
 E(q)&=\tfrac\delta4 \psi_{1,\delta},\\
 \log\chi(q)&=\log\frac{(1+\delta\xi_1)(1+\delta\xi_2)}
 {(1+\delta a)(1+\delta b)}-\log U_\delta(1/\delta)
 =\delta \psi_{1,\delta}+\delta^3 \psi_{3,\delta}+O(\delta^4).
\end{aligned}
\]
Indeed, $2H_\delta'(0)=\xi_1^2+\xi_2^2-a^2-b^2$ by the coefficient of $p^{2N+2}$ in $\widetilde P_{\delta,\zeta}$, so the quadratic terms cancel. It follows that $tE(q)+d\log\chi(q)\to\Psi$ and $M_{j_0}=1+O(\delta)$ uniformly on the arcs.

The column bounds in Step 3 apply on $c+\ii\R$ since $(p+\xi)/(p-\xi)$ is uniformly bounded there for all selected roots and the boundary residues are bounded. For $\delta|\xi|>1/100$ or $\delta|\eta|>1/100$ the same finite-rank estimate gives $e^{CN}$, using the uniform inverse bound for $I-R_{\delta,\gamma}E_{\delta,\gamma}$. Hence \eqref{eq:matrix bound} holds in both regions. The weighted columns for converging roots converge by \eqref{eq:g delta bound}, and \eqref{eq:Hadamard bound} gives uniform convergence of the lattice integrands on each arc. The limiting series converges normally, locally uniformly in $s\in\C$.

Changing the sign of $\tau$ flips the two boundary roots. By Proposition \ref{prop:fiber sum formula}, the finite integrand, with measure $\dd\zeta/\zeta$, is $z$ times the full fiber sum on either sheet. Its integral is independent of $\rho$ and equals the matrix integral \eqref{eq:chi contour matrix} with the shifts in Definition \ref{def:shifted amplitudes}. Indeed, the antisymmetrization in Lemma \ref{lem:fiber sums} removes the singularities of the fiber sum jointly in $a,b,z$ for $z\ne0$, so this equality extends from positive $a,b$ to the polydisc. Passing to the limit for real $s$ gives agreement of the integrands on overlapping arcs and of the integrals on overlapping parameter neighborhoods, even for different radii. The same holds for complex $s$ by analyticity. Since $M$ is arbitrary we obtain an entire function on $\C^3$, agreeing with \eqref{eq:unified limit} for nondegenerate real parameters.

For real convergent data the same local convergence proves \eqref{eq:signed limit} at every $(a_0,b_0)\in\R^2$. The diagonal argument of Corollary \ref{cor:properties}(i) gives joint continuity on $\R^2\times(0,\infty)\times\R\times\UC\times\UC$.

(ii) For $|a|<M$ take $c$ large as above. For $b=d\in[d_*,\infty]$ with $d_*>4c$, the same shift $\Gamma\to c+\ii\R$ with $\mu$ directly gives $P_\mu(p)=(a^2-p^2)(1-p^2/d^2)e^{-2Lp^2}+\frac14\mu p^2$ (with $1/\infty=0$), which has only two zeros $\pm r$ in $|p|<c/2$. The same factorization, now with a single pair of boundary roots, gives $P_\mu(p)U(p)U(-p)e^{2Lp^2}/(1-p^2/d^2)=r^2-p^2$ on $|\Re p|<c$. Evaluating at $p=0$ and taking $r=a$ at $\mu=0$ gives $r=av$. Here $m[F]=0$ (no pole at $d$ is crossed), $V(p)=\frac{p+a}{p+r}U(p)$,
\[
\Ns=\frac{U(r)}{\sqrt v}\exp\left(\tfrac12\int_0^\infty xH(x)^2\,\dd x\right),\qquad
\Psi=\tfrac s2\bigl(H(0)+r-a\bigr)-\tfrac T2\bigl(H''(0)+\tfrac13(r^3-a^3)\bigr),
\]
and differentiation at $p=r$ gives $\omega(r)=-U(-r)/U(r)$, in particular $\omega(0)=-1$ at $a=0$. For $d=\infty$ the bulk roots satisfy $|e^{-2L\xi^2}|\asymp\rho$ on $|\mu|=\rho$, and the preceding bounds apply with $\mathbf Z_\ff,S_\gamma$ on $c+\ii\R$. Thus the integral is holomorphic for $|a|<M$, $s\in\C$. For $1<a<2$ all these representations agree by the contour shift, so they agree on overlaps by analyticity. For any real $a\ne0$ the same shift with sufficiently small $\rho$ identifies this extension with \eqref{eq:unified limit}. The uniform bulk estimates for large finite $d$ are given in Section \ref{subsec:infinite}.

(iii) First let $(a,b)\in\R^2$ and consider the two terms $I=\emptyset$ and $I=\{\xi_1,\xi_2\}$ in \eqref{eq:signed scaled formula} (those with no bulk root). By Lemma \ref{lem:flips} and the Pfaffian Schur complement, the term indexed by $\{\xi_1,\xi_2\}$ equals the empty term evaluated at $-\tau$. This identity involves no inverse for the flipped factor and extends continuously to $ab=0$. By the finite version of \eqref{eq:c line N}, the sum of the two terms equals
\[
\frac{\tau+b+av_\delta}{2\tau}\mathcal I_\delta(\tau,\zeta)+\frac{-\tau+b+av_\delta}{-2\tau}\mathcal I_\delta(-\tau,\zeta)=\frac{\mathcal I_\delta(\tau,\zeta)+\mathcal I_\delta(-\tau,\zeta)}2+(b+av_\delta)\frac{\mathcal I_\delta(\tau,\zeta)-\mathcal I_\delta(-\tau,\zeta)}{2\tau},
\]
where $\mathcal I_\delta(\tau,\zeta)$ denotes the lattice empty term with the prefactor $(\tau+b+av_\delta)/(2\tau)$ removed. Both $q(\delta p)$ and $U_\delta(\xi_1)U_\delta(\xi_2)$ are symmetric and holomorphic in the boundary roots, including at coalescence. Since $q(1)=(1+\delta\xi_1)(1+\delta\xi_2)2^N/U_\delta(1/\delta)\ne0$ on $|\zeta|\le\rho$ for small $\delta$, the coefficient formula for $\Phi_h(q)$ shows that $\mathcal I_\delta$ is holomorphic near both sheets, including at $\tau=0$. Hence the displayed combination is even in $\tau$ and holomorphic throughout the disc $|\zeta|\le\rho$. At $\zeta=0$ we have $v_\delta=1$ and $q=\qst$ on the sheet $\tau=a+b$. Here $\chi(\qst)=1$, and $\Phi_h(\qst)=1$ extends from $\alpha,\beta>\frac12$ to all positive rates by Lemma \ref{lem:amplitudes}(ii). Thus the expression evaluates to $\mathcal I_\delta(a+b,0)=1$, also when $a+b=0$. By Cauchy's formula its integral over $|\zeta|=\rho$ equals $1$. Passing to the limit $\delta\downarrow0$ gives
\[
\frac1{2\pi\ii}\oint_{|\zeta|=\rho}\Ns\,e^\Psi\,\Xi_\ff\Xi_\fg\bigl(1+\Apr_\ff(\xi_1,\xi_2)\Apr_\fg(\xi_1,\xi_2)\nu(\xi_1)\nu(\xi_2)\bigr)\,\frac{\dd\zeta}\zeta=1.
\]
Every remaining even subset $I\subset\Rs$ contains a bulk root with $\Re\xi>2c$, while $|\xi_1|,|\xi_2|<c/2$, so $\Re\sum_{\xi\in I}\xi>c$. Choosing $\rho$ small so that $|H(0)+\tau-a-b|<c/2$, the factor $e^{\Psi-s\sum_{\xi\in I}\xi}$ gains at most $e^{-cs/4}$ for $s\ge0$ relative to $s=0$, and the absolute sum bound at $s=0$ yields $|\Fc_T^{a,b}(s;\ff,\fg)-1|\le Ce^{-cs/4}$. When $b=\infty$ (and $a\in\R$), the single boundary root satisfies $|r|<c/2$, so $I=\emptyset$ alone integrates to $1$ by analyticity at $\mu=0$, and every nonempty even $I$ contains a bulk root with $\Re\xi>2c$, giving $|\Fc_T^{a,\infty}(s;\ff,\fg)-1|\le Ce^{-cs/2}$ for $s\ge0$.
\end{proof}

\subsection{Infinite boundary parameters and completion of the proof}\label{subsec:infinite}

For $(a,b)=(\infty,\infty)$ the transition function has the following explicit form, in which the interval $[0,L]$ is split at $L/2$. We use \eqref{eq:unified limit} with $P_0(p)=e^{-2Lp^2}$, $P_\mu(p)=e^{-2Lp^2}+\frac14\mu p^2$, $\Gamma=\ii\R$, $V(\infty):=1$, and $\omega(\xi)=-\frac1{4(1+2L\xi^2)V(\xi)^2}$. These are the limits of \eqref{eq:spectral function}--\eqref{eq:limit weights} as $a=b=d\to\infty$ with $\lambda=\mu$ fixed, which corresponds to the spectral parameter $d^2\mu$ in \eqref{eq:unified spectral}. Split each survival kernel at $L/2$ as $\Wop_i=\Wop_i'\Wop_i''$ for $i\in\{\ff,\nw\}$, where $\Wop_i'$ and $\Wop_i''$ are the survival kernels on $[0,L/2]$ and $[L/2,L]$; a restriction identically equal to $-\infty$ gives the free heat kernel $e^{(L/2)\pt^2}$. Using \eqref{eq:boundary form}, put $\mathsf Y_i'(x,y):=[\Wop_i'(\cdot,x),\Wop_i'(\cdot,y)]_\infty$ and $\mathsf Y_i''(x,y):=[\Wop_i''(x,\cdot),\Wop_i''(y,\cdot)]_\infty$, and set
\begin{equation}\label{eq:two infinity}
\begin{gathered}
\log\Xi_\ff:=\frac12\sum_{k\ge1}\frac{(-1)^{k+1}\mu^k}k\int_\R\bigl((\mathsf Y_\ff'\mathsf Y_\ff'')^k-(\mathsf Y_{\nw}'\mathsf Y_{\nw}'')^k\bigr)(x,x)\,\dd x,\\
\Apr_\ff(\xi,\eta):=\langle\be_\xi,\bX_\ff\be_\eta\rangle-[\mathbf h_\xi^1,\mathbf h_\eta^1]_\infty-\mu[\mathbf h_\xi^2,\mathbf h_\eta^2]_\infty-\langle\mathbf v_\xi,\mathbf M_\ff^{-1}\mathbf v_\eta\rangle,
\end{gathered}
\end{equation}
where $\be_\xi(u):=V(\xi)e^{\xi u}(\xi,-2e^{-L\xi^2})^\tr$, $\mathbf h_\xi=(\mathbf h_\xi^1,\mathbf h_\xi^2)^\tr:=\bX_\ff\be_\xi$, $\mathbf M_\ff:=\bigl[\begin{smallmatrix}0&-I\\I&0\end{smallmatrix}\bigr]+\diag(\mathsf Y_\ff',\mu\mathsf Y_\ff'')$, and
\[
\mathbf v_\xi(x):=\bigl([\Wop_\ff'(\cdot,x),\mathbf h_\xi^1]_\infty,\,\mu[\Wop_\ff''(x,\cdot),\mathbf h_\xi^2]_\infty\bigr)^\tr.
\]

\begin{lemma}\label{lem:infinity formula limit}
Fix $T>0$ and $\ff,\fg\in\UC$.
\begin{enumerate}[label=(\roman*)]
\item As $d\to\infty$, we have $\Fc_T^{a,d}(s;\ff,\fg)\to\Fc_T^{a,\infty}(s;\ff,\fg)$ locally uniformly in $(a,s)\in\C^2$, where both sides are the entire functions of Lemma \ref{lem:analytic finite}.
\item The limit $\Fc_T^{\infty,\infty}(s;\ff,\fg)=\lim_{d\to\infty}\Fc_T^{d,d}(s;\ff,\fg)$ exists locally uniformly in $s\in\C$ and is given by \eqref{eq:unified limit} with the data \eqref{eq:two infinity}. Moreover, $\Fc_T^{\infty,\infty}(s;\ff,\fg)\to1$ as $s\to+\infty$.
\end{enumerate}
\end{lemma}

\begin{proof}
We first record bulk root estimates which are uniform in the boundary parameter and cover both parts. Let $|\mu|=\rho$ with $\rho>0$ small, and let $d\in[d_*,\infty]$, where $d_*:=\rho^{-1/4}$. We consider either
\[
P_\mu^d(p):=(a^2-p^2)(1-p^2/d^2)e^{-2Lp^2}+\tfrac14\mu p^2\qquad\text{or}\qquad\Qs_\mu^d(p):=(1-p^2/d^2)^2e^{-2Lp^2}+\tfrac14\mu p^2 .
\]
In the first case $|a|<M$ and $c$ is large compared with $1+M+L^{-1/2}$. In the second case we take $c=0$, and $\Qs_\mu^d$ has no zeros in $|\Re p|\le2c_0$ for small $c_0,\rho>0$. Let $\xi$ be a bulk root, that is, a zero with $\Re\xi>c$. If $d<\infty$, then $|\xi^2-d^2|\ge d^2/2$: otherwise $\Re\xi^2>d^2/2$, so that the unperturbed term is at most $C(1+d^2)e^{-Ld^2}$ in modulus, whereas $|\mu\xi^2|/4\ge\rho d^2/8$, which is impossible for $d\ge\rho^{-1/4}$ and small $\rho$. Hence $|1-\xi^2/d^2|\asymp1+|\xi|^2/d^2$ uniformly in $d\in[d_*,\infty]$. Taking the modulus and the logarithmic derivative of the equation at $\xi$, we obtain
\begin{equation}\label{eq:inf bulk bounds}
|\Re\xi^2|\le C_\rho+C\log(2+|\xi|^2),\qquad \frac{2(P_\mu^d)'(\xi)}{\mu\xi}=1+\frac{\xi^2}{a^2-\xi^2}+\frac{\xi^2}{d^2-\xi^2}+2L\xi^2,
\end{equation}
and the same holds for $\Qs_\mu^d$ with $a$ replaced by $d$; a fraction with $d=\infty$ is read as $0$. Since the two fractions are bounded and $|\xi|$ is large, the term $2L\xi^2$ dominates. Thus all bulk roots are simple. For large $|\xi|$ they satisfy $\Re\xi\ge c_1|\xi|$ and $\Re\xi^3\le-c_1|\xi|^3$, which gives $|\nu(\xi)|\le C_\rho e^{-c_2|\xi|^3}$, and Jensen's formula (centered at $c$ in the first case and at $0$ in the second) gives $\#\{\xi\in\mathscr B^d:|\xi|\le K\}\le C_\rho(1+K^2)$, where $\mathscr B^d$ denotes the set of bulk roots. In particular, $|(\xi+d)/(\xi-d)|$ is uniformly bounded on $\mathscr B^d$. Implicit differentiation using \eqref{eq:inf bulk bounds} bounds $\partial_d\xi$ and $\partial_a\xi$ locally uniformly for large roots, so no root escapes to infinity along a short path in $d$ or in $a$.

(i) For $|a|<M$, choose $c$ large and $\rho>0$ small so that $d_*=\rho^{-1/4}>4c$, and work with the $c+\ii\R$ representation of Lemma \ref{lem:analytic finite}(ii) for $d\in[d_*,\infty]$. As $d\to\infty$, $P_\mu^d\to P_\mu^\infty$ locally uniformly, and the logarithmic symbols on $c+\ii\R$ converge in $L^1$ and $H^1$ with a common Gaussian bound, giving convergence of $H,U,v,r,\Ns,\Psi$, and $\omega$ (including $\omega(0)=-1$ at $a=0$). By \eqref{eq:cell bound}--\eqref{eq:cell variation} and $[f,g]_d\to[f,g]_\infty$, the upper-left kernel $-\mu[\Eop_\ff(u,\cdot),\Eop_\ff(y,\cdot)]_d$ of $\mathbf Z_\ff^d$ converges pointwise to $-\mu[\Eop_\ff(u,\cdot),\Eop_\ff(y,\cdot)]_\infty$ with a uniform Gaussian bound, so $Z_\gamma^d\to Z_\gamma^\infty$ in Hilbert--Schmidt norm for any $\gamma>c$. Likewise $S_\gamma^d\to S_\gamma^\infty$ in Hilbert--Schmidt norm (since $\frac{\mu pe^{Lp^2}}{2(1-p^2/d^2)}\to\frac12\mu pe^{Lp^2}$ with Gaussian decay on $c+\ii\R$), and the weighted columns $e^{-\theta|\cdot|}\mathbf p_\xi^d$ converge in $L^2$ for converging roots with the uniform bound $\|e^{-\theta_\xi|\cdot|}\mathbf p_\xi^d\|_{L^2}\le Ce^{C|\xi|^2}$ ($\theta_\xi=\gamma+1+|\xi|$), because $|(p+\xi)/(p-\xi)|$ is uniformly bounded on $c+\ii\R$ by \eqref{eq:inf bulk bounds}. All estimates persist for complex $d$ in a small sector about $[d_*,\infty)$ (where $|\kappa_d(x)|\le C(\Re d)e^{-(\Re d)|x|}$ still holds), so the integral is real analytic in $d\in[d_*,\infty)$ and holomorphic in $(a,s)\in\{|a|<M\}\times\C$. For $1<a<2$ and $d$ in an open interval about $2d_*$, we have $|\mu|d/a<3\rho^{3/4}<16$ for small $\rho$, so the integral agrees with $\Fc_T^{a,d}(s;\ff,\fg)$ from Lemma \ref{lem:unified well defined}(v) by shifting $\Gamma\to c+\ii\R$. The pole at $d$ and all selected bulk roots lie to the right of this line. By the identity theorem, equality holds for all $d\ge d_*$ and all $|a|<M$. Hadamard's inequality \eqref{eq:Hadamard bound} now gives $\lim_{d\to\infty}\Fc_T^{a,d}(s;\ff,\fg)=\Fc_T^{a,\infty}(s;\ff,\fg)$, locally uniformly in $(a,s)\in\C^2$.

(ii) For finite $d\ge d_*$, put $a=b=d$ and $\lambda=\mu$ in \eqref{eq:limit transition function}, so $\Qs_\mu^d(p)=(1-p^2/d^2)^2e^{-2Lp^2}+\frac14\mu p^2$. For all $d\in[d_*,\infty]$ and $v\in\R$,
\[
\left|\frac{\mu v^2e^{-2Lv^2}}{4(1+v^2/d^2)^2}\right|\le\frac{|\mu|}{8eL},
\]
so for $|\mu|\le\rho$ with a fixed small $\rho$ the function $\Qs_\mu^d$ has no zeros on $\ii\R$ and the logarithmic symbol is well defined there, uniformly in $d\in[d_*,\infty]$. Set $\mathsf Y_{i,d}'(x,y):=[\Wop_i'(\cdot,x),\Wop_i'(\cdot,y)]_d$ and $\mathsf Y_{i,d}''(x,y):=[\Wop_i''(x,\cdot),\Wop_i''(y,\cdot)]_d$ for $i\in\{\ff,\nw\}$. Near $\mu=0$, where $|\mu|d^2<16$, expanding $\log\Xi_\ff$ from \eqref{eq:Xi} gives $\frac12\sum_{k\ge1}\frac{(-1)^{k+1}\mu^k}k\Tr\bigl((\Kop_\ff^d)^k-(\Kop_{\nw}^d)^k\bigr)$ with $\Kop_i^d=\Dop_d\Wop_i^\tr\Dop_d\Wop_i$. Telescoping the difference using $\Wop_{\nw}-\Wop_\ff=\Eop_\ff$, justifying cyclic integration by Lemma \ref{lem:Gaussian bound} and the exponential decay of the kernel of $\Dop_d$, and splitting $\Wop_i=\Wop_i'\Wop_i''$ yields the first line of \eqref{eq:two infinity} with $\mathsf Y_{i,d}',\mathsf Y_{i,d}''$ in place of $\mathsf Y_i',\mathsf Y_i''$. For the matrix, recall that $\bD_\mu=\diag(\Dop_d,\mu\Dop_d)$ in the present case, and put $\mathbf U:=\diag(\Wop_\ff',(\Wop_\ff'')^\tr)$ and $\mathbf J:=\bigl[\begin{smallmatrix}0&I\\-I&0\end{smallmatrix}\bigr]$. Then $\bW_\ff=\mathbf U\mathbf J\mathbf U^\tr$, $\mathbf U^\tr\bD_\mu\mathbf U=\diag(\mathsf Y_{\ff,d}',\mu\mathsf Y_{\ff,d}'')$, and
\[
(I+\bD_\mu\bW_\ff)^{-1}\bD_\mu=\bD_\mu-\bD_\mu\mathbf U\mathbf M_{\ff,d}^{-1}\mathbf U^\tr\bD_\mu,\qquad \mathbf M_{\ff,d}:=\mathbf J^{-1}+\diag(\mathsf Y_{\ff,d}',\mu\mathsf Y_{\ff,d}'').
\]
Substituting into \eqref{eq:profile matrix} (using $\bX_\ff^\tr=-\bX_\ff$ and $\bD_\mu^\tr=-\bD_\mu$) gives the second line of \eqref{eq:two infinity} with $[\cdot,\cdot]_d$ in place of $[\cdot,\cdot]_\infty$.

By \eqref{eq:cell bound} and \eqref{eq:cell variation}, $|\mathsf Y_{i,d}'(x,y)|+|\mathsf Y_{i,d}''(x,y)|\le Ce^{-c_2|x-y|}$ uniformly for $d\in[d_*,\infty]$. The kernels converge pointwise to $\mathsf Y_i',\mathsf Y_i''$ as $d\to\infty$, hence strongly as operators (testing on compactly supported functions and using the uniform Schur norm bound). Eliminating the second component in $\mathbf M_{\ff,d}$ reduces its inversion to that of $I+\mu\mathsf Y_{\ff,d}''\mathsf Y_{\ff,d}'$, whose Neumann series converges uniformly on a common small disc $|\mu|\le\rho$, with $\mathbf M_{\ff,d}^{-1}\to\mathbf M_\ff^{-1}$ strongly.

To justify the cycle expansion on $|\mu|\le\rho$ uniformly in $d\in[d_*,\infty]$, consider a half-interval survival column $w_x$ with endpoint $x$ and its free counterpart $w_x^{\free}$. For $x>0$, $\|w_x-w_x^{\free}\|_j\le Ce^{-c_3(j^2+x^2)}$: if $|j-x|$ is large compared with $|j|+x$ this follows from \eqref{eq:cell variation}, while otherwise both $j$ and $x$ are large and positive and the reflection principle bounds the probability that the bridge reaches $\max\ff\le M$ (with variation controlled by monotonicity as in \eqref{eq:cell variation}). For $x<0$, the surviving column $w_x$ on a half-interval containing a maximizer of $\ff$ satisfies $\|w_x\|_j\le Ce^{-c_3(j^2+x^2)}$ for the same reason (the path must exceed $-M$). In a $2k$-cycle of $(\mathsf Y_{\ff,d}'\mathsf Y_{\ff,d}'')^k-(\mathsf Y_{\nw,d}'\mathsf Y_{\nw,d}'')^k$ starting at $x$: if some integration variable differs from $x$ by at least $|x|/2$, half the exponential decay along the cycle supplies $e^{-c_4|x|}$; otherwise, for $x>0$ we subtract the common free product and telescope, and for $x<0$ we bound the cycle containing a maximizer half-interval in each product, obtaining the same decay $e^{-c_4|x|}$ while retaining half the exponential decay between successive variables. Integrating out the remaining variables bounds the absolute integral of the difference by $kC^{2k}$. Thus the first line of \eqref{eq:two infinity} converges normally on a common small disc $|\mu|\le\rho$ and converges as $d\to\infty$.

On $|\mu|=\rho$, the logarithmic symbols and their derivatives have a common Gaussian bound, so the scalar factors converge as in Lemma \ref{lem:scalar asymptotics} (with $V_\mu^d(d)\to1$ by \eqref{eq:V representation}). By \eqref{eq:inf bulk bounds}, all roots in $\Rs^d$ satisfy $\Re\xi\ge c_5>0$ uniformly, $\omega(\xi)\to-\frac1{4(1+2L\xi^2)V(\xi)^2}$, and $|(\xi+d)/(\xi-d)|\le C$. Writing $\mathbf h_{\xi,d}:=\bX_\ff\be_{\mu,\xi}^d$, the decomposition \eqref{eq:hitting exponentials} and \eqref{eq:cell variation} yield $\|\mathbf h_{\xi,d}^1\|_j+\|\mathbf h_{\xi,d}^2\|_j\le Ce^{C|\xi|^2-c_6|j|}$ (the free terms are multiples of $\one_{(-\infty,0]}e^{\xi\cdot}$ and its heat convolution, and integrating $\Eop_\ff$ against $e^{\xi u}$ costs at most $Ce^{C|\xi|^2}$), and convergence in cell norm on each unit interval for converging roots. By \eqref{eq:cell bound}, $[\mathbf h_{\xi,d}^1,\mathbf h_{\eta,d}^1]_d+\mu[\mathbf h_{\xi,d}^2,\mathbf h_{\eta,d}^2]_d$ converges to its $d=\infty$ counterpart and $\mathbf v_{\xi,d}\to\mathbf v_\xi$ in $L^2$; the first term $\langle\be_{\mu,\xi}^d,\bX_\ff\be_{\mu,\eta}^d\rangle$ is bounded and converges by \eqref{eq:hitting pairing}. This proves \eqref{eq:matrix bound} and convergence of the entries. All estimates extend locally to complex $d$ near $[d_*,\infty)$, so the integral is real analytic in $d\ge d_*$, agrees with $\Fc_T^{d,d}(s;\ff,\fg)$ on an interval near $2d_*$ where $\rho d^2<16$ (and hence for all $d\ge d_*$ by the identity theorem), and converges as $d\to\infty$ to \eqref{eq:two infinity} locally uniformly in $s\in\C$ by Hadamard's inequality \eqref{eq:Hadamard bound}. Finally, $I=\emptyset$ integrates to $1$ by analyticity at $\mu=0$, and every nonempty even $I$ satisfies $\Re\sum_{\xi\in I}\xi\ge2c_5$; shrinking $\rho$ so that the coefficient of $s$ in $\Psi$ has modulus at most $c_5$ yields $|\Fc_T^{\infty,\infty}(s;\ff,\fg)-1|\le Ce^{-c_5s}$ for $s\ge0$.
\end{proof}

We next identify the limit of the current through the left boundary for unit boundary rates and the empty initial condition. This is the only additional probabilistic input needed for the comparison of boundary rates below.

\begin{lemma}\label{lem:unit empty}
Let $\alpha=\beta=1$, $N\delta^2\to2L$ and $\delta^3t\to2T>0$, and start the open TASEP from the empty profile $\emp(j)=-j$. Let $J_t$ be the number of particles that have entered up to time $t$. Then $\delta(t/2-2J_t)$ converges in distribution to a random variable $Z_T$ with $\PP(Z_T\le s)=\Fc_T^{\infty,\infty}(s;\nw,\nw)$ for all $s\in\R$.
\end{lemma}

\begin{proof}
For the empty profile we have $\Phi_\emp=1$ and $\Apr_\emp=\Cpr$, and in the limit $\Xi_{\nw}=1$ and $\Apr_{\nw}=\cau$ (by Remark \ref{rem:narrow wedge} and the analytic continuation in the boundary parameter in the proof of Lemma \ref{lem:infinity formula limit}(ii), applied entry by entry). Put $n=N+2$, $z=\mu/\delta^2$, and $P_z(\delta p)=(1-\delta^2p^2)^n+\frac14\mu p^2$. As a polynomial in $x=\delta^2p^2$, $(1-x)^n+\frac\mu{4\delta^2}x$ has a multiple root at $\mu\neq0$ only when $1-x=-nx$, that is, $\mu=4(n-1)\delta^2(1+\frac1{n-1})^n\to8Le$, which is also the minimum of $4(1+\delta^2v^2)^n/v^2$ over $v\neq0$. Thus on a sufficiently small fixed circle $|\mu|=\rho$, $P_z(\delta p)$ has no zeros on $\ii\R$ and all $n$ of its zeros in the right half-plane are simple (with no opposite pair), so \eqref{eq:large circle} and Proposition \ref{prop:fiber sum formula} apply to the Bethe factor $q$ formed from these zeros.

Choose $d\in\Z$ with $s_\delta=2\delta(d+t/4)\to s$. Since $h_t(j)-j$ is nonincreasing in $j$ and $h_t(0)=-2J_t$, the event $h_t\le2d-\emp$ is exactly $\delta(t/2-2J_t)\le s_\delta$. With $a_\delta=b_\delta=\delta^{-1}$, the logarithmic symbols converge in $H^1(\R)$ and $L^1(\R,(1+v^2)\dd v)$ to the symbol for $(\infty,\infty)$ (taking $\rho$ small so the fraction in the logarithm has modulus at most $\frac12$), and the integral identities of Lemma \ref{lem:scalar asymptotics} extend from a neighborhood of $0$ to $|\mu|\le\rho$ by analyticity of $q$. In \eqref{eq:normalization factor one} all unperturbed roots equal $1$, giving $z\Omega_N(q)\to\Ns$ and $e^{tE(q)}\chi(q)^d\to e^\Psi$ (since $V_{\delta,\mu}(1/\delta)\to1$ by \eqref{eq:V representation}).

For a root $\xi$ of $P_z(\delta p)$ in the right half-plane, put $r=\delta\xi$ and $\eta=|1-r^2|$. Then $\eta^n=\rho|\xi|^2/4$ and $2\partial_p(P_z(\delta p))|_{p=\xi}/(\mu\xi)=1+n\delta^2\xi^2/(1-r^2)$. The first identity excludes $|r|\ge2$ for small $\delta$ (as $(|r|^2-1)^n\le\rho|r|^2/(4\delta^2)$ fails), and for large $|\xi|$ gives $|\log\eta|\le C_\rho\delta^2\log(2+|\xi|)$ and $|1-\eta|/|r|^2\le C_\rho\log(2+|\xi|)/|\xi|^2$. Following $r(u)^2=1+ue^{4\ii\varphi}$ between $\eta$ and $1$ as in the proof of \eqref{eq:cubic lower bound} yields $|\Re\mathfrak l(r)-\Re\mathfrak l(r(1))|\le2|r||\log\eta|=o(|r|^3)$ and hence the same cubic lower bound on $\Re\mathfrak l(r)$ and $|\nu_\delta(\xi)|\le Ce^{-c_1|\xi|^3}$ (also $\eta$ stays bounded away from $0$, so $|(r+1)/(r-1)|$ is bounded). Bounded roots converge by Hurwitz's theorem with $\omega_\delta(\xi)\to-\frac1{4(1+2L\xi^2)V(\xi)^2}$, and Jensen's formula gives $\#\{\xi\in\Rs_\delta:|\xi|\le R\}\le C_\rho(1+R^2)$. For large $|\xi|$,
\[
 2\Re(r^2)=|r|^4+1-\eta^2\ge-o(|r|^2),
\]
so $\Re\xi\ge c_1|\xi|$. The bounded roots stay a positive distance from $\ii\R$, whence $|\cau(\xi,\xi')|\le C$ for all $\xi,\xi'\in\Rs_\delta$.

Hadamard's inequality \eqref{eq:Hadamard bound} gives $\PP(\delta(t/2-2J_t)\le s_\delta)\to\Fc_T^{\infty,\infty}(s;\nw,\nw)$, which is continuous in $s$. The upper tail follows from Lemma \ref{lem:infinity formula limit}(ii). For the lower tail, apply \eqref{eq:sub-interval} with $j_*=0$ and $K=\lceil(t/\theta)^{2/3}\rceil$, $\theta=2T(2/L)^{3/2}$, and use \cite[Proposition 2.5]{Sch23} as in Lemma \ref{lem:tightness}.
\end{proof}

Finally, we compare arbitrary boundary rates by coupling. We realize a larger boundary rate by adding independent Poisson rings at the corresponding boundary while keeping all other clocks, and write $h_t^{\alpha,\beta;f}$ for the height function started from $f$. We also allow the rates $\alpha=\infty$ and $\beta=\infty$, for which the update at the corresponding boundary site is performed at time $0$ and immediately after every other update. Thus an instantaneous boundary site is kept one unit below its neighbor. For fixed $t>0$ this is the limit of the coupled processes as the rate increases to infinity, since only finitely many bulk rings occur on $[0,t]$.

\begin{lemma}\label{lem:boundary comparison}
Let $0<\alpha_1\le\alpha_2\le\infty$ and $0<\beta\le\beta'\le\infty$. Then, in the above coupling, simultaneously for all $t\ge0$, $f\in\HN$ and $0\le j\le N$,
\begin{equation}\label{eq:discrepancy}
0\le h_t^{\alpha_1,\beta;f}(j)-h_t^{\alpha_2,\beta;f}(j)\le h_t^{\alpha_1,\beta';\emp}(0)-h_t^{\alpha_2,\beta';\emp}(0).
\end{equation}
The analogous bound at the right endpoint $N$ follows by reflection.
\end{lemma}

\begin{proof}
Write $h^1,h^2,h^3,h^4$ for the four height functions in \eqref{eq:discrepancy}, in the order of their appearance. The update maps $\Uc_x$ preserve the pointwise order, which gives the first inequality. In the occupation variables $\eta(x)=\frac12(h(x+1)-h(x)+1)$, increasing $\alpha$ adds particles, while emptying $f$ to $\emp$ and increasing $\beta$ remove particles. These orders are preserved by common rings, so $h^1-h^2$ and $h^3-h^4$ are nonincreasing in space, while $h^1-h^3$ and $h^2-h^4$ are nondecreasing.

We verify $h^1+h^4\le h^2+h^3$ by induction on the updates; equality holds at $t=0$. At a common ring at $j$, let $x,y$ be neighbors of $j$ maximizing $h^1$ and $h^4$, respectively. If $x\ge y$, then $h^1(x)-h^2(x)\le h^3(x)-h^4(x)\le h^3(y)-h^4(y)$; if $x\le y$, then $h^1(x)-h^3(x)\le h^2(x)-h^4(x)\le h^2(y)-h^4(y)$. Since $\Uc_j$ sets the height at $j$ to the maximum of its neighbors minus $1$, both cases preserve $h^1+h^4\le h^2+h^3$ at $j$. At an extra entrance update only $h^2$ and $h^4$ change, at the site $0$, to $h^2(1)-1$ and $h^4(1)-1$, and $h^1(0)-h^3(0)\le h^1(1)-h^3(1)\le h^2(1)-h^4(1)$. At an extra exit update only $h^3$ and $h^4$ change, at the site $N$, to $h^3(N-1)-1$ and $h^4(N-1)-1$, and $h^1(N)-h^2(N)\le h^1(N-1)-h^2(N-1)\le h^3(N-1)-h^4(N-1)$. This completes the induction, and hence $h^1(j)-h^2(j)\le h^3(j)-h^4(j)\le h^3(0)-h^4(0)$.
\end{proof}

\begin{proof}[Proof of Theorem \ref{thm:open KPZ FP} for all $a,b\in(-\infty,\infty\rbrack$]
For $m>0$, let $h^{m,f}$ be the open TASEP started from $f\in\HN$ in which each of the two boundary rates is capped at $\varrho_m:=(1+\delta m)/2$, coupled to the original process $h^f$ as above. We claim that for every $\eta>0$ and any sequence with $\delta^2N\to2L$ and $\delta^3t\to2T>0$, and with arbitrary rates $\alpha,\beta\in(0,\infty)$,
\begin{equation}\label{eq:rate transfer}
\lim_{m\to\infty}\limsup_{\delta\downarrow0}\PP\left(\delta\sup_{f\in\HN}\|h_t^{m,f}-h_t^f\|_\infty>\eta\right)=0.
\end{equation}
We change the two boundary rates one at a time. If $\alpha>\varrho_m$, we apply \eqref{eq:discrepancy} with $\alpha_1=\varrho_m$, $\alpha_2=\alpha$ and $\beta'=\infty$. By the monotonicity of the heights in the rates, $h_t^{\varrho_m,\infty;\emp}(0)-h_t^{\alpha,\infty;\emp}(0)\le h_t^{\varrho_m,\varrho_m;\emp}(0)-h_t^{\infty,\infty;\emp}(0)$. The exit discrepancy has the same bound by reflection (any unit parity shift cancels in the difference). For $N\ge4$, deleting the two instantaneous endpoints leaves the open TASEP on $N-2$ sites with unit boundary rates started from $-1+\emp_{N-2}$, so its height at $0$ equals that of the shortened empty unit-rate system minus $2$, and $(N-2)\delta^2\to2L$. Write $X_\delta\le Y_{\delta,m}$ for the centered and rescaled heights at $0$ of the instantaneous and of the capped empty systems. By Lemma \ref{lem:unit empty} and Lemma \ref{lem:analytic finite}(i), their distribution functions converge to $\Fc_T^{\infty,\infty}(s;\nw,\nw)$ and $\Fc_T^{m,m}(s;\nw,\nw)$, respectively, and the latter tends to the former as $m\to\infty$ by Lemma \ref{lem:infinity formula limit}(ii). For any $K>0$ and any finite grid $\mathcal D\subset[-K,K]$ of mesh less than $\eta$ containing $\pm K$,
\[
\PP(Y_{\delta,m}-X_\delta>\eta)\le\PP(X_\delta<-K)+\PP(Y_{\delta,m}>K)+\sum_{u\in\mathcal D}\bigl(\PP(X_\delta\le u)-\PP(Y_{\delta,m}\le u)\bigr).
\]
Letting $\delta\downarrow0$, then $m\to\infty$, and then $K\to\infty$, and using the tightness provided by Lemma \ref{lem:unit empty} and Lemma \ref{lem:analytic finite}(iii), we obtain \eqref{eq:rate transfer}.

Now let convergent data have limit $(a,b,T,s,\ff,\fg)$ with $a,b\in(-\infty,\infty]$. For fixed $m>0$, the capped parameters converge to $(\min(a,m),\min(b,m))\in\R^2$. By Lemma \ref{lem:analytic finite}(i) and \eqref{eq:rate transfer}, the lower and upper limits of $\PP(h_t\le2d-g_\delta\mid h_0=f_\delta)$ are bounded between $\Fc_T^{\min(a,m),\min(b,m)}(s-\eta;\ff,\fg)$ and $\Fc_T^{\min(a,m),\min(b,m)}(s+\eta;\ff,\fg)$ (up to an error vanishing as $m\to\infty$). Letting $m\to\infty$ using Lemma \ref{lem:infinity formula limit} (and reflection symmetry $\Fc_T^{\infty,b}(s;\ff,\fg)=\Fc_T^{b,\infty}(s;\ff^\leftarrow,\fg^\leftarrow)$ when $a=\infty,b\in\R$) and then $\eta\downarrow0$ proves \eqref{eq:limit of distribution functions} for all $a,b\in(-\infty,\infty]$.

Independence of the auxiliary choices in Definition \ref{def:unified formula} follows from \eqref{eq:limit of distribution functions} and Lemma \ref{lem:approximation}. Since \eqref{eq:limit of distribution functions} allows all parameters to vary simultaneously, the diagonal argument of Corollary \ref{cor:properties}(i) gives continuity of $\Fc_T^{a,b}(s;\ff,\fg)$ on $(-\infty,\infty]^2\times(0,\infty)\times\R\times\UC\times\UC$ (with the $\arctan$ topology on $(-\infty,\infty]$), which also confirms that Definition \ref{def:unified formula} agrees with the unique continuous extension on $\{a=0\}\cup\{b=0\}\cup\{a+b=0\}$. For tightness of the rescaled heights $\fh_\eps^*$ at a fixed time, the upper tail follows from \eqref{eq:limit of distribution functions} and the $s\to+\infty$ limit in Lemmas \ref{lem:analytic finite}(iii) and \ref{lem:infinity formula limit}(ii), while the lower tail follows from \eqref{eq:rate transfer} and the coupling in Lemma \ref{lem:tightness} (applied to the capped process, whose rates are eventually at most $1$). The proof of Proposition \ref{prop:one time} now identifies every subsequential limit uniquely via \eqref{eq:transition kernels}, establishing part (i). Finally, the diagonal argument for weak continuity on $(-\infty,\infty]^2\times(0,\infty)\times\UC$ and the induction for \eqref{eq:several times}--\eqref{eq:Chapman Kolmogorov} in Section \ref{subsec:proof KPZ} use no restriction on the boundary rates, completing parts (ii) and (iii).
\end{proof}

\begingroup
\let\clearpage\relax
\let\newpage\relax
\bibliographystyle{goodbibtexstyle}
\bibliography{bib}
\endgroup

\end{document}